\documentclass[11pt,twoside,reqno]{amsart}

\usepackage[no-math]{fontspec}
\usepackage{xeCJK}
\IfFontExistsTF{Songti SC}
{\setCJKmainfont[ItalicFont=FandolKai-Regular.otf]{Songti SC}}
{\setCJKmainfont[BoldFont=FandolSong-Bold.otf, ItalicFont=FandolKai-Regular.otf]{FandolSong-Regular.otf}}
\setCJKsansfont[BoldFont=FandolHei-Bold.otf]{FandolHei-Regular.otf}
\setCJKmonofont{FandolFang-Regular.otf}

\usepackage{amsmath,amssymb,amsthm,mathtools}
\usepackage{mathrsfs,enumitem,pifont,xcolor}
\usepackage{geometry}
\usepackage{hyperref}
\usepackage[nobysame]{amsrefs}
\hypersetup{
	colorlinks,
	citecolor=black,
	filecolor=black,
	linkcolor=blue,
	urlcolor=blue,
	bookmarksnumbered=true,
	bookmarksopen=false,
	bookmarksdepth=3,
	pdftitle={Global Well-Posedness in Besov Spaces for the Hypo-Viscous Isentropic Compressible Navier--Stokes Equations},
	pdfauthor={},
	pdfkeywords={Compressible Navier--Stokes equations, fractional dissipation, periodic domain, whole space, Besov spaces, global strong solutions, small initial perturbations}
}

\allowdisplaybreaks[4]
\theoremstyle{plain}
\newtheorem{theorem}{Theorem}[section]
\newtheorem{definition}{Definition}[section]
\newtheorem{lemma}{Lemma}[section]
\newtheorem{remark}{Remark}[section]
\newtheorem{proposition}{Proposition}[section]
\newtheorem{corollary}{Corollary}[section]
\newtheorem{englishremark}[remark]{Remark}
\newtheorem{englishtheorem}[theorem]{Theorem}
\newtheorem{englishcorollary}[corollary]{Corollary}
\numberwithin{equation}{section}
\numberwithin{figure}{section}

\makeatletter
\renewcommand{\l@subsection}{\@tocline{2}{0pt}{2.5pc}{2.6em}{}}
\renewcommand{\l@subsubsection}{\@tocline{3}{0pt}{4pc}{3.5em}{}}
\makeatother

\DeclareMathOperator{\Div}{div}
\newcommand{\Rd}{\mathbb{R}^{d}}
\newcommand{\Td}{\mathbb{T}^{d}}
\newcommand{\Zd}{\mathbb{Z}^{d}}
\newcommand{\T}{{\mathbb T^d}}
\newcommand{\R}{\mathbb R}
\newcommand{\Z}{\mathbb Z}
\newcommand{\Q}{\mathbb Q}

\newcommand{\LL}{\mathcal L}

\newcommand{\av}[1]{\langle #1\rangle}
\newcommand{\ip}[2]{(#1,#2)_{L^2}}
\newcommand{\norm}[2]{\lVert #1\rVert_{#2}}

\newcommand{\bs}[2]{\lVert #1\rVert_{B^{#2}}}
\newcommand{\diver}{\operatorname{div}}
\newcommand{\supp}{\operatorname{supp}}

\newcommand{\dd}{\,\mathrm d}

\newcommand{\step}[1]{\par\smallskip\noindent\textbf{#1}\quad}

\begin{document}
	
	\title[Well-Posedness of Hypo-Viscous Compressible Navier--Stokes Equations]{Global Well-Posedness in Besov Spaces for the Hypo-Viscous Isentropic Compressible Navier--Stokes Equations}
	\date{\today}
	
	\author{Yachun Li}
	\address[Yachun Li]{School of Mathematical Sciences, CMA--Shanghai, and MOE--LSC, Shanghai Jiao Tong 
		University \\
		Shanghai 200240, P. R. China;}
	\email{\tt ycli@sjtu.edu.cn}

	\author{Zixuan Qu}
	\address[Zixuan Qu]{School of Mathematical Sciences, Shanghai Jiao Tong University, Shanghai 200240, P. R. China;}
	\email{\tt quzx1010@sjtu.edu.cn}
	
	\begin{abstract}
		We study the isentropic compressible Navier--Stokes equations with fractional viscous term $\mu^\alpha(-\Delta)^{\alpha}u-((2\mu+\lambda)^\alpha-\mu^\alpha)\nabla^\alpha\Div^\alpha u$ in the whole space $\Rd$,
		where $d\ge 2$, $0<\alpha<1$.  In particular, to the best of our knowledge, we establish the first small-data global well-posedness result for this system in the range \(0<\alpha<\tfrac{1}{2}\).
		Assuming that the pressure law is smooth with $P'(\rho)>0$ and that the density is close to a positive
		constant equilibrium, we prove that, for every $s>d/2+1$, sufficiently small initial perturbations
		in the inhomogeneous Besov space $B^s_{2,1}$ generate a unique global strong solution, and we
		establish a global energy--dissipation estimate. The solution maintains strictly positive density
		and depends continuously on the initial data with the same Besov regularity on every finite time
		interval.
		We combine the physical relative energy, a regularized cross energy, and
		the high-frequency Besov energy to obtain global dissipation bounds that retain the derivative
		weights at continuous low frequencies. The proof uses symmetrization through a sound-speed variable,
		Littlewood--Paley decomposition, and commutator estimates adapted to fractional viscosity,
		while treating the principal terms, frequency commutator errors, and cross-energy
		errors simultaneously. Starting from smooth approximations of general initial data, we construct the
		corresponding local solutions of the original system and continue them globally with uniform bounds.
		A stability estimate in \(B^{s-1}_{2,1}\) and a two-scale Bona--Smith comparison then
		yield strong convergence in \(B^{s}_{2,1}\), completing the proof of global well-posedness
		for general Besov initial data. On $\Td$, the same estimates apply to the nonzero Fourier modes,
		and in addition, conservation of mass and momentum controls the zero Fourier mode, and the spectral gap yields exponential decay in the
		zero-momentum frame.
	\end{abstract}
	
	
	\maketitle
	\setcounter{tocdepth}{3}
	\tableofcontents
	
	\section{Introduction}\label{sec:introduction}
	\subsection{The model and fractional operators}\label{sec:model}
	\subsubsection{A model with fractional viscosity of the same order on the periodic domain and in the whole space}\label{sec:problem}
	Let
	\[
	\Omega=\Rd \quad\text{or}\quad \Omega=\Td,\qquad
	\Td:=\Rd/(2\pi\mathbb{Z})^{d}.
	\]
	We consider the initial value problem of the hypo-viscous Navier-Stokes equations
	\begin{equation}\label{eq:model}
		\left\{\begin{aligned}
			&\partial_t\rho+\Div(\rho u)=0,\\
			&\partial_t(\rho u)+\Div(\rho u\otimes u)+\nabla P(\rho)
			=\Div^\alpha T_\alpha(u),
		\end{aligned}\right.
		\qquad(t,x)\in(0,+\infty)\times\Omega.
	\end{equation}
	with the initial data
	\begin{align}\label{eq:periodicity}
		&\qquad\rho|_{t=0}=\rho_0(x),\qquad u|_{t=0}=u_0(x),\qquad x\in \mathbb{R}^{d}\\&\text{or}\notag\\
		&\qquad\rho|_{t=0}=\rho_0(x)=\rho_0(x+2\pi ),\qquad u|_{t=0}=u_0(x)=u_0(x+2\pi),\qquad x\in \mathbb{T}^{d}.\label{eq:periodic-initial-data}
	\end{align}
	Here $\rho>0$ is the density, $u\in\Rd$ is the velocity, and $P=P(\rho)$ is the pressure.
	For $d\ge2$ and $0<\alpha<1$, the $d\times d$ fractional viscous stress is
	\[
	T_\alpha(u)=2\mu^\alpha \mathbb{D}^\alpha u
	+\big[(2\mu+\lambda)^\alpha-2\mu^\alpha\big](\Div^\alpha u)\mathbb{I}_d ,
	\]
	where $\mathbb{I}_d$ is the  $d\times d$  identity matrix, and the viscosity coefficients $\mu$ and $\lambda$ are constants.
	%	and satisfy
	%	\begin{equation}\label{epllitic condition}
		%		\mu>0,\ \ 2\mu+\lambda>0.
		%	\end{equation}
	%	Let \(A_\alpha(\zeta)\) denote the Fourier symbol of $-\Div^\alpha T_\alpha(u)$. If \(\mu>0\) and \(2\mu+\lambda>0\), then
	%	\[
	%	v^{\mathsf T}A_\alpha(\zeta)v
	%	\ge c\,|\zeta|^{2\alpha}|v|^2
	%	\qquad \text{for all } \zeta\ne0 \text{ and } v\in\mathbb R^d,
	%	\]
	%	where \(c=\min\{\mu^\alpha,(2\mu+\lambda)^\alpha\}>0\). 
	%	This uniform lower bound shows that $-\Div^\alpha T_\alpha(u)$ is strongly elliptic of order \(2\alpha\).
	We denote
	$$\Lambda=(-\Delta)^{1/2},$$
	where $(-\Delta)^{1/2}$ is defined by the Fourier transform (see below), then the
	velocity gradient $\mathbb{D}^\alpha u$ and $\Div^\alpha u$ can be represented, respectively, as
	\[
	(\mathbb{D}^\alpha u)_{ij}=\tfrac12(\partial_j\Lambda^{\alpha-1}u_i+\partial_i\Lambda^{\alpha-1} u_j),\]
	and 
	\[ \Div^\alpha u=\sum_{j=1}^d \partial_j\Lambda^{\alpha-1}u_j.
	\]
	The fractional gradient is
	$$\nabla^\alpha f=(\partial_1\Lambda^{\alpha-1} f,\ldots,\partial_d\Lambda^{\alpha-1}f),$$ 
	and since the $\partial_j\Lambda^{\alpha-1}$
	is commutative and $\sum_j(\partial_j\Lambda^{\alpha-1})^2=-\Lambda^{2\alpha}$, the fractional viscous stress gives
	\begin{equation}\label{eq:viscosity}
		-\Div^\alpha T_\alpha(u)
		=\mu^\alpha\Lambda^{2\alpha}u-((2\mu+\lambda)^\alpha-\mu^\alpha)\nabla^\alpha\Div^\alpha u:= \mathcal{L}_{\alpha}u,
	\end{equation}
	where $ \mathcal{L}_{\alpha}u$ is the so-called fractional Lamé–Navier operator. These representations in the whole space can be found in \cite{Scott2023FractionalLame}*{Section~\S3.1} and the same calculation applies to
	periodic Fourier modes.

	%When $\Omega=\Td$, the initial data satisfy the $2\pi$-periodicity condition:
	%\begin{equation}\label{eq:periodicity}
	%	\rho_0(x+2\pi )=\rho_0(x),\qquad u_0(x+2\pi )=u_0(x).
	%\end{equation}
	
	\begin{englishremark}\label{rem:stress-bulk}
		%	将应力张量分解为无迹部分和体积部分
		It is worth noticing that, when $\alpha=1$,
		\eqref{eq:model} recovers the classical compressible Navier--Stokes equations in every $d\ge2$. 
	\end{englishremark}
	\begin{englishremark}[Fractional viscosity coefficients]The fractional  viscous stress can be decomposed as
		\[
		{
			T_\alpha(u)=
			\underbrace{2\mu^\alpha\left(\mathbb D^\alpha u-\frac{\Div^{\alpha}u}{d}\mathbb{I}_d\right)}_{\text{trace-free part}}
			+
			\underbrace{\kappa_{\alpha,d}\,\Div^{\alpha}u\  \mathbb{I}_d}_{\text{volume part}},
			\qquad
			\kappa_{\alpha,d}=(2\mu+\lambda)^\alpha-\frac{2(d-1)}{d}\mu^\alpha .
		}
		\]
		
		We assume 
		\begin{equation}\label{condition}
			\mu^{\alpha}>0, \quad	\kappa_{\alpha,d}=(2\mu+\lambda)^\alpha-\frac{2(d-1)}{d}\mu^\alpha\ge 0.
		\end{equation}
		
		The first term in $T_\alpha(u)$ is the trace-free part, also called the deviatoric stress. Since \(\operatorname{tr}\mathbb D^\alpha u=\Div^{\alpha}u\) and \(\operatorname{tr}\mathbb{I}_d=d\), the matrix \(\mathbb D^\alpha u-(\Div^{\alpha}u/d)\mathbb{I}_d\) has trace zero. In the classical case \(\alpha=1\), this term describes the viscous stress associated with a change in the shape of a fluid element, as in shear deformation. Accordingly, we call $\mu^{\alpha}$ the shear viscosity coefficient of order $\alpha$.
		
		The second term in $T_\alpha(u)$  is the volumetric part, which is a scalar matrix.  So it exerts the same normal stress in every direction. When \(\alpha=1\), $\kappa_{1,d}=\lambda+\frac{2}{d}\mu$, and \(\operatorname{div}u\) is the local rate of volume change per unit volume. This term therefore describes the viscous stress associated with the expansion or compression of a fluid element. Accordingly, we call $\kappa_{\alpha,d}=(2\mu+\lambda)^\alpha-\frac{2(d-1)}{d}\mu^\alpha$ the bulk viscosity coefficient of order $\alpha$.

		Since the shear viscosity is positive, nonnegativity of the bulk viscosity coefficient implies that the fractional Lamé–Navier operator is strongly elliptic of order \(2\alpha\). In fact,
		let \(A_\alpha(\zeta)\) denote the Fourier symbol of $-\Div^\alpha T_\alpha(u)$. Then under assumption $\eqref{condition}$, 
		\[
		v^{\mathsf T}A_\alpha(\zeta)v
		\ge c\,|\zeta|^{2\alpha}|v|^2
		\qquad \text{for all } \zeta\ne0 \text{ and } v\in\mathbb R^d,
		\]
		where \(c=\min\{\mu^\alpha,(2\mu+\lambda)^\alpha\}>0\). 
		%		This uniform lower bound shows that $-\Div^\alpha T_\alpha(u)$ is strongly elliptic of order \(2\alpha\).
		%The trace-free and s of the stress give
		%\[
		%  T_\alpha(u):\mathbb{D}^\alpha u=2\mu^{\alpha}|D^\alpha u-(\frac{\Div^\alpha u}{d})\mathbb{I}_d|^2+\kappa_{\alpha,d}(\Div^{\alpha}u)^2
		% ,\qquad
		%  \kappa_{\alpha,d}=(2\mu+\lambda)^\alpha-\frac{2(d-1)}{d}\mu^\alpha .
		%\]
		%Here the colon denotes the matrix inner product. For $d=3$ the bulk coefficient is
		%$\kappa_{\alpha,3}=(2\mu+\lambda)^\alpha-\tfrac43\mu^\alpha$.
		%At $\alpha=1$ the stress reduces to the classical Newtonian stress
		%$T_1=2\mu D u+\lambda(\Div u)\mathbb{I}_3$, where $D u$ is the symmetric velocity gradient.
		%Since a pure dilation has $\displaystyle D^\alpha u-(\frac{\Div^\alpha u}{3})\mathbb{I}_3=0$, the stress power is nonnegative for every
		%symmetric strain precisely when $\lambda+\tfrac23\mu\ge0$.
	\end{englishremark}
	
	\begin{englishremark}[The zero-order limit and its relation to the Euler equations]\label{rem:stress-endpoint}
		As $\alpha\downarrow0$, we have $\mu^\alpha\to1$ and $(2\mu+\lambda)^\alpha-\mu^\alpha\to0$. The viscosity
		symbol tends to the identity at each nonzero frequency. Keeping the periodic
		zero mode equal to zero gives the following limiting force in the momentum equation:
		\[
		\partial_t(\rho u)+\Div(\rho u\otimes u)+\nabla P(\rho)=-Bu,\qquad
		Bu=\begin{cases}
			u, & \Omega=\Rd,\quad u\in L^2(\Rd),\\
			u-\langle u\rangle, & \Omega=\Td ,
		\end{cases}
		\]
		where $\langle u\rangle$ is the spatial mean. This is the barotropic Euler system
		with zero-order velocity damping. For smooth solutions its mechanical energy
		decreases at the rate $\|Bu\|_2^2$. The undamped Euler system has zero force
		on the right and conserves mechanical energy for such solutions.
		
	\end{englishremark}
	
	\subsubsection{Definition of the fractional operators}\label{sec:operators}
	%The fractional Lamé–Navier operator used in this paper is
	%\begin{equation}\label{eq:viscosity}
	%  \mathcal{L}_{\alpha}u: =\mu^\alpha\Lambda^{2\alpha}u-((2\mu+\lambda)^\alpha-\mu^\alpha)\nabla^\alpha\Div^\alpha u.
	%\end{equation}
	We first give the Fourier definitions of these
	operators on Schwartz functions in the whole space and on smooth periodic functions.
	
	On $\Rd$, we use the normalized Fourier transform
	\[
	\widehat{f}(\xi)=(2\pi)^{-d/2}\int_{\Rd} f(x)e^{-ix\cdot\xi}\,dx;
	\]
	on $\Td$, we use the Fourier series
	\[
	f(x)=\sum_{k\in\Zd}\widehat{f}(k)e^{ik\cdot x},\qquad
	\widehat{f}(k)=\frac{1}{(2\pi)^d}\int_{\Td}f(x)e^{-ik\cdot x}\,dx.
	\]
	We use $\zeta$ to denote either the whole-space frequency $\xi\in\Rd$ or the periodic
	frequency $k\in\Zd$. For $\zeta\ne 0$, define
	\begin{align}
		\widehat{\Lambda^\theta f}(\zeta)
		&=|\zeta|^\theta\widehat{f}(\zeta),\qquad \theta>0,\label{eq:lambda}\\
		\widehat{\nabla^\alpha f}(\zeta)
		&=i\zeta|\zeta|^{\alpha-1}\widehat{f}(\zeta),\label{eq:gradient}\\
		\widehat{\Div^\alpha u}(\zeta)
		&=i|\zeta|^{\alpha-1}\zeta\cdot\widehat{u}(\zeta).\label{eq:divergence}
	\end{align}
	All these multipliers are set to zero at zero frequency. The Fourier transform and scalar multipliers
	act componentwise on vector-valued functions. Both the fractional gradient and the fractional
	divergence are operators of order $\alpha$.
	
	For the definitions and properties of the operators in the whole space, see \cite{Scott2023FractionalLame}*{Sections~\S2 and~\S3.1};
	for the definition and integral representation of the periodic fractional Laplacian, see \cite{RoncalStinga2016}*{Theorem~1.5}.
	The integral kernel representations and corresponding estimates needed below are given in Appendix~\ref{app:fractional}.
	
	\subsubsection{Physical background and applications of fractional operators}\label{sec:background}
	Classical diffusion models % 经典扩散模型。diffusion 指大量粒子的随机运动使它们逐渐散开
	use the Laplacian, a local operator, % 拉普拉斯算子。local 表示只需考察该点附近的函数值
	to describe how random particle motion gives rise to % 引起，产生
	diffusion at the macroscopic scale. % 宏观尺度，即从大量粒子的整体来看
	In systems with long-range interactions, % 长程相互作用，即相距较远的粒子也会互相影响
	heavy-tailed distributions, % 重尾分布，即远离典型值的结果仍有相对较大的概率出现
	or transport across multiple scales, local diffusion may fail to capture the dynamics. % 描述系统如何随时间演变。capture 在这里是“刻画”的意思
	The fractional Laplacian % 分数阶拉普拉斯算子。fractional 指算子的阶数可以不是整数
	couples % 使……相互关联；这里指把不同位置的函数值联系起来
	different points in space and thus provides a natural way to model such anomalous diffusion. % 反常扩散，即扩散规律与通常的布朗扩散不同
	%	为说明分数阶耗散的背景，先回顾全空间上分数阶 Laplace 算子的表示；本文所用的周期算子将在第~\S\ref{subsec:frequency-spaces}~节通过 Fourier 级数定义。记 $\Lambda=(-\Delta)^{1/2}$，则
	%	\begin{equation}\label{eq:revision-001}
		%		\widehat{\Lambda^{2\alpha}f}(\xi)=|\xi|^{2\alpha}\widehat f(\xi).
		%	\end{equation}
	%	当 $0<\alpha<1$ 时，该算子还可写为奇异积分
	%	\begin{equation}\label{eq:revision-002}
		%		(-\Delta)^\alpha f(x)
		%		=c_{d,\alpha}\,\operatorname{p.v.}\!\int_{\R^d}
		%		\frac{f(x)-f(y)}{|x-y|^{d+2\alpha}}\,\mathrm dy,
		%	\end{equation}
	%	从而直接体现不同空间位置之间的相互作用。
	From a probabilistic viewpoint, % 概率论的角度
	for $0<\alpha<1$, the operator $-(-\Delta)^\alpha$ is the generator % 生成元，即描述随机过程如何在极短时间内演变的算子
	of a rotationally invariant % 旋转不变的。改变坐标方向后，过程的概率规律相同
	$2\alpha$-stable Lévy process. % 稳定指数为 2α 的 Lévy（莱维）过程
	At $\alpha=1$, it reduces to $\Delta$ and gives rise to Brownian diffusion~\cite{Applebaum}. % 布朗扩散，即大量粒子作布朗运动时呈现的扩散
	Fractional diffusion therefore allows continuum models % 连续介质模型，即用连续变化的物理量描述物质
	to account for % 把……的影响考虑在内
	random jumps in the microscopic motion % 微观运动，这里指单个粒子尺度上的运动
	of particles.
	
	Fractional and related nonlocal models % 非局部模型，即一个位置的变化可以受远处状态的影响
	have applications in particle transport, biological movement, diffusion in complex media, % 复杂介质。media 是 medium（介质）的复数
	and solid mechanics. % 固体力学
	In their study of foraging % 觅食，即动物寻找食物
	in microzooplankton, % 微型浮游动物
	Bartumeus et al.~\cite{Bartumeus} % 等人，列出首位作者后用来指其余合著者
	found a link between Lévy walks % Lévy 游走，即短程移动中偶尔穿插很长一段移动的随机运动
	and the search for food.
	%	Results，图 1 和图 4。图 1 在期刊第 12772 页，给出不同猎物密度下的运动轨迹。图 4 在第 12773 页，是最直接的依据。	随猎物密度降低，甲藻 Oxyrrhis marina 两次大幅转向之间的运动时长，由近似指数分布转为接近 \(t^{-2}\) 的幂律分布。这一观测支撑你写的“Lévy 游走与资源搜索之间的联系”。
	Mellet, Mischler and Mouhot~\cite{Mellet} studied linear kinetic equations % 动理学方程，用来描述大量粒子的位置和速度分布如何演变
	with collisions % 碰撞，这里指粒子之间的碰撞
	and heavy-tailed equilibrium distributions. % 平衡分布，即系统处于平衡状态时的分布
	They proved that, under an appropriate rescaling of space and time, % 重新选取空间与时间的尺度
	the macroscopic particle density % 粒子密度，即单位体积内的粒子数
	satisfies a diffusion equation with a spatial fractional Laplacian.
	%	作者版第 5–6 页，式 (9)–(11) 和定理 1.1。更一般的线性碰撞算子见第 15 页，定理 3.2、式 (29)。	式 (9) 给出平衡速度分布的重尾条件，式 (10) 给出缩放，定理 1.1 证明粒子分布收敛到 \(\rho(t,x)F(v)\)，其中宏观密度 \(\rho\) 满足式 (11) 的空间分数阶扩散方程。你写的“从重尾平衡分布导出宏观分数阶扩散”由此直接得到。
	Jara, Komorowski and Olla~\cite{Jara2015} studied energy transport in a one-dimensional chain of harmonic oscillators % 谐振子，例如理想弹簧上作往复运动的小球
	subject to % 受到……的作用
	conservative noise. % 守恒型随机扰动，这里指保持总能量和总动量的随机扰动
	They proved that, in the absence of % 在没有……的情况下
	a pinning potential, % 钉扎势，即把振子束缚在某个固定位置附近的势能
	the macroscopic energy profile % 能量的空间分布。profile 在这里指能量随位置的变化
	satisfies a fractional heat equation with diffusion operator $(-\Delta)^{3/4}$.
	%	摘要： 我们研究一条由谐振子组成的一维无限链，其动力学受到一个保持能量和动量守恒的随机项的扰动。我们证明，在无钉扎势的情形下，能量的宏观演化收敛到分数阶扩散方程
	%\[
	%\partial_t u=-(-\Delta)^{3/4}u
	%\]
	%的解。对于有钉扎势的系统，我们证明其能量遵循通常的扩散规律，从而推广了 Basile 和 Olla 的部分结果（《统计物理学杂志》，155 卷第 6 期，1126–1142 页，2014 年）。核心结论在第 3.2.1 节，定理 3.1，式 (3.14)–(3.15)，期刊第 414 页。	式 (3.14) 给出无钉扎谐振子链的平均能量分布在宏观缩放下的极限 \(W\)，式 (3.15) 明确写出 \(\partial_t W=-\widehat c(-\Delta)^{3/4}W\)。你文中的 \(3/4\) 次幂就出自这一式。
	In the context of porous media, % 多孔介质，指内部含有许多孔隙的材料
	de Pablo, Quirós, Rodríguez and Vázquez~\cite{Porous} studied a fractional porous medium equation that combines nonlinear diffusion % 非线性扩散，扩散强度可随局部状态而改变
	with long-range spatial interactions.
	%	第 1 节，式 (1.1) 和式 (1.3)，PDF 第 1–2 页。	式 (1.1) 是 \(\partial_tu+(-\Delta)^{1/2}(\lvert u\rvert^{m-1}u)=0\)，其中 \(m\ne1\) 时有非线性。式 (1.3) 把半阶 Laplace 算子写成遍及 \(\mathbb R^N\) 的奇异积分，直接说明 \(x\) 点的扩散依赖其他位置的函数值。两式合起来正好支撑“非线性扩散与长程空间作用相结合”。
	In solid mechanics, Evgrafov and Bellido~\cite{Elasticity} established a connection between Eringen's model of nonlocal elasticity % 非局部弹性，即某处的应力也受其他位置的变形影响
	and fractional elasticity. % 分数阶弹性，即用分数阶算子描述材料的弹性响应
	In such models, the stress % 应力，指材料内部单位面积上承受的力
	at one point can depend on the strain % 应变，衡量材料相对于原状的变形程度
	at distant points, with the strength of this dependence decaying as a power of the distance. % 随距离按幂律衰减，例如距离加倍，强度变为原来的某个固定比例
	%	在群体动力学中，具有奇异通信核的 Euler 速度一致化系统可用于描述个体间的非局部协同行为，其相互作用项与分数阶 Laplace 算子及交换子具有紧密联系\cite{Do,ChenTanTong}。
	%第 2 节，式 (2) 第三行，PDF 第 3 页。第 3.5 节讨论 Riesz 核，重点看 PDF 第 12 页及命题 11。	式 (2) 把 \(x\) 点的应力写成对其他位置应变 \(\varepsilon(x')\) 的加权积分，直接支撑“某点的本构响应依赖远处的变形”。第 3.5 节选取随距离按幂律衰减的 Riesz 核，并识别出对应的分数阶能量空间，支撑你后半句的“幂律型空间非局部性”。
	
	In fluid mechanics, models with fractional viscosity % 分数阶黏性，即用分数阶算子描述流体的黏性作用
	provide a way to study nonlocal momentum transport % 非局部动量输运，指相隔一定距离的区域之间也能传递动量
	and energy dissipation % 能量耗散，这里指黏性使流体运动的机械能减少
	at different scales. Using data from direct numerical simulations of turbulence, % 湍流直接数值模拟，即直接计算湍流中从大到小各尺度的运动
	Clark Di Leoni et al.~\cite{ClarkDiLeoni2021} examined the correlation % 相关性，即两个量的变化在多大程度上相互关联
	between the subfilter stress % 亚滤波应力，表示滤波未能分辨的小尺度运动对动量输运的影响
	at one point and the filtered strain rate % 滤波应变率，即滤去细小尺度变化后得到的变形速率
	at another. Their eddy-viscosity model, % 涡黏性模型，用一种等效黏性描述湍流涡旋输运动量的作用
	based on fractional velocity gradients, % 分数阶速度梯度，用分数阶导数衡量速度在空间中的变化
	better reproduced the observed long-range correlations in isotropic turbulence % 各向同性湍流，即各方向的统计性质相同
	and in the streamwise direction % 流向，即沿流体主要流动的方向
	of turbulent channel flow. % 槽道湍流，即流体在槽道内形成的湍流
	%	第 3 节图 1；第 4 节式 (4.5)–(4.6)、(4.11)；第 5 节图 6、图 10	图 1 用直接数值模拟数据展示了不同位置的亚滤波应力与滤波应变率之间的相关。式 (4.11) 用分数阶速度梯度构造涡黏性应力。图 6 对应各向同性湍流，图 10 对应槽道湍流的流向，这两幅图直接支持你写的“较好地再现了长程相关”。图 11 中的展向结果不同，所以建议保留“流向上”这个限定。
	Samiee, Akhavan-Safaei and Zayernouri~\cite{Samiee2022} started from a kinetic model with an exponentially tempered Lévy-stable distribution. % 指数截断的 Lévy 稳定分布，即用指数衰减因子抑制分布的尾部
	They derived % 推导出了，即通过计算得到
	a subgrid-scale closure term % 亚格子闭合项，用可计算的量表示网格无法分辨的小尺度运动的影响
	for the filtered Navier--Stokes equations used in large-eddy simulation. % 大涡模拟，直接计算大尺度涡旋，并用模型描述小尺度涡旋的影响
	This term involves a tempered fractional Laplacian % 截断型分数阶拉普拉斯算子，这里用指数因子减弱远距离作用
	acting on the filtered velocity.
	%	第 3.3 节，式 (3.12)、(3.24)–(3.27)	式 (3.12) 在动理学模型中引入指数截断的 Lévy 稳定分布。式 (3.24)–(3.26) 导出作用于滤波速度的分数阶闭合项，式 (3.27) 将它代回滤波动量方程。你这句可以写得更精确些：“作者将亚格子应力的散度表示为作用于滤波速度的分数阶算子的加权组合，其中包含指数截断分数阶 Laplace 算子。
	Hyperviscosity % 超黏性，即利用高阶算子加强对小尺度运动的耗散
	has also been used in numerical simulations of turbulence to control small-scale dissipation and the effects of spectral truncation~\cite{Frisch}. % 谱截断，即只保留有限的频率模态
	%	第 1 页式 (1)–(3)，第 3 页图 1、图 2	作者给出波数 \(k\) 上的超黏性耗散率 \(\mu(k/k_G)^{2\alpha}\)，并讨论固定 \(k_G\)、增大 \(\alpha\) 时与 Galerkin 谱截断的联系。图 1、图 2 展示截断附近的能量堆积。这里研究的是 \(\alpha>1\) 的超黏性，适合支撑你关于“小尺度耗散及谱截断效应”的那一句。
	These examples illustrate how fractional fluid equations can help explain the dynamics of nonlocal models and provide a common framework % 共同的分析框架，即用同一种思路研究不同问题
	for studying the competition between transport, compression, and dissipation. % 输运、压缩和耗散。compression 指流体受压时体积减小
	
	\subsection{Related results for fractional equations}\label{sec:literature}
	
	For equations with fractional dissipation, % 分数阶耗散，这里指通过分数阶算子减弱流体运动中的波动
	the regularity of solutions % 解的正则性，即解有多光滑，例如能求多少阶导数
	depends on the order of dissipation. % 耗散阶数，即耗散算子的微分阶数；下式中为 2α
	Consider the incompressible % 不可压缩的，这里指速度场的散度为零
	Navier--Stokes equations with dissipation $(-\Delta)^\alpha u$. Classical theory gives global regularity % 整体正则性，即光滑解在所有以后时刻都保持光滑
	in the critical and subcritical cases, % 临界和次临界情形；这里分别指 α 等于或大于下文的阈值
	that is, when $\alpha\ge(d+2)/4$. In three dimensions, this condition becomes $\alpha\ge5/4$~\cites{LionsN,Tao}.
	% 第 I 章 §6，注 6.11，第 96–98 页，尤其是式 (6.164)	Lions 在带人工高阶黏性的边值问题中给出 \(m\ge(n+2)/4\) 的能量类唯一性条件。这是阈值的经典出处。你句子里“全空间、纯幂耗散、整体光滑性”的直接出处则是下一行 Tao 的引言。原书未查到出版社开放的整本 PDF。
	Katz and Pavlović~\cite{Katz} studied partial regularity % 部分正则性，这里研究解可能失去光滑性的点集有多小
	for the hyperdissipative % 超耗散的，这里指耗散算子的微分阶数高于二阶
	Navier--Stokes equations.
	% 第 1 节，定理 1.2，期刊第 356 页	对 \(\mathbb R^3\) 上 \(1<\alpha<5/4\) 的方程，若 \(T\) 是光滑解首次失去正则性的时刻，则 \(T\) 时刻的空间奇点集的 Hausdorff 维数至多为 \(5-4\alpha\)。这就是你说的“部分正则性”的具体含义。
	Tao~\cite{Tao} proved that global regularity still holds % 仍然成立。hold 在数学论述中常指结论成立
	when the critical dissipation is weakened by a suitable logarithmic factor. % 被适当的对数因子削弱，即在临界耗散的基础上稍微减弱耗散
	% 第 1 节，期刊第 361–362 页，式 (1) 后的说明、定理 1.1 及式 (2)–(4)	第 361 页说明，在 \(\mathbb R^d\)、\(d\ge3\) 上，纯幂耗散的经典整体正则性阈值为 \(\alpha\ge(d+2)/4\)，代入 \(d=3\) 即为 \(5/4\)。第 362 页定理 1.1 和式 (4) 给出临界耗散经适当对数弱化后仍有整体光滑解的例子。你写的两项结论分别对应这两页。
	These results show that the order of dissipation determines how strongly it controls nonlinear interactions at high frequencies. % 高频非线性相互作用，指空间变化很快的波动通过非线性项相互影响
	The relevant threshold % 阈值，即区分不同情形的界限值
	depends on both the equation and the class of solutions under consideration. % 正在讨论的；这里修饰前面的解的类别
	
	The two-dimensional dissipative surface quasi-geostrophic (SQG) equation % 耗散表面准地转方程，SQG 是 surface quasi-geostrophic 的缩写
	provides another example in which nonlocal transport % 非局部输运，这里指某点的输运速度还取决于其他位置的状态
	competes with % 与……相抗衡，这里指输运和耗散两种作用的竞争
	fractional dissipation. Constantin and Wu~\cite{ConstantinWu} studied the regularity of solutions in the subcritical range.
	% 第 2 节，定理 2.1、2.2，尤其是期刊第 939 页式 (2.1)	定理 2.1 对二维周期 SQG 方程给出 \(\tfrac12<\alpha\le1\) 时的 Sobolev 正则性估计，定理 2.2 讨论唯一性。你可以把“研究了解的正则性”具体写为“在次临界耗散范围 \(\tfrac12<\alpha\le1\) 建立了光滑解的整体存在唯一性”。
	Kiselev, Nazarov and Volberg~\cite{KNV} proved global well-posedness % 整体适定性，即解对所有时间存在、唯一，并且连续依赖于初值
	for the critical dissipative SQG equation with smooth periodic initial data. % 光滑的周期初值，即初始状态随空间位置周期性重复
	Their proof uses a suitable modulus of continuity % 连续模，即用两点之间的距离来估计这两点函数值之差的函数
	and a nonlocal maximum principle. % 非局部最大值原理，这里用它证明两点间的函数值之差始终受连续模控制
	% 第 1 节主定理；第 2–5 节关于连续模的论证	主定理明确针对 \(\alpha=\tfrac12\)、二维光滑周期初值，结论是存在唯一整体光滑解。后文构造随演化保持的连续模，并通过比较输运项和耗散项排除连续模首次失效。这直接支撑你写的“连续模及非局部最大值原理”。
	Caffarelli and Vasseur~\cite{CV} developed a regularity theory for drift-diffusion equations % 漂移扩散方程，同时描述物理量随流动迁移和向周围扩散
	with fractional dissipation and applied it to the critical SQG equation.
	% 第 1 节，定理 1、2、3，尤其是定理 3	定理 1、2 分别从能量控制得到有界性和局部 Hölder 连续性。定理 3 把这些估计用于临界 SQG，证明满足文中能量不等式的解在正时间具有 Hölder 正则性。因此，你写的“先建立漂移扩散正则性理论，再应用于临界 SQG”与文章结构完全对应。
	These works show that the structure of the equation and precise estimates for the nonlocal terms % 非局部项，即计算某点的值时还会用到其他位置的信息
	can provide global control % 整体控制，即能对任意长时间内的解给出估计
	even when the dissipation is of lower order than the classical Laplacian. Extending these arguments % 推广这些论证。arguments 在这里指证明所用的推理
	to compressible systems % 可压缩系统，流体的密度可随压缩或膨胀而改变
	requires additional work because the velocity field is no longer divergence-free. % 散度为零的，即在一点附近单位体积的净流出率为零
	
	For coupled equations, % 耦合方程，即不同未知量通过方程彼此影响
	Stefanov, Wu, Xu and Ye~\cite{Boussinesq} proved global regularity for the two-dimensional fractional Boussinesq system in several subcritical parameter ranges. They also obtained global regularity in part of the critical range under an additional smallness condition % 小性条件，即要求某个量小于给定阈值；这里限制的是初始温度的大小
	on the initial temperature.
	% 第 1 节，定理 1.1、1.2、1.3；临界情形见定理 1.2 和式 (1.7)	定理 1.1、1.3 给出两个次临界参数范围内的整体正则性。定理 1.2 在 \(\alpha+\beta=1\)、\(2/3<\alpha\le10/13\) 时要求 \(\lvert\nu\rvert|\theta_0|_{L^\infty}\le C_0\)，其中 \(\nu\) 是浮力项 \(\nu\theta e_2\) 的系数。这就是你说的“附加温度小性条件”。该文的 \(\alpha,\beta\) 是 \(\Lambda^\alpha,\Lambda^\beta\) 的微分阶数。
	Their results show that global solvability % 整体可解性，即方程有对所有以后时刻都存在的解
	depends both on how dissipation is distributed among the unknowns % 未知量，这里指要求解的函数
	and on how the equations are coupled.
	
	For compressible models with nonlocal velocity alignment, % 非局部速度一致化，即不同位置的个体相互作用，使速度趋于一致
	Do, Kiselev, Ryzhik and Tan~\cite{Do} proved global regularity for the one-dimensional pressureless % 无压的，即模型中没有压力项
	fractional Euler alignment system. Their result illustrates the regularizing effect % 正则化作用，这里指速度趋于一致有助于保持解的光滑性
	of velocity alignment.
	% 第 1 节式 (1.25)–(1.26)，定理 1.1	式 (1.26) 把 \(x\) 处的加速度写成其他位置的速度与 \(u(x)\) 之差的加权积分，权重包含密度和奇异通信核。这直接解释了“非局部协同”。定理 1.1 证明，在一维周期域上，当核的微分阶数 \(0<\alpha<1\)、初始密度严格为正时，光滑初值产生唯一整体光滑解。
	Chen, Tan and Tong~\cite{ChenTanTong} studied a compressible Euler system with pressure and a singular velocity alignment term. % 奇异速度一致化项，其中的相互作用权重在距离趋于零时变得很大
	They established local well-posedness % 局部适定性，这里的 local 指在一段有限时间内解存在、唯一且连续依赖于初值
	and obtained global solutions for small perturbations of a constant equilibrium. % 常数平衡态的小扰动，即初始状态只稍微偏离这个平衡状态
	% 第 1 节式 (1.5)–(1.8)；第 2.2 节定理 2.1、2.2；注 2.1 式 (2.8)；引理 3.2 式 (3.3)	定理 2.1 给出正初始密度下的局部经典解，定理 2.2 给出小 \(H^s\) 扰动的整体经典解。整体定理在 \(\mathbb R^N\) 上要求正线性阻尼，在 \(\mathbb T^N\) 上允许零阻尼。你最后一句有两处尤其直接的依据：式 (2.8) 写出了交换子 \([\Lambda^{2\alpha},u](\rho-1)\)，式 (3.3) 的速度耗散项含有 \(\rho_{\min}/2\)，表明估计用到了密度正下界。
	In these equations, the dissipation typically involves a fractional commutator % 分数阶交换子，衡量分数阶算子与另一运算交换先后次序时产生的差
	containing both the density and the velocity. The energy estimates rely on the structure of this nonlocal term and on a positive lower bound % 正下界，即存在一个固定的正数，使这里的密度始终不低于它
	for the density. These studies extend the well-posedness theory for fractional fluid equations. They also highlight three difficulties that arise when the unknown density is coupled to nonlocal viscosity. % 非局部黏性，即某点的黏性作用还受其他位置运动的影响
	One must estimate the resulting commutators, control the loss of derivatives, % 导数损失，即要控制某一阶的量，估计中却需要更高阶的导数
	and use the coupling to obtain dissipation estimates % 耗散估计，这里指借助方程之间的耦合来控制没有直接耗散项的变量
	for variables that have no dissipation term of their own.
	
	Compressible fluid systems in which a fractional operator replaces classical viscosity have attracted increasing attention. For the hypoviscous % 弱黏性的，这里指黏性算子的微分阶数低于经典的二阶
	compressible Navier--Stokes equations on $\mathbb T^d$, Li, Qu, Zeng and Zhang~\cite{LiQuZengZhang} constructed infinitely many weak solutions % 弱解，即用测试函数和积分来表达方程，从而降低对解的可微性要求
	with the same initial data for $d\ge2$ and $0<\alpha<1$. This result shows that uniqueness % 唯一性，即相同初值在指定的解空间内至多对应一个解
	depends on the choice of solution space. % 解空间，即规定解应满足哪些光滑性、可积性等条件的函数集合
	% 期刊版第 1657 页，定理 1.2；第 1690 页，该定理的证明。公开作者稿对应第 4 页和第 30–31 页。	对 \(d\ge2\)、\(0<\alpha<1\)，作者在 \(\mathbb T^d\) 上构造了具有相同初始密度和动量的无穷多个弱解。证明中实际取 \((\rho_0,m_0)=(1,0)\)。因此，“存在一组初值对应无穷多个弱解”最准确。另须留意，原模型式 (1.1) 还含二阶项 \(-(\mu+\nu)\nabla\operatorname{div}u\)。
	
	We first review strong-solution results for compressible systems with scalar fractional viscosity % 标量分数阶黏性，这里指同一个分数阶算子分别作用于各速度分量
	on the whole space. % 在全空间上，即空间变量取遍整个欧氏空间
	The momentum equation % 动量方程，描述流体动量如何变化
	takes the form
	\[
	\rho(\partial_t u+u\cdot\nabla u)+\nabla P(\rho)+\mu(-\Delta)^\alpha u=0,
	\qquad \mu>0.
	\]
	Here $(-\Delta)^\alpha$ acts on each component % 逐分量作用，即分别对速度向量的每一个分量施加同一算子
	of the velocity.
	
	In $\R^3$, Wang and Zhang~\cite{WZ2023}*{Theorems~3.1 and~3.3} studied the range $1/2<\alpha\le1$. By analyzing the linearized semigroup % 线性化半群，即把初值推进到各个时刻的线性演化算子族
	and deriving nonlinear energy estimates, % 推导非线性能量估计，即用不等式控制解的大小及其随时间的变化
	they proved that the system has a unique global classical solution % 经典解，具有足够的连续导数，使方程在每一点都成立
	when the  $H^4$ and $L^1$ norms % 范数，用来衡量函数大小；不同范数可以衡量不同性质
	of $(\rho_0-\bar\rho,u_0)$ is sufficiently small. The solution satisfies
	\[
	\|(\rho(t)-\bar\rho,u(t))\|_{H^2}
	\lesssim (1+t)^{-3/(4\alpha)}.
	\]
	% 期刊第 375–376 页，定理 3.1–3.3，尤其是定理 3.3 和式 (3.5)。第 373 页有范数记号。	在 \(\mathbb R^3\)、\(\tfrac12<\alpha\le1\) 下，定理 3.3 给出 \(H^4\) 与 \(L^1\) 范数之和充分小时的唯一整体经典解。式 (3.5) 给出 \((1+t)^{-3/(4\alpha)}\) 的衰减率。第 373 页定义了 \(|f|_l=|f|_{H^l}\)，所以式 (3.5) 左端的下标 \(2\) 确实表示 \(H^2\)。原定理用对称化后的密度变量表述。
	In a subsequent paper, % 后续论文，即同一作者后来发表的工作
	Wang and Zhang~\cite{WZ2024}*{Theorems~1.1 and~1.3} lowered the regularity requirement on the initial data to $H^{3\alpha+1}$. They proved local existence and uniqueness when the initial density is bounded away from zero. % 有严格正下界，即每个位置的初始密度都至少等于同一个正数
	When the $H^{3\alpha+1}$ and $L^1$ norms of the initial perturbation is sufficiently small, they also obtained a unique global classical solution with the same algebraic decay rate % 代数衰减率，即按时间的负幂衰减，例如随时间按 1/t 减小
	in $H^2$.
	% PDF 第 2 页，定理 1.1、1.3；第 3 页，式 (1.8)。	定理 1.1 对应 \(H^{3\alpha+1}\) 初值、初始密度有正下界时的局部存在唯一性。定理 1.3 对应 \(H^{3\alpha+1}\) 与 \(L^1\) 范数之和充分小时的整体经典解。你写的 \(H^2\) 代数衰减直接引用式 (1.8) 即可。
	Liu, Niu and Wu~\cite{LNW}*{Theorems~1.2 and~1.3} proved that, for $1/2<\alpha<1$ and any $r>5/2$, smallness of $(\rho_0-\bar\rho,u_0)$ in $H^r$ alone suffices % 单凭这一条件就足够。suffices 意为“足以保证”
	for the existence of a unique global strong solution. % 强解，具有足够的导数，使方程几乎处处成立
	If the initial perturbation also belongs to % 属于，这里指初始扰动满足该函数空间的要求
	$L^1$ and $5/2<r<(3+4\alpha)/2$, then for every $0\le k\le r$,
	\[
	\|\Lambda^k(\rho(t)-\bar\rho,u(t))\|_{L^2}
	\lesssim (1+t)^{-3/(4\alpha)-k/2}.
	\]
	% PDF 第 4 页，定理 1.2、1.3，式 (1.6)–(1.9)。	令 \(r=s+1\)。定理 1.2 说明，对任意 \(r>5/2\)，仅需 \(H^r\) 小扰动就有唯一整体强解。定理 1.3 在 \(L^1\) 范数有限且 \(5/2<r<(3+4\alpha)/2\) 时给出导数衰减。\(L^1\) 条件只用于衰减，式 (1.9) 的导数指数为 \(k/2\)。
	
	Very recently, the three-dimensional local theory also covers the range $0<\alpha<1/2$. Angeles~\cite{Angeles} considered all $0<\alpha<1$ and integers $s>5/2$, with a smooth pressure law % 光滑的压力律，即压力是密度的光滑函数
	satisfying $P>0$ and $P'>0$. If the initial density is bounded away from zero and $(\rho_0-\bar\rho,u_0)\in H^s(\R^3)$, then there is a unique local solution with
	\[
	(\rho-\bar\rho,u)\in C([0,T];H^s),
	\qquad u\in L^2(0,T;H^{s+\alpha}).
	\]
	The $H^s$ norm of the initial perturbation may be arbitrarily large. % 可以任意大，即不要求初始扰动的这个范数小于某个固定上限
	% v4 第 13.1 节，假设 (T)、定理 13.1；v5 第 12 节，注 2。	v4 定理 13.1 明确针对三维可压缩 NS：对所有 \(0<\alpha<1\)，整数 \(s>5/2\)，正密度和任意大小的 \(H^s\) 初始扰动，得到唯一局部解，并有 \(u\in L^2(0,T;H^{s+\alpha})\)。压力条件 \(P,P'>0\) 见同节假设 (T)。你要支撑“覆盖 \(0<\alpha<1/2\)”时，最直接的是 v4 定理 13.1。v5 第 12 节注 2 给出无交换子系统的一般局部理论。
	
	In $\R^2$, Liang, Luo and Yin~\cite{LLY2D}*{Theorems~1.1 and~1.3} proved that, for $1/2\le\alpha<1$ and $s>1$, a local strong solution arising from % 由……产生的，这里引出产生该解的初始扰动
	a sufficiently small $H^s$ perturbation can be extended uniquely % 可以唯一延拓，即能把已有的解唯一地继续到更长的时间区间
	to a global strong solution. If the initial perturbation also belongs to $\dot B^{-1}_{2,\infty}$, then
	\[
	\|\Lambda^k(\rho(t)-\bar\rho,u(t))\|_{L^2}
	\lesssim (1+t)^{-(1+k)/(2\alpha)},
	\qquad 0\le k\le s.
	\]
	Under the additional assumptions that $(\rho_0-\bar\rho,u_0)\in H^{s+\alpha}$ and
	$\int_{\R^2}(\rho_0-\bar\rho,u_0)\,\mathrm dx\ne0$, they also obtained a matching lower bound. % 与上界同阶的下界，即衰减速率的时间幂次与前面的上界相同
	% 第 1.2 节，PDF 第 2 页式 (1.2) 前后的参数选择；第 3 页定理 1.1、1.3。	第 2 页明确取 \(\mu=1,\nu=-1\)，所以二阶项消失。定理 1.1 给出 \(\tfrac12\le\alpha<1\)、\(s>1\) 时小 \(H^s\) 扰动的整体延拓。定理 1.3 给出你写的 \((1+t)^{-(1+k)/(2\alpha)}\) 上界，也给出附加 \(H^{s+\alpha}\) 和非零空间积分条件后的同阶下界。上下界都针对 \((a,u)\) 的联合 \(L^2\) 范数。
	
	On $\R$, Liang, Luo and Yin~\cite{LLY1D}*{Theorems~1.1--1.4} proved that local strong solutions arising from small $H^s$ perturbations can be extended uniquely to global strong solutions and that the constant equilibrium is stable % 稳定的，即起初接近平衡态的解在以后的演化中仍保持接近
	in $H^s$. For $1/2<\alpha<1$, their result holds for $s\ge\alpha$. At the endpoint % 端点，这里指所讨论的 α 取值区间的左端
	$\alpha=1/2$, it requires $s>1/2$. If the initial perturbation is also sufficiently small in $\dot B^{-1/2}_{2,\infty}$, they obtained optimal decay estimates % 最优衰减估计，指给出的衰减幂次一般不能再提高
	for derivatives up to order $s$. % 直至 s 阶的导数，其中可包括分数阶导数
	The same paper also gives a global continuation % 整体延拓，即将局部解延伸到任意以后的时刻
	result for initial perturbations with a possibly large $L^2$ norm for either $1/2<\alpha<3/4$ and $s\ge1+\alpha$, or $\alpha=1/2$ and $s>3/2$: for any prescribed % 预先给定的，这里表示可以先任意选定 M
	$M>0$, global continuation holds provided that % 只要……就成立，用来引出足以保证上述结论的条件
	\[
	\|(\rho_0-\bar\rho,u_0)\|_{L^2}\le M,
	\qquad
	\|\partial_x(\rho_0-\bar\rho,u_0)\|_{H^{s-1}}\le\delta(M),
	\]
	where $\delta(M)>0$ is a sufficiently small constant depending on $M$. % 取决于 M，即换一个 M，允许的小量阈值也可以随之改变
	% 第 1.2 节，PDF 第 3–4 页，定理 1.1–1.4。	定理 1.1 给出两组正则性条件及小初值整体延拓。定理 1.2 要求 \(H^s\) 与 \(\dot B^{-1/2}_{2,\infty}\) 范数之和小，给出直至 \(s\) 阶导数的衰减。定理 1.3 正是你写的“先任给 \(L^2\) 上界 \(M\)，再要求一阶导数小于 \(\delta(M)\)”的出处，两个 \((\alpha,s)\) 区间也在该定理开头。定理 1.4 给出这类初值附加低频条件后的衰减。
	
	In one-dimensional critical Besov spaces, % 临界 Besov 空间，指其正则性指标与方程相应的尺度变换匹配
	Liang, Luo and Yin~\cite{LLYBesov}*{Theorem~1.1} proved global existence for small initial data throughout the range % 在整个取值范围内，即对该区间中的每个 α 都成立
	$1/2\le\alpha<1$. More precisely, they assumed that
	\[
	\rho_0-\bar\rho\in\dot B^{3/2-2\alpha}_{2,1}\cap\dot B^{1/2}_{2,1},
	\qquad
	u_0\in\dot B^{3/2-2\alpha}_{2,1}.
	\]
	At low frequencies, % 在低频部分，即考察空间中变化较慢、波长较长的成分
	the pair $(\rho_0-\bar\rho,u_0)$ must be sufficiently small in $\dot B^{3/2-2\alpha}_{2,1}$. At high frequencies, % 在高频部分，即考察空间中变化较快、波长较短的成分
	the required smallness is in $\dot B^{1/2}_{2,1}$ for the density perturbation % 密度扰动，即实际密度与参考平衡密度之差
	and in $\dot B^{3/2-2\alpha}_{2,1}$ for the velocity. At the endpoint $\alpha=1/2$, the authors also proved global well-posedness in the sense of Hadamard % 按 Hadamard 的定义，即解存在、唯一并连续依赖于初值
	in $\dot B^{1/2}_{2,1}$, including uniqueness and continuous dependence on the initial data. % 对初值的连续依赖，即初值越接近，对应的解也越接近
	If the low-frequency part of the initial perturbation also belongs to $\dot B^{-\sigma}_{2,\infty}$ for some $2\alpha-3/2<\sigma\le1/2$, they obtained decay rates matching those of % 与……的相同。those 代指前面的 decay rates（衰减速率）
	the fractional heat equation~\cite{LLYBesov}*{Theorem~1.5}.
	% 11 月 12 日修订的 v2，第 4 页定理 1.1；第 5 页注 1.2、1.4、定理 1.5 和注 1.6。	定理 1.1 列出你写的初值空间和低、高频小性条件，在 \(\tfrac12\le\alpha<1\) 给出整体存在，在 \(\alpha=\tfrac12\) 给出整体 Hadamard 适定性。对 \(\tfrac12<\alpha<1\)，注 1.2 说连续依赖仍开放，注 1.4 说唯一性仍开放，均针对该临界解类。定理 1.5、注 1.6 对应分数阶热核衰减：当 \(-\sigma<k\le r_\alpha\) 时估计 \((a,u)\)，当 \(r_\alpha<k\le\tfrac12\) 时估计密度 \(a\)。
	
	For systems coupled to a potential field, % 势场，即用势函数来描述的场；这里通过势场与流体的相互作用来建立模型
	Wang and Zhang~\cite{WZ2025} studied the three-dimensional fractional Navier--Stokes--Poisson system with viscosity exponent % 黏性指数，即黏性算子中表示分数幂的参数 α
	$1/2<\alpha\le1$ and Poisson exponent % Poisson 指数，即势场方程中表示分数幂的参数 β
	$1/2\le\beta\le1$. They proved the existence of a unique global classical solution for sufficiently small initial perturbations in $H^{k\alpha+1}\cap L^1$, with $k\ge3$.
	% PDF 第 2 页式 (1.1)；第 4 页定理 1.1、式 (1.3)–(1.4)。	定理 1.1 给出 \(\tfrac12<\alpha\le1\)、\(\tfrac12\le\beta\le1\)、整数 \(k\ge3\) 时的整体经典解存在唯一性。这里可以把你文中的“小扰动”写得更具体：原文要求 密度扰动和初始动量 \((\tilde\rho_0-1,m_0)\) 在 \(H^{k\alpha+1}\cap L^1\) 中充分小，初始电势由式 (1.1) 决定。
	Xu and Zhang~\cite{XZ2026} studied a system with fractional Lamé--Navier dissipation % 分数阶 Lamé–Navier 耗散，即用向量算子描述剪切和压缩两种运动的耗散
	and a repulsive Riesz interaction. % 排斥型 Riesz 相互作用，即由 Riesz 势描述的远距离排斥作用
	For $\alpha\in[1/2,1]$ and $\beta\in[0,1]$, they established global well-posedness when the initial density perturbation, velocity and potential variable $\Lambda^\beta\phi_0$ are sufficiently small in $H^{N\alpha}$, where $N\ge3$ and $N\alpha>5/2$. 
	%	They also proved that any additional negative Sobolev regularity % 负阶 Sobolev 正则性，表示能用阶数为负的 Sobolev 范数来控制这个量
	%	of the initial data is preserved uniformly in time % 关于时间一致，即所有时刻的估计都可以使用同一个上界
	%	within the range of indices % 指标，index 的复数；这里指 Sobolev 空间的阶数
	%	covered by their theorem.
	% v2 第 1 页式 (1.1)–(1.2)；第 3 页定理 1.1(i)、(ii)，式 (1.3)–(1.6)。	式 (1.1)–(1.2) 给出分数阶 Lamé–Navier 耗散和 Riesz 耦合。定理 1.1(i) 对应整体存在唯一性，小性条件加在 \((\rho_0-1,u_0,\Lambda^\beta\phi_0)\) 上，范围是 \(N\ge3\)、\(N\alpha>5/2\)。所以你写的“势能变量”可以直接写为 \(\Lambda^\beta\phi\)。定理 1.1(ii) 对应负 Sobolev 正则性的一致传播，允许的指标为 \(0\le\vartheta<3/2\)。
	
	These global results for strong solutions all assume \(\alpha\ge\tfrac12\).
	A common difficulty in these works is that the acoustic coupling involves one spatial derivative, whereas the viscosity operator has order \(2\alpha\). At high frequencies, controlling one derivative by the viscous term introduces a factor of \(|\zeta|^{1-2\alpha}\). When \(\alpha<\tfrac12\), this factor grows without bound as \(|\zeta|\to\infty\), resulting in a loss of \(1-2\alpha\) derivatives.
	This loss is visible in Eq.~(5.87) of Wang and Zhang~\cite{WZ2023}*{p.~413} and in the unnumbered estimate immediately following Eq.~(3.9) of Liang, Luo and Yin~\cite{LLY2D}*{p.~8}.
	Equation~(3.24) of Liu, Niu and Wu~\cite{LNW}*{p.~21} involves the operator \(\nabla\Lambda^{2\alpha-2}\).
	For \(\alpha<\tfrac12\), its Fourier symbol has magnitude \(|\zeta|^{2\alpha-1}\),
	which tends to infinity as \(|\zeta|\to0\).
	%		这些研究面临的一个共同困难是，声学耦合项含有一阶空间导数，而黏性算子的阶数为 \(2\alpha\)。在高频处，若用黏性项控制一阶导数，就会多出因子 \(|\zeta|^{1-2\alpha}\)。当 \(\alpha<\tfrac12\) 时，这个因子随 \(|\zeta|\to\infty\) 而趋于无穷，因此这样的估计会损失 \(1-2\alpha\) 阶导数。
	%		
	%		这一导数损失可以从 Wang–Zhang 的式 (5.87) 和 Liang–Luo–Yin 在式 (3.9) 之后的估计中看出。在低频处，Liu–Niu–Wu 的式 (3.24) 中出现了算子 \(\nabla\Lambda^{2\alpha-2}\)，其傅里叶符号的模为 \(|\zeta|^{2\alpha-1}\)。当 \(\alpha<\tfrac12\) 时，该符号在 \(|\zeta|\to0\) 时趋于无穷。

	Two ideas allow us to treat \(0<\alpha<\tfrac12\).
	First, we symmetrize the system so that the first-order acoustic terms cancel up to a term
	involving the gradient of their common coefficient. This avoids derivative loss in the energy estimate.
	Second, we add a cross term to the energy to recover density dissipation.
	Frequency localization and product and commutator estimates in inhomogeneous Besov spaces
	allow us to control the nonlinear errors by the fractional viscous dissipation
	and close the global a priori estimates even when \(2\alpha<1\).
	\subsection{Main Results }\label{sec:results}
	In this section, we present our main results, analyze the main difficulties of the problem, outline the ideas behind the proofs, and highlight the novel contributions of this paper.
	
	\noindent\textbf{Parameters and assumptions on the pressure.}
	Assume
	\begin{equation}
		d\ge2,\quad 0<\alpha<1,\quad \mu^{\alpha}>0, \quad	(2\mu+\lambda)^\alpha-\frac{2(d-1)}{d}\mu^\alpha\ge 0,\quad \bar\rho>0,\quad s>\frac d2+1.
		\label{eq:pressure-parameters}
	\end{equation}
	Choose an open interval $I\subset(0,+\infty)$ and a compact interval $I_0\Subset I$ such that
	\begin{equation}
		\bar\rho\in\operatorname{int}I_0, \qquad P\in C^\infty(I), \qquad
		P'(r)>0 \quad (r\in I).
		\label{eq:pressure-assumptions}
	\end{equation}
	We may further choose $I_0\subset[\bar\rho/2,3\bar\rho/2]$.
	The smallness threshold for the initial data will ensure that the density of the solution remains
	in $I_0$ for all time.
	At any fixed regularity level, only a corresponding finite degree of smoothness of the pressure law
	is needed; the $C^\infty$ assumption is adopted here to give a unified formulation of the
	persistence of higher regularity.
	
	We write
	\[
	B^q(\Omega):=B^q_{2,1}(\Omega), \qquad
	C_T B^q:=C([0,T]; B^q(\Omega)).
	\]
	\noindent
	For vectors and ordered pairs, the Besov norm is defined as the sum of the component norms. Energy
	inner products are Euclidean componentwise inner products, and the squared $L^2$ norms are sums of the
	squared component norms.
	
	\medskip\noindent
	\textbf{Projections and viscous dissipation.}
	We use the convention for the frequency variable $\zeta$ introduced
	in  Subsection~\S\ref{sec:operators}. For $\zeta\ne0$, define
	\begin{equation}
		\widehat{\mathbb{Q}u}(\zeta)
		=\frac{\zeta\otimes\zeta}{|\zeta|^2}\widehat{u}(\zeta),
		\qquad
		\widehat{\mathbb{P}u}(\zeta)
		=\left(\mathbb{I}_d-\frac{\zeta\otimes\zeta}{|\zeta|^2}\right)\widehat{u}(\zeta).
		\label{eq:projections}
	\end{equation}
	In the periodic case, the zero modes of both $\mathbb{P}$ and $\mathbb{Q}$ are set to zero, and we write
	\[
	\langle u\rangle:=\frac{1}{(2\pi)^d}\int_{\Td}u(x)\,dx,
	\qquad \Pi_0u:=u-\langle u\rangle.
	\]
	Thus,
	\[
	\mathbb{P}=\Pi_0-\mathbb{Q},
	\qquad u=\langle u\rangle+\mathbb{P}u+\mathbb{Q}u.
	\]
	In the $L^2$ framework on the whole space, the value of the multiplier at the origin does not affect the
	operator, and
	\[
	\mathbb{P}=\mathbb{I}-\mathbb{Q},
	\qquad u=\mathbb{P}u+\mathbb{Q}u.
	\]
	These projections are bounded on $B^q(\Omega)$ and commute with the frequency blocks and with
	$\Lambda^\theta$. In both cases, we have
	\[
	\Div\mathbb{P}u=0,
	\qquad
	\mathcal{L}_\alpha u=\mu^\alpha\Lambda^{2\alpha}\mathbb{P}u
	+(2\mu+\lambda)^\alpha\Lambda^{2\alpha}\mathbb{Q}u,
	\]
	where we have used $\nabla^\alpha\Div^\alpha u=-\Lambda^{2\alpha}\mathbb{Q}u$.
	
	\medskip\noindent
	\textbf{Unified energy and Besov dissipation quantities.} Set
	\begin{equation}
		\begin{gathered}
			a:=\frac{\mu^\alpha}{\bar\rho}>0,
			\qquad b:=\frac{(2\mu+\lambda)^\alpha-\mu^\alpha}{\bar\rho}>0,\\
			Y_{q,\Omega}(t):=\|\rho(t)-\bar\rho\|_{B^q(\Omega)}+\|u(t)\|_{B^q(\Omega)},
		\end{gathered}
		\label{eq:energy}
	\end{equation}
	and let
	\[
	Y_{q,0}:=\|\rho_0-\bar\rho\|_{B^q(\Omega)}+\|u_0\|_{B^q(\Omega)}.
	\]
	In both cases, we define the dissipation quantity uniformly by
	\begin{equation}
		\mathcal{D}_{q,\Omega}(u):=\sqrt{a}\,\|\Lambda^\alpha u\|_{B^q(\Omega)}
		+\sqrt{b}\,\|\Lambda^\alpha\mathbb{Q}u\|_{B^q(\Omega)}.
		\label{eq:dissipation}
	\end{equation}
	When $b=0$, the second term is simply omitted.
	In the periodic case, $\Delta_{-1}u=\langle u\rangle$, and every nonzero frequency satisfies
	$|k|\ge1$. Hence,
	\begin{equation}
		\mathcal{D}_{q,\Td}(u)\simeq\sqrt{a}\,\|\Pi_0u\|_{B^{q+\alpha}(\Td)}
		+\sqrt{b}\,\|\mathbb{Q}u\|_{B^{q+\alpha}(\Td)}.
		\label{eq:dissipation-periodic}
	\end{equation}
	In the whole-space case, the derivative weight on the lowest-frequency block must be retained:
	\begin{equation}
		\begin{aligned}
			\mathcal{D}_{q,\Rd}(u)\simeq{}&
			\sqrt{a}\left(\|\Lambda^\alpha\Delta_{-1}u\|_2
			+\sum_{j\ge0}2^{j(q+\alpha)}\|\Delta_j u\|_2\right)+\sqrt{b}\left(\|\Lambda^\alpha\mathbb{Q}\Delta_{-1}u\|_2
			+\sum_{j\ge0}2^{j(q+\alpha)}\|\mathbb{Q}\Delta_j u\|_2\right).
		\end{aligned}
		\label{eq:dissipation-whole-space}
	\end{equation}
	
	\begin{englishtheorem}[Small-data global well-posedness on the periodic domain and the whole
		space]\label{thm:wellposedness} Assume that \eqref{eq:pressure-parameters} and
		\eqref{eq:pressure-assumptions} hold. Then there exist constants $\varepsilon_*>0$ and $C>0$,
		depending
		only on the fixed parameters and the index $s$,
		such that the following conclusions hold for
		initial data satisfying
		\begin{equation}
			\begin{aligned}
				&(\rho_0-\bar\rho,u_0)\in B^s(\Omega)\times\bigl(B^s(\Omega)\bigr)^d,\ Y_{s,0}\le\varepsilon_*.
			\end{aligned}
			\label{eq:small-data}
		\end{equation}
		In the periodic case, we additionally require
		\begin{equation}
			\langle\rho_0\rangle=\bar\rho,\qquad \langle\rho_0 u_0\rangle=0.
			\label{eq:mean-constraints}
		\end{equation}
		No such mean-value conditions are imposed in the whole-space case.
		\begin{enumerate}[label=(\roman*)]
			\item \textbf{(Existence)} The system admits a unique global strong solution, and the density remains in $I_0$ for all
			$t\ge0$. Moreover,
			\begin{equation}
				\begin{aligned}
					&(\rho-\bar\rho,u)\in C\!\left([0,+\infty); B^s(\Omega)\times\bigl(B^s(\Omega)\bigr)^d\right),\\
					&\mathcal{D}_{s,\Omega}(u)\in L^2(0,+\infty).
				\end{aligned}
				\label{eq:solution-regularity}
			\end{equation}
			The equations hold in the sense of distributions, and the solution attains the initial data by strong
			continuity in the Besov spaces of the same order. For every finite $T>0$,
			\begin{equation}
				\begin{aligned}
					&\partial_t\rho\in C([0,T];B^{s-1}(\Omega)),\\
					&\partial_t u\in L^2\!\left(0,T;\bigl(B^{s-1}(\Omega)\bigr)^d\right).
				\end{aligned}
				\label{eq:time-derivatives}
			\end{equation}
			\item \textbf{(Dissipation)} In both cases, the following global energy--dissipation estimate holds:
			\begin{equation}
				\sup_{t\ge0}Y^2_{s,\Omega}(t)+
				\int_0^\infty\!\left(\|\nabla\rho(t)\|_{B^{s-1}(\Omega)}^2
				+\mathcal{D}^2_{s,\Omega}(u(t))\right)\,dt\le C Y_{s,0}^2.
				\label{eq:global-estimate}
			\end{equation}
			In the periodic case, there further exists $\eta_{0,\Td}>0$ such that
			\begin{equation}
				\begin{aligned}
					&\sup_{t\ge0}e^{\eta_{0,\Td}t}Y_{s,\Td}(t)+\left[\int_0^\infty e^{2\eta_{0,\Td}t}
					\bigl(Y^2_{s,\Td}(t)+\mathcal{D}^2_{s,\Td}(u(t))\bigr)\,dt\right]^{1/2}
					\le C Y_{s,0}.
				\end{aligned}
				\label{eq:periodic-decay}
			\end{equation}
			Consequently,
			\[
			(\rho(t),u(t))\longrightarrow (\bar\rho,0)\quad\text{in }B^s(\Td)\times
			\bigl(B^s(\Td)\bigr)^d,\qquad t\to\infty.
			\]
			In the whole-space case, only \eqref{eq:global-estimate} is asserted here; the same exponential
			decay does not follow
			directly from this estimate.
			\item \textbf{(Stability)} The solution is unique in the above strong-solution regularity class with locally finite dissipation.
			For every finite $T>0$, the map from initial data to solutions is continuous on the corresponding
			small-data set, with values in
			\[
			C\!\left([0,T];B^s(\Omega)\times\bigl(B^s(\Omega)\bigr)^d\right).
			\]
			In addition, the solution satisfies a quantitative stability estimate at one lower order
			of regularity, namely, at the $B^{s-1}(\Omega)$ level. In the periodic case, the initial-data set also satisfies
			\eqref{eq:mean-constraints}.
			
			\item \textbf{(Regularity)} If the initial perturbation additionally satisfies
			\[
			(\rho_0-\bar\rho,u_0)\in B^S(\Omega)\times\bigl(B^S(\Omega)\bigr)^d,
			\qquad S>s,
			\]
			then, for every finite $T>0$,
			\begin{equation}
				\begin{aligned}
					&(\rho-\bar\rho,u)\in C\!\left([0,T];B^S(\Omega)\times\bigl(B^S(\Omega)\bigr)^d\right),\\
					&\mathcal{D}_{S,\Omega}(u)\in L^2(0,T).
				\end{aligned}
				\label{eq:higher-regularity}
			\end{equation}
			No smallness is required of the higher-order initial norm; 
			The same smallness threshold $\varepsilon_*$ for the $B^s(\Omega)$ norm
			of the initial perturbation applies for every $S>s$.
			If the initial perturbation belongs to all
			higher-order Besov spaces, then the solution retains its spatial smoothness on every finite time
			interval.
		\end{enumerate}
	\end{englishtheorem}
	\begin{englishremark}[Global well-posedness for $0<\alpha<\tfrac12$]\label{rem:below-half}
		To the best of our knowledge, Theorem~\ref{thm:wellposedness} gives the first small-data global well-posedness result for system~\eqref{eq:model} throughout the range $0<\alpha<\tfrac12$ on $\Rd$ and $\Td$, $d\ge2$.

	\end{englishremark}
	
	\begin{englishremark}[The distinction between periodic means and whole-space low frequencies]\label{rem:zero-mode}
		The periodic conditions \eqref{eq:mean-constraints} correspond, respectively, to the normalization
		of mass and total momentum. By the
		conservation laws,
		\[
		\langle\rho(t)\rangle=\bar\rho,\qquad \langle\rho(t)u(t)\rangle=0.
		\]
		Therefore,
		\begin{equation}
			\bar\rho\langle u(t)\rangle=-\langle(\rho(t)-\bar\rho)\Pi_0u(t)\rangle.
			\label{eq:mean-velocity}
		\end{equation}
		By combining the smallness condition, the periodic spectral gap, and
		\eqref{eq:dissipation-periodic}, we can control the energy
		of the full solution by the density and the nonzero velocity modes. In particular, in the small-solution
		regime,
		\[
		Y^2_{s,\Td}(t)\lesssim\|\nabla\rho(t)\|_{B^{s-1}(\Td)}^2+
		\mathcal{D}^2_{s,\Td}(u(t)).
		\]
		Combining this control with the closed differential energy inequality yields the exponentially weighted
		estimate on the periodic domain. 
		%The condition $\langle u_0\rangle=0$ is not required here; zero total momentum
		%and zero mean velocity are distinct conditions.
		
		In the whole space, there is no analogous gap separating nonzero frequencies from zero, and the
		lowest-frequency block is not the mean. The low-frequency derivative terms in
		\eqref{eq:dissipation-whole-space} must therefore
		be retained. To obtain further decay rates in the whole space, additional low-frequency assumptions
		and the corresponding estimates are required.
		%		周期域上的条件 \eqref{eq:mean-constraints} 分别规定了初始平均密度和初始总动量。
		%		由质量守恒和动量守恒，对任意时刻 $t$ 都有
		%		\[
		%		\langle\rho(t)\rangle=\bar\rho,\qquad \langle\rho(t)u(t)\rangle=0.
		%		\]
		%		因此，速度的空间平均满足
		%		\begin{equation}
			%			\bar\rho\langle u(t)\rangle=-\langle(\rho(t)-\bar\rho)\Pi_0u(t)\rangle.
			%			\label{eq:mean-velocity}
			%		\end{equation}
		%		结合小性条件、周期域上的谱隙和 \eqref{eq:dissipation-periodic}，
		%		可以用密度扰动和速度的非零模态控制整个解的能量。
		%		具体而言，当解充分小时，有
		%		\[
		%		Y^2_{s,\Td}(t)
		%		\lesssim \|\nabla\rho(t)\|_{B^{s-1}(\Td)}^2
		%		+\mathcal{D}^2_{s,\Td}(u(t)).
		%		\]
		%		将这一估计与已经闭合的微分能量不等式结合，即可得到周期域上的指数加权估计。
		%		% 这里无需假设 $\langle u_0\rangle=0$。总动量为零时，速度的空间平均仍可能非零。
		%		
		%		在全空间上，非零频率可以任意接近零，因此不存在上述谱隙。
		%		最低频率块也包含零点附近的非零频率，不能用空间平均来表示。
		%		因此，必须保留 \eqref{eq:dissipation-whole-space} 中带有导数权重的低频项。
		%		若要进一步得到全空间上的衰减率，还需要对低频部分施加额外假设，并建立相应的估计。
	\end{englishremark}

	\begin{englishremark}[Why the coefficient $b$ may vanish]\label{rem:beta}
		Although assumption $\eqref{eq:energy}$ implies that \(b>0\), we emphasize that Theorem \ref{thm:wellposedness} also holds in the borderline case \(b=0\). In fact, the Helmholtz decomposition gives
		\[
		\begin{aligned}
			(\mathcal{L}_\alpha u,u)_{L^2}
			&=\mu^\alpha\|\Lambda^\alpha\mathbb{P}u\|_2^2
			+(2\mu+\lambda)^\alpha\|\Lambda^\alpha\mathbb{Q}u\|_2^2\\
			&=\mu^\alpha\|\Lambda^\alpha u\|_2^2
			+\bigl[(2\mu+\lambda)^\alpha-\mu^\alpha\bigr]\|\Lambda^\alpha\mathbb{Q}u\|_2^2 .
		\end{aligned}
		\]
		When $(2\mu+\lambda)^\alpha=\mu^\alpha$, equivalently $b=0$, the viscosity still dissipates all nonzero Fourier modes of the velocity. In the symmetrized equations the viscosity
		coefficient is then $a+b=a=\mu^\alpha/\bar\rho>0$, and \eqref{eq:dissipation} becomes
		$\mathcal D_{q,\Omega}(u)=\sqrt a\,\|\Lambda^\alpha u\|_{B^q(\Omega)}$.
		The regularized cross term recovers density dissipation through the acoustic coupling.
		The commutators in Appendix~\ref{app:mixed} carry the same coefficients as the
		corresponding principal terms. With $a,b$ as in \eqref{eq:energy},
		\[
		\bar\rho a\,\|\Lambda^\alpha u\|_{B^q(\Omega)}
		+\bar\rho b\,\|\Lambda^\alpha\mathbb{Q}u\|_{B^q(\Omega)}
		\le \bar\rho(\sqrt a+\sqrt b)\,\mathcal D_{q,\Omega}(u).
		\]
		Thus the argument also applies at $b=0$ by dropping the terms proportional to $b$.
		On $\Td$, $\Lambda^\alpha$ kills the mean velocity for every $b\ge0$.
		For solutions satisfying \eqref{eq:mean-constraints}, the momentum identity
		\eqref{eq:mean-velocity} controls this mean, and Lemma~\ref{lem:zero} also
		controls the mean of the sound-speed variable. The spectral gap
		\eqref{eq:periodic-regularized-gap} then yields the weighted estimate
		\eqref{eq:periodic-weighted-apriori}, including the case when $b=0$.
		%		在全空间和周期域上，由 Helmholtz 分解均可得到
		%		\[
		%		\begin{aligned}
			%			(\mathcal{L}_\alpha u,u)_{L^2}
			%			&=\mu^\alpha\|\Lambda^\alpha\mathbb{P}u\|_2^2
			%			+(2\mu+\lambda)^\alpha\|\Lambda^\alpha\mathbb{Q}u\|_2^2\\
			%			&=\mu^\alpha\|\Lambda^\alpha u\|_2^2
			%			+\bigl[(2\mu+\lambda)^\alpha-\mu^\alpha\bigr]
			%			\|\Lambda^\alpha\mathbb{Q}u\|_2^2.
			%		\end{aligned}
		%		\]
		%		当 $(2\mu+\lambda)^\alpha=\mu^\alpha$，即 $b=0$ 时，
		%		由于 $\mu^\alpha>0$，剪切黏性项仍能同时耗散速度在非零频率上的横向分量和纵向分量。
		%		此时，对称化方程中的纵向耗散系数为 $a+b=a=\mu^\alpha/\bar\rho>0$，
		%		而 \eqref{eq:dissipation} 化为
		%		\[
		%		\mathcal D_{q,\Omega}(u)=\sqrt a\,\|\Lambda^\alpha u\|_{B^q(\Omega)}.
		%		\]
		%		借助密度与速度之间的声学耦合，正则化交叉项仍能给出密度的耗散估计。
		%		
		%		附录~\ref{app:mixed} 中各交换子的系数与相应主项的系数相同。
		%		由 \eqref{eq:energy} 中 $a,b$ 的定义，有
		%		\[
		%		\bar\rho a\,\|\Lambda^\alpha u\|_{B^q(\Omega)}
		%		+\bar\rho b\,\|\Lambda^\alpha\mathbb{Q}u\|_{B^q(\Omega)}
		%		\le \bar\rho(\sqrt a+\sqrt b)\,\mathcal D_{q,\Omega}(u).
		%		\]
		%		因此，当 $b=0$ 时，所有含因子 $b$ 的项均为零，上述论证仍然成立。
		%		
		%		在周期域 $\Td$ 上，对任意 $b\ge0$，速度的空间平均都满足
		%		$\Lambda^\alpha\langle u\rangle=0$。
		%		对于满足 \eqref{eq:mean-constraints} 的解，可以利用动量恒等式
		%		\eqref{eq:mean-velocity} 控制速度的空间平均，并利用引理~\ref{lem:zero}
		%		控制声速变量的空间平均。再由谱隙估计 \eqref{eq:periodic-regularized-gap}，
		%		即可得到加权估计 \eqref{eq:periodic-weighted-apriori}。
		%		该估计在 $b=0$ 时也成立。
	\end{englishremark}
	
	\medskip\noindent
	\subsection{Main difficulties and new ingredients in the proof}\label{rem:difficulties}
	
	\begin{enumerate}[label=(\roman*),itemsep=6pt]
		\item \textbf{Controlling the fractional viscosity terms.}
		Applying $\Delta_j$ to $\rho^{-1}\LL_\alpha u$ produces the two terms $
		\Delta_j(h\mathcal L_\alpha u),\ h\,\Delta_j\mathcal L_\alpha u$.
		%$	,\ h=\rho^{-1}-\bar a$
		Estimating them in $B^s$ would require $\|\Lambda^{2\alpha}u\|_{B^s}$, while the velocity dissipation controls only $\|\Lambda^\alpha u\|_{B^s}$. Therefore, on a block of frequency $2^j$, the missing factor is $2^{j\alpha}$, which grows without bound as $j\to\infty$.
		We observe that the Lipschitz regularity of $h$ can compensate for this loss.
		When a low-frequency component of $h$ multiplies a higher-frequency component of $u$, the coefficient difference in the commutator kernel gives a factor of $2^{-j}$.
		Since $0<\alpha<1$, the gain $2^{-j}$ offsets the loss $2^{j\alpha}$ on every block with $j\ge0$.
		See Appendix~\ref{app:mixed} for the proof.
		On the other hand, fractional integration by parts produces the nonlocal commutators $[\Lambda^\alpha,h]$ and $[\diver^\alpha,h]$, which cannot be expanded by the ordinary product rule.
		We estimate these commutators in Lemma~\ref{lem:fractional-block} and the coefficient errors in the cross term in Appendix~\ref{app:cross}.
		%在频率约为 $2^j$ 的块上，两者相差的因子 $2^{j\alpha}$ 随 $j\to\infty$ 而趋于无穷。
		%			当 $h$ 的频率低于 $u$ 时，交换子核中的系数差 $h(y)-h(x)$ 给出因子 $2^{-j}$，由于 $0<\alpha<1$，在每个 $j\ge0$ 的频率块上都有 $2^{-j}2^{j\alpha}=2^{-j(1-\alpha)}\le1$，这一增益足以抵消 $2^{j\alpha}$ 的损失。具体证明见附录~\ref{app:mixed}。
		%			另一方面，分数阶分部积分会产生非局部交换子 $[\Lambda^\alpha,h]$ 和 $[\diver^\alpha,h]$，普通乘积法则无法将其展开。我们在引理~\ref{lem:fractional-block} 中估计这两个交换子，在附录~\ref{app:cross} 中估计交叉项中的系数误差。
		
		\item \textbf{Recovering density dissipation.}
		The continuity equation contains no diffusion. To recover density dissipation, we pair $u$ with $K\sigma$, where $K=\nabla(\mathbf{I}-\Delta)^{-1}$.
		Differentiating this cross term in time yields the positive term $\|M\sigma\|_2^2$ with
		$M=\Lambda(\mathbf{I}+\Lambda^2)^{-1/2}$. Here $\mathbf{I}$ denotes the identity operator. In fact, differentiating the cross term $(u,K\sigma)_{L^2}$ with respect to time gives
		\[
		\frac{\mathrm d}{\mathrm dt}(u,K\sigma)_{L^2}
		=(\partial_t u,K\sigma)_{L^2}+(u,K\partial_t\sigma)_{L^2}.
		\]
		In the first term, we substitute for $\partial_t u$ using the second equation
		of the symmetrized system~\eqref{eq:symmetric}. The linear acoustic term
		$-\bar c\,\nabla\sigma$ then contributes $-\bar c\,(\nabla\sigma,K\sigma)_{L^2}$.
		By the definitions of $K$ and $M$,
		\[
		-\bar c\,(\nabla\sigma,K\sigma)_{L^2}
		=-\bar c\,\|M\sigma\|_{L^2}^2.
		\]
		Moving this term to the left-hand side of the energy identity gives the
		positive density dissipation term $\bar c\,\|M\sigma\|_{L^2}^2$. 
		
		\quad We introduce the factor $(I-\Delta)^{-1}$ for the following reason.
		A direct estimate of $(u,\nabla\sigma)_{L^2}$ would require
		$\|\nabla\sigma\|_{L^2}$. However, the zeroth-order energy estimate alone does not control $\|\nabla\sigma\|_{L^2}$.
		With $K=\nabla(I-\Delta)^{-1}$, the Fourier symbol of $K$ has magnitude
		$|\xi|/(1+|\xi|^2)\le 1/2$. Hence
		\[
		|(u,K\sigma)_{L^2}|
		\le \tfrac12\|u\|_{L^2}\|\sigma\|_{L^2}.
		\]
		We can therefore include this cross term in the zeroth-order energy. Combined with the high-frequency estimate, this allows
		us to close the global a priori estimate.
		
		%			\quad On $\Rd$ the symbol of $M$ vanishes linearly
		%			at the origin. The physical relative energy controls the undifferentiated lowest frequency block,
		%			and \eqref{eq:whole-space-high-dissipation-bridge} combines its derivative-weighted
		%			dissipation with the high-frequency Besov estimate to give \eqref{eq:whole-space-total-apriori-bound}.
		%			连续性方程中没有扩散项。为了恢复密度耗散，我们将 $u$ 与 $K\sigma$ 作内积，其中 $K=\nabla(\mathbf{I}-\Delta)^{-1}$。
		%			对这一交叉项求时间导数，可得到正的耗散项 $\|M\sigma\|_2^2$，其中 $M=\Lambda(\mathbf{I}+\Lambda^2)^{-1/2}$。
		%			在全空间 $\Rd$ 上，当 $\xi\to0$ 时，$M$ 的 Fourier 符号以 $|\xi|$ 的阶趋于零。
		%			物理相对能量控制最低频率块的零阶 $L^2$ 范数。
		%			利用 \eqref{eq:whole-space-high-dissipation-bridge}，
		%			将最低频率块带有导数权重的耗散与高频 Besov 估计相结合，
		%			即可得到整体先验估计 \eqref{eq:whole-space-total-apriori-bound}。

		\item \textbf{Controlling the periodic zero mode.}
		On $\Td$, the dissipative multipliers vanish at $k=0$, so they give no direct control of the means $\langle\sigma\rangle$ and $\langle u\rangle$.
		To control these means, we use conservation of mass and momentum in the zero-momentum frame.
		For small perturbations, we expand $\rho=R(\sigma)$ about $\sigma=0$ and use $\langle\rho\rangle=\bar\rho$ to obtain $|\langle\sigma\rangle|\lesssim\|\sigma-\langle\sigma\rangle\|_{L^2(\Td)}^2$.
		Writing $u=\langle u\rangle+(u-\langle u\rangle)$ in the momentum identity $\langle\rho u\rangle=0$ gives $\bar\rho\langle u\rangle=-\langle(\rho-\bar\rho)(u-\langle u\rangle)\rangle$, as in~\eqref{eq:zero-quadratic}.
		%			The two means therefore inherit the exponential decay of the nonzero modes, as in~\eqref{eq:periodic-weighted-apriori}.
		%			在周期域上，耗散乘子在 $k=0$ 处为零，因此耗散不能直接控制均值 $\langle\sigma\rangle$ 和 $\langle u\rangle$。
		%			为控制这两个均值，我们在零动量参考系中利用质量和动量守恒。
		%			对于小扰动，将 $\rho=R(\sigma)$ 在 $\sigma=0$ 处展开，再利用 $\langle\rho\rangle=\bar\rho$，得到 $|\langle\sigma\rangle|\lesssim\|\sigma-\langle\sigma\rangle\|_{L^2(\Td)}^2$。
		%			将 $u=\langle u\rangle+(u-\langle u\rangle)$ 代入动量恒等式 $\langle\rho u\rangle=0$，得到 $\bar\rho\langle u\rangle=-\langle(\rho-\bar\rho)(u-\langle u\rangle)\rangle$，见式~\eqref{eq:zero-quadratic}。
		%			因此，这两个均值也随非零模态一起指数衰减，见式~\eqref{eq:periodic-weighted-apriori}。
		
		%			\item \textbf{Constructing a local solution for each smooth datum.}
		%			On $\Rd$, bounded sets in the higher Besov norm need not be compact in the lower
		%			norm because spatial translations preserve these norms. In both cases we estimate
		%			the residual of the Fourier-projected equation in $L^1(0,T;B^{s-1})$.
		%			Lower-order stability and interpolation then give convergence as the projection
		%			order tends to infinity. In the periodic construction the lowest block of the
		%			linearized system is its spatial mean. We retain it in the local energy and use
		%			\eqref{eq:periodic-local-mean} during the approximation. Once the limit solves
		%			the original equations, its mass and momentum are conserved.

		\item \textbf{Two-scale Bona--Smith comparison in $B^s$.}
		In proving strong convergence in $B^s$, we encounter terms such as $(u_M-u_N)\cdot\nabla\sigma_N$ in the equations for $U_M-U_N$.
		Estimating this term in $B^s$ requires one extra derivative of $U_N$.
		Since the initial data for $U_N$ are smoothed at frequency $2^N$, the resulting bound for $\|U_N\|_{B^{s+1}}$ contains a factor $2^N$, which tends to infinity as $N\to\infty$ .
		To handle this growth, we use a two-scale Bona--Smith comparison of $U_M$ and $U_N$ for $M\ge N$.
		We estimate terms that do not produce a factor $2^N$ directly in $B^s$.
		For terms that carry $2^N$, we estimate the difference $U_M-U_N$ in $B^{s-1}$ and use stability in this norm to bound it.
		The smoothing estimate $\|U_{0,M}-U_{0,N}\|_{B^{s-1}(\Omega)}\lesssim 2^{-N}\tau_{N,\Omega}$ supplies the factor $2^{-N}$ that cancels $2^N$.
		Thus $\|U_M-U_N\|_{C([0,T];B^s(\Omega))}\le C_T\tau_{N,\Omega}\to0$ uniformly in $M\ge N$. 
		
		%			The same comparison gives continuous dependence in $B^s$. For initial data in $B^S$, $S>s$, the higher-order estimates and uniform control of the frequency tails yield strong time continuity in $B^S$.
		%			在证明 $B^s$ 中的强收敛时，$U_M-U_N$ 的方程中会出现 $(u_M-u_N)\cdot\nabla\sigma_N$ 这样的项。
		%			在 $B^s$ 中估计这一项需要 $U_N$ 多一阶导数。
		%			由于 $U_N$ 的初值在频率 $2^N$ 处经过光滑化，所得 $\|U_N\|_{B^{s+1}}$ 的估计含有因子 $2^N$，且该因子随 $N\to\infty$ 而趋于无穷（见全空间中式~\eqref{eq:whole-space-smoothed-high-bound} 取 $\theta=1$ 的情形）。
		%			为控制这一增长，我们对 $M\ge N$ 的两个近似解 $U_M$ 和 $U_N$ 作两尺度 Bona--Smith 比较。
		%			对于不产生 $2^N$ 因子的项，我们直接在 $B^s$ 中估计。
		%			对于带有 $2^N$ 因子的项，我们在 $B^{s-1}$ 中估计解之差 $U_M-U_N$，并利用该范数下的稳定性将其控制在初值之差的范数之内，见全空间中的式~\eqref{eq:whole-space-BS-estimate}。
		%			光滑化估计 $\|U_{0,M}-U_{0,N}\|_{B^{s-1}(\Omega)}\lesssim 2^{-N}\tau_{N,\Omega}$ 提供了抵消 $2^N$ 所需的因子 $2^{-N}$，从而只剩下初值的 $B^s$ 高频尾项 $\tau_{N,\Omega}$。
		%			因而对所有 $M\ge N$，解之差的 $C([0,T];B^s(\Omega))$ 范数一致地由趋于零的 $C_T\tau_{N,\Omega}$ 控制。同一比较给出解在 $B^s$ 中对初值的连续依赖性。当初值属于 $B^S$、$S>s$ 时，高阶估计和对高频尾项的一致控制给出 $B^S$ 中的强时间连续性。
	\end{enumerate}
	
	\medskip\noindent
	\subsection{Proof Strategy}\label{rem:outline}
	
	The proof of Theorem~\ref{thm:wellposedness} uses the same Besov construction framework on both whole space and periodic domain,
	with separate treatments of the periodic zero mode and the continuous low frequencies
	in the whole space. The main steps are outlined as follows.
	\begin{enumerate}[label=Step~\arabic*.,font=\bfseries,align=left,leftmargin=*,itemsep=6pt]
		\item \textbf{Symmetrization.}
		We rewrite system~\eqref{eq:model} in terms of the sound-speed variable $\sigma=\Psi(\rho)$ and the velocity $u$.
		Let $\Omega=\mathbb R^d$ or $\mathbb T^d$.
		On a fixed compact interval $I_0\Subset I\subset(0,+\infty)$, define
		\begin{equation}\label{eq:sound}
			c(\rho)=\sqrt{P'(\rho)},\qquad \bar c=c(\bar\rho),\qquad
			\sigma=\Psi(\rho):=\int_{\bar\rho}^{\rho}\frac{c(z)}z\dd z.
		\end{equation}
		The function $\Psi$ has a smooth inverse $\rho=R(\sigma)$. Write
		\begin{equation}\label{eq:coefficients}
			\begin{gathered}
				\kappa(\sigma)=c(R(\sigma)),\quad g(\sigma)=\kappa(\sigma)-\bar c,\quad
				\bar a=\bar\rho^{-1},\quad h(\sigma)=R(\sigma)^{-1}-\bar a.
			\end{gathered}
		\end{equation}
		Let $\LL_\alpha$ be as in~\eqref{eq:viscosity}. For positive density, system~\eqref{eq:model}
		with initial data~\eqref{eq:periodicity} on $\Rd$ or~\eqref{eq:periodic-initial-data} on $\Td$
		is equivalent to the following symmetrized system
		\begin{equation}\label{eq:symmetric}
			\left\{\begin{aligned}
				&\partial_t\sigma+u\cdot\nabla\sigma+(\bar c+g(\sigma))\diver u=0,\\
				&\partial_tu+u\cdot\nabla u+(\bar c+g(\sigma))\nabla\sigma
				+(\bar a+h(\sigma))\LL_\alpha u=0,
			\end{aligned}\right.
		\end{equation}
		with initial data
		\[
		(\sigma,u)|_{t=0}=U_0:=(\sigma_0,u_0),\qquad
		\sigma_0=\Psi(\rho_0),\qquad \rho_0=R(\sigma_0).
		\]
		In addition, there exists $\delta>0$ such that whenever $\norm{\rho-\bar\rho}{B^{s}(\Omega)}<\delta$, the following estimates hold:
		\begin{equation}\label{eq:sound-equivalence}
			\norm{\sigma}{B^{s}(\Omega)}\simeq\norm{\rho-\bar\rho}{B^{s}(\Omega)},\qquad
			\norm{g(\sigma)}{B^{s}(\Omega)}+\norm{h(\sigma)}{B^{s}(\Omega)}\le C\norm{\sigma}{B^{s}(\Omega)},
		\end{equation}
		and estimates analogous to \eqref{eq:sound-equivalence} hold for higher-order norms and for differences in the norm of order $s-1$.
		\begin{remark}
			The purpose of rewriting the original system \eqref{eq:model} as the symmetrized system~\eqref{eq:symmetric} is to treat the
			first-order coupling terms $g(\sigma)\diver u$ and $g(\sigma) \nabla \sigma$. It is essential that they have the same coefficient. Integration by
			parts gives
			\begin{equation}\label{eq:acoustic-cancellation}
				\bigl(g(\sigma)\diver u,\sigma\bigr)_{L^2(\Omega)}+\bigl(g(\sigma)\nabla \sigma,u\bigr)_{L^2(\Omega)}
				=-\int_{\Omega}\nabla g(\sigma)\cdot u\sigma\dd x.
			\end{equation}
			The right-hand side contains only a first derivative of the coefficient and requires no additional derivative of $u$ or $\sigma$.
		\end{remark}
		
		\item \textbf{Global a priori estimates.}
		Consider a smooth solution on $[0,T]\times\Omega$ with $\rho\in I_0$
		and $\sup_{0\le t\le T}Y_{s,\Omega}(t)\le\varepsilon$ for sufficiently small $\varepsilon>0$.
		On $\T$, assume also $\av{\rho_0}=\bar\rho$ and $\av{\rho_0u_0}=0$.
		Our goal is to prove
		\begin{align}\label{sss}
			\sup_{0\le t\le T}Y^2_{s,\Omega}(t)
			+\int_0^T\left(
			\norm{\nabla\sigma(t)}{B^{s-1}(\Omega)}^2
			+\mathcal D^2_{s,\Omega}(u(t))
			\right)\dd t
			\le C Y^2_{s,\Omega}(0)
		\end{align}
		with $C$ independent of $T$.
		\begin{enumerate}[label=(\roman*),leftmargin=*,itemsep=4pt]
			\item \textbf{Zeroth-order energy estimate on $\Rd$.}
			The physical relative energy satisfies
			\[
			\mathcal E_{\mathrm{phys},\Rd}:=\frac1{\bar\rho}\int_{\Rd}\left(
			\frac12\rho |u|^2+\rho\int_{\bar\rho}^{\rho}\frac{P(z)-P(\bar\rho)}{z^2}\dd z
			\right)\dd x
			\simeq\norm{\sigma}{L^2(\Rd)}^2+\norm{u}{L^2(\Rd)}^2.
			\]
			To recover density dissipation, we add
			$\eta(u,K\sigma)_{L^2(\Rd)}$ to the energy for small $\eta>0$.
			Differentiating this cross term in time gives
			$\eta\bar c\norm{M\sigma}{L^2(\Rd)}^2$ on the left. Set
			\[
			\begin{aligned}
				\mathfrak d^2_{0,\Rd}(\sigma,u)
				&:=\norm{M\sigma}{L^2(\Rd)}^2
				+a\norm{\Lambda^\alpha u}{L^2(\Rd)}^2
				+b\norm{\diver^\alpha u}{L^2(\Rd)}^2,\\
				\mathfrak D^2_{s,\Rd}(\sigma,u)
				&:=\norm{\nabla\sigma}{B^{s-1}(\Rd)}^2
				+\left[\sqrt a\,\norm{\Lambda^\alpha u}{B^s(\Rd)}
				+\sqrt b\,\norm{\diver^\alpha u}{B^s(\Rd)}\right]^2.
			\end{aligned}
			\]
			Combining the physical energy identity with the cross term estimate, we obtain
			\begin{equation}\label{eq:strategy-zeroth-order}
				\frac{\mathrm d}{\mathrm dt}
				\left(\mathcal E_{\mathrm{phys},\Rd}
				+\eta\bigl(u,K\sigma\bigr)_{L^2(\Rd)}\right)
				+c\,\mathfrak d^2_{0,\Rd}(\sigma,u)
				\le C Y_{s,\Rd}\,\mathfrak D^2_{s,\Rd}(\sigma,u).
			\end{equation}
			Since the symbol of $M$ is comparable to $\min\{|\xi|,1\}$,
			$\norm{M\sigma}{L^2(\Rd)}$ controls the $L^2$ norms of $\nabla\Delta_{-1}\sigma$
			and of each $\Delta_j\sigma$ for $j\ge0$.
			
			\item \textbf{High-frequency Besov estimates.}
			For $j\ge0$, write $(\sigma_j,u_j)=\Delta_j(\sigma,u)$.
			Applying $\Delta_j$ to~\eqref{eq:symmetric}, we use~\eqref{eq:acoustic-cancellation}
			and add the cross term $\eta(u_j,K\sigma_j)_{L^2(\Rd)}$ to the block energy.
			The resulting energy and dissipation are $\tfrac12 E_{j,\Rd}^2$ and $d_{j,\Rd}^2$, where
			\[
			\begin{aligned}
				E_{j,\Rd}^2
				&:=\norm{\sigma_j}{L^2(\Rd)}^2+\norm{u_j}{L^2(\Rd)}^2
				+2\eta\bigl(u_j,K\sigma_j\bigr)_{L^2(\Rd)},\\
				d_{j,\Rd}^2
				&:=\norm{\sigma_j}{L^2(\Rd)}^2
				+a\norm{\Lambda^\alpha u_j}{L^2(\Rd)}^2
				+b\norm{\diver^\alpha u_j}{L^2(\Rd)}^2.
			\end{aligned}
			\]
			By frequency localization,
			$2^{js}\norm{\sigma_j}{L^2(\Rd)}\simeq 2^{j(s-1)}\norm{\nabla\sigma_j}{L^2(\Rd)}$.
			Set
			\[
			\mathcal Y^h_{s,\Rd}:=\sum_{j\ge0}2^{js}E_{j,\Rd},
			\qquad
			\mathcal K^h_{s,\Rd}:=\sum_{j\ge0}2^{js}\frac{d_{j,\Rd}^2}{E_{j,\Rd}},
			\]
			where the quotient is set to zero when $E_{j,\Rd}=0$.
			We divide each block inequality by $(E_{j,\Rd}^2+\delta^2)^{1/2}$,
			sum with weights $2^{js}$ over $0\le j\le J$, and integrate in time.
			We let $\delta\downarrow0$ and then $J\to\infty$.
			The commutator bounds then give, for a.e. $t\in(0,T)$,
			\begin{equation}\label{eq:strategy-high-frequency}
				\frac{\mathrm d}{\mathrm dt}\mathcal Y^h_{s,\Rd}
				+c_1\mathcal K^h_{s,\Rd}
				\le C_1Y_{s,\Rd}\mathcal K^h_{s,\Rd}
				+C Y_{s,\Rd}\,\mathfrak D_{s,\Rd}(\sigma,u).
			\end{equation}
			
			\item \textbf{Closing the global a priori estimate.}
			Separating the lowest block and applying Cauchy--Schwarz gives
			\[
			\begin{aligned}
				\mathfrak D^2_{s,\Rd}(\sigma,u)
				&\simeq\norm{\nabla\sigma}{B^{s-1}(\Rd)}^2+\mathcal D^2_{s,\Rd}(u)\\
				&\lesssim \mathfrak d^2_{0,\Rd}(\sigma,u)
				+\left(\sum_{j\ge0}2^{js}d_{j,\Rd}\right)^2\\
				&\lesssim \mathfrak d^2_{0,\Rd}(\sigma,u)
				+\mathcal Y^h_{s,\Rd}\mathcal K^h_{s,\Rd}.
			\end{aligned}
			\]
			Multiplying the high-frequency inequality~\eqref{eq:strategy-high-frequency}
			by $\mathcal Y^h_{s,\Rd}$ and adding the zeroth-order inequality~\eqref{eq:strategy-zeroth-order}
			gives an estimate for
			\[
			\mathscr E_{s,\Rd}:=\mathcal E_{\mathrm{phys},\Rd}
			+\eta\bigl(u,K\sigma\bigr)_{L^2(\Rd)}
			+\tfrac12\bigl(\mathcal Y^h_{s,\Rd}\bigr)^2
			\simeq Y_{s,\Rd}^2.
			\]
			Since $\mathcal Y^h_{s,\Rd}\lesssim\mathcal K^h_{s,\Rd}$, Young's inequality and the bound on
			$\mathfrak D^2_{s,\Rd}$ yield
			\begin{align}\label{ss}
				\frac{\mathrm d}{\mathrm dt}\mathscr E_{s,\Rd}
				+\bigl(c_*-C_*Y_{s,\Rd}\bigr)
				\left(\mathfrak d^2_{0,\Rd}(\sigma,u)
				+\mathcal Y^h_{s,\Rd}\mathcal K^h_{s,\Rd}\right)\le0.
			\end{align}
			Choose $\varepsilon\le c_*/(2C_*)$. Since $\sup_{0\le t\le T}Y_{s,\Rd}(t)\le\varepsilon$,
			we have $c_*-C_*Y_{s,\Rd}(t)\ge c_*/2$ on $[0,T]$.
			Integrating \eqref{ss} from $0$ to any $t\in[0,T]$ gives
			\begin{align}\label{s}
				\mathscr E_{s,\Rd}(t)
				+\frac{c_*}{2}\int_0^t
				\left(
				\mathfrak d^2_{0,\Rd}\bigl(\sigma(\tau),u(\tau)\bigr)
				+\mathcal Y^h_{s,\Rd}(\tau)\mathcal K^h_{s,\Rd}(\tau)
				\right)\dd\tau
				\le \mathscr E_{s,\Rd}(0).
			\end{align}
			Using $\mathscr E_{s,\Rd}\simeq Y_{s,\Rd}^2$ at times $t$ and $0$
			and the preceding bound on $\mathfrak D^2_{s,\Rd}(\sigma,u)$, we obtain
			\eqref{sss}.
			%			Dropping the nonnegative integral and taking the supremum over $t\in[0,T]$ gives
			%			$\sup_{0\le t\le T}Y^2_{s,\Rd}(t)\le C Y^2_{s,\Rd}(0)$.
			%			Setting $t=T$ and dropping $Y^2_{s,\Rd}(T)$ bounds the integral over $[0,T]$
			%			by the same quantity. Adding the two bounds and replacing $2C$ by $C$
			%			yields~\eqref{sss} for $\Omega=\Rd$.
			
			\item \textbf{The periodic case.}
			The lowest block is the spatial mean.
			Expanding $R$ at zero and using the conservation laws
			$\av{R(\sigma)}=\bar\rho$ and $\av{\rho u}=0$, we obtain
			$|\av{\sigma}|+|\av{u}|\le C Y_{s,\T}\mathcal Y^h_{s,\T}$.
			Hence $Y_{s,\T}\simeq\mathcal Y^h_{s,\T}$ for small solutions.
			Since $|k|\ge1$ on the nonzero modes, their dissipation controls the energy itself.
			After absorbing the nonlinear terms, we obtain
			\[
			\frac12\frac{\mathrm d}{\mathrm dt}\bigl(\mathcal Y^h_{s,\T}\bigr)^2
			+c_1\bigl(Y_{s,\T}^2+\mathfrak D^2_{s,\T}\bigr)\le0,
			\qquad
			\mathfrak D^2_{s,\T}:=\norm{\nabla\sigma}{B^{s-1}(\T)}^2+\mathcal D^2_{s,\T}(u).
			\]
			For small $\eta_{0,\T}>0$, multiplying by $e^{2\eta_{0,\T}t}$ and integrating gives
			the weighted dissipation bound and $Y_{s,\T}(t)\le C e^{-\eta_{0,\T}t}Y_{s,\T}(0)$.
			Since $e^{2\eta_{0,\T}t}\ge1$ for $t\ge0$, these bounds imply~\eqref{sss} for $\Omega=\T$.
		\end{enumerate}
		Similar arguments give linear and higher-order estimates and stability in $B^{s-1}(\Omega)$.
		On $\T$, we estimate the means separately by averaging the forced equations.
		
		\item \textbf{Existence of global solutions.}
		\begin{enumerate}[label=(\roman*),leftmargin=*,nosep]
			\item \textbf{Smooth the initial data}
			For each integer $N\ge0$, we smooth $\rho_0-\bar\rho$ and $u_0$ using the Fourier cutoff $J_N$ defined by
			\[
			\widehat{J_N f}(\zeta)=\chi(2^{-N}\zeta)\widehat f(\zeta),
			\]
			where $\chi$ is a smooth radial cutoff equal to $1$ for $|\zeta|\le1$ and to $0$ for $|\zeta|\ge2$.
			%				Thus $J_N$ preserves modes with $|\zeta|\le2^N$ and removes those with $|\zeta|\ge2^{N+1}$. 
			On $\Td$, subtract 
			%		subtract 是“减去”。常见用法是 subtract A from B，意思是“从 B 中减去 A”，即 \(B-A\)
			a
			constant from the smoothed velocity to preserve zero total momentum. Let $U_{0,N}$ denote the smoothed initial data. 
			
			\item \textbf{Smooth approximate solutions}
			Fix $N$ and use the smoothed initial data $U_{0,N}$. Let $P_{m,\Omega}$ be the Fourier projection
			\[
			\widehat{P_{m,\Omega}f}(\zeta)=\mathbf{1}_{\{|\zeta|\le m\}}\widehat f(\zeta),
			\]
			where $\zeta\in\mathbb R^d$ on $\Rd$ and $\zeta\in\mathbb Z^d$ on $\Td$.
			With $U=(\sigma,u)$, the symmetrized system~\eqref{eq:symmetric} with the smoothed initial data reads
			\[
			\partial_t U+\mathscr N(U)=0,\qquad U(0)=U_{0,N},
			\]
			where
			\[
			\mathscr N(U)=
			\begin{pmatrix}
				u\cdot\nabla\sigma+(\bar c+g(\sigma))\diver u\\[2pt]
				u\cdot\nabla u+(\bar c+g(\sigma))\nabla\sigma+(\bar a+h(\sigma))\LL_\alpha u
			\end{pmatrix}.
			\]
			We construct $U_{N,m}$ by solving the projected system
			\[
			\partial_t U_{N,m}+P_{m,\Omega}\mathscr N(U_{N,m})=0,
			\qquad U_{N,m}(0)=P_{m,\Omega}U_{0,N}.
			\]
			The a priori estimates give a common interval of existence $[0,T_0]$
			and a $B^{s+1}(\Omega)$ bound independent of $m$.
			Stability in $B^{s-1}(\Omega)$ and interpolation with the $B^{s+1}(\Omega)$ bound give
			\[
			U_{N,m}\longrightarrow U_N \quad\text{strongly in } C([0,T_0];B^s(\Omega))
			\quad\text{as }m\to\infty,
			\]
			where $U_N=(\sigma_N,u_N)$ solves the symmetrized system~\eqref{eq:symmetric}
			with initial data $U_N(0)=U_{0,N}$.
			The a priori estimate from Step~2 keeps $U_N$ small in $B^s(\Omega)$,
			so we can extend it globally.

			\item \textbf{Global solutions to the original system}	Fix $T>0$ and compare $U_M$ and $U_N$ for $M\ge N$.
			Step~2 bounds both solutions in $L^\infty(0,T;B^s(\Omega))$ and their velocity
			dissipation $\mathcal D_{s,\Omega}$ in $L^2(0,T)$, uniformly in $M$ and $N$.
			These bounds and stability in $B^{s-1}(\Omega)$ and the two-scale Bona--Smith estimate then give
			\[
			\|U_M-U_N\|_{C([0,T];B^s(\Omega))}\le C_T\tau_{N,\Omega},
			\]
			where $C_T$ is independent of $M,N$ and $\tau_{N,\Omega}$ is the $B^s(\Omega)$ high-frequency
			tail of the initial perturbation. Since $\tau_{N,\Omega}\to0$, the sequence converges
			strongly in $C([0,T];B^s(\Omega))$ to a limit $U=(\sigma,u)$.
			Returning to the density variable $\rho=R(\sigma)$, we obtain a global solution
			$(\rho,u)$ of the original system~\eqref{eq:model} with initial data
			$(\rho,u)|_{t=0}=(\rho_0,u_0)$ as in~\eqref{eq:periodicity} on $\Rd$ or~\eqref{eq:periodic-initial-data} on $\Td$. 
		\end{enumerate}

		%\item \textbf{构造一列光滑逼近解。}
		%对每个 $N$，用 $J_N$ 光滑化初始扰动 $\rho_0-\bar\rho$ 和初始速度 $u_0$。
		%在周期域 $\Td$ 上，从光滑化后的速度中减去一个常向量，使初始总动量仍为零。
		%用 $U_{0,N}$ 表示在变量 $(\sigma,u)$ 下得到的初值。
		%为构造以 $U_{0,N}$ 为初值的解 $U_N$，固定 $N$，求解 Fourier 投影方程
		%\[
		%\partial_t U_{N,m}+P_{m,\Omega}\mathscr N(U_{N,m})=0,
		%\qquad U_{N,m}(0)=P_{m,\Omega}U_{0,N},
		%\]
		%其中 $\mathscr N(U)$ 表示对称化方程组中的空间项。
		%局部 $B^s$ 估计给出与 $m$ 无关的共同存在时间 $T_0$。
		%将 $U_{N,m}$ 代入对称化方程组~\eqref{eq:symmetric}，得到
		%\[
		%  \partial_t U_{N,m}+\mathscr N(U_{N,m})=\mathscr R_{N,m},
		%  \qquad \mathscr R_{N,m}:=(I-P_{m,\Omega})\mathscr N(U_{N,m}).
		%\]
		%对每个固定的 $N$，我们证明，当 $m\to\infty$ 时，残差 $\mathscr R_{N,m}$ 在 $L^1(0,T_0;B^{s-1}(\Omega))$ 中趋于零。
		%用 $B^{s-1}$ 稳定性估计~\eqref{eq:whole-space-residual-stability-total} 比较 $U_{N,m}$ 和 $U_{N,n}$，
		%再通过插值得到序列 $\{U_{N,m}\}_m$ 在 $C([0,T_0];B^s(\Omega))$ 中强收敛。
		%在更高阶上作同样的插值，得到光滑极限 $U_N$。由于残差趋于零，$U_N$ 满足对称化方程组~\eqref{eq:symmetric}。
		%由第二步的先验估计，$U_N$ 的 $B^s$ 范数始终保持充分小，
		%因此可以将 $U_N$ 延拓为整体光滑解。
		%由此得到一列光滑逼近解 $U_N=(\sigma_N,u_N)$。
		
	\end{enumerate}

	\begin{englishremark}\label{rem:frame}
		{(Working in a zero-momentum frame on the periodic domain)}
		To eliminate the mean translation determined by the total momentum and to use the
		conservation constraints to control the zero mode of the velocity, we now pass to a
		frame with zero total momentum. More precisely, denote the normalized mean and its
		nonzero-mode part by
		\begin{equation}
			\langle f\rangle=\frac{1}{(2\pi)^d}\int_{\Td}f(x)\,\mathrm{d}x,
			\qquad \Pi_0 f=f-\langle f\rangle.
			\label{eq:normalized-mean}
		\end{equation}
		Conservation of mass and total momentum determines the constant state compatible
		with the initial data:
		\begin{equation}
			\bar\rho=\langle\rho_0\rangle,\qquad
			U_*=\frac{\langle\rho_0 u_0\rangle}{\bar\rho}.
			\label{eq:equilibrium}
		\end{equation}
		The main theorem is first stated in the frame with zero total momentum, that is,
		\begin{equation}
			\langle\rho_0\rangle=\bar\rho,\qquad \langle\rho_0 u_0\rangle=0.
			\label{eq:zero-momentum}
		\end{equation}
		The condition $\langle\rho_0 u_0\rangle=0$ need not imply $\langle u_0\rangle=0$.
		For general initial data, the change of variables $y=x-U_*t$ replaces the velocity
		by $u-U_*$ and gives $\langle\rho_0(u_0-U_*)\rangle=0$.
		%		为消除由总动量决定的整体平移运动，并利用质量和动量守恒来控制速度的零模态，
		%		我们转到总动量为零的参考系。记 $\langle f\rangle$ 为函数 $f$ 的空间平均，
		%		$\Pi_0 f$ 为其非零模态部分，即
		%		\begin{equation}
			%			\langle f\rangle=\frac{1}{(2\pi)^d}\int_{\Td} f(x)\,\mathrm{d}x,
			%			\qquad \Pi_0 f=f-\langle f\rangle.
			%			\label{eq:normalized-mean}
			%		\end{equation}
		%		由质量守恒和总动量守恒可知，与初值具有相同质量和总动量的常平衡态
		%		$(\bar\rho,U_*)$ 满足
		%		\begin{equation}
			%			\bar\rho=\langle\rho_0\rangle,\qquad
			%			U_*=\frac{\langle\rho_0u_0\rangle}{\bar\rho}.
			%			\label{eq:equilibrium}
			%		\end{equation}
		%		我们首先在总动量为零的参考系中陈述主定理。此时初值满足
		%		\begin{equation}
			%			\langle\rho_0\rangle=\bar\rho,\qquad \langle\rho_0u_0\rangle=0.
			%			\label{eq:zero-momentum}
			%		\end{equation}
		%		总动量为零与平均速度为零（$\langle u_0\rangle=0$）是两个不同的条件。
		%		对于一般初值，可通过匀速参考系变换 $y=x-U_*t$ 转到总动量为零的参考系。
		%		具体结论见推论~\ref{cor:mean-motion}。
		
		In this frame, \eqref{eq:mean-velocity} and the Cauchy--Schwarz inequality give
		\[
		|\langle u\rangle|\le C\|\rho-\bar\rho\|_{L^2(\Td)}\|\Pi_0u\|_{L^2(\Td)}.
		\]
		Thus, for small density perturbations, estimates for $\Pi_0u$ also control the full velocity.
		%		在零总动量参考系中，由式~\eqref{eq:mean-velocity} 和 Cauchy--Schwarz 不等式可知，
		%		速度均值由密度扰动与速度非零模态的 $L^2(\Td)$ 范数之积控制。
		%		因此，当密度扰动充分小时，对 $\Pi_0u$ 的估计也能控制整个速度。
		
		Moreover, the frame with zero total momentum simplifies the notation and the statement
		of the main theorem. Continuing to denote the transformed velocity by $u$, we can work
		directly with the perturbation variables $(\rho-\bar\rho,u)$ and write the equilibrium
		state as $(\bar\rho,0)$, without repeatedly writing $u-U_*$ in every norm and decay
		estimate. The conclusions in a general frame are then recovered by the inverse
		transformation as the corresponding estimates for $(\rho-\bar\rho,u-U_*)$.
		
	\end{englishremark}
	
	The main theorem and Remark~\ref{rem:frame} yield the following corollary.
	\begin{englishcorollary}[General mean motion on the periodic domain]\label{cor:mean-motion}
		Let $(\rho_0,u_0)$ satisfy \eqref{eq:periodic-initial-data} on $\Td$, and set
		\[
		\bar\rho=\langle\rho_0\rangle>0,\qquad
		U_*=\frac{\langle\rho_0u_0\rangle}{\bar\rho}.
		\]
		Assume that \eqref{eq:pressure-parameters} and \eqref{eq:pressure-assumptions}
		hold for $\bar\rho$, and that $\rho_0(x)\in I_0$.
		If
		\[
		\|\rho_0-\bar\rho\|_{B^s(\Td)}+\|u_0-U_*\|_{B^s(\Td)}
		\le\varepsilon_*,
		\]
		then the system admits a unique global strong solution with the regularity
		stated in Theorem~\ref{thm:wellposedness}.
		The decay estimate \eqref{eq:periodic-decay} holds with
		\[
		Y_{s,\Td}(t)=\|\rho(t)-\bar\rho\|_{B^s(\Td)}
		+\|u(t)-U_*\|_{B^s(\Td)}
		\]
		and with the corresponding initial value $Y_{s,\Td}(0)$ on the right-hand side.
		%		In particular, $(\rho(t),u(t))$ converges exponentially to $(\bar\rho,U_*)$
		%		in $B^s(\Td)$.
	\end{englishcorollary}
	%	\begin{englishcorollary}[General mean motion on the periodic domain]\label{cor:mean-motion}
		%		Consider only $\Omega=\Td$, retaining the assumptions on the parameters and
		%		the pressure and the periodic conditions in Theorem~\ref{thm:wellposedness}. Let $\bar\rho=\langle\rho_0\rangle$
		%		and $U_*=\langle\rho_0u_0\rangle/\bar\rho$.
		%		If $\lVert\rho_0-\bar\rho\rVert_{B^s}+\lVert u_0-U_*\rVert_{B^s}\le\varepsilon_*$,
		%		then the original problem admits a global strong solution with the same regularity.
		%		The estimate remains valid after replacing $Y_{s,\Td}(t)$ in \eqref{eq:periodic-decay} by
		%		$\lVert\rho(t)-\bar\rho\rVert_{B^s}+\lVert u(t)-U_*\rVert_{B^s}$.
		%		The limiting state is $(\bar\rho,U_*)$.
		%		
		%	\end{englishcorollary}
	%	
	\begin{proof}
		Define $\widetilde\rho(t,y)=\rho(t,y+U_*t)$ and
		$\widetilde u(t,y)=u(t,y+U_*t)-U_*$. 
		It is easy to prove that $\widetilde\rho(t,y)$ and $\widetilde u(t,y)$ satisfy the original system \eqref{eq:model}.
		The initial data satisfy $\langle\widetilde\rho_0\rangle=\bar\rho$
		and $\langle\widetilde\rho_0\widetilde u_0\rangle=0$. Apply the main theorem and
		then use the inverse transformation $\rho(t,x)=\widetilde\rho(t,x-U_*t)$ and
		$u(t,x)=\widetilde u(t,x-U_*t)+U_*$ to obtain the conclusion. 
		%		Translations change
		%		only the Fourier phase and preserve the $L^2$ norm of every block; subtracting a
		%		constant does not change $\Pi_0u$ or $\mathbb Q u$.
	\end{proof}
	
	\subsection{Organization of the paper}\label{sec:organization}
	Section~\S\ref{sec:introduction} introduces the model and states the main theorem (Theorem~\ref{thm:wellposedness}).
	Section~\S\ref{sec:preliminaries} chooses appropriate inhomogeneous Besov and time norms on
	$\Rd$ and $\Td$ and collects the product, composition, and commutator estimates used below.
	Section~\S\ref{sec:apriori} establishes the a priori estimates for smooth solutions in the whole space $\Rd$ and on the torus $\Td$.
	Section~\S\ref{sec:global-existence} constructs solutions both in the whole space $\Rd$ and on the torus $\Td$.
	Appendix~\ref{app:fractional} proves the fractional block commutator estimates and
	the whole-space Lipschitz multiplication estimate in $H^\alpha$.
	Appendix~\ref{app:mixed} gives viscous commutator estimates in $B^{s-1}(\Omega)$
	and $B^s(\Omega)$, together with tame estimates in $B^S(\Omega)$ for $S>s$.
	It also treats the lowest output block on $\Rd$.
	Appendix~\ref{app:cross}
	proves the coefficient estimates for the regularized cross operator in both cases.
	
	\section{Preliminaries}\label{sec:preliminaries}
	In this section, we recall the inhomogeneous Besov spaces
	and prove several lemmas used later.
	\subsection{Inhomogeneous Besov spaces}\label{sec:decomposition}
	We retain the Fourier conventions and the frequency variable $\zeta$ from
	Subsection~\S\ref{sec:operators}. We recall the inhomogeneous Littlewood--Paley decomposition below
	in $\mathcal S'(\Rd)$ and $\mathcal D'(\Td)$, respectively, and write
	$\lVert\,\cdot\,\rVert_2=\lVert\,\cdot\,\rVert_{L^2(\Omega)}$.
	
	Choose a real-valued radial function $\chi\in C_c^\infty(\Rd)$ satisfying
	\[
	0\le\chi\le1,\qquad \chi(\xi)=1\quad (|\xi|\le1),\qquad
	\chi(\xi)=0\quad (|\xi|\ge2).
	\]
	Set
	\begin{equation}
		\psi_{-1}(\xi):=\chi(2\xi),\qquad
		\psi_j(\xi):=\chi(2^{-j}\xi)-\chi(2^{1-j}\xi),\qquad j\ge 0.
		\label{eq:dyadic-cutoffs}
	\end{equation}
	These functions form a partition of unity:
	\[
	\psi_{-1}(\xi)+\sum_{j\ge0}\psi_j(\xi)=1,\qquad
	\operatorname{supp}\psi_j\subset\{2^{j-1}\le|\xi|\le 2^{j+1}\},\qquad j\ge0.
	\]
	Define the frequency blocks $\Delta_j:=\psi_j(D)$, that is,
	\[
	\widehat{\Delta_j f}(\zeta)=\psi_j(\zeta)\widehat f(\zeta),\qquad j\ge-1.
	\]
	Then, in the corresponding distribution space,
	\begin{equation}
		f=\Delta_{-1}f+\sum_{j\ge0}\Delta_j f.
		\label{eq:dyadic-decomposition}
	\end{equation}
	
	For each integer $j\ge0$, define the low-frequency cutoff by
	\begin{equation}
		S_jf
		:=\Delta_{-1}f+\sum_{0\le\ell<j}\Delta_\ell f
		=\chi(2^{1-j}D)f.
		\label{eq:low-frequency-cutoff}
	\end{equation}
	An empty sum is understood to be zero. For negative indices, we set $S_jf:=\Delta_{-1}f$ for $j<0$.
	
	On the torus, every nonzero integer frequency satisfies $|k|\ge1$, so
	\begin{equation}
		\Delta_{-1}f=\langle f\rangle,
		\qquad
		\Pi_0f=\sum_{j\ge0}\Delta_jf.
		\label{eq:fractional-periodic-condition-reconstruction}
	\end{equation}
	On the whole space, $\Delta_{-1}f$ retains a continuum of low frequencies near the origin and is generally nonconstant.
	
	\begin{definition}[Inhomogeneous Besov spaces]
		\label{def:inhomogeneous-besov}
		Let $q\in\mathbb R$. For $f\in\mathcal S'(\mathbb R^d)$ or $f\in\mathcal D'(\mathbb T^d)$, set
		\begin{equation}
			\|f\|_{B^q(\Omega)}
			:=
			\|\Delta_{-1}f\|_{L^2(\Omega)}
			+\sum_{j\ge0}
			2^{jq}\|\Delta_jf\|_{L^2(\Omega)}.
			\label{eq:besov-norm}
		\end{equation}
		On the whole space, define
		\[
		B^q(\mathbb R^d)
		:=B^q_{2,1}(\mathbb R^d)
		=
		\left\{
		f\in\mathcal S'(\mathbb R^d):
		\|f\|_{B^q(\mathbb R^d)}<\infty
		\right\}.
		\]
		On the torus, define
		\[
		B^q(\mathbb T^d)
		:=B^q_{2,1}(\mathbb T^d)
		=
		\left\{
		f\in\mathcal D'(\mathbb T^d):
		\|f\|_{B^q(\mathbb T^d)}<\infty
		\right\}.
		\]
		We equip both spaces with the norm \eqref{eq:besov-norm} and write $B^q$ when the domain is clear.
	\end{definition}
	
	Both spaces are Banach spaces. Any two admissible smooth dyadic decompositions yield equivalent norms. We
	assign weight $1$ to the lowest block. Assigning it weight $2^{-q}$ gives an equivalent norm. For the
	whole-space definition, see \cite{BCD}*{Chapter~2}. For the periodic definition and the properties of the
	associated Fourier multipliers and linear operators, see \cite{GIP2015}*{Appendix~A.1} and
	\cite{GIP2015}*{Appendix~A.2}, respectively. For vectors and ordered pairs, we sum the component norms as in
	Subsection~\S\ref{sec:results}.
	
	Since the periodic $L^2$ norm uses unnormalized Lebesgue measure, every scalar function satisfies
	\begin{equation}
		\|f\|_{B^q(\mathbb T^d)}
		=(2\pi)^{d/2}|\langle f\rangle|
		+\sum_{j\ge0}2^{jq}\|\Delta_jf\|_2.
		\label{eq:fractional-periodic-condition-besov-exact}
	\end{equation}
	Moreover, for $q>0$, the following norm equivalence holds in both cases:
	\begin{equation}
		\|f\|_{B^q(\Omega)}
		\simeq
		\|f\|_{L^2(\Omega)}
		+\sum_{j\ge0}
		2^{jq}\|\Delta_jf\|_{L^2(\Omega)}.
		\label{eq:besov-l2-equivalence}
	\end{equation}
	
	\step{Time norms and other notation.}
	
	We use $C_TB^q$ as in Subsection~\S\ref{sec:results}. All time-integrated norms below are Bochner norms. For $T>0$, we write
	\begin{equation}
		\|f\|_{L^2(0,T;B^q)}^2
		:=\int_0^T\|f(t)\|_{B^q(\Omega)}^2\,\mathrm{d}t.
		\label{eq:bochner-norm}
	\end{equation}
	
	We denote the commutator by
	\[
	[A,B]:=AB-BA.
	\]
	For nonnegative quantities $A$ and $B$, we write $A\lesssim B$ if $A\le CB$, and $A\simeq B$ if the bound
	holds in both directions. The constant $C$ may depend on the dimension, the fixed regularity indices, the
	choice of cutoff, and other fixed parameters. It is independent of the frequency index and of the functions
	being estimated. We write $C_S$ when the dependence on a higher regularity index $S$ needs to be explicit.
	For an open interval $I$, the notation $I_0\Subset I$ means that the closure $\overline{I_0}$ is a compact subset of $I$.
	
	\subsection{Key lemmas}
	We use the dyadic decomposition \eqref{eq:dyadic-cutoffs}, the norm \eqref{eq:besov-norm}, the projections
	\eqref{eq:projections}, and the notation $a,b$ and $\mathcal D_{q,\Omega}$ from
	\eqref{eq:energy}--\eqref{eq:dissipation}. Throughout, the viscosity operator is the equal-order fractional
	operator $\LL_\alpha$ defined in \eqref{eq:viscosity}. Unless otherwise stated, the results below hold in
	both cases. The constants may depend on the fixed parameters and the choice of dyadic cutoffs. They are independent of both the frequency index and the functions being estimated.
	
	\begin{lemma}[Bernstein inequalities and embeddings]\label{lem:bernstein}
		Let $f_j=\Delta_jf$ with $j\ge0$. For each integer $m\ge0$ and each $\theta\in\mathbb R$,
		\begin{align}\label{eq:bernstein}
			&\norm{\nabla^mf_j}{2}\le C_m2^{jm}\norm{f_j}{2},\quad
			\norm{f_j}{\infty}\le C2^{jd/2}\norm{f_j}{2},\quad\notag\\&
			\norm{\Lambda^\theta f_j}{2}\simeq2^{j\theta}\norm{f_j}{2}, \quad \norm{\operatorname{div} f_j}{2}\simeq2^{j}\norm{\mathbb{Q}f_j}{2}.
		\end{align}
		For a vector-valued block $f_j$, we also have
		\begin{align}\label{eq:bernstein-fractional-divergence}
			\norm{\diver^\alpha f_j}{2}
			=\norm{\Lambda^\alpha\Q f_j}{2}
			\simeq2^{j\alpha}\norm{\Q f_j}{2}.
		\end{align}
		Moreover, $B^{d/2}\hookrightarrow L^\infty$ and $B^{d/2+1}\hookrightarrow W^{1,\infty}$. In particular, if
		$s>d/2+1$, then $\norm{f}{\infty}+\norm{\nabla f}{\infty}\le C_s\bs{f}{s}$.
	\end{lemma}
	
	\begin{lemma}[Products, compositions, and differences]\label{lem:product}
		For $q>0$, we have
		\begin{equation}\label{eq:product}
			\bs{fg}{q}\le C_q\bigl(\norm{f}{\infty}\bs{g}{q}
			+\norm{g}{\infty}\bs{f}{q}\bigr).
		\end{equation}
		Thus $B^q$ is an algebra under multiplication whenever $q>d/2$. If $F$ is smooth with $F(0)=0$ and $z$ takes
		values in a fixed compact interval, then
		\begin{equation}\label{eq:composition}
			\bs{F(z)}{q}\le C_{F,\norm{z}{\infty}}\bs{z}{q}.
		\end{equation}
		If $q>d/2$ and $z_1,z_2$ take values in the same fixed interval, then
		\begin{equation}\label{eq:composition-diff}
			\bs{F(z_1)-F(z_2)}{q}
			\le C\bigl(1+\bs{z_1}{q}+\bs{z_2}{q}\bigr)\bs{z_1-z_2}{q}.
		\end{equation}
	\end{lemma}
	
	\begin{lemma}[Transport commutators and first-order commutators with coefficients]\label{lem:transport}
		Fix $s>d/2+1$ and let $r=s-1>d/2$. Then
		\begin{align}
			\sum_{j\ge0}2^{js}\norm{[\Delta_j,v\cdot\nabla]z}2
			&\le C_s\bs{v}{s}\bs{z}{s},\label{eq:transport-s}\\
			\sum_{j\ge0}2^{jr}\norm{[\Delta_j,v\cdot\nabla]z}2
			&\le C_s\bs{v}{s}\bs{z}{r}.\label{eq:transport-r}
		\end{align}
		The same bounds hold for $[\Delta_j,g]\nabla z$ and $[\Delta_j,g]\diver w$. For $S\ge s$, we have the tame estimate
		\begin{equation}\label{eq:transport-tame}
			\sum_{j\ge0}2^{jS}\norm{[\Delta_j,v\cdot\nabla]z}2
			\le C_S\bigl(\bs{v}{s}\bs{z}{S}+\bs{v}{S}\bs{z}{s}\bigr).
		\end{equation}
	\end{lemma}
	
	\begin{lemma}[Whole-space first-order commutator estimates for all output blocks]
		\label{lem:whole-space-first-order-all-blocks}
		In this lemma, all Besov norms are taken on $\mathbb R^d$. We use the inhomogeneous decomposition
		\eqref{eq:dyadic-cutoffs} and set
		\begin{equation}\label{eq:all-output-block-weights}
			\omega_{-1}(q):=1,\qquad
			\omega_j(q):=2^{jq}\quad(j\ge0).
		\end{equation}
		Let $h$ be scalar-valued and let $k\in\{1,\ldots,d\}$. If $q>0$ and the right-hand side is finite, then
		\begin{equation}\label{eq:whole-space-first-order-all-blocks}
			\sum_{j\ge-1}\omega_j(q)
			\norm{[\Delta_j,h]\partial_k z}{2}
			\le C_q\Bigl(
			\norm{\nabla h}{\infty}\bs zq
			+\bs hq\norm{\nabla z}{\infty}
			\Bigr).
		\end{equation}
		The estimate for $[\Delta_j,v\cdot\nabla]z$ follows by taking $h=v_k$ and summing over $k$. Moreover, if
		$s>d/2+1$ and $r=s-1$, then
		\begin{equation}\label{eq:whole-space-first-order-all-blocks-low}
			\sum_{j\ge-1}\omega_j(r)
			\norm{[\Delta_j,h]\partial_k z}{2}
			\le C_s\bs hs\bs zr.
		\end{equation}
		For every $S\ge s$, we also have the tame estimate
		\begin{equation}\label{eq:whole-space-first-order-all-blocks-tame}
			\sum_{j\ge-1}\omega_j(S)
			\norm{[\Delta_j,h]\partial_k z}{2}
			\le C_S\Bigl(
			\bs hs\bs zS+\bs hS\bs zs
			\Bigr).
		\end{equation}
		These estimates hold componentwise for vector-valued $z$.
	\end{lemma}
	\begin{remark}
		The Besov estimates in Lemmas~\ref{lem:bernstein}--\ref{lem:whole-space-first-order-all-blocks} are standard
		results of Littlewood--Paley theory and paradifferential calculus. See Bony~\cite{Bony} and Bahouri, Chemin,
		and Danchin~\cite{BCD}*{Chapters~2--4}. The relevant estimates on the whole space are proved in \cite{Bony} and \cite{BCD}*{Chapters~2--4}. The periodic estimates stated above can be proved by periodizing the dyadic kernels and applying the same paraproduct
		decomposition. We omit the details here.
	\end{remark}
	
	The following lemma follows directly from {\cite{DPV2012}*{Proposition~3.4 and Theorem~6.5}}.
	\begin{lemma}[Low-order H\"older pairing on the whole space]\label{lem:whole-space-holder}
		Set
		\begin{equation}\label{eq:holder-exponents}
			p_\alpha:=\frac{2d}{d-2\alpha},\qquad
			q_\alpha:=\frac d\alpha,\qquad
			\frac1{p_\alpha}+\frac1{q_\alpha}=\frac12.
		\end{equation}
		Since $d\ge2$ and $0<\alpha<1$, we have $0<\alpha<d/2$ and $2<p_\alpha,q_\alpha<\infty$. 
		
		If $s>d/2+1$, $u\in
		L^2(\mathbb R^d)$, $\Lambda^\alpha u\in L^2(\mathbb R^d)$ and $f\in B^s(\mathbb R^d)$, then
		\begin{equation}\label{eq:whole-space-gradient-holder}
			\|\nabla f\|_{L^{q_\alpha}(\mathbb R^d)}
			\le C_{d,s,\alpha}\|f\|_{B^s(\mathbb R^d)}.
		\end{equation}
		Consequently, for a vector field $u$ and a scalar function $f$,
		\begin{equation}\label{eq:whole-space-holder-product}
			\|u\cdot\nabla f\|_2
			\le C\|\Lambda^\alpha u\|_2\|f\|_{B^s(\mathbb R^d)}.
		\end{equation}
	\end{lemma}
	\begin{proof}
		From
		\cite{DPV2012}*{Theorem~6.5 and Section~\S3}, we have
		\begin{equation}\label{eq:whole-space-sobolev}
			\|u\|_{L^{p_\alpha}(\mathbb R^d)}
			\le C_{d,\alpha}\|\Lambda^\alpha u\|_2.
		\end{equation}
		%		 The assumption $u\in L^2$ removes the need to choose a
		%		representative modulo polynomials. 
		Since $\nabla f\in L^2\cap L^\infty$, interpolation yields
		\[
		\|\nabla f\|_{L^{q_\alpha}}
		\le\|\nabla f\|_2^{2/q_\alpha}
		\|\nabla f\|_\infty^{1-2/q_\alpha}
		\le C\|f\|_{B^s}.
		\]
		H\"older's inequality now gives \eqref{eq:whole-space-holder-product}.
	\end{proof}
	
	The following lemma follows from the time chain rule
	in \cite{ArendtKreuter2018}*{Theorem~4.2}
	and the product and composition estimates in $B^r$.
	\begin{lemma}[Product and chain rules in time]\label{lem:chain}
		Let $r>d/2$ and $f,g\in C([0,T];B^r)\cap W^{1,1}(0,T;B^r)$. Then $\partial_t(fg)=f_tg+fg_t$ in
		$L^1(0,T;B^r)$. If $F$ is smooth on a neighborhood of the fixed range of $f$, then
		$\partial_tF(f)=F'(f)f_t$. The same rules apply to vector-valued functions and to the smooth reciprocal map
		for a positive density.
	\end{lemma}
	%	\begin{proof}
		%		By \eqref{eq:product}, multiplication is a continuous bilinear map on $B^r$ since $r>d/2$.
		%		Differentiating this map along $(f,g)$ gives the product rule.
		%		Extend $F$ smoothly from the compact range of $f$ to a globally Lipschitz function.
		%		Since point evaluation is continuous on $B^r$, we may apply
		%		\cite[Theorem~4.2]{ArendtKreuter2018} to $t\mapsto f(t,x)$ for each $x$.
		%		This gives $\partial_t F(f)=F'(f)f_t$.
		%		The composition estimate \eqref{eq:composition} applied to $F'-F'(0)$ and the product estimate
		%		\eqref{eq:product} give $F'(f)f_t\in L^1(0,T;B^r)$.
		%		The vector-valued case uses the Jacobian of $F$. For $\rho=\bar\rho+f$ bounded away from zero,
		%		take $F(z)=(\bar\rho+z)^{-1}$ on the range of $f$.
		%	\end{proof}
	%	
	As before, the regularized cross operator and the associated density dissipation multiplier are defined by
	\begin{equation}\label{eq:whole-space-K-M}
		K:=\nabla(\mathbf{I}-\Delta)^{-1},
		\qquad
		M:=\Lambda(\mathbf{I}+\Lambda^2)^{-1/2}.
	\end{equation}
	
	\begin{lemma}[Identities and bounds for $K$]
		\label{prop:whole-space-regularized-cross}
		Let $0<\alpha<1$. For every $r\ge0$,
		\begin{equation}\label{eq:whole-space-symbol-bounds}
			\frac{r^2}{1+r^2}\le r^{2\alpha},
			\qquad
			\frac{(a+b)r^{2\alpha}}{1+r^2}\le a+b,
			\qquad
			\frac r{1+r^2}\le\frac12.
		\end{equation}
		Moreover,
		\begin{equation}\label{eq:whole-space-K-identities}
			\diver K=-M^2,
			\qquad
			K\diver=-M^2\mathbb Q,
			\qquad
			K^{*}=-(\mathbf{I}-\Delta)^{-1}\diver.
		\end{equation}
		For a scalar function $f\in L^2(\mathbb R^d)$,
		\begin{align}
			\norm{K f}{L^2(\Rd)}
			&\le\frac12\norm{f}{L^2(\Rd)},
			\label{eq:whole-space-K-L2}\\
			\norm{K f}{H^1(\Rd)}
			&=\norm{Mf}{L^2(\Rd)},
			\qquad
			\norm{K f}{H^\alpha(\Rd)}
			\le\norm{Mf}{L^2(\Rd)},
			\label{eq:whole-space-K-Sobolev}\\
			\norm{\diver^\alpha K f}{L^2(\Rd)}
			&=\norm{\Lambda^\alpha K f}{L^2(\Rd)}
			\le\norm{Mf}{L^2(\Rd)}.
			\label{eq:whole-space-K-fractional}
		\end{align}
		and for a vector field $v\in H^\alpha(\mathbb R^d;\mathbb R^d)$,
		\begin{equation}\label{eq:whole-space-K-adjoint}
			\norm{K^{*}v}{L^2(\Rd)}
			\le\norm{\Lambda^\alpha v}{L^2(\Rd)}.
		\end{equation}
		Here $K^{*}$ denotes the adjoint of $K$.
	\end{lemma}
	
	\begin{proof}
		The bounds in \eqref{eq:whole-space-symbol-bounds} follow by considering $r\le1$ and $r\ge1$
		and using $2r\le1+r^2$. The symbols of $K$ and $M$ are
		$\mathrm i\xi/(1+|\xi|^2)$ and $|\xi|/(1+|\xi|^2)^{1/2}$, respectively.
		Multiplying the symbols gives the first two identities in \eqref{eq:whole-space-K-identities},
		and taking the conjugate transpose of the symbol of $K$ gives the adjoint formula.
		
		We show the estimate in \eqref{eq:whole-space-K-fractional} as an example. The remaining estimates follow in the same way.
		Since $Kf$ is a gradient field, Plancherel's identity and $|\xi|^{2\alpha}\le1+|\xi|^2$ give
		\[
		\norm{\diver^\alpha Kf}{L^2(\Rd)}^2
		=\norm{\Lambda^\alpha Kf}{L^2(\Rd)}^2
		=\int_{\Rd}\frac{|\xi|^{2\alpha+2}}{(1+|\xi|^2)^2}|\widehat f(\xi)|^2\dd\xi
		\le\norm{Mf}{L^2(\Rd)}^2.
		\]
		The remaining norm estimates follow by the same Fourier multiplier calculation.
	\end{proof}
	
	\begin{remark}
		On the whole space, $|\xi|^{-1}$ is unbounded near the origin. The regularization in
		\eqref{eq:whole-space-K-M} makes the cross operator bounded at low frequencies while preserving the weight
		$|\xi|$ of the density dissipation near the origin.
		%		你文中的密度变量是 \(\sigma\)，交叉项产生的耗散是 \(\|M\sigma\|_2^2\)，其中 \(M\) 的 Fourier 符号为
		%\[
		%M(\xi)=\frac{|\xi|}{\sqrt{1+|\xi|^2}}.
		%\]
		%当 \(|\xi|\) 很小时，分母接近 \(1\)，所以 \(M(\xi)\) 与 \(|\xi|\) 同阶。
	\end{remark}
	\begin{lemma}[Low-order Besov estimates on $\Rd$]
		\label{prop:whole-space-dissipation-derivatives}
		Let $d\ge2$, $0<\alpha<1$, and $s>d/2+1$. For a scalar function $f\in B^s(\Rd)$ and a vector field $v\in(B^s(\Rd))^d$, the following estimates
		hold whenever their right-hand sides are finite:
		\begin{align}
			\norm{M f}{L^2(\Rd)}
			+\norm{\nabla f}{L^2(\Rd)}
			+\norm{\nabla f}{L^\infty(\Rd)}
			&\le C\norm{\nabla f}{B^{s-1}(\Rd)},
			\label{eq:whole-space-density-derivatives}\\
			\norm{\diver v}{L^2(\Rd)}+\norm{\nabla v}{L^\infty(\Rd)}
			&\le C\norm{\Lambda^\alpha v}{B^s(\Rd)}.
			\label{eq:whole-space-velocity-derivatives}
		\end{align}
		%	In particular,
		%	\begin{equation}\label{eq:whole-space-low-high-dissipation}
			%		\mathfrak d_{0,\mathbb R^d}(f,v)
			%		\le C\mathfrak D_{s,\mathbb R^d}(f,v).
			%	\end{equation}
		%	These estimates require neither an evolution equation for $(f,v)$ nor a smallness assumption.
	\end{lemma}
	
	\begin{proof}
		By the symbol of $M$ and Plancherel's identity,
		\[
		\norm{M f}{L^2(\Rd)}\le\norm{\nabla f}{L^2(\Rd)}.
		\]
		Since $s-1>d/2$, we also have
		\[
		B^{s-1}(\Rd)\hookrightarrow L^2(\Rd)\cap L^\infty(\Rd),
		\]
		which proves \eqref{eq:whole-space-density-derivatives}.
		
		We next prove \eqref{eq:whole-space-velocity-derivatives}. Write $v_j=\Delta_j v$ for the blocks in \eqref{eq:dyadic-decomposition}. The symbol of the lowest block is $\chi(2\xi)$, supported in $|\xi|\le1$. Hence
		\begin{align*}
			\norm{\nabla v_{-1}}{L^2(\Rd)}^2
			&=\int_{\mathbb R^d}
			|\chi(2\xi)|^2|\xi|^2|\widehat v(\xi)|^2\dd\xi\le\int_{\mathbb R^d}
			|\chi(2\xi)|^2|\xi|^{2\alpha}
			|\widehat v(\xi)|^2\dd\xi
			=\norm{\Lambda^\alpha v_{-1}}{L^2(\Rd)}^2.
		\end{align*}
		The low-frequency Bernstein inequality then gives
		\[
		\norm{\diver v_{-1}}{L^2(\Rd)}
		+\norm{\nabla v_{-1}}{L^\infty(\Rd)}
		\le C\norm{\Lambda^\alpha v_{-1}}{L^2(\Rd)}.
		\]
		For $j\ge0$, Lemma~\ref{lem:bernstein} gives
		\begin{align*}
			\norm{\diver v_j}{L^2(\Rd)}+\norm{\nabla v_j}{L^\infty(\Rd)}
			&\le
			C\left(2^{j(1-\alpha)}
			+2^{j(1+d/2-\alpha)}\right)
			\norm{\Lambda^\alpha v_j}{L^2(\Rd)}\\
			&\le C2^{js}\norm{\Lambda^\alpha v_j}{L^2(\Rd)}.
		\end{align*}
		Summing over all frequency blocks yields \eqref{eq:whole-space-velocity-derivatives}.
	\end{proof}
	
	Lemma~\ref{lem:cutoff} establishes uniform bounds for Fourier cutoffs and estimates the high-frequency tail $(I-J_N)f$.
	\begin{lemma}[Smooth cutoffs and high-frequency tails]\label{lem:cutoff}
		Let $\Omega=\mathbb R^d$ or $\mathbb T^d$, and write $\zeta=\xi\in\mathbb R^d$
		or $\zeta=k\in\mathbb Z^d$, respectively. For each integer $N\ge0$ and each $m\ge2$,
		define $J_N$ and $P_{m,\Omega}$ by
		\[
		\widehat{J_N f}(\zeta)=\chi(2^{-N}\zeta)\widehat f(\zeta),
		\qquad
		\widehat{P_{m,\Omega}f}(\zeta)
		=\mathbf 1_{\{|\zeta|\le m\}}\widehat f(\zeta).
		\]
		
		On $\mathbb T^d$, both $J_N$ and $P_{m,\Omega}$ preserve the spatial mean.
		For every $f\in B^q(\Omega), g\in L^{\infty}(\Omega)$ and $\theta\ge0$, we have
		\[
		\|P_{m,\Omega}f\|_{B^q(\Omega)}\le\|f\|_{B^q(\Omega)},\quad \|J_N g\|_{L^\infty}(\Omega)\le C\|g\|_{L^\infty}(\Omega).
		\]
		\begin{align}
			\|(I-J_N)f\|_{B^q(\Omega)}
			&\le C_q\sum_{j\ge N}2^{jq}\|\Delta_j f\|_{L^2(\Omega)},
			\label{eq:tail-s}\\
			\|(I-J_N)f\|_{B^{q-1}(\Omega)}
			&\le C_q2^{-N}\sum_{j\ge N}2^{jq}\|\Delta_j f\|_{L^2(\Omega)},
			\label{eq:tail-r}\\
			\|J_N f\|_{B^{q+\theta}(\Omega)}
			&\le C_{q,\theta}2^{N\theta}\|f\|_{B^q(\Omega)}.
			\label{eq:smoothing}
		\end{align}
		The constants are independent of $N$ and $m$.
	\end{lemma}
	
	\begin{proof}
		\begin{samepage}
			We prove~\eqref{eq:smoothing} on $\Rd$. The periodic case is analogous.
			By Plancherel's identity and $0\le\chi\le1$,
			\[
			\|\Delta_j J_N f\|_{L^2(\Rd)}
			=\bigl\|\chi(2^{-N}\xi)\,\widehat{\Delta_j f}(\xi)\bigr\|_{L^2_\xi(\Rd)}
			\le \|\Delta_j f\|_{L^2(\Rd)}.
			\]
			Since $\Delta_j J_N f=0$ for $j\ge N+2$, the weights in~\eqref{eq:all-output-block-weights} give
			\begin{align*}
				\|J_N f\|_{B^{q+\theta}(\Rd)}
				&= \sum_{j=-1}^{N+1}\omega_j(q+\theta)\,\|\Delta_j J_N f\|_{L^2(\Rd)}\\*
				&\le 2^{(N+1)\theta}\sum_{j=-1}^{N+1}\omega_j(q)\,\|\Delta_j f\|_{L^2(\Rd)}\\*
				&\le C_\theta\,2^{N\theta}\|f\|_{B^q(\Rd)}.\qedhere
			\end{align*}
		\end{samepage}
	\end{proof}
	
	\begin{lemma}[The $B^{q-\alpha}$ estimate for $\LL_\alpha u$]\label{lem:viscosity-lower}
		Let $\Omega=\mathbb R^d$ or $\mathbb T^d$.
		For any $q\in\mathbb R$, the following estimate holds whenever its right-hand side is finite:
		\begin{equation}\label{eq:viscosity-sharp}
			\|\LL_\alpha u\|_{B^{q-\alpha}(\Omega)}
			\le C\mathcal D_{q,\Omega}(u).
		\end{equation}
		In particular,
		\begin{equation}\label{eq:viscosity-lower}
			\|\LL_\alpha u\|_{B^{s-1}(\Omega)}
			\le C\mathcal D_{s,\Omega}(u),\qquad
			\|\LL_\alpha u\|_{B^s(\Omega)}
			\le C\mathcal D_{s+\alpha,\Omega}(u)
			\le C\mathcal D_{s+1,\Omega}(u).
		\end{equation}
		The constant may depend on the fixed parameters $\mu^{\alpha},\ (2\mu+\lambda)^{\alpha}-\mu^{\alpha},\ \bar\rho$.
	\end{lemma}
	\begin{proof}
		% 我们只证明全空间版本的，周期域上类似。
		We give the proof on $\Rd$. The periodic case is analogous. We have
		\begin{align*}
			\|\LL_\alpha u\|_{B^{q-\alpha}(\Rd)}
			&= \bigl\|\mu^{\alpha}\Lambda^{2\alpha}u
			-\bigl((2\mu+\lambda)^{\alpha}-\mu^{\alpha}\bigr)\nabla^\alpha\Div^\alpha u\bigr\|_{B^{q-\alpha}(\Rd)}
			\\*
			&\le  \mu^{\alpha}\|\Lambda^{2\alpha}u\|_{B^{q-\alpha}(\Rd)}
			+\bigl((2\mu+\lambda)^{\alpha}-\mu^{\alpha}\bigr)\|\Lambda^{2\alpha}\mathbb Q u\|_{B^{q-\alpha}(\Rd)}
			\\*[3pt]
			&\le C\Bigl(
			\mu^{\alpha}\|\Lambda^{2\alpha}\Delta_{-1}u\|_{L^2(\Rd)}
			+\bigl((2\mu+\lambda)^{\alpha}-\mu^{\alpha}\bigr)\|\Lambda^{2\alpha}\mathbb Q\Delta_{-1}u\|_{L^2(\Rd)}
			\Bigr)
			\\*
			&\quad + C\sum_{j\ge0}2^{j(q-\alpha)}
			\Bigl(
			\mu^{\alpha}\|\Lambda^{2\alpha}\Delta_j u\|_{L^2(\Rd)}
			+\bigl((2\mu+\lambda)^{\alpha}-\mu^{\alpha}\bigr)\|\Lambda^{2\alpha}\mathbb Q\Delta_j u\|_{L^2(\Rd)}
			\Bigr)
			\\*[3pt]
			&\le C\Bigl(
			\mu^{\alpha}\|\Lambda^\alpha\Delta_{-1}u\|_{L^2(\Rd)}
			+\bigl((2\mu+\lambda)^{\alpha}-\mu^{\alpha}\bigr)\|\Lambda^\alpha\mathbb Q\Delta_{-1}u\|_{L^2(\Rd)}
			\Bigr)
			\\*
			&\quad + C\sum_{j\ge0}2^{j(q-\alpha)}2^{j\alpha}
			\Bigl(
			\mu^{\alpha}\|\Lambda^\alpha\Delta_j u\|_{L^2(\Rd)}
			+\bigl((2\mu+\lambda)^{\alpha}-\mu^{\alpha}\bigr)\|\Lambda^\alpha\mathbb Q\Delta_j u\|_{L^2(\Rd)}
			\Bigr)
			\\*[3pt]
			&= C\mu^{\alpha}\Bigl[
			\|\Lambda^\alpha\Delta_{-1}u\|_{L^2(\Rd)}
			+\sum_{j\ge0}2^{jq}\|\Lambda^\alpha\Delta_j u\|_{L^2(\Rd)}
			\Bigr]
			\\*
			&\quad + C\bigl((2\mu+\lambda)^{\alpha}-\mu^{\alpha}\bigr)\Bigl[
			\|\Lambda^\alpha\mathbb Q\Delta_{-1}u\|_{L^2(\Rd)}
			+\sum_{j\ge0}2^{jq}\|\Lambda^\alpha\mathbb Q\Delta_j u\|_{L^2(\Rd)}
			\Bigr]
			\\*[3pt]
			&\le C\Bigl(
			\mu^{\alpha}\|\Lambda^\alpha u\|_{B^q(\Rd)}
			+\bigl((2\mu+\lambda)^{\alpha}-\mu^{\alpha}\bigr)\|\Lambda^\alpha\mathbb Q u\|_{B^q(\Rd)}
			\Bigr)
			\\*
			&\le C\mathcal D_{q,\Rd}(u).
		\end{align*}
		Here we used the definition of $\Delta_{-1}$ in~\eqref{eq:dyadic-cutoffs} and the Fourier multiplier identity
		$
		\nabla^\alpha\Div^\alpha u=-\Lambda^{2\alpha}\mathbb Q u.
		$
		For $j\ge0$, we used the Bernstein inequalities~\eqref{eq:bernstein} in Lemma~\ref{lem:bernstein}.
		% 这就证明了（2.37）。
		This proves~\eqref{eq:viscosity-sharp}.
	\end{proof}
	\section{A priori estimates}\label{sec:apriori}
	In this section, we establish the a priori estimates needed to construct global solutions of~\eqref{eq:model}.
	In Subsections~\ref{subsec:whole-space-physical-energy}--\ref{subsec:whole-space-high-frequency-energy},
	we derive the global bound~\eqref{eq:whole-space-total-apriori-bound} on $\Rd$ from the relative energy,
	cross-term, and high-frequency Besov estimates.
	Subsections~\ref{subsec:whole-space-local-linear}--\ref{subsec:whole-space-residual-stability}
	cover linear and higher-order estimates and stability in $B^{s-1}(\Rd)$.
	In Subsection~\ref{subsec:periodic-apriori}, we use conservation of mass and momentum
	to control the zero mode on $\T$. The spectral gap then yields the exponentially
	weighted estimate~\eqref{eq:periodic-weighted-apriori}.
	%	we use the sound-speed variable $\sigma=\Psi(\rho)$ to symmetrize
	%	the first-order terms and derive global a priori estimates for smooth solutions
	%	in the inhomogeneous Besov framework.
	%	% 在本节中，我们利用声速变量 $\sigma=\Psi(\rho)$ 将方程的一阶项对称化，
	%	% 并在非齐次 Besov 空间中建立光滑解的整体先验估计。
	% 在全空间 $\Rd$ 上，我们将相对能量估计、零阶交叉项估计和高频 Besov 估计结合起来。
	% 在第~\S\ref{subsec:whole-space-local-linear} 节中，我们建立全空间 $\Rd$ 上变系数线性系统的局部能量估计。
	% 在第~\S\ref{subsec:whole-space-local-high} 节中，我们建立 $S>s$ 时的 $B^S(\Rd)$ 高阶先验估计。
	% 在第~\S\ref{subsec:whole-space-residual-stability} 节中，我们用初值差和外力差估计两个解在 $B^{s-1}(\Rd)$ 中的差。
	% 在周期域上，我们将逐频率块的交叉项估计用于非零模态，并利用质量守恒和动量守恒控制零模态。
	% 再利用非零模态上的谱隙，即可得到指数加权估计。
	% 估计中的常数与频率块指标和 Fourier 截断阶数均无关。
	%Section~\S\ref{sec:global-existence} uses these bounds to construct local solutions
	%and extend them globally.
	% 第~\S\ref{sec:global-existence} 节利用这些估计构造局部解，并将其延拓为整体解。

	Starting from this section, write the two viscosity coefficients in \eqref{eq:viscosity} as
	\[
	\mu_\alpha:=\mu^\alpha>0,\qquad
	\nu_\alpha:=(2\mu+\lambda)^\alpha-\mu^\alpha\ge0 .
	\]
	The viscosity operator then takes the form
	\[
	\mathcal L_\alpha u
	=\mu_\alpha\Lambda^{2\alpha}u
	-\nu_\alpha\nabla^\alpha\Div^\alpha u .
	\]
	\makeatletter
	\let\amsartsubsection\subsection
	\renewcommand{\subsection}{\@startsection{subsection}{2}%
		\z@{.5\linespacing\@plus.7\linespacing}{.25\linespacing}%
		{\normalfont\bfseries\raggedright}}
	\makeatother
	
	\subsection{Physical relative energy and its dissipation on the whole space}
	\label{subsec:whole-space-physical-energy}
	
	In this subsection, we show that the physical relative energy is equivalent to the squared
	$L^2(\Rd)$ norm of $(\sigma,u)$. We then derive the corresponding energy identity
	(see Lemma~\ref{lem:whole-space-physical-energy}).
	% 本小节中，我们先证明物理相对能量与 $(\sigma,u)$ 的 $L^2(\Rd)$ 范数的平方等价，
	% 再推导相应的耗散恒等式（见引理~\ref{lem:whole-space-physical-energy}）。
	
	Define
	\begin{equation}\label{eq:whole-space-relative-energy}
		\begin{aligned}
			H(r)&:=r\int_{\bar\rho}^{r}
			\frac{P(z)-P(\bar\rho)}{z^2}\dd z,\qquad r\in I_0,\\
			\mathcal E_{\mathrm{phys},\Rd}(t)
			&:=\frac1{\bar\rho}\int_{\mathbb R^d}
			\left(\frac12\rho(t,x)|u(t,x)|^2+H(\rho(t,x))\right)\dd x.
		\end{aligned}
	\end{equation}
	\begin{lemma}[Relative energy bounds and dissipation identity]
		\label{lem:whole-space-physical-energy}
		Assume the parameter and pressure conditions in
		\eqref{eq:pressure-parameters}--\eqref{eq:pressure-assumptions}
		and take
		$I_0\subset[\bar\rho/2,3\bar\rho/2]$.
		For any $T>0$, let $(\rho,u)$ be a smooth solution of \eqref{eq:model} on $[0,T]\times\mathbb R^d$ satisfying
		\[
		\rho(t,x)\in I_0,\qquad
		(\rho-\bar\rho,u)\in
		C\bigl([0,T];B^{s+3}(\mathbb R^d)
		\times(B^{s+3}(\mathbb R^d))^d\bigr).
		\]
		Let $\sigma$ and the coefficients $a,b$ be as in \eqref{eq:sound} and \eqref{eq:energy}, respectively.
		%		 Define
		%		\begin{equation}\label{eq:whole-space-relative-energy}
			%			\begin{aligned}
				%				H(r)&:=r\int_{\bar\rho}^{r}
				%				\frac{P(z)-P(\bar\rho)}{z^2}\dd z,\qquad r\in I_0,\\
				%				\mathcal E_{\mathrm{phys},\Rd}(t)
				%				&:=\frac1{\bar\rho}\int_{\mathbb R^d}
				%				\left(\frac12\rho(t,x)|u(t,x)|^2+H(\rho(t,x))\right)\dd x.
				%			\end{aligned}
			%		\end{equation}
		Then for $0\le t\le T$,
		\begin{equation}\label{eq:whole-space-relative-energy-equivalence}
			\mathcal E_{\mathrm{phys},\Rd}(t)
			\simeq\norm{\sigma(t)}{L^2(\Rd)}^2+\norm{u(t)}{L^2(\Rd)}^2,
		\end{equation}
		and the following energy identity holds:
		\begin{equation}\label{eq:whole-space-physical-energy-identity}
			\frac{\mathrm d}{\mathrm dt}\mathcal E_{\mathrm{phys},\Rd}(t)
			+a\norm{\Lambda^\alpha u(t)}{L^2(\Rd)}^2
			+b\norm{\diver^\alpha u(t)}{L^2(\Rd)}^2=0.
		\end{equation}
		The equivalence constants and the constant $C$ in this estimate depend only on the fixed parameters, $I_0$,
		the pressure law, and the fixed frequency decomposition, but are independent of $T$.
	\end{lemma}
	
	\begin{proof}
		We divide the proof into two steps.
		\step{Step 1. Equivalence of the relative energy and the zeroth-order norm}
		
		Direct calculation from the definition gives
		\[
		H'(r)=\int_{\bar\rho}^{r}
		\frac{P(z)-P(\bar\rho)}{z^2}\dd z
		+\frac{P(r)-P(\bar\rho)}r,
		\qquad H''(r)=\frac{P'(r)}r.
		\]
		Moreover, $H(\bar\rho)=H'(\bar\rho)=0$ and
		\begin{equation}\label{eq:whole-space-pressure-potential-identity}
			rH'(r)-H(r)=P(r)-P(\bar\rho).
		\end{equation}
		Since $I_0\Subset I$ is compact and $P'(r)>0$, there are fixed constants $0<m_H\le M_H<+\infty$ such that
		$m_H\le H''(r)\le M_H$ for all $r\in I_0$. Taylor's formula therefore gives
		\begin{align}\label{Tuesday}
			\frac{m_H}{2}|r-\bar\rho|^2
			\le H(r)\le\frac{M_H}{2}|r-\bar\rho|^2,
			\qquad r\in I_0.
		\end{align}
		
		By the definition of $\sigma$ in~\eqref{eq:sound}, we have
		\[
		\Psi(\bar\rho)=0,\qquad
		\Psi'(\rho)=\frac{\sqrt{P'(\rho)}}{\rho}.
		\]
		The mean value theorem then implies that there exists $\eta$
		between $\rho$ and $\bar\rho$ such that
		\begin{align}\label{Tuesday-3}
			\begin{aligned}
				\sigma
				&=\Psi(\rho)-\Psi(\bar\rho)=\Psi'(\eta)(\rho-\bar\rho)=\frac{\sqrt{P'(\eta)}}{\eta}(\rho-\bar\rho).
			\end{aligned}
		\end{align}
		Similarly, since $\eta\in I_0$, we have
		\[
		0<c\le\frac{\sqrt{P'(\eta)}}{\eta}\le C.
		\]
		Taking absolute values on both sides of $\eqref{Tuesday-3}$ for $\sigma$ and then squaring, we obtain
		\begin{align}\label{eq:sigma-density-pointwise}
			|\sigma|^2\simeq|\rho-\bar\rho|^2.
		\end{align}
		Together with
		$\bar\rho/2\le\rho\le3\bar\rho/2$, this gives
		\begin{align}\label{Tuesday-1}
			\frac14|u|^2
			\le\frac{\rho}{2\bar\rho}|u|^2
			\le\frac34|u|^2.
		\end{align}
		Integrating~\eqref{Tuesday} (with $r=\rho(t,x)$) and~\eqref{Tuesday-1} over $\Rd$
		and using~\eqref{eq:sigma-density-pointwise}, we obtain~\eqref{eq:whole-space-relative-energy-equivalence}.
		
		\step{Step 2. The physical relative energy identity}
		
		The continuity equation and \eqref{eq:whole-space-pressure-potential-identity} give
		\[
		\partial_tH(\rho)+\diver(H(\rho)u)
		=-(P(\rho)-P(\bar\rho))\diver u.
		\]
		Integrating over $\mathbb R^d$ yields
		\begin{equation}\label{eq:whole-space-internal-energy}
			\frac{\mathrm d}{\mathrm dt}
			\int_{\mathbb R^d}H(\rho)\dd x
			+\int_{\mathbb R^d}(P(\rho)-P(\bar\rho))\diver u\dd x=0.
		\end{equation}
		
		Using the continuity equation, we obtain
		\[
		u\cdot\left(\partial_t(\rho u)
		+\diver(\rho u\otimes u)\right)
		=\partial_t\left(\frac12\rho|u|^2\right)
		+\diver\left(\frac12\rho|u|^2u\right).
		\]
		Hence
		\begin{equation}\label{eq:whole-space-kinetic-energy}
			\frac12\frac{\mathrm d}{\mathrm dt}
			\int_{\mathbb R^d}\rho|u|^2\dd x
			-\int_{\mathbb R^d}(P(\rho)-P(\bar\rho))\diver u\dd x
			+\int_{\mathbb R^d}u\cdot\LL_\alpha u\dd x=0.
		\end{equation}
		By Plancherel's identity, 
		we obtain
		\begin{align}\label{Tuesday-2}
			\int_{\mathbb R^d}u\cdot\LL_\alpha u\dd x
			&=\mu_\alpha\norm{\Lambda^\alpha u}{L^2(\Rd)}^2
			-\nu_\alpha(\nabla^\alpha\diver^\alpha u,u)_{L^2(\Rd)}=\mu_\alpha\norm{\Lambda^\alpha u}{L^2(\Rd)}^2
			+\nu_\alpha\norm{\diver^\alpha u}{L^2(\Rd)}^2.
		\end{align}
		Combining~\eqref{eq:whole-space-internal-energy}, \eqref{eq:whole-space-kinetic-energy},
		and~\eqref{Tuesday-2} and dividing by
		$\bar\rho$,  we obtain 
		\eqref{eq:whole-space-physical-energy-identity}. 
	\end{proof}
	\begin{remark}
		The assumed regularity and the fixed range of the density ensure that $\rho-\bar\rho,u\in L^2(\Rd)\cap
		W^{1,\infty}(\Rd)$, $P(\rho)-P(\bar\rho)\in L^2(\Rd)$, and $H(\rho)\in L^1(\Rd)$. Thus the fluxes $H(\rho)u$, $\rho|u|^2u$,
		and $(P(\rho)-P(\bar\rho))u$ all belong to $L^1(\Rd)$, so the integrals in the preceding computation are well
		defined. To justify integration by parts, we insert a spatial cutoff tending to $1$ and let its radius tend
		to infinity. The boundary terms of the fluxes then vanish. We treat the fractional terms by $L^2(\Rd)$ pairing.
	\end{remark}
	\subsection{Estimates for the zeroth-order nonlinear cross terms on the whole space}
	\label{subsec:whole-space-nonlinear-cross}
	In this subsection, we add the cross term $\eta(u,K\sigma)_{L^2(\Rd)}$ to the physical relative energy
	to recover density dissipation in the zeroth-order energy inequality~\eqref{eq:whole-space-nonlinear-cross-differential}.
	%	We use Lemma~\ref{prop:whole-space-dissipation-derivatives} to estimate the nonlinear terms arising from the cross term $(u,K\sigma)_{L^2(\Rd)}$ in Lemma~\ref{lem:whole-space-nonlinear-cross}. This yields the zeroth-order energy inequality~\eqref{eq:whole-space-nonlinear-cross-differential}.
	%	在本小节中，我们将零阶能量估计推广到 \(\mathbb R^d\) 上的非线性系统。引理~\ref{prop:whole-space-dissipation-derivatives} 表明，非线性项中出现的 \(\sigma\) 和 \(u\) 的导数可以由耗散量 \(\mathfrak D_{s,\mathbb R^d}(\sigma,u)\) 控制。在引理~\ref{lem:whole-space-nonlinear-cross} 中，我们利用这些导数估计，控制对交叉项 \((u,K\sigma)_{L^2(\mathbb R^d)}\) 关于时间求导时产生的非线性项，从而得到零阶能量不等式 (3.42)。
	
	Write
	\begin{equation}\label{eq:whole-space-joint-dissipation}
		\begin{aligned}
			\mathfrak D^2_{s,\mathbb R^d}(\sigma,u)
			&:=
			\norm{\nabla\sigma}{B^{s-1}(\Rd)}^2
			+\left[\sqrt{a}\,\norm{\Lambda^\alpha u}{B^s(\Rd)}
			+\sqrt{b}\,\norm{\diver^\alpha u}{B^s(\Rd)}\right]^2,\\
			\mathfrak d^2_{0,\mathbb R^d}(\sigma,u)
			&:=
			\norm{M\sigma}{L^2(\Rd)}^2
			+a\norm{\Lambda^\alpha u}{L^2(\Rd)}^2
			+b\norm{\diver^\alpha u}{L^2(\Rd)}^2.
		\end{aligned}
	\end{equation}
	Here $\mathfrak d_{0,\Rd}$ denotes the zeroth-order dissipation.
	By~\eqref{eq:divergence}, \eqref{eq:projections}, and Plancherel's identity,
	\[
	\norm{\Delta_j\diver^\alpha u}{L^2(\Rd)}
	=\norm{\Delta_j\Lambda^\alpha\mathbb Q u}{L^2(\Rd)},
	\qquad j\ge-1.
	\]
	Summing over the blocks with the weights in~\eqref{eq:besov-norm} and using the componentwise
	Besov norm convention gives
	$\norm{\diver^\alpha u}{B^s(\Rd)}\simeq\norm{\Lambda^\alpha\mathbb Q u}{B^s(\Rd)}$.
	Thus, by~\eqref{eq:dissipation}, Lemma~\ref{prop:whole-space-dissipation-derivatives},
	and the embedding $B^s(\Rd)\hookrightarrow L^2(\Rd)$, we obtain
	\begin{equation}\label{eq:whole-space-low-high-dissipation}
		\mathfrak d_{0,\Rd}(\sigma,u)\le C\mathfrak D_{s,\Rd}(\sigma,u),
		\qquad
		\mathfrak D^2_{s,\Rd}(\sigma,u)
		\simeq \norm{\nabla\sigma}{B^{s-1}(\Rd)}^2+\mathcal D^2_{s,\Rd}(u).
	\end{equation}

	\begin{lemma}[Zeroth-order nonlinear cross estimate on the whole space]
		\label{lem:whole-space-nonlinear-cross}
		Assume the parameter and pressure conditions \eqref{eq:pressure-parameters}--\eqref{eq:pressure-assumptions}. Let $(\rho,u)$ be a smooth solution of
		\eqref{eq:model} on $[0,T]\times\mathbb R^d$ whose symmetrized variables satisfy
		\begin{equation}\label{eq:whole-space-smooth-regularity}
			(\sigma,u)\in
			C\bigl([0,T];B^{s+3}(\Rd)\times(B^{s+3}(\Rd))^d\bigr)
			\cap
			C^1\bigl([0,T];B^{s+1}(\Rd)\times(B^{s+1}(\Rd))^d\bigr).
		\end{equation}
		There exists a sufficiently small $\varepsilon_0>0$, depending only on
		$d,s,\alpha,\mu,\lambda,\bar\rho$, the pressure law, $I_0$, and the frequency decomposition,
		such that whenever
		\begin{equation}\label{Tuesday-4}
			\sup_{0\le t\le T}Y_{s,\mathbb R^d}(t)\le\varepsilon_0,
		\end{equation}
		we have
		%		 that the density remains in $I_0$ and the norm
		%		equivalence and coefficient bounds in~\eqref{eq:sound-equivalence} hold.
		\begin{equation}\label{eq:whole-space-nonlinear-cross-equivalence}
			\mathcal E_{\mathrm{phys},\Rd}
			+\eta\bigl(u,K\sigma\bigr)_{L^2(\Rd)}
			\simeq\norm{\sigma}{L^2(\Rd)}^2+\norm{u}{L^2(\Rd)}^2,
		\end{equation}
		and
		\begin{equation}\label{eq:whole-space-nonlinear-cross-differential}
			\frac{\mathrm d}{\mathrm dt}
			\left(
			\mathcal E_{\mathrm{phys},\Rd}
			+\eta\bigl(u,K\sigma\bigr)_{L^2(\Rd)}
			\right)
			+c\,\mathfrak d^2_{0,\mathbb R^d}(\sigma,u)
			\le
			C Y_{s,\mathbb R^d}\,
			\mathfrak D^2_{s,\mathbb R^d}(\sigma,u).
		\end{equation}
		Consequently, the following total estimate holds:
		\begin{equation}\label{eq:whole-space-nonlinear-cross-total}
			{
				\begin{aligned}
					&\sup_{0\le t\le T}
					\left(\norm{\sigma(t)}{L^2(\Rd)}^2+\norm{u(t)}{L^2(\Rd)}^2\right)
					+\int_0^T
					\mathfrak d^2_{0,\mathbb R^d}(\sigma(t),u(t))\dd t\\
					&\qquad\le
					C\left(\norm{\sigma_0}{L^2(\Rd)}^2+\norm{u_0}{L^2(\Rd)}^2\right)
					+C\int_0^T
					Y_{s,\mathbb R^d}(t)\,
					\mathfrak D^2_{s,\mathbb R^d}(\sigma(t),u(t))\dd t.
				\end{aligned}
			}
		\end{equation}
		The constants $\eta,c,C>0$ and the equivalence constants in~\eqref{eq:whole-space-nonlinear-cross-equivalence}
		depend only on the same quantities as $\varepsilon_0$ and are independent of $T$.
	\end{lemma}
	
	\begin{proof}
		We divide the proof into three steps.
		\step{Step 1. The energy with a cross term and its differential identity}
		
		Write the symmetrized system~\eqref{eq:symmetric} as
		\begin{equation}\label{eq:whole-space-nonlinear-forced-system}
			\left\{
			\begin{aligned}
				&\partial_t\sigma+\bar c\diver u=F,\\
				&\partial_tu+\bar c\nabla\sigma+\bar a\LL_\alpha u=G,
			\end{aligned}
			\right.
		\end{equation}
		where
		\begin{equation}\label{eq:whole-space-nonlinear-forcing}
			\begin{aligned}
				F&:=-u\cdot\nabla\sigma-g(\sigma)\diver u,\\
				G&:=-u\cdot\nabla u-g(\sigma)\nabla\sigma
				-h(\sigma)\LL_\alpha u.
			\end{aligned}
		\end{equation}
		By Lemma~\ref{lem:whole-space-physical-energy}, there are fixed constants $m_{\mathrm{phys}},M_{\mathrm{phys}}>0$ such that
		\[
		m_{\mathrm{phys}}
		\left(\norm{\sigma}{L^2(\Rd)}^2+\norm{u}{L^2(\Rd)}^2\right)
		\le\mathcal E_{\mathrm{phys},\Rd}
		\le M_{\mathrm{phys}}
		\left(\norm{\sigma}{L^2(\Rd)}^2+\norm{u}{L^2(\Rd)}^2\right).
		\]
		Choose $\eta$ satisfy
		\begin{equation}\label{eq:whole-space-nonlinear-cross-eta}
			0<\eta\le
			\min\left\{
			1,\,
			2m_{\mathrm{phys}},\,
			\frac a{4\bar c},\,
			\frac{\bar c}{4(a+b)}
			\right\}.
		\end{equation}
		By Lemma~\ref{prop:whole-space-regularized-cross},
		\[
		\left|\bigl(u,K\sigma\bigr)_{L^2(\Rd)}\right|
		\le\frac14\left(\norm{u}{L^2(\Rd)}^2+\norm{\sigma}{L^2(\Rd)}^2\right).
		\]
		Therefore, we have
		\[
		\begin{aligned}
			\frac{m_{\mathrm{phys}}}{2}
			\left(\norm{\sigma}{L^2(\Rd)}^2+\norm{u}{L^2(\Rd)}^2\right)
			&\le \mathcal E_{\mathrm{phys},\Rd}
			+\eta\bigl(u,K\sigma\bigr)_{L^2(\Rd)}\le \left(M_{\mathrm{phys}}+\frac{\eta}{4}\right)
			\left(\norm{\sigma}{L^2(\Rd)}^2+\norm{u}{L^2(\Rd)}^2\right),
		\end{aligned}
		\]
		which proves \eqref{eq:whole-space-nonlinear-cross-equivalence}.
		
		Equations \eqref{eq:whole-space-nonlinear-forced-system} and \eqref{eq:whole-space-K-identities} give
		\begin{align}\label{Tuesday-5}
			\frac{\mathrm d}{\mathrm dt}
			\bigl(u,K\sigma\bigr)_{L^2(\Rd)}
			&=-\bar c\norm{M\sigma}{L^2(\Rd)}^2
			+\bar c\norm{M\mathbb Qu}{L^2(\Rd)}^2
			-\bar a\bigl(\LL_\alpha u,K\sigma\bigr)_{L^2(\Rd)}\notag\\
			&\quad+\bigl(G,K\sigma\bigr)_{L^2(\Rd)}
			+\bigl(u,K F\bigr)_{L^2(\Rd)}.
		\end{align}
		Multiply \eqref{Tuesday-5} by $\eta$ and add it to the physical energy identity
		\eqref{eq:whole-space-physical-energy-identity}. 
		We have:
		\begin{equation}\label{eq:whole-space-combined-energy-identity}
			\begin{aligned}
				&\frac{\mathrm d}{\mathrm dt}
				\left(
				\mathcal E_{\mathrm{phys},\Rd}
				+\eta\bigl(u,K\sigma\bigr)_{L^2(\Rd)}
				\right)
				+a\norm{\Lambda^\alpha u}{L^2(\Rd)}^2
				+b\norm{\diver^\alpha u}{L^2(\Rd)}^2
				+\eta\bar c\norm{M\sigma}{L^2(\Rd)}^2\\
				&\qquad=\eta\bar c\norm{M\mathbb Q u}{L^2(\Rd)}^2
				-\eta\bar a\bigl(\LL_\alpha u,K\sigma\bigr)_{L^2(\Rd)}
				+\eta\bigl(G,K\sigma\bigr)_{L^2(\Rd)}
				+\eta\bigl(u,K F\bigr)_{L^2(\Rd)}.
			\end{aligned}
		\end{equation}
		
		Since $\mathbb QK\sigma=K\sigma$ and
		\[
		(a+b)\norm{\Lambda^\alpha\mathbb Qu}{L^2(\Rd)}^2
		\le a\norm{\Lambda^\alpha u}{L^2(\Rd)}^2+b\norm{\diver^\alpha u}{L^2(\Rd)}^2,
		\]
		it follows from \eqref{eq:whole-space-K-fractional} that
		\begin{align}
			\left|
			\frac1{\bar\rho}
			\bigl(\LL_\alpha u,K \sigma\bigr)_{L^2(\Rd)}
			\right|
			&=
			\left|
			\bigl(a\Lambda^{2\alpha} u-b\nabla^{\alpha}\Div^{\alpha}u, K \sigma\bigr)_{L^2(\Rd)}
			\right|
			\notag\\
			&\le\sqrt{a+b}\,\bigl(a\norm{\Lambda^\alpha u}{L^2(\Rd)}^2+b\norm{\diver^\alpha u}{L^2(\Rd)}^2\bigr)^{1/2}\norm{M\sigma}{L^2(\Rd)}.
			\label{eq:whole-space-cross-viscosity}
		\end{align}
		On the other hand, \eqref{eq:whole-space-symbol-bounds} gives
		\begin{align}\label{Tuesday-6}
			\norm{M\mathbb Qu}{L^2(\Rd)}^2
			\le\norm{\Lambda^\alpha\mathbb Qu}{L^2(\Rd)}^2
			\le\norm{\Lambda^\alpha u}{L^2(\Rd)}^2.
		\end{align}
		Hence, by \eqref{eq:whole-space-nonlinear-cross-eta},
		\begin{align}\label{Tuesday-8}
			\eta \bar c\norm{M\mathbb Qu}{L^2(\Rd)}^2
			\le\frac a4\norm{\Lambda^\alpha u}{L^2(\Rd)}^2+\frac b4\norm{\diver^\alpha u}{L^2(\Rd)}^2.
		\end{align}
		Applying Young's inequality to \eqref{eq:whole-space-cross-viscosity} yields
		\begin{align}\label{Tuesday-7}
			\eta\left|
			\frac1{\bar\rho}
			\bigl(\LL_\alpha u,K\sigma\bigr)_{L^2(\Rd)}
			\right|
			&\le\frac a4\norm{\Lambda^\alpha u}{L^2(\Rd)}^2+\frac b4\norm{\diver^\alpha u}{L^2(\Rd)}^2+\eta^2(a+b)\norm{M\sigma}{L^2(\Rd)}^2\notag\\
			&\le\frac a4\norm{\Lambda^\alpha u}{L^2(\Rd)}^2+\frac b4\norm{\diver^\alpha u}{L^2(\Rd)}^2+\frac{\eta \bar c}{4}\norm{M\sigma}{L^2(\Rd)}^2.
		\end{align}
		Using
		\eqref{Tuesday-7}, \eqref{Tuesday-8}
		together with \eqref{eq:whole-space-nonlinear-cross-eta}, we obtain
		\begin{align}
			&\frac{\mathrm d}{\mathrm dt}
			\left(
			\mathcal E_{\mathrm{phys},\Rd}
			+\eta\bigl(u,K\sigma\bigr)_{L^2(\Rd)}
			\right)
			+\frac a2\norm{\Lambda^\alpha u}{L^2(\Rd)}^2
			+\frac b2\norm{\diver^\alpha u}{L^2(\Rd)}^2
			+\frac{3\eta \bar c}{4}\norm{M\sigma}{L^2(\Rd)}^2
			\notag\\
			&\qquad\le
			\eta\left|\bigl(G,K\sigma\bigr)_{L^2(\Rd)}\right|
			+\eta\left|\bigl(u,K F\bigr)_{L^2(\Rd)}\right|.
			\label{eq:whole-space-nonlinear-cross-reduction}
		\end{align}
		
		\step{Step 2. Estimates for the five nonlinear terms}
		
		Since $s>d/2+1$, \eqref{eq:sound-equivalence}, \eqref{Tuesday-4} and the embedding $B^s(\Rd)\hookrightarrow W^{1,\infty}(\Rd)$ give:
		\begin{equation}\label{eq:whole-space-cross-coefficient-bounds}
			\norm{\sigma}{B^s(\Rd)}+\norm u{B^s(\Rd)}
			+\norm{g(\sigma)}{W^{1,\infty}(\Rd)}
			+\norm{h(\sigma)}{W^{1,\infty}(\Rd)}
			\le C Y_{s,\mathbb R^d}.
		\end{equation}
		According to \eqref{eq:whole-space-nonlinear-forcing}, the cross terms decompose as
		\begin{align*}
			\left|\bigl(G,K\sigma\bigr)_{L^2(\Rd)}\right|
			\le I_1+I_2+I_3,\
			\left|\bigl(u,K F\bigr)_{L^2(\Rd)}\right|
			\le J_1+J_2,
		\end{align*}
		where
		\[
		\begin{aligned}
			I_1&:=\left|\bigl(u\cdot\nabla u,K\sigma\bigr)_{L^2(\Rd)}\right|,
			&I_2&:=\left|\bigl(g(\sigma)\nabla\sigma,K\sigma\bigr)_{L^2(\Rd)}\right|,\\
			I_3&:=\left|\bigl(h(\sigma)\LL_\alpha u,K\sigma\bigr)_{L^2(\Rd)}\right|,
			&J_1&:=\left|\bigl(u,K(u\cdot\nabla\sigma)\bigr)_{L^2(\Rd)}\right|,\\
			J_2&:=\left|\bigl(u,K
			(g(\sigma)\diver u)\bigr)_{L^2(\Rd)}\right|.
		\end{aligned}
		\]
		
		\smallskip
		\noindent\textbf{(i) The velocity convection term $I_1$.} With the exponents $p_\alpha,q_\alpha$ from Lemma~\ref{lem:whole-space-holder}, H\"older's inequality and Lemma~\ref{prop:whole-space-regularized-cross} give
		\begin{equation}\label{eq:whole-space-I1-estimate}
			\begin{aligned}
				I_1
				&\le\norm{K\sigma}{L^2(\Rd)}
				\norm u{L^{p_\alpha}(\Rd)}
				\norm{\nabla u}{L^{q_\alpha}(\Rd)}\\
				&\le C\norm{M\sigma}{L^2(\Rd)}
				\norm{\Lambda^\alpha u}{L^2(\Rd)}
				\norm u{B^s(\Rd)}\\
				&\le C Y_{s,\mathbb R^d}\,
				\mathfrak d^2_{0,\mathbb R^d}(\sigma,u)\\
				&\le C Y_{s,\mathbb R^d}\,
				\mathfrak D^2_{s,\mathbb R^d}(\sigma,u),
			\end{aligned}
		\end{equation}
		where we used~\eqref{eq:whole-space-low-high-dissipation} in the last inequality.
		
		\smallskip
		\noindent\textbf{(ii) The sound-speed coefficient term $I_2$.} By \eqref{eq:whole-space-cross-coefficient-bounds} and Lemma~\ref{prop:whole-space-dissipation-derivatives},
		\begin{equation}\label{eq:whole-space-I2-estimate}
			\begin{aligned}
				I_2
				&\le\norm{g(\sigma)}{L^\infty(\Rd)}
				\norm{\nabla\sigma}{L^2(\Rd)}
				\norm{K\sigma}{L^2(\Rd)}\\
				&\le C Y_{s,\mathbb R^d}\,
				\norm{\nabla\sigma}{B^{s-1}(\Rd)}
				\norm{M\sigma}{L^2(\Rd)}\\
				&\le C Y_{s,\mathbb R^d}\,
				\mathfrak D^2_{s,\mathbb R^d}(\sigma,u).
			\end{aligned}
		\end{equation}
		
		\smallskip
		\noindent\textbf{(iii) The variable-coefficient fractional viscosity term $I_3$.} Applying estimates~\eqref{eq:app-whole-space-K-product} and~\eqref{eq:app-whole-space-K-div-product}
		from Lemma~\ref{lem:whole-space-lipschitz-multiplication} in Appendix~\ref{app:fractional}, we obtain
		\begin{align}
			&\norm{\Lambda^\alpha
				(h(\sigma)K\sigma)}{L^2(\Rd)}
			+\norm{\diver^\alpha
				(h(\sigma)K\sigma)}{L^2(\Rd)}
			\notag\\
			&\qquad\le
			C\norm{h(\sigma)}{W^{1,\infty}(\Rd)}
			\norm{K\sigma}{H^\alpha(\Rd)}
			\le
			C\norm{h(\sigma)}{W^{1,\infty}(\Rd)}
			\norm{M\sigma}{L^2(\Rd)}.
			\label{eq:whole-space-cross-viscous-product}
		\end{align}
		
		Using~\eqref{eq:viscosity} and Plancherel's identity, we obtain
		\begin{equation}\label{eq:whole-space-I3-identity}
			\begin{aligned}
				I_3
				&=\left|\bigl(h(\sigma)\LL_\alpha u,K\sigma\bigr)_{L^2(\Rd)}\right|\\
				&=\left|
				\mu_\alpha\bigl(h(\sigma)\Lambda^{2\alpha}u,K\sigma\bigr)_{L^2(\Rd)}
				-\nu_\alpha\bigl(h(\sigma)\nabla^\alpha\diver^\alpha u,K\sigma\bigr)_{L^2(\Rd)}
				\right|\\
				&=\left|
				\mu_\alpha\bigl(\Lambda^\alpha u,\Lambda^\alpha(h(\sigma)K\sigma)\bigr)_{L^2(\Rd)}
				+\nu_\alpha\bigl(\diver^\alpha u,\diver^\alpha(h(\sigma)K\sigma)\bigr)_{L^2(\Rd)}
				\right|.
			\end{aligned}
		\end{equation}
		Applying the Cauchy--Schwarz inequality to~\eqref{eq:whole-space-I3-identity}
		and using~\eqref{eq:whole-space-cross-viscous-product}, we obtain
		\begin{equation}\label{eq:whole-space-I3-estimate}
			\begin{aligned}
				I_3
				&\le
				\mu_\alpha\norm{\Lambda^\alpha u}{L^2(\Rd)}
				\norm{\Lambda^\alpha
					(h(\sigma)K\sigma)}{L^2(\Rd)}+
				\nu_\alpha\norm{\diver^\alpha u}{L^2(\Rd)}
				\norm{\diver^\alpha
					(h(\sigma)K\sigma)}{L^2(\Rd)}\\
				&\le
				C\left(
				\mu_\alpha\norm{\Lambda^\alpha u}{L^2(\Rd)}
				+\nu_\alpha\norm{\diver^\alpha u}{L^2(\Rd)}
				\right)
				\norm{h(\sigma)}{W^{1,\infty}(\Rd)}
				\norm{M\sigma}{L^2(\Rd)}\\
				&\le
				C Y_{s,\mathbb R^d}\,
				\mathfrak d^2_{0,\mathbb R^d}(\sigma,u)\le
				C Y_{s,\mathbb R^d}\,
				\mathfrak D^2_{s,\mathbb R^d}(\sigma,u),
			\end{aligned}
		\end{equation}
		where we used~\eqref{eq:whole-space-low-high-dissipation} in the last inequality.
		Here the constant may depend on the fixed parameters $\mu_\alpha,\nu_\alpha,\bar\rho$.
		
		\smallskip
		\noindent\textbf{(iv) The density transport term $J_1$.} Using the adjoint, \eqref{eq:whole-space-low-high-dissipation} and Lemma~\ref{lem:whole-space-holder}, we find
		\begin{equation}\label{eq:whole-space-J1-estimate}
			\begin{aligned}
				J_1
				=\left|\bigl(K^{*}u,u\cdot\nabla\sigma\bigr)_{L^2(\Rd)}\right|&\le\norm{K^{*}u}{L^2(\Rd)}
				\norm u{L^{p_\alpha}(\Rd)}
				\norm{\nabla\sigma}{L^{q_\alpha}(\Rd)}\\
				&\le C\norm{\Lambda^\alpha u}{L^2(\Rd)}^2
				\norm{\sigma}{B^s(\Rd)}\le C Y_{s,\mathbb R^d}\,
				\mathfrak D^2_{s,\mathbb R^d}(\sigma,u).
			\end{aligned}
		\end{equation}
		
		\smallskip
		\noindent\textbf{(v) The variable-coefficient term $J_2$ in the continuity equation.} By \eqref{eq:whole-space-K-adjoint} and \eqref{eq:whole-space-velocity-derivatives},
		\begin{equation}\label{eq:whole-space-J2-estimate}
			\begin{aligned}
				J_2
				=\left|\bigl(K^{*}u,g(\sigma)\diver u\bigr)_{L^2(\Rd)}\right|&\le\norm{g(\sigma)}{L^\infty(\Rd)}
				\norm{K^{*}u}{L^2(\Rd)}
				\norm{\diver u}{L^2(\Rd)}\\
				&\le C Y_{s,\mathbb R^d}\,
				\norm{\Lambda^\alpha u}{L^2(\Rd)}
				\norm{\Lambda^\alpha u}{B^s(\Rd)}\\
				&\le C Y_{s,\mathbb R^d}\,
				\mathfrak D^2_{s,\mathbb R^d}(\sigma,u),
			\end{aligned}
		\end{equation}
		where the last inequality follows from $B^s(\Rd)\hookrightarrow L^2(\Rd)$
		and~\eqref{eq:whole-space-joint-dissipation}.
		%		The ordinary divergence in this expression comes from the continuity equation.该式中的一阶散度算子来自连续性方程。
		Combining~\eqref{eq:whole-space-I1-estimate}, \eqref{eq:whole-space-I2-estimate},
		\eqref{eq:whole-space-I3-estimate}, \eqref{eq:whole-space-J1-estimate},
		and~\eqref{eq:whole-space-J2-estimate}, we obtain
		\begin{equation}\label{eq:whole-space-five-cross-terms}
			\left|\bigl(G,K\sigma\bigr)_{L^2(\Rd)}\right|
			+\left|\bigl(u,K F\bigr)_{L^2(\Rd)}\right|
			\le
			C Y_{s,\mathbb R^d}\,
			\mathfrak D^2_{s,\mathbb R^d}(\sigma,u).
		\end{equation}
		
		\step{Step 3. Differential and time-integrated estimates}\par\nopagebreak
		
		Substituting~\eqref{eq:whole-space-five-cross-terms} into~\eqref{eq:whole-space-nonlinear-cross-reduction}, we have
		\[
		\begin{aligned}
			\frac{\mathrm d}{\mathrm dt}
			\left(
			\mathcal E_{\mathrm{phys},\Rd}
			+\eta\bigl(u,K\sigma\bigr)_{L^2(\Rd)}
			\right)
			&+\frac a2\norm{\Lambda^\alpha u}{L^2(\Rd)}^2
			\\&+\frac b2\norm{\diver^\alpha u}{L^2(\Rd)}^2
			+\frac{3\eta\bar c}{4}\norm{M\sigma}{L^2(\Rd)}^2\le C\eta\,Y_{s,\Rd}\,\mathfrak D^2_{s,\Rd}(\sigma,u).
		\end{aligned}
		\]
		Since $\eta$ is fixed, we may take
		\[
		c=\min\left\{\frac12,\frac{3\eta \bar c}{4}\right\}>0,
		\]
		and incorporate the fixed factor $\eta$ on the right into the constant to obtain
		\eqref{eq:whole-space-nonlinear-cross-differential}.
		
		Integrating in time, using \eqref{eq:whole-space-nonlinear-cross-equivalence}, and estimating separately the
		supremum in time of the energy and the dissipation integral gives
		\eqref{eq:whole-space-nonlinear-cross-total}.
		%		```latex
		%		将 \eqref{eq:whole-space-five-cross-terms} 代入
		%		\eqref{eq:whole-space-nonlinear-cross-reduction}。
		%		由于 $\eta$ 已经固定，可以取
		%		\[
		%		c=\min\left\{\frac12,\frac{3\eta\bar c}{4}\right\}>0.
		%		\]
		%		将右端的固定因子 $\eta$ 吸收到常数中，即得
		%		\eqref{eq:whole-space-nonlinear-cross-differential}。
		%		
		%		对该不等式关于时间积分，并利用 \eqref{eq:whole-space-nonlinear-cross-equivalence}，
		%		分别估计能量关于时间的上确界和耗散项的时间积分，即得
		%		\eqref{eq:whole-space-nonlinear-cross-total}。
		%		```
	\end{proof}
	
	\subsection{High-frequency Besov energy and the total a priori estimate on the whole space}
	\label{subsec:whole-space-high-frequency-energy}
	In this subsection, we first derive an energy estimate of order $s$ for the high-frequency part of $(\sigma,u)$
	by summing the dyadic estimates with weights $2^{js}$ over $j\ge0$.
	We then combine this estimate with the zeroth-order energy inequality~\eqref{eq:whole-space-nonlinear-cross-differential}
	to obtain the full $B^s(\Rd)$ a priori bound~\eqref{eq:whole-space-total-apriori-bound} for smooth solutions.
	%	Proposition~\ref{prop:whole-space-high-frequency-bridge} shows that dissipation controls the energy on each frequency block with $j\ge0$ and after summation with the weights $2^{js}$.
	%	In Lemma~\ref{lem:whole-space-high-frequency-energy}, we combine the nonlinear high-frequency estimate with the zeroth-order energy estimate. This bounds both the solution and its time-integrated dissipation in terms of the initial data.
	%	在本小节中，我们建立光滑解在 \(B^s(\mathbb R^d)\) 中的整体先验估计。命题~\ref{prop:whole-space-high-frequency-bridge} 表明，对每个 \(j\ge 0\)，第 \(j\) 个频率块上的耗散均可控制该块的能量。以 \(2^{js}\) 为权重求和后，高频总耗散仍可控制高频总能量。在引理~\ref{lem:whole-space-high-frequency-energy} 中，我们将非线性高频估计与零阶能量估计相结合，从而用初始数据控制解的 \(B^s(\mathbb R^d)\) 范数及耗散项的时间积分。其中，解的范数估计关于时间一致。
	
	Fix $\eta>0$ satisfying
	\eqref{eq:whole-space-nonlinear-cross-eta}. For $j\ge0$, set $\sigma_j:=\Delta_j\sigma$ and $u_j:=\Delta_ju$
	and define
	\begin{equation}\label{eq:whole-space-high-block-energy}
		\begin{aligned}
			E_{j,\mathbb R^d}^{\,2}
			&:=
			\norm{\sigma_j}{L^2(\Rd)}^2+\norm{u_j}{L^2(\Rd)}^2
			+2\eta\bigl(u_j,K\sigma_j\bigr)_{L^2(\Rd)},
			\\
			d_{j,\mathbb R^d}^{\,2}
			&:=
			\norm{\sigma_j}{L^2(\Rd)}^2+a\norm{\Lambda^\alpha u_j}{L^2(\Rd)}^2
			+b\norm{\diver^\alpha u_j}{L^2(\Rd)}^2,
			\\
			\mathcal Y^h_{s,\mathbb R^d}
			&:=
			\sum_{j\ge0}2^{js}E_{j,\mathbb R^d},
			\qquad
			\mathcal K^h_{s,\mathbb R^d}
			:=
			\sum_{j\ge0}2^{js}
			\frac{d_{j,\mathbb R^d}^{\,2}}{E_{j,\mathbb R^d}}.
		\end{aligned}
	\end{equation}
	If $E_{j,\mathbb R^d}=0$, then
	$\sigma_j=u_j=0$ and consequently $d_{j,\mathbb R^d}=0$. We set the corresponding quotient equal to zero.
	
	\begin{proposition}[High-frequency summation and dissipation bounds]
		\label{prop:whole-space-high-frequency-bridge}
		With the preceding definitions, for every $j\ge0$,
		\begin{equation}\label{eq:whole-space-high-block-coercivity}
			E_{j,\mathbb R^d}^{\,2}
			\simeq\norm{\sigma_j}{L^2(\Rd)}^2+\norm{u_j}{L^2(\Rd)}^2,
			\qquad
			d_{j,\mathbb R^d}^{\,2}
			\ge cE_{j,\mathbb R^d}^{\,2}.
		\end{equation}
		Consequently,
		\begin{equation}\label{eq:whole-space-high-sum-coercivity}
			\mathcal K^h_{s,\mathbb R^d}
			\ge c\mathcal Y^h_{s,\mathbb R^d},
			\qquad
			\left(
			\sum_{j\ge0}2^{js}d_{j,\mathbb R^d}
			\right)^2
			\le
			\mathcal Y^h_{s,\mathbb R^d}
			\mathcal K^h_{s,\mathbb R^d}.
		\end{equation}
		The dissipation defined in \eqref{eq:whole-space-joint-dissipation} satisfies
		\begin{equation}\label{eq:whole-space-high-dissipation-bridge}
			\mathfrak D^2_{s,\mathbb R^d}(\sigma,u)
			\le C\left(
			\mathfrak d^2_{0,\mathbb R^d}(\sigma,u)
			+\mathcal Y^h_{s,\mathbb R^d}
			\mathcal K^h_{s,\mathbb R^d}
			\right).
		\end{equation}
		Moreover,
		\begin{equation}\label{eq:whole-space-high-energy-bridge}
			\left(\norm{\sigma}{B^{s}(\Rd)}+\norm{u}{B^{s}(\Rd)}\right)^2
			\simeq
			\norm{\sigma}{L^2(\Rd)}^2+\norm{u}{L^2(\Rd)}^2
			+\left(\mathcal Y^h_{s,\mathbb R^d}\right)^2.
		\end{equation}
		The constants depend only on the fixed parameters, the frequency decomposition, and $\eta$.
	\end{proposition}
	
	\begin{proof}
		By Lemma~\ref{prop:whole-space-regularized-cross},
		\[
		\left|\bigl(u_j,K\sigma_j\bigr)_{L^2(\Rd)}\right|
		\le\frac12\norm{u_j}{L^2(\Rd)}\norm{\sigma_j}{L^2(\Rd)}
		\le\frac14\left(
		\norm{u_j}{L^2(\Rd)}^2+\norm{\sigma_j}{L^2(\Rd)}^2
		\right).
		\]
		Together with $0<\eta\le1$ this gives
		\begin{align}\label{Tuesday-9}
			\frac12\left(
			\norm{\sigma_j}{L^2(\Rd)}^2+\norm{u_j}{L^2(\Rd)}^2
			\right)
			\le E_{j,\mathbb R^d}^{\,2}
			\le
			\frac32\left(
			\norm{\sigma_j}{L^2(\Rd)}^2+\norm{u_j}{L^2(\Rd)}^2
			\right).
		\end{align}
		
		For $j\ge0$, the support of $\widehat{u_j}$ is contained in $\{2^{j-1}\le|\xi|\le2^{j+1}\}$, so
		\[
		\norm{\Lambda^\alpha u_j}{L^2(\Rd)}^2
		\ge2^{2\alpha(j-1)}\norm{u_j}{L^2(\Rd)}^2
		\ge2^{-2\alpha}\norm{u_j}{L^2(\Rd)}^2.
		\]
		Therefore, for $j\ge0$, we have
		\[
		\begin{aligned}
			&\norm{\sigma_j}{L^2(\Rd)}^2
			+\norm{u_j}{L^2(\Rd)}^2\le
			2^{2\alpha}\norm{\Lambda^\alpha u_j}{L^2(\Rd)}^2
			+\norm{\sigma_j}{L^2(\Rd)}^2\le C d^2_{j,\Rd}.
		\end{aligned}
		\]
		It follows that
		\begin{align}\label{Tuesday-10}
			c E^2_{j,\Rd}\le d^2_{j,\Rd}.
		\end{align}
		For each $j\ge0$ with $E_{j,\Rd}>0$, we multiply \eqref{Tuesday-10} by $2^{js}/E_{j,\Rd}$.
		Summing over $j\ge0$ and using the convention for $E_{j,\Rd}=0$, we obtain
		\begin{equation}\label{eq:whole-space-high-weighted-coercivity}
			\mathcal K^h_{s,\Rd}
			=\sum_{j\ge0}2^{js}\frac{d^2_{j,\Rd}}{E_{j,\Rd}}
			\ge c\sum_{j\ge0}2^{js}E_{j,\Rd}
			=c\mathcal Y^h_{s,\Rd}.
		\end{equation}
		
		Applying the Cauchy--Schwarz inequality to a finite sum of blocks yields
		\[
		\begin{aligned}
			\left(
			\sum_{j=0}^J2^{js}d_{j,\mathbb R^d}
			\right)^2
			&=
			\left(
			\sum_{j=0}^J
			\left(2^{js}E_{j,\mathbb R^d}\right)^{1/2}
			\left(
			2^{js}
			\frac{d_{j,\mathbb R^d}^{\,2}}{E_{j,\mathbb R^d}}
			\right)^{1/2}
			\right)^2
			\le
			\left(
			\sum_{j=0}^J2^{js}E_{j,\mathbb R^d}
			\right)
			\left(
			\sum_{j=0}^J2^{js}
			\frac{d_{j,\mathbb R^d}^{\,2}}{E_{j,\mathbb R^d}}
			\right).
		\end{aligned}
		\]
		Letting $J\to\infty$ and using monotone convergence, we obtain
		\begin{equation}\label{eq:whole-space-high-weighted-cauchy-schwarz}
			\left(\sum_{j\ge0}2^{js}d_{j,\Rd}\right)^2
			\le \mathcal Y^h_{s,\Rd}\mathcal K^h_{s,\Rd}.
		\end{equation}
		By~\eqref{eq:whole-space-joint-dissipation} and the equivalence of the componentwise
		and Euclidean norms on each block, we have
		\begin{equation}\label{eq:whole-space-dissipation-split}
			\begin{aligned}
				\mathfrak D_{s,\Rd}(\sigma,u)
				&\le
				\norm{\nabla\sigma}{B^{s-1}(\Rd)}
				+\sqrt a\,\norm{\Lambda^\alpha u}{B^s(\Rd)}
				+\sqrt b\,\norm{\diver^\alpha u}{B^s(\Rd)}
				\\
				&\simeq
				\underbrace{
					\begin{aligned}
						&\norm{\nabla\Delta_{-1}\sigma}{L^2(\Rd)}
						+\sqrt a\,\norm{\Delta_{-1}\Lambda^\alpha u}{L^2(\Rd)}
						+\sqrt b\,\norm{\Delta_{-1}\diver^\alpha u}{L^2(\Rd)}
					\end{aligned}
				}_{L_1\ \text{(low frequencies)}}
				\\
				&\quad+
				\underbrace{
					\begin{aligned}
						&\sum_{j\ge0}2^{j(s-1)}
						\norm{\nabla\Delta_j\sigma}{L^2(\Rd)}
						+\sum_{j\ge0}2^{js}\left(
						\sqrt a\,\norm{\Delta_j\Lambda^\alpha u}{L^2(\Rd)}
						+\sqrt b\,\norm{\Delta_j\diver^\alpha u}{L^2(\Rd)}
						\right)
					\end{aligned}
				}_{L_2\ \text{(high frequencies)}}.
			\end{aligned}
		\end{equation}
		Using the Fourier transform and the definitions of $M$ and $\Delta_{-1}$,
		we obtain
		\begin{equation}\label{eq:whole-space-low-dissipation-L1}
			\begin{aligned}
				L_1
				&\le C\left[
				\norm{M\sigma}{L^2(\Rd)}
				+\left(
				a\norm{\Lambda^\alpha u}{L^2(\Rd)}^2
				+b\norm{\diver^\alpha u}{L^2(\Rd)}^2
				\right)^{1/2}
				\right]\le C\mathfrak d_{0,\Rd}(\sigma,u).
			\end{aligned}
		\end{equation}
		For $L_2$, applying Lemma~\ref{lem:bernstein}, we obtain
		\begin{equation}\label{eq:whole-space-high-dissipation-L2}
			L_2\le C\sum_{j\ge0}2^{js}d_{j,\Rd}.
		\end{equation}
		Combining \eqref{eq:whole-space-dissipation-split}, \eqref{eq:whole-space-low-dissipation-L1},
		and \eqref{eq:whole-space-high-dissipation-L2}, we obtain
		\[
		\mathfrak D_{s,\mathbb R^d}(\sigma,u)
		\le C\left(
		\mathfrak d_{0,\mathbb R^d}(\sigma,u)
		+\sum_{j\ge0}2^{js}d_{j,\mathbb R^d}
		\right).
		\]
		Squaring both sides and using \eqref{eq:whole-space-high-weighted-cauchy-schwarz} gives \eqref{eq:whole-space-high-dissipation-bridge}.
		
		Finally, \eqref{eq:besov-l2-equivalence} and \eqref{eq:whole-space-high-block-coercivity} imply
		\eqref{eq:whole-space-high-energy-bridge}.
	\end{proof}
	
	Define the total energy by
	\begin{equation}\label{eq:whole-space-total-high-energy}
		\mathscr E_{s,\mathbb R^d}
		:=
		\mathcal E_{\mathrm{phys},\Rd}
		+\eta\bigl(u,K\sigma\bigr)_{L^2(\Rd)}
		+\frac12
		\left(\mathcal Y^h_{s,\mathbb R^d}\right)^2.
	\end{equation}
	
	\begin{lemma}[High-frequency energy and the full a priori bound]
		\label{lem:whole-space-high-frequency-energy}
		Assume the same conditions on the parameters, the pressure law, and the regularity of the
		smooth solution $(\rho,u)$ as in Lemma~\ref{lem:whole-space-nonlinear-cross}.
		There exists a sufficiently small $\varepsilon_1\in(0,\varepsilon_0]$, depending only on
		$d,s,\alpha,\mu,\lambda,\bar\rho$, the pressure law, $I_0$, and the frequency decomposition,
		such that whenever
		\[
		\sup_{0\le t\le T}Y_{s,\mathbb R^d}(t)\le\varepsilon_1,
		\]
		we have, for every $t\in[0,T]$,
		\begin{equation}\label{eq:whole-space-high-frequency-integral}
			\begin{aligned}
				\mathcal Y^h_{s,\mathbb R^d}(t)
				+c\int_0^t
				\mathcal K^h_{s,\mathbb R^d}(\tau)\dd\tau
				&\le
				\mathcal Y^h_{s,\mathbb R^d}(0)
				+C\int_0^t
				Y_{s,\mathbb R^d}(\tau)
				\mathcal K^h_{s,\mathbb R^d}(\tau)\dd\tau
				\\
				&\quad
				+C\int_0^t
				Y_{s,\mathbb R^d}(\tau)
				\mathfrak D_{s,\mathbb R^d}
				\bigl(\sigma(\tau),u(\tau)\bigr)\dd\tau.
			\end{aligned}
		\end{equation}
		
		Moreover, the total energy defined in \eqref{eq:whole-space-total-high-energy} satisfies
		\begin{equation}\label{eq:whole-space-total-high-equivalence}
			\mathscr E_{s,\mathbb R^d}
			\simeq Y_{s,\mathbb R^d}^{\,2},
		\end{equation}
		and the following total a priori estimate holds:
		\begin{equation}\label{eq:whole-space-total-apriori-bound}
			{
				\begin{aligned}
					&\sup_{0\le t\le T}Y^2_{s,\mathbb R^d}(t)
					+
					\int_0^T
					\left(
					\norm{\nabla\sigma(t)}{B^{s-1}(\mathbb R^d)}^2
					+\mathcal D^2_{s,\mathbb R^d}(u(t))
					\right)\dd t
					\le C Y^2_{s,\mathbb R^d}(0).
				\end{aligned}
			}
		\end{equation}
		The constants depend only on the same quantities as $\varepsilon_1$ and are independent of $T$.
	\end{lemma}
	
	\begin{proof}
		We divide the proof into six steps.
		\step{Step 1. The block equations and their commutator errors}
		
		Applying $\Delta_j$ to the symmetrized system~\eqref{eq:symmetric} gives
		\begin{equation}\label{eq:whole-space-high-block-system}
			\left\{
			\begin{aligned}
				&\partial_t\sigma_j
				+u\cdot\nabla\sigma_j
				+(\bar c+g(\sigma))\diver u_j
				=R_j^\sigma,
				\\
				&\partial_tu_j
				+u\cdot\nabla u_j
				+(\bar c+g(\sigma))\nabla\sigma_j
				+(\bar a+h(\sigma))\LL_\alpha u_j
				=R_j^u,
			\end{aligned}
			\right.
		\end{equation}
		where
		\begin{equation}\label{eq:whole-space-high-remainders}
			\begin{aligned}
				R_j^\sigma
				&:=
				[u\cdot\nabla,\Delta_j]\sigma
				+[g(\sigma),\Delta_j]\diver u,
				\\
				R_j^u
				&:=
				[u\cdot\nabla,\Delta_j]u
				+[g(\sigma),\Delta_j]\nabla\sigma
				+[h(\sigma),\Delta_j]\LL_\alpha u.
			\end{aligned}
		\end{equation}
		Write
		\[
		\mathcal R_{j,\Rd}:=\norm{R_j^\sigma}{L^2(\Rd)}+\norm{R_j^u}{L^2(\Rd)}.
		\]
		%		The first-order acoustic coupling terms retain the form they have in the symmetrized system~\eqref{eq:symmetric}. We use the
		%		operator $\LL_\alpha$ from \eqref{eq:viscosity} for the viscous terms.
		
		Using Lemmas~\ref{lem:bernstein} and~\ref{lem:product} together with the chain rule, we obtain
		\begin{equation}\label{eq:whole-space-high-coefficients}
			\begin{aligned}
				&\norm{\sigma}{B^{s}(\Rd)}+\norm{u}{B^{s}(\Rd)}+\norm{g(\sigma)}{B^{s}(\Rd)}+\norm{h(\sigma)}{B^{s}(\Rd)}\\
				&\qquad+\norm{g(\sigma)}{W^{1,\infty}(\Rd)}
				+\norm{h(\sigma)}{W^{1,\infty}(\Rd)}
				\le C Y_{s,\mathbb R^d},
				\\
				&\norm{\nabla g(\sigma)}{L^\infty(\Rd)}
				\le C\norm{\nabla\sigma}{L^\infty(\Rd)}.
			\end{aligned}
		\end{equation}
		
		\step{Step 2. The basic block energy and the fractional viscosity coefficient}
		
		Taking the $L^2(\Rd)$ inner products of the two equations in \eqref{eq:whole-space-high-block-system} with
		$\sigma_j$ and $u_j$, respectively, and adding the results gives the exact identity
		\begin{equation}\label{eq:whole-space-high-basic-energy}
			\begin{aligned}
				&\frac12\frac{\mathrm d}{\mathrm dt}
				\left(\norm{\sigma_j}{L^2(\Rd)}^2+\norm{u_j}{L^2(\Rd)}^2\right)
				+a\|\Lambda^\alpha u_j\|_{L^2(\mathbb{R}^d)}^2
				+b\|\operatorname{div}^\alpha u_j\|_{L^2(\mathbb{R}^d)}^2
				\\
				&=
				\frac12\int_{\mathbb R^d}
				(\diver u)
				\left(|\sigma_j|^2+|u_j|^2\right)\dd x
				+\int_{\mathbb R^d}
				\nabla g(\sigma)\cdot u_j\,\sigma_j\dd x
				\\
				&\quad
				-\bigl(h(\sigma)\LL_\alpha u_j,u_j\bigr)_{L^2(\Rd)}
				+\bigl(R_j^\sigma,\sigma_j\bigr)_{L^2(\Rd)}
				+\bigl(R_j^u,u_j\bigr)_{L^2(\Rd)}.
			\end{aligned}
		\end{equation}
		
		Fractional integration by parts gives
		\begin{equation}\label{eq:whole-space-high-h-viscosity-identity}
			\begin{aligned}
				\bigl(h(\sigma)\LL_\alpha u_j,u_j\bigr)_{L^2(\Rd)}
				&=
				\mu_\alpha\bigl(h(\sigma)\Lambda^\alpha u_j,\Lambda^\alpha u_j\bigr)_{L^2(\Rd)}
				+\mu_\alpha\bigl([\Lambda^\alpha,h(\sigma)]u_j,\Lambda^\alpha u_j\bigr)_{L^2(\Rd)}
				\\
				&\quad
				+\nu_\alpha\bigl(h(\sigma)\diver^\alpha u_j,\diver^\alpha u_j\bigr)_{L^2(\Rd)}
				+\nu_\alpha\bigl([\diver^\alpha,h(\sigma)]u_j,\diver^\alpha u_j\bigr)_{L^2(\Rd)}.
			\end{aligned}
		\end{equation}
		By Lemma~\ref{lem:fractional-block}, $0<\alpha<1$ and $j\ge0$, we have:
		\begin{align}\label{Wednesday}
			\norm{[\Lambda^\alpha,h(\sigma)]u_j}{L^2(\Rd)}
			+\norm{[\diver^\alpha,h(\sigma)]u_j}{L^2(\Rd)}
			&\le
			C2^{j(\alpha-1)}
			\norm{\nabla h(\sigma)}{L^\infty(\Rd)}\norm{u_j}{L^2(\Rd)}\notag\\&\le
			C
			\norm{\nabla h(\sigma)}{L^\infty(\Rd)}\norm{u_j}{L^2(\Rd)}.
		\end{align}
		Taking absolute values on both sides of~\eqref{eq:whole-space-high-h-viscosity-identity}
		and using~\eqref{Wednesday}, we obtain
		% 对（3.64）两端取绝对值并利用（3.65），我们得到
		\begin{equation}\label{eq:whole-space-high-h-viscosity-bound}
			\begin{aligned}
				\left|\bigl(h(\sigma)\LL_\alpha u_j,u_j\bigr)_{L^2(\Rd)}\right|
				&\le
				\norm{h(\sigma)}{L^\infty(\Rd)}
				\left(
				\mu_\alpha\norm{\Lambda^\alpha u_j}{L^2(\Rd)}^2
				+\nu_\alpha\norm{\diver^\alpha u_j}{L^2(\Rd)}^2
				\right)
				\\
				&\quad+
				C\norm{\nabla h(\sigma)}{L^\infty(\Rd)}\norm{u_j}{L^2(\Rd)}
				\left(
				\mu_\alpha\norm{\Lambda^\alpha u_j}{L^2(\Rd)}
				+\nu_\alpha\norm{\diver^\alpha u_j}{L^2(\Rd)}
				\right)
				\\
				&\le
				C\norm{h(\sigma)}{W^{1,\infty}(\Rd)}
				\left(d_{j,\mathbb R^d}^2+E_{j,\mathbb R^d}d_{j,\mathbb R^d}\right).
			\end{aligned}
		\end{equation}

		Substituting this bound into \eqref{eq:whole-space-high-basic-energy} and using \eqref{eq:whole-space-high-coefficients} gives
		\begin{equation}\label{eq:whole-space-high-basic-bound}
			\begin{aligned}
				&\frac12\frac{\mathrm d}{\mathrm dt}
				\left(\norm{\sigma_j}{L^2(\Rd)}^2+\norm{u_j}{L^2(\Rd)}^2\right)
				+a\|\Lambda^\alpha u_j\|_{L^2(\mathbb{R}^d)}^2
				+b\|\operatorname{div}^\alpha u_j\|_{L^2(\mathbb{R}^d)}^2\\
				&\qquad\le
				C Y_{s,\mathbb R^d}
				\left(E_{j,\mathbb R^d}^2+E_{j,\mathbb R^d}d_{j,\mathbb R^d}+d_{j,\mathbb R^d}^2\right)
				+CE_{j,\mathbb R^d}\mathcal R_{j,\Rd}.
			\end{aligned}
		\end{equation}
		
		\step{Step 3. The cross-term identity and estimates for $J_1$--$J_6$}
		
		For each $j\ge0$, we differentiate $\bigl(u_j,K\sigma_j\bigr)_{L^2(\Rd)}$ in time.
		Using the block equations~\eqref{eq:whole-space-high-block-system} and the identities~\eqref{eq:whole-space-K-identities}, we obtain
		\begin{equation}\label{eq:whole-space-high-cross-identity}
			\frac{\mathrm d}{\mathrm dt}\bigl(u_j,K\sigma_j\bigr)_{L^2(\Rd)}
			+\bar c\norm{M\sigma_j}{L^2(\Rd)}^2
			=J_1+J_2+J_3+J_4+J_5+J_6,
		\end{equation}
		where
		\[
		\begin{aligned}
			J_1&:=\bar c\norm{M\mathbb Q u_j}{L^2(\Rd)}^2,\
			J_2:=-\bar a\bigl(\LL_\alpha u_j,K\sigma_j\bigr)_{L^2(\Rd)},\\
			J_3&:=-\bigl(u\cdot\nabla u_j,K\sigma_j\bigr)_{L^2(\Rd)}
			-\bigl(u_j,K(u\cdot\nabla\sigma_j)\bigr)_{L^2(\Rd)},\\
			J_4&:=-\bigl(g(\sigma)\nabla\sigma_j,K\sigma_j\bigr)_{L^2(\Rd)}
			-\bigl(u_j,K(g(\sigma)\diver u_j)\bigr)_{L^2(\Rd)},\\
			J_5&:=-\bigl(h(\sigma)\LL_\alpha u_j,K\sigma_j\bigr)_{L^2(\Rd)},\\
			J_6&:=\bigl(R_j^u,K\sigma_j\bigr)_{L^2(\Rd)}
			+\bigl(u_j,K R_j^\sigma\bigr)_{L^2(\Rd)}.
		\end{aligned}
		\]
		
		\noindent\textbf{For $J_1$ and $J_2$.}
		Applying~\eqref{Tuesday-8} and~\eqref{Tuesday-7} to $(\sigma_j,u_j)$, respectively, we obtain
		\begin{align}\label{J1J2}
			0\le\eta J_1
			&\le\frac14\left(
			a\norm{\Lambda^\alpha u_j}{L^2(\Rd)}^2
			+b\norm{\diver^\alpha u_j}{L^2(\Rd)}^2\right),\notag\\
			\eta|J_2|
			&\le\frac14\left(
			a\norm{\Lambda^\alpha u_j}{L^2(\Rd)}^2
			+b\norm{\diver^\alpha u_j}{L^2(\Rd)}^2\right)
			+\frac{\eta\bar c}{4}\norm{M\sigma_j}{L^2(\Rd)}^2.
		\end{align}
		
		\noindent\textbf{For $J_3$.}
		Integrating by parts in the first term of $J_3$, we obtain
		\[
		J_3=\bigl((\diver u)u_j,K\sigma_j\bigr)_{L^2(\Rd)}
		-\bigl(u_j,[K,u\cdot\nabla]\sigma_j\bigr)_{L^2(\Rd)}.
		\]
		We bound the two terms using~\eqref{eq:whole-space-K-L2} and~\eqref{eq:K-transport-whole-space}, respectively.
		By~\eqref{eq:whole-space-high-block-coercivity},
		\begin{equation}\label{eq:whole-space-high-cross-transport}
			|J_3|\le C\norm{\nabla u}{L^\infty(\Rd)}E_{j,\Rd}^2.
		\end{equation}
		
		\noindent\textbf{For $J_4$.}
		For the coefficient $g(\sigma)$, estimates~\eqref{eq:K-g-whole-space} and~\eqref{eq:K-g-pair-whole-space} give
		\begin{equation}\label{eq:whole-space-high-cross-acoustic}
			|J_4|\le C\norm{g(\sigma)}{W^{1,\infty}(\Rd)}E_{j,\Rd}^2.
		\end{equation}
		
		\noindent\textbf{For $J_5$.}
		Fractional integration by parts gives
		\[
		\begin{aligned}
			-J_5
			&=\mu_\alpha\bigl(\Lambda^\alpha u_j,\Lambda^\alpha(h(\sigma)K\sigma_j)\bigr)_{L^2(\Rd)}+\nu_\alpha\bigl(\diver^\alpha u_j,\diver^\alpha(h(\sigma)K\sigma_j)\bigr)_{L^2(\Rd)}.
		\end{aligned}
		\]
		By the Cauchy--Schwarz inequality and~\eqref{eq:K-h-whole-space},
		\begin{equation}\label{eq:whole-space-high-cross-viscosity-error}
			\begin{aligned}
				|J_5|&\le C\norm{h(\sigma)}{W^{1,\infty}(\Rd)}\norm{\sigma_j}{L^2(\Rd)}
				\left(\mu_\alpha\norm{\Lambda^\alpha u_j}{L^2(\Rd)}
				+\nu_\alpha\norm{\diver^\alpha u_j}{L^2(\Rd)}\right)\\
				&\le C\norm{h(\sigma)}{W^{1,\infty}(\Rd)}E_{j,\Rd}d_{j,\Rd}.
			\end{aligned}
		\end{equation}
		
		\noindent\textbf{For $J_6$.}
		Using~\eqref{eq:whole-space-K-L2} and~\eqref{eq:whole-space-high-block-coercivity}, we obtain
		\begin{align}\label{Wednesday-1}
			|J_6|\le\tfrac12\left(
			\norm{R_j^u}{L^2(\Rd)}\norm{\sigma_j}{L^2(\Rd)}
			+\norm{u_j}{L^2(\Rd)}\norm{R_j^\sigma}{L^2(\Rd)}
			\right)
			\le CE_{j,\Rd}\mathcal R_{j,\Rd}.
		\end{align}
		By Lemma~\ref{lem:whole-space-first-order-all-blocks} and \eqref{eq:whole-space-high-coefficients}, the
		first four commutators satisfy
		\begin{equation}\label{eq:whole-space-high-first-commutators}
			\begin{aligned}
				&\sum_{j\ge0}2^{js}
				\Bigl(
				\norm{[u\cdot\nabla,\Delta_j]\sigma}{L^2(\Rd)}
				+\norm{[g(\sigma),\Delta_j]\diver u}{L^2(\Rd)}
				\\
				&\hspace{38mm}
				+\norm{[u\cdot\nabla,\Delta_j]u}{L^2(\Rd)}
				+\norm{[g(\sigma),\Delta_j]\nabla\sigma}{L^2(\Rd)}
				\Bigr)
				\\
				&\qquad\le
				C Y_{s,\mathbb R^d}
				\left(
				\norm{\nabla u}{L^\infty(\Rd)}
				+\norm{\nabla\sigma}{L^\infty(\Rd)}
				\right)
				\\
				&\qquad\le
				C Y_{s,\mathbb R^d}
				\mathfrak D_{s,\mathbb R^d}(\sigma,u).
			\end{aligned}
		\end{equation}
		The last inequality follows from Lemma~\ref{prop:whole-space-dissipation-derivatives}
		and~\eqref{eq:whole-space-joint-dissipation}.
		
		For the fifth term, Lemma~\ref{lem:whole-space-viscosity-all-blocks} gives
		\begin{equation}\label{eq:whole-space-high-viscous-commutator}
			\begin{aligned}
				&\sum_{j\ge0}2^{js}
				\norm{[h(\sigma),\Delta_j]\LL_\alpha u}{L^2(\Rd)}
				\\
				&\quad\le
				\mu_\alpha\sum_{j\ge0}2^{js}
				\norm{[h(\sigma),\Delta_j]\Lambda^{2\alpha}u}{L^2(\Rd)}
				+\nu_\alpha\sum_{j\ge0}2^{js}
				\norm{[h(\sigma),\Delta_j]\nabla^\alpha\diver^\alpha u}{L^2(\Rd)}
				\\
				&\quad\le
				C\norm{h(\sigma)}{B^{s}(\Rd)}
				\left(
				\mu_\alpha\norm{\Lambda^\alpha u}{B^{s}(\Rd)}
				+\nu_\alpha\norm{\Lambda^\alpha\mathbb Qu}{B^{s}(\Rd)}
				\right)
				\\
				&\quad\le
				C Y_{s,\mathbb R^d}\,
				\mathcal D_{s,\mathbb R^d}(u)
				\le
				C Y_{s,\mathbb R^d}\,
				\mathfrak D_{s,\mathbb R^d}(\sigma,u).
			\end{aligned}
		\end{equation}
		The last inequality follows from~\eqref{eq:whole-space-low-high-dissipation}.
		Combining~\eqref{eq:whole-space-high-first-commutators}
		and~\eqref{eq:whole-space-high-viscous-commutator}, we obtain
		\begin{equation}\label{eq:whole-space-high-all-remainders}
			\sum_{j\ge0}2^{js}\mathcal R_{j,\Rd}
			\le
			C Y_{s,\mathbb R^d}
			\mathfrak D_{s,\mathbb R^d}(\sigma,u).
		\end{equation}
		
		\step{Step 4. The energy inequality for each high-frequency block}
		
		We now add $\eta$ times~\eqref{eq:whole-space-high-cross-identity} to~\eqref{eq:whole-space-high-basic-bound}.
		Using the definition of $E_{j,\Rd}$ in~\eqref{eq:whole-space-high-block-energy}
		together with estimates~\eqref{eq:whole-space-high-coefficients} and~\eqref{J1J2}--\eqref{Wednesday-1}, we obtain
		\begin{equation}\label{eq:whole-space-high-combined-energy}
			\begin{aligned}
				&\frac12\frac{\mathrm d}{\mathrm dt}E_{j,\Rd}^2
				+\frac a2\norm{\Lambda^\alpha u_j}{L^2(\Rd)}^2
				+\frac b2\norm{\diver^\alpha u_j}{L^2(\Rd)}^2
				+\frac{3\eta\bar c}{4}\norm{M\sigma_j}{L^2(\Rd)}^2\\
				&\qquad\le C Y_{s,\Rd}
				\left(E_{j,\Rd}^2+E_{j,\Rd}d_{j,\Rd}+d_{j,\Rd}^2\right)
				+CE_{j,\Rd}\mathcal R_{j,\Rd}.
			\end{aligned}
		\end{equation}
		For $j\ge0$, the bound
		$\norm{M\sigma_j}{L^2(\Rd)}^2\ge\tfrac15\norm{\sigma_j}{L^2(\Rd)}^2$
		implies
		\[
		\frac a2\norm{\Lambda^\alpha u_j}{L^2(\Rd)}^2
		+\frac b2\norm{\diver^\alpha u_j}{L^2(\Rd)}^2
		+\frac{3\eta\bar c}{4}\norm{M\sigma_j}{L^2(\Rd)}^2
		\ge c_1d_{j,\Rd}^2,
		\]
		where $c_1:=\min\{1/2,3\eta\bar c/20\}$.
		Using $E_{j,\Rd}\le C d_{j,\Rd}$ from~\eqref{eq:whole-space-high-block-coercivity}, we obtain
		\begin{equation}\label{eq:whole-space-high-block-differential}
			\frac12\frac{\mathrm d}{\mathrm dt}E_{j,\mathbb R^d}^2
			+c_1d_{j,\mathbb R^d}^2
			\le
			C_1Y_{s,\mathbb R^d}d_{j,\mathbb R^d}^2
			+CE_{j,\mathbb R^d}\mathcal R_{j,\Rd}.
		\end{equation}

		\step{Step 5. Regularization, finite summation, and passage to the limit}
		
		For $\varepsilon>0$, let
		\[
		E_{j,\Rd}^{\varepsilon}:=(E_{j,\mathbb R^d}^2+\varepsilon^2)^{1/2}.
		\]
		Dividing \eqref{eq:whole-space-high-block-differential} by $E_{j,\Rd}^{\varepsilon}$ gives
		\begin{equation}\label{eq:whole-space-high-epsilon-block}
			\frac{\mathrm d}{\mathrm dt}E_{j,\Rd}^{\varepsilon}
			+c_1\frac{d_{j,\mathbb R^d}^2}{E_{j,\Rd}^{\varepsilon}}
			\le
			C_1Y_{s,\mathbb R^d}
			\frac{d_{j,\mathbb R^d}^2}{E_{j,\Rd}^{\varepsilon}}
			+C\frac{E_{j,\mathbb R^d}}{E_{j,\Rd}^{\varepsilon}}\mathcal R_{j,\Rd}.
		\end{equation}
		Fix $J$, multiply by $2^{js}$, sum over $0\le j\le J$, and integrate in time to obtain
		\begin{equation}\label{eq:whole-space-high-finite-sum}
			\begin{aligned}
				\sum_{j=0}^J2^{js}E_{j,\Rd}^{\varepsilon}(t)
				+c_1\int_0^t
				\sum_{j=0}^J2^{js}
				\frac{d^2_{j,\mathbb R^d}(\tau)}{E_{j,\Rd}^{\varepsilon}(\tau)}
				\dd\tau
				&\le
				\sum_{j=0}^J2^{js}E_{j,\Rd}^{\varepsilon}(0)
				+C_1\int_0^t
				Y_{s,\mathbb R^d}(\tau)
				\sum_{j=0}^J2^{js}
				\frac{d^2_{j,\mathbb R^d}(\tau)}{E_{j,\Rd}^{\varepsilon}(\tau)}
				\dd\tau
				\\
				&\quad
				+C\int_0^t
				\sum_{j=0}^J2^{js}
				\frac{E_{j,\mathbb R^d}(\tau)}{E_{j,\Rd}^{\varepsilon}(\tau)}
				\mathcal R_{j,\Rd}(\tau)\dd\tau.
			\end{aligned}
		\end{equation}
		
		%		Frequency localization and the equivalence of energies give
		%		\[
		%		d_{j,\mathbb R^d}^2\le C2^{2\alpha j}E_{j,\mathbb R^d}^2,
		%		\qquad
		%		\mathcal K^h_{s,\mathbb R^d}\le
		%		C\left(
		%		\norm{\sigma}{B^{s+2\alpha}(\Rd)}
		%		+\norm{u}{B^{s+2\alpha}(\Rd)}
		%		\right).
		%		\]
		%		The regularity of the smooth solution ensures that $\mathcal K^h_{s,\mathbb R^d}\in L^\infty(0,T)$ and that the right-hand side of
		%		\eqref{eq:whole-space-high-all-remainders} is integrable on finite time intervals.
		
		Note that
		\[
		\frac{E_{j,\mathbb R^d}}{E_{j,\Rd}^{\varepsilon}}\le1,
		\qquad
		\frac{d_{j,\mathbb R^d}^2}{E_{j,\Rd}^{\varepsilon}}
		\uparrow\frac{d_{j,\mathbb R^d}^2}{E_{j,\mathbb R^d}}
		\quad(\varepsilon\downarrow0).
		\]
		In~\eqref{eq:whole-space-high-finite-sum}, we first let
		$\varepsilon\downarrow0$ with $J$ fixed and then let $J\to\infty$.  By monotone convergence and
		\eqref{eq:whole-space-high-all-remainders},
		\begin{align}\label{Wednesday-3}
			\mathcal Y^h_{s,\mathbb R^d}(t)+c_1\int_0^t \mathcal K^h_{s,\mathbb R^d}(\tau)\dd\tau& \le \mathcal Y^h_{s,\mathbb R^d}(0)
			+C_1\int_0^t Y_{s,\mathbb R^d}(\tau)\mathcal K^h_{s,\mathbb R^d}(\tau)\dd\tau \notag\\
			&\quad+C\int_0^t
			Y_{s,\mathbb R^d}(\tau)
			\mathfrak D_{s,\mathbb R^d}
			\bigl(\sigma(\tau),u(\tau)\bigr)\dd\tau.
		\end{align}
		This proves \eqref{eq:whole-space-high-frequency-integral}.
		
		For $0\le t_2\le t_1\le T$, we apply the reverse triangle inequality
		$\bigl|\lVert x\rVert-\lVert y\rVert\bigr|\le\lVert x-y\rVert$
		to the norm in~\eqref{eq:whole-space-high-block-energy}
		and use~\eqref{eq:whole-space-high-block-coercivity} to obtain
		\[
		\begin{aligned}
			\bigl|\mathcal Y^h_{s,\Rd}(t_1)-\mathcal Y^h_{s,\Rd}(t_2)\bigr|
			&\le \sum_{j\ge0}2^{js}\bigl|E_{j,\Rd}(t_1)-E_{j,\Rd}(t_2)\bigr|\\
			&\le C\int_{t_2}^{t_1}\sum_{j\ge0}2^{js}
			\left(\norm{\partial_t\sigma_j(\tau)}{L^2(\Rd)}
			+\norm{\partial_t u_j(\tau)}{L^2(\Rd)}\right)\dd\tau\\
			&\le C\int_{t_2}^{t_1}
			\left(\norm{\partial_t\sigma(\tau)}{B^s(\Rd)}
			+\norm{\partial_t u(\tau)}{B^s(\Rd)}\right)\dd\tau.
		\end{aligned}
		\]
		By~\eqref{eq:whole-space-smooth-regularity}, the last integrand belongs to $L^1(0,T)$.
		Hence $\mathcal Y^h_{s,\Rd}\in W^{1,1}(0,T)$.
		Applying~\eqref{Wednesday-3} with initial time $t_2$, we readily obtain the following estimate on $[t_2,t_1]$.
		\begin{align}\label{eq:whole-space-high-subinterval}
			\mathcal Y^h_{s,\mathbb R^d}(t_1)+c_1\int_{t_2}^{t_1}\mathcal K^h_{s,\mathbb R^d}(\tau)\dd\tau
			&\le \mathcal Y^h_{s,\mathbb R^d}(t_2)
			+C_1\int_{t_2}^{t_1}Y_{s,\mathbb R^d}(\tau)\mathcal K^h_{s,\mathbb R^d}(\tau)\dd\tau \notag\\
			&\quad+C\int_{t_2}^{t_1}
			Y_{s,\mathbb R^d}(\tau)
			\mathfrak D_{s,\mathbb R^d}
			\bigl(\sigma(\tau),u(\tau)\bigr)\dd\tau.
		\end{align}
		Since $\mathcal Y^h_{s,\Rd}\in W^{1,1}(0,T)$, it is absolutely continuous.
		Combining this fact with~\eqref{eq:whole-space-high-subinterval}, we obtain
		\begin{equation}\label{eq:whole-space-high-sum-differential}
			\bigl(\mathcal Y^h_{s,\mathbb R^d}\bigr)'+c_1\mathcal K^h_{s,\mathbb R^d}
			\le
			C_1Y_{s,\mathbb R^d}\mathcal K^h_{s,\mathbb R^d}
			+C Y_{s,\mathbb R^d}
			\mathfrak D_{s,\mathbb R^d}(\sigma,u).
		\end{equation}
		
		\step{Step 6. Combining with the zeroth-order energy and closing the total estimate}
		
		Multiplying \eqref{eq:whole-space-high-sum-differential} by $\mathcal Y^h_{s,\mathbb R^d}\ge0$ gives
		\begin{align}\label{Wednesday-4}
			\frac12\frac{\mathrm d}{\mathrm dt}\bigl(\mathcal Y^h_{s,\mathbb R^d}\bigr)^2+c_1\mathcal Y^h_{s,\mathbb R^d}\mathcal K^h_{s,\mathbb R^d}
			\le
			C Y_{s,\mathbb R^d}
			\left(
			\mathcal Y^h_{s,\mathbb R^d}\mathcal K^h_{s,\mathbb R^d}+\mathcal Y^h_{s,\mathbb R^d}\,\mathfrak D_{s,\mathbb R^d}(\sigma,u)
			\right).
		\end{align}
		By Proposition~\ref{prop:whole-space-high-frequency-bridge},
		\begin{align}\label{Wednesday-5}
			\mathcal Y^h_{s,\mathbb R^d}\,\mathfrak D_{s,\mathbb R^d}(\sigma,u)
			&\le
			\frac12\bigl(\mathcal Y^h_{s,\mathbb R^d}\bigr)^2
			+\frac12\mathfrak D^2_{s,\mathbb R^d}(\sigma,u)
			\le
			C\left(
			\mathfrak d^2_{0,\mathbb R^d}(\sigma,u)+\mathcal Y^h_{s,\mathbb R^d}\mathcal K^h_{s,\mathbb R^d}
			\right).
		\end{align}
		Adding~\eqref{Wednesday-4} to~\eqref{eq:whole-space-nonlinear-cross-differential}
		and using~\eqref{eq:whole-space-high-dissipation-bridge} and~\eqref{Wednesday-5}, we obtain
		\begin{equation}\label{eq:whole-space-total-high-differential}
			\begin{aligned}
				&\frac{\mathrm d}{\mathrm dt}
				\mathscr E_{s,\mathbb R^d}
				+c_*
				\left(
				\mathfrak d^2_{0,\mathbb R^d}(\sigma,u)+\mathcal Y^h_{s,\mathbb R^d}\mathcal K^h_{s,\mathbb R^d}
				\right)
				\le
				C_*Y_{s,\mathbb R^d}
				\left(
				\mathfrak d^2_{0,\mathbb R^d}(\sigma,u)+\mathcal Y^h_{s,\mathbb R^d}\mathcal K^h_{s,\mathbb R^d}
				\right).
			\end{aligned}
		\end{equation}
		Choosing $\varepsilon_1\le\min\{\varepsilon_0,c_*/(2C_*)\}$ allows us to absorb the right-hand side and obtain
		\begin{align}\label{Wednesday-6}
			\mathscr E_{s,\mathbb R^d}(t)
			+\frac{c_*}{2}\int_0^t
			\left(
			\mathfrak d^2_{0,\mathbb R^d}
			\bigl(\sigma(\tau),u(\tau)\bigr)
			+\mathcal Y^h_{s,\mathbb R^d}(\tau)\mathcal K^h_{s,\mathbb R^d}(\tau)
			\right)\dd\tau
			\le\mathscr E_{s,\mathbb R^d}(0).
		\end{align}
		
		By \eqref{eq:whole-space-nonlinear-cross-equivalence}, \eqref{eq:whole-space-high-energy-bridge},
		and the norm equivalence in~\eqref{eq:sound-equivalence},
		\begin{align}\label{wednesdat-7}
			\mathscr E_{s,\mathbb R^d}
			\simeq
			\norm{\sigma}{L^2(\Rd)}^2+\norm{u}{L^2(\Rd)}^2+\bigl(\mathcal Y^h_{s,\mathbb R^d}\bigr)^2
			\simeq
			\left(\norm{\sigma}{B^{s}(\Rd)}+\norm{u}{B^{s}(\Rd)}\right)^2
			\simeq Y_{s,\mathbb R^d}^{\,2}.
		\end{align}
		By~\eqref{eq:whole-space-low-high-dissipation} and~\eqref{eq:whole-space-high-dissipation-bridge},
		the integral in~\eqref{Wednesday-6} controls the full Besov dissipation.
		Taking the supremum over $0\le t\le T$ separately for the energy and the dissipation integral
		in~\eqref{Wednesday-6} and using~\eqref{wednesdat-7}, we obtain~\eqref{eq:whole-space-total-apriori-bound}.
	\end{proof}
	
	\subsection{Energy estimates for the linear system on the whole space}\label{subsec:whole-space-local-linear}
	
	In this subsection, we consider the following linearized form of the symmetrized
	system~\eqref{eq:symmetric} on $\Rd$ with external forcing.
	\begin{equation}\label{eq:whole-space-local-linear-system}
		\left\{
		\begin{aligned}
			&\partial_t\sigma+v\cdot\nabla\sigma
			+(\bar c+g)\diver u=F,\\
			&\partial_t u+v\cdot\nabla u
			+(\bar c+g)\nabla\sigma
			+(\bar a+h)\LL_\alpha u=G.
		\end{aligned}
		\right.
	\end{equation}
	Here $v$, $g$, and $h$ are prescribed coefficients, and $F$ and $G$ are given forcing terms.
	We now derive an energy inequality for system~\eqref{eq:whole-space-local-linear-system}.
	
	For $q\in\{s-1,s\}$, set
	\[
	\begin{aligned}
		\delta_{s,\Rd}
		&:=\norm{v}{B^s(\Rd)}+\norm{g}{B^s(\Rd)}+\norm{h}{B^s(\Rd)},\
		H_{q,\Rd}
		&:=\norm{F}{B^q(\Rd)}+\norm{G}{B^q(\Rd)}.
	\end{aligned}
	\]
	Following the notation in~\eqref{eq:whole-space-high-block-energy}, we define
	\begin{equation}\label{eq:whole-space-local-block-energy}
		\begin{aligned}
			E^2_{\mathrm{lin},j,\Rd}
			&:=\norm{\sigma_j}{L^2(\Rd)}^2+\norm{u_j}{L^2(\Rd)}^2,\
			d^2_{\mathrm{lin},j,\Rd}
			:=a\|\Lambda^\alpha u_j\|_{L^2(\Rd)}^2
			+b\|\operatorname{div}^\alpha u_j\|_{L^2(\Rd)}^2,\\
			\mathcal Y_{\mathrm{lin},q,\Rd}
			&:=\sum_{j\ge-1}\omega_j(q)E_{\mathrm{lin},j,\Rd},
			\qquad
			\mathcal K_{\mathrm{lin},q,\Rd}
			:=\sum_{j\ge-1}\omega_j(q)
			\frac{d^2_{\mathrm{lin},j,\Rd}}{E_{\mathrm{lin},j,\Rd}}.
		\end{aligned}
	\end{equation}
	We set $d^2_{\mathrm{lin},j,\Rd}/E_{\mathrm{lin},j,\Rd}=0$ when $E_{\mathrm{lin},j,\Rd}=0$.
	By~\eqref{Tuesday-2}, \eqref{eq:dissipation}, and the componentwise Besov norm convention,
	\begin{equation}\label{eq:whole-space-local-energy-comparison}
		\mathcal Y_{\mathrm{lin},q,\Rd}\simeq\norm{\sigma}{B^q(\Rd)}+\norm{u}{B^q(\Rd)},\qquad
		\sum_{j\ge-1}\omega_j(q)d_{\mathrm{lin},j,\Rd}\simeq\mathcal D_{q,\Rd}(u).
	\end{equation}
	The Cauchy--Schwarz inequality gives
	\begin{equation}\label{eq:whole-space-local-dissipation-algebra}
		\left(\sum_{j\ge-1}\omega_j(q)d_{\mathrm{lin},j,\Rd}\right)^2\le \mathcal Y_{\mathrm{lin},q,\Rd} \mathcal K_{\mathrm{lin},q,\Rd},\qquad
		\mathcal D^2_{q,\Rd}(u)\le C \mathcal Y_{\mathrm{lin},q,\Rd} \mathcal K_{\mathrm{lin},q,\Rd}.
	\end{equation}
	%	We use equivalence here to accommodate the convention that vector-valued Besov norms are sums of the component norms.
	%	We use norm equivalence because the Besov norm of a vector is defined as the sum of the norms of its components.
	
	\begin{lemma}[Linear estimates on $\Rd$]
		\label{lem:whole-space-local-linear}
		Let $v$ be a real vector field and $g,h$ real scalar functions satisfying
		\[
		v\in C([0,T];(B^s(\Rd))^d),
		\qquad g,h\in C([0,T];B^s(\Rd)),
		\]
		and
		\[
		F\in L^1(0,T;B^q(\Rd)),
		\qquad G\in L^1(0,T;(B^q(\Rd))^d).
		\]
		Let $(\sigma,u)$ be a solution of~\eqref{eq:whole-space-local-linear-system} on $[0,T]\times\Rd$
		satisfying
		\[
		(\sigma,u)\in
		C\bigl([0,T];B^{s+3}(\Rd)\times(B^{s+3}(\Rd))^d\bigr)
		\cap
		C^1\bigl([0,T];B^{s+1}(\Rd)\times(B^{s+1}(\Rd))^d\bigr).
		\]
		Then, for every $t\in[0,T]$, we have
		\begin{equation}\label{eq:whole-space-local-linear-unabsorbed}
			\begin{aligned}
				\mathcal Y_{\mathrm{lin},q,\Rd}(t)+c\int_0^t \mathcal K_{\mathrm{lin},q,\Rd}\,\dd\tau
				&\le \mathcal Y_{\mathrm{lin},q,\Rd}(0)+C_p\int_0^t\norm h{W^{1,\infty}(\Rd)}\mathcal K_{\mathrm{lin},q,\Rd}\,\dd\tau\\
				&\quad+C_s\int_0^t\bigl[\delta_{s,\Rd}\bigl(\mathcal Y_{\mathrm{lin},q,\Rd}+\mathcal D_{q,\Rd}(u)\bigr)+H_{q,\Rd}\bigr]\,\dd\tau.
			\end{aligned}
		\end{equation}
		Here $c,C_p>0$ depend only on the fixed parameters and the frequency decomposition.
		
		If the following condition holds on $[0,T]$,
		\begin{equation}\label{eq:whole-space-local-coefficient-smallness}
			C_p\norm{h(t)}{W^{1,\infty}(\Rd)}\le\frac c4,
		\end{equation}
		then
		\begin{equation}\label{eq:whole-space-local-linear-absorbed}
			\mathcal Y_{\mathrm{lin},q,\Rd}(t)+\frac c2\int_0^t \mathcal K_{\mathrm{lin},q,\Rd}\,\dd\tau
			\le \mathcal Y_{\mathrm{lin},q,\Rd}(0)+C_s\int_0^t\bigl[(\delta_{s,\Rd}+\delta^2_{s,\Rd})\mathcal Y_{\mathrm{lin},q,\Rd}+H_{q,\Rd}\bigr]\,\dd\tau.
		\end{equation}
		In particular, we have the combined estimate
		\begin{equation}\label{eq:whole-space-local-linear-total}
			\begin{aligned}
				&\sup_{0\le\tau\le t}
				\left(\norm{\sigma(\tau)}{B^q(\Rd)}+\norm{u(\tau)}{B^q(\Rd)}\right)
				+\norm{\mathcal D_{q,\Rd}(u)}{L^2(0,t)}\\
				&\quad\le
				C_s\exp\left(
				C_s\int_0^t
				\left(\delta_{s,\Rd}
				+\delta^2_{s,\Rd}\right)\dd\tau
				\right)
				\left(
				\norm{\sigma(0)}{B^q(\Rd)}+\norm{u(0)}{B^q(\Rd)}
				+\int_0^tH_{q,\Rd}\dd\tau
				\right).
			\end{aligned}
		\end{equation}
	\end{lemma}
	
	\begin{proof}
		We divide the proof into four steps.
		\step{Step 1. The localized equations and block energy}
		
		Applying $\Delta_j$ to \eqref{eq:whole-space-local-linear-system} for $j\ge-1$ gives
		\[
		\left\{
		\begin{aligned}
			&\partial_t\sigma_j+v\cdot\nabla\sigma_j
			+(\bar c+g)\diver u_j=F_j+R_j^\sigma,\\
			&\partial_t u_j+v\cdot\nabla u_j
			+(\bar c+g)\nabla\sigma_j
			+(\bar a+h)\LL_\alpha u_j=G_j+R_j^u,
		\end{aligned}
		\right.
		\]
		where
		\begin{equation}\label{eq:whole-space-local-remainders}
			\begin{aligned}
				R_j^\sigma
				&:=[v\cdot\nabla,\Delta_j]\sigma
				+[g,\Delta_j]\diver u,\\
				R_j^u
				&:=[v\cdot\nabla,\Delta_j]u
				+[g,\Delta_j]\nabla\sigma
				+[h,\Delta_j]\LL_\alpha u.
			\end{aligned}
		\end{equation}
		Taking the respective $L^2(\Rd)$ inner products with $\sigma_j,u_j$ and adding gives
		\begin{equation}\label{eq:whole-space-local-block-identity}
			\begin{aligned}
				\frac12\frac{\mathrm d}{\mathrm dt}E^2_{\mathrm{lin},j,\Rd}+d^2_{\mathrm{lin},j,\Rd}
				&=
				\frac12\int_{\Rd}
				(\diver v)(|\sigma_j|^2+|u_j|^2)\dd x\\
				&\quad+
				\int_{\Rd}\nabla g\cdot u_j\,\sigma_j\dd x
				-\bigl(h\LL_\alpha u_j,u_j\bigr)_{L^2(\Rd)}\\
				&\quad+
				\bigl(F_j+R_j^\sigma,\sigma_j\bigr)_{L^2(\Rd)}
				+\bigl(G_j+R_j^u,u_j\bigr)_{L^2(\Rd)}.
			\end{aligned}
		\end{equation}
		
		\step{Step 2. The fractional viscosity coefficient term and the lowest frequency block}

		Write
		\[
		\mathcal F_{j,\Rd}
		:=\norm{F_j}{L^2(\Rd)}+\norm{G_j}{L^2(\Rd)},
		\qquad
		\mathcal R_{j,\Rd}
		:=\norm{R_j^\sigma}{L^2(\Rd)}+\norm{R_j^u}{L^2(\Rd)}.
		\]
		For $j\ge0$, we argue as in the proof of Lemma~\ref{lem:whole-space-high-frequency-energy}.
		For $j=-1$, we apply~\eqref{eq:app-fractional-whole-low} and~\eqref{eq:app-fractional-div-whole-low} directly.
		Combining the two cases, we obtain
		\begin{equation}\label{eq:whole-space-local-block-bound}
			\begin{aligned}
				\frac12\frac{\mathrm d}{\mathrm dt}E^2_{\mathrm{lin},j,\Rd}+d^2_{\mathrm{lin},j,\Rd}
				&\le
				C_s\delta_{s,\Rd} E^2_{\mathrm{lin},j,\Rd}
				+C_p\norm h{W^{1,\infty}(\Rd)}d^2_{\mathrm{lin},j,\Rd}\\
				&\quad+
				C_s\delta_{s,\Rd} E_{\mathrm{lin},j,\Rd} d_{\mathrm{lin},j,\Rd}
				+E_{\mathrm{lin},j,\Rd}(\mathcal F_{j,\Rd}+\mathcal R_{j,\Rd}).
			\end{aligned}
		\end{equation}
		
		\step{Step 3. Summation of the commutators over all output blocks}
		
		For $q=s$, we use~\eqref{eq:whole-space-first-order-all-blocks} in Lemma~\ref{lem:whole-space-first-order-all-blocks}
		together with the embedding $B^s(\Rd)\hookrightarrow W^{1,\infty}(\Rd)$.
		For $q=s-1$, we use~\eqref{eq:whole-space-first-order-all-blocks-low} in Lemma~\ref{lem:whole-space-first-order-all-blocks}.
		In both cases,
		\[
		\begin{aligned}
			&\sum_{j\ge-1}\omega_j(q)
			\Bigl(
			\norm{[v\cdot\nabla,\Delta_j]\sigma}{L^2(\Rd)}
			+\norm{[g,\Delta_j]\diver u}{L^2(\Rd)}\\
			&\hspace{33mm}
			+\norm{[v\cdot\nabla,\Delta_j]u}{L^2(\Rd)}
			+\norm{[g,\Delta_j]\nabla\sigma}{L^2(\Rd)}
			\Bigr)\\
			&\qquad\le
			C_s\delta_{s,\Rd}
			\mathcal Y_{\mathrm{lin},q,\Rd}.
		\end{aligned}
		\]
		For the viscous commutator, Lemma~\ref{lem:whole-space-viscosity-all-blocks} gives
		\[
		\begin{aligned}
			&\sum_{j\ge-1}\omega_j(q)
			\norm{[h,\Delta_j]\LL_\alpha u}{L^2(\Rd)}\\
			&\quad\le
			C_s\norm{h}{B^{s}(\Rd)}
			\left(
			\mu_\alpha\norm{\Lambda^\alpha u}{B^{q}(\Rd)}
			+\nu_\alpha\norm{\Lambda^\alpha\mathbb Q u}{B^{q}(\Rd)}
			\right)\\
			&\quad\le
			C_s\delta_{s,\Rd}
			\mathcal D_{q,\Rd}(u).
		\end{aligned}
		\]
		Hence
		\begin{equation}\label{eq:whole-space-local-remainder-sum}
			\sum_{j\ge-1}\omega_j(q)\mathcal R_{j,\Rd}
			\le C_s\delta_{s,\Rd}
			\left(
			\mathcal Y_{\mathrm{lin},q,\Rd}
			+\mathcal D_{q,\Rd}(u)
			\right).
		\end{equation}
		
		\step{Step 4. Regularization, summation, and absorption}
		
		Using~\eqref{eq:whole-space-local-energy-comparison}, \eqref{eq:whole-space-local-block-bound},
		and~\eqref{eq:whole-space-local-remainder-sum}, we argue as in Step~5 of the proof of
		Lemma~\ref{lem:whole-space-high-frequency-energy} to obtain~\eqref{eq:whole-space-local-linear-unabsorbed}.
		% Write out inequality~\eqref{eq:whole-space-local-linear-unabsorbed} here.
		Under condition \eqref{eq:whole-space-local-coefficient-smallness}, the relation
		\eqref{eq:whole-space-local-dissipation-algebra} and Young's inequality give
		\begin{align}\label{Wednesday-7}
			C_s\delta_{s,\Rd}
			\mathcal D_{q,\Rd}(u)
			&\le
			C_s\delta_{s,\Rd}
			\mathcal Y^{1/2}_{\mathrm{lin},q,\Rd}
			\mathcal K^{1/2}_{\mathrm{lin},q,\Rd}\le
			\frac c4\mathcal K_{\mathrm{lin},q,\Rd}
			+C_s\delta^2_{s,\Rd}
			\mathcal Y_{\mathrm{lin},q,\Rd}.
		\end{align}
		Combining~\eqref{eq:whole-space-local-coefficient-smallness} and~\eqref{Wednesday-7},
		we obtain~\eqref{eq:whole-space-local-linear-absorbed}.
		
		Finally, we apply Gronwall's inequality to~\eqref{eq:whole-space-local-linear-absorbed}
		and use the estimate
		\[
		\begin{aligned}
			\norm{\mathcal D_{q,\Rd}(u)}{L^2(0,t)}^2
			&\le
			C\int_0^t
			\mathcal Y_{\mathrm{lin},q,\Rd} \mathcal K_{\mathrm{lin},q,\Rd}\dd\tau\le
			C\sup_{0\le\tau\le t}\mathcal Y_{\mathrm{lin},q,\Rd}(\tau)
			\int_0^t\mathcal K_{\mathrm{lin},q,\Rd}(\tau)\dd\tau
		\end{aligned}
		\]
		to obtain~\eqref{eq:whole-space-local-linear-total}.
	\end{proof}
	
	\subsection{Higher-order a priori estimates on the whole space}\label{subsec:whole-space-local-high}
	In this subsection, we derive an a priori estimate in $B^S(\Rd)$ for $S>s$.
	%	Lemma~\ref{lem:whole-space-local-high} controls the higher-order norm and velocity dissipation using the initial $B^S$ norm and estimates at order $s$. The smallness threshold at order $s$ is independent of $S$.
	
	\begin{lemma}[Whole-space a priori bounds for higher regularity]
		\label{lem:whole-space-local-high}
		Let $S>s$ and let $U=(\sigma,u)$ be a solution of the symmetrized system~\eqref{eq:symmetric}
		on $[0,T]\times\Rd$ satisfying
		\[
		(\sigma,u)\in
		C\bigl([0,T];B^{S+3}(\Rd)\times(B^{S+3}(\Rd))^d\bigr)
		\cap
		C^1\bigl([0,T];B^{S+1}(\Rd)\times(B^{S+1}(\Rd))^d\bigr).
		\]
		
		There exists a sufficiently small $m_0>0$, depending only on the regularity index $s$ and the fixed parameters, such that whenever
		\[
		\sup_{0\le t\le T}Y_{s,\mathbb R^d}(t)\le m_0,
		\]
		we have
		\begin{equation}\label{eq:whole-space-local-high-integral}
			\begin{aligned}
				&\mathcal Y_{\mathrm{lin},S,\Rd}(U(t))
				+\frac c2\int_0^t\mathcal K_{\mathrm{lin},S,\Rd}(U(\tau))\dd\tau\\
				&\quad\le\mathcal Y_{\mathrm{lin},S,\Rd}(U(0))
				+C_S\int_0^t
				\left(
				Y_{s,\mathbb R^d}
				+Y_{s,\mathbb R^d}^{\,2}
				+\mathcal D_{s,\mathbb R^d}(u)
				\right)
				\mathcal Y_{\mathrm{lin},S,\Rd}(U)\dd\tau.
			\end{aligned}
		\end{equation}
		The threshold $m_0$ is uniform as $S$ increases.
		
		If $\mathcal D_{s,\mathbb R^d}(u)\in L^2(0,T)$, then
		\begin{equation}\label{eq:whole-space-local-high-total}
			\begin{aligned}
				&\sup_{0\le t\le T}Y_{S,\Rd}(t)
				+\norm{\mathcal D_{S,\Rd}(u)}{L^2(0,T)}\le C_S\exp\!\left[
				C_S\int_0^T\left(
				Y_{s,\Rd}(t)+Y_{s,\Rd}^2(t)+\mathcal D_{s,\Rd}(u(t))
				\right)\dd t\right]Y_{S,\Rd}(0).
			\end{aligned}
		\end{equation}
		In particular,
		\[
		C_S\int_0^T\left(
		Y_{s,\Rd}(t)+Y_{s,\Rd}^2(t)+\mathcal D_{s,\Rd}(u(t))
		\right)\dd t
		\le C_S\left(
		T(m_0+m_0^2)
		+\sqrt T\,
		\norm{\mathcal D_{s,\mathbb R^d}(u)}{L^2(0,T)}
		\right).
		\]
	\end{lemma}
	
	\begin{proof}
		The proof follows that of Lemma~\ref{lem:whole-space-local-linear}.
		We only explain how to adapt Step~3 of that proof to the case $S>s$.
		For the first-order
		commutators we use \eqref{eq:whole-space-first-order-all-blocks-tame}. For example,
		\[
		\begin{aligned}
			&\sum_{j\ge-1}\omega_j(S)
			\norm{[u\cdot\nabla,\Delta_j]\sigma}{L^2(\Rd)}\le
			C_S\left(
			\norm{u}{B^{s}(\Rd)}\norm{\sigma}{B^{S}(\Rd)}+\norm{u}{B^{S}(\Rd)}\norm{\sigma}{B^{s}(\Rd)}
			\right).
		\end{aligned}
		\]
		We treat the remaining first-order coefficient commutators in the same way. By the composition estimates their sum is bounded by
		\[
		C_S Y_{s,\mathbb R^d}\mathcal Y_{\mathrm{lin},S,\Rd}(U).
		\]
		
		For the viscous commutators, \eqref{eq:whole-space-viscosity-all-blocks-shear-tame} and
		\eqref{eq:whole-space-viscosity-all-blocks-bulk-tame} give
		\[
		\begin{aligned}
			&\sum_{j\ge-1}\omega_j(S)
			\norm{[h(\sigma),\Delta_j]\LL_\alpha u}{L^2(\Rd)}\\
			&\quad\le
			C_S\left(
			\norm{h(\sigma)}{B^{s}(\Rd)}\mathcal D_{S,\mathbb R^d}(u)
			+\norm{h(\sigma)}{B^{S}(\Rd)}\mathcal D_{s,\mathbb R^d}(u)
			\right)\\
			&\quad\le
			C_S Y_{s,\mathbb R^d}\mathcal D_{S,\mathbb R^d}(u)
			+C_S\mathcal D_{s,\mathbb R^d}(u)
			\mathcal Y_{\mathrm{lin},S,\Rd}(U).
		\end{aligned}
		\]
	\end{proof}
	
	\begin{remark}[Uniform estimates for orthogonal Fourier truncations]
		\label{rem:whole-space-projected-energy}
		Recall the orthogonal Fourier projection from Lemma~\ref{lem:cutoff} on $\Rd$,
		\begin{equation}\label{eq:whole-space-orthogonal-projection}
			\widehat{P_{m,\Rd}f}(\xi)
			=\mathbf1_{\{|\xi|\le m\}}\widehat f(\xi),
			\qquad m\ge2.
		\end{equation}
		To form the projected equations, apply $P_{m,\Rd}$ to all spatial terms and source terms,
		leave the time derivatives unchanged, and impose $(\sigma_m,u_m)=P_{m,\Rd}(\sigma_m,u_m)$.
		The estimates in Lemma~\ref{lem:whole-space-local-linear} hold for the projected linear
		system~\eqref{eq:whole-space-local-linear-system}, and those in Lemma~\ref{lem:whole-space-local-high}
		hold for the projected symmetrized system~\eqref{eq:symmetric}.
		In both cases, the constants are independent of $m$.
		
		Indeed, $P_{m,\Rd}$ is self-adjoint and idempotent and commutes with $\Delta_j$ and the
		differential multipliers. The test functions $\sigma_{m,j},u_{m,j}$ belong to its range, so the outer
		projection can be removed in the energy inner products. Its range is a closed, infinite-dimensional subspace of $L^2(\Rd)$.
	\end{remark}
	
	\subsection{Stability estimates in \texorpdfstring{$B^{s-1}(\Rd)$}{Bˢ⁻¹(ℝᵈ)} on the whole space}\label{subsec:whole-space-residual-stability}
	
	In this subsection, we establish the stability of the forced symmetrized
	system~\eqref{eq:whole-space-residual-system} in $B^{s-1}(\Rd)$
	with respect to the initial data and forcing terms.
	
	Let $r=s-1>d/2$. For $i=1,2$, consider the symmetrized system~\eqref{eq:symmetric}
	with prescribed forcing terms $(F_i,G_i)$ and initial data $U_{0,i}=(\sigma_{0,i},u_{0,i})$ on $\Rd$.
	\begin{equation}\label{eq:whole-space-residual-system}
		\left\{
		\begin{aligned}
			&\partial_t\sigma_i+u_i\cdot\nabla\sigma_i
			+(\bar c+g(\sigma_i))\diver u_i=F_i,\\
			&\partial_tu_i+u_i\cdot\nabla u_i
			+(\bar c+g(\sigma_i))\nabla\sigma_i
			+(\bar a+h(\sigma_i))\LL_\alpha u_i=G_i,\\
			&(\sigma_i,u_i)|_{t=0}=U_{0,i}.
		\end{aligned}
		\right.
	\end{equation}
	Write $U_i=(\sigma_i,u_i)$ and let $Y_{s,\Rd}^{(i)}$ denote the quantity in~\eqref{eq:energy}
	with $(\rho,u)=(R(\sigma_i),u_i)$.
	
	\begin{lemma}[Stability with respect to the initial data and forcing]
		\label{lem:whole-space-residual-stability}
		For $i=1,2$, let $U_i$ solve~\eqref{eq:whole-space-residual-system} on $[0,T]\times\Rd$ with
		\[
		F_i\in L^1(0,T;B^r(\Rd)),\qquad
		G_i\in L^1(0,T;(B^r(\Rd))^d).
		\]
		Assume that
		\[
		U_i\in C([0,T];B^s(\Rd)\times(B^s(\Rd))^d),\qquad
		\mathcal D_{s,\Rd}(u_i)\in L^2(0,T).
		\]
		There exists a sufficiently small $m_1>0$, depending only on the regularity index $s$ and the fixed parameters,
		such that whenever
		\begin{equation}\label{Wednesday-8}
			\max_{i=1,2}\sup_{0\le t\le T}Y_{s,\Rd}^{(i)}(t)\le m_1,
		\end{equation}
		we have
		\begin{equation}\label{eq:whole-space-residual-stability-total}
			\begin{aligned}
				&\norm{U_1-U_2}{C([0,T];B^r(\Rd)\times(B^r(\Rd))^d)}
				+\norm{\mathcal D_{r,\Rd}(u_1-u_2)}{L^2(0,T)}\\
				&\quad\le C_T\Bigl(
				\norm{U_{0,1}-U_{0,2}}{B^r(\Rd)\times(B^r(\Rd))^d}
				+\norm{F_1-F_2}{L^1(0,T;B^r(\Rd))}
				+\norm{G_1-G_2}{L^1(0,T;(B^r(\Rd))^d)}\Bigr).
			\end{aligned}
		\end{equation}
		The constant $C_T$ depends only on $T$, the fixed parameters, the density range,
		and the bounds on the $B^s(\Rd)$ norms and velocity dissipation of the two solutions.
		It is independent of their higher-order norms.
	\end{lemma}
	
	\begin{proof}
		Set
		\[
		\delta U=(\delta\sigma,\delta u):=U_1-U_2,\qquad
		\delta F:=F_1-F_2,\qquad \delta G:=G_1-G_2.
		\]
		Subtracting the two systems in~\eqref{eq:whole-space-residual-system} gives
		\begin{equation}\label{eq:whole-space-residual-difference-system}
			\left\{
			\begin{aligned}
				&\partial_t\delta\sigma
				+u_1\cdot\nabla\delta\sigma
				+(\bar c+g(\sigma_1))\diver\delta u
				=\delta F+\mathcal N^\sigma,\\
				&\partial_t\delta u
				+u_1\cdot\nabla\delta u
				+(\bar c+g(\sigma_1))\nabla\delta\sigma
				+(\bar a+h(\sigma_1))\LL_\alpha\delta u
				=\delta G+\mathcal N^u,
			\end{aligned}
			\right.
		\end{equation}
		where
		\[
		\begin{aligned}
			\mathcal N^\sigma&=-\delta u\cdot\nabla\sigma_2
			-\bigl(g(\sigma_1)-g(\sigma_2)\bigr)\,\diver u_2,\\
			\mathcal N^u&=-\delta u\cdot\nabla u_2
			-\bigl(g(\sigma_1)-g(\sigma_2)\bigr)\,\nabla\sigma_2
			-\bigl(h(\sigma_1)-h(\sigma_2)\bigr)\,\LL_\alpha u_2.
		\end{aligned}
		\]
		Following the proof of Lemma~\ref{lem:whole-space-local-linear}, we take $q=r$ and $(v,g,h)=(u_1,g(\sigma_1),h(\sigma_1))$.
		By~\eqref{eq:sound-equivalence} and~\eqref{Wednesday-8}, we have
		\[
		\delta_{s,\mathbb R^d}
		=\norm{u_1}{B^{s}(\Rd)}+\norm{g(\sigma_1)}{B^{s}(\Rd)}+\norm{h(\sigma_1)}{B^{s}(\Rd)}
		\le C Y_{s,\mathbb R^d}^{(1)}\le C m_1.
		\]
		By Lemma~\ref{lem:bernstein}, this ensures~\eqref{eq:whole-space-local-coefficient-smallness}
		for sufficiently small $m_1$.
		The forcing terms in~\eqref{eq:whole-space-local-linear-system} are
		$F=\delta F+\mathcal N^\sigma$ and $G=\delta G+\mathcal N^u$.
		
		Since $r>d/2$, the composition estimate~\eqref{eq:composition-diff} in Lemma~\ref{lem:product}
		and the smallness condition~\eqref{Wednesday-8} give
		\[
		\norm{g(\sigma_1)-g(\sigma_2)}{B^{r}(\Rd)}+\norm{h(\sigma_1)-h(\sigma_2)}{B^{r}(\Rd)}
		\le C\norm{\delta\sigma}{B^{r}(\Rd)}.
		\]
		Moreover, by Lemma~\ref{lem:viscosity-lower},
		\[
		\norm{\LL_\alpha u_2}{B^{r}(\Rd)}
		\le C\mathcal D_{s,\mathbb R^d}(u_2).
		\]
		Thus
		\begin{equation}\label{eq:whole-space-difference-source-bound}
			\norm{\mathcal N^\sigma}{B^r(\Rd)}+\norm{\mathcal N^u}{(B^r(\Rd))^d}
			\le
			C\left(
			Y_{s,\mathbb R^d}^{(2)}
			+\mathcal D_{s,\mathbb R^d}(u_2)
			\right)
			\mathcal Y_{\mathrm{lin},r,\Rd}(\delta U).
		\end{equation}
		
		We assume less regularity than in Lemma~\ref{lem:whole-space-local-linear},
		and continuity in time alone does not justify differentiating the energy of each dyadic block.
		By~\eqref{eq:whole-space-residual-system}, \eqref{eq:product},
		\eqref{eq:viscosity-lower}, and~\eqref{Wednesday-8}, for $i=1,2$,
		\[
		\begin{aligned}
			\norm{\partial_t\sigma_i}{B^r(\Rd)}+\norm{\partial_t u_i}{B^r(\Rd)}
			&\le \norm{F_i}{B^r(\Rd)}+\norm{G_i}{B^r(\Rd)}
			+C\bigl(Y^{(i)}_{s,\Rd}+\mathcal D_{s,\Rd}(u_i)\bigr),
		\end{aligned}
		\]
		where $\norm{F_i}{B^r(\Rd)}$, $\norm{G_i}{B^r(\Rd)}$, $Y^{(i)}_{s,\Rd}$,
		and $\mathcal D_{s,\Rd}(u_i)$ all belong to $L^1(0,T)$.
		Thus, for $f\in\{\delta\sigma,\delta u\}$ and $j\ge-1$,
		\[
		\Delta_j f\in W^{1,1}(0,T;L^2(\Rd)),\qquad
		\frac12\frac{\mathrm d}{\mathrm dt}\norm{\Delta_j f}{L^2(\Rd)}^2
		=\bigl(\Delta_j\partial_t f,\Delta_j f\bigr)_{L^2(\Rd)}
		\quad\text{a.e.}
		\]
		This justifies~\eqref{eq:whole-space-local-block-identity}--\eqref{eq:whole-space-local-block-bound}
		for~\eqref{eq:whole-space-residual-difference-system}.
		
		We next justify summing the blockwise energy estimates over all $j\ge-1$.
		By~\eqref{eq:whole-space-local-remainder-sum},
		\[
		\mathcal D_{r,\Rd}(\delta u)
		\le \sum_{i=1}^2\mathcal D_{s,\Rd}(u_i)\in L^2(0,T)
		\quad\Longrightarrow\quad
		\sum_{j\ge-1}\omega_j(r)\mathcal R_{j,\Rd}\in L^1(0,T).
		\]
		After absorbing the $h$-term in~\eqref{eq:whole-space-local-block-bound}
		by~\eqref{eq:whole-space-local-coefficient-smallness}, we multiply by
		$\omega_j(r)/\sqrt{E^2_{\mathrm{lin},j,\Rd}(\delta U)+\varepsilon^2}$,
		sum over $-1\le j\le J$, and integrate in time.
		We let $\varepsilon\downarrow0$ and then $J\to\infty$, using monotone
		convergence for the dissipation term. Using~\eqref{Wednesday-7} gives
		\eqref{eq:whole-space-local-linear-absorbed} with $q=r$, which together
		with~\eqref{eq:whole-space-difference-source-bound} yields
		\begin{align}\label{Wednesday-9}
			&\mathcal Y_{\mathrm{lin},r,\Rd}(\delta U(t))
			+\frac c2\int_0^t
			\mathcal K_{\mathrm{lin},r,\Rd}(\delta U(\tau))\dd\tau\notag\\
			&\quad\le
			\mathcal Y_{\mathrm{lin},r,\Rd}(U_{0,1}-U_{0,2})
			+\int_0^t
			L(\tau)\mathcal Y_{\mathrm{lin},r,\Rd}(\delta U(\tau))\dd\tau\notag\\
			&\qquad+
			C\int_0^t\left(
			\norm{\delta F(\tau)}{B^r(\Rd)}
			+\norm{\delta G(\tau)}{(B^r(\Rd))^d}
			\right)\dd\tau,
		\end{align}
		where we may take
		\[
		L(t):=
		C\left(
		Y_{s,\mathbb R^d}^{(1)}
		+(Y_{s,\mathbb R^d}^{(1)})^2
		+Y_{s,\mathbb R^d}^{(2)}
		+\mathcal D_{s,\mathbb R^d}(u_2)
		\right).
		\]
		On any finite time interval,
		\[
		\int_0^T\mathcal D_{s,\mathbb R^d}(u_2)\dd t
		\le\sqrt T\,
		\norm{\mathcal D_{s,\mathbb R^d}(u_2)}{L^2(0,T)},
		\]
		so $L\in L^1(0,T)$. Applying Gronwall's inequality to~\eqref{Wednesday-9} gives
		\begin{align}\label{Wednesday-10}
			&\sup_{0\le t\le T}\mathcal Y_{\mathrm{lin},r,\Rd}(\delta U(t))
			+\int_0^T\mathcal K_{\mathrm{lin},r,\Rd}(\delta U(t))\dd t\notag\\
			&\quad\le C_T\Bigl(\mathcal Y_{\mathrm{lin},r,\Rd}(U_{0,1}-U_{0,2})
			+\norm{\delta F}{L^1(0,T;B^r(\Rd))}
			+\norm{\delta G}{L^1(0,T;(B^r(\Rd))^d)}\Bigr).
		\end{align}
		Combining~\eqref{Wednesday-10} with~\eqref{eq:whole-space-local-energy-comparison} and
		\[
		\begin{aligned}
			\norm{\mathcal D_{r,\mathbb R^d}(\delta u)}{L^2(0,T)}^2
			&\le
			C\sup_{0\le t\le T}\mathcal Y_{\mathrm{lin},r,\Rd}(\delta U(t))
			\int_0^T\mathcal K_{\mathrm{lin},r,\Rd}(\delta U(t))\dd t,
		\end{aligned}
		\]
		we obtain \eqref{eq:whole-space-residual-stability-total}.
		
		%		We first perform the calculation for smooth functions. At the regularity assumed in the lemma, the
		%		right-hand sides of the evolution equations belong to $L^1(0,T;B^r(\Rd)\times(B^r(\Rd))^d)$, so each fixed
		%		frequency block is absolutely continuous in time. The commutator estimates for all output blocks,
		%		together with finite summation and passage to the limit in the regularization, extend the estimate to
		%		the stated solution class.
	\end{proof}
	\subsection{A priori estimates on the periodic domain}\label{subsec:periodic-apriori}
	In this subsection, we derive a priori estimates on $\T$.
	We give details only where the proofs differ from those on $\Rd$.
	By~\eqref{eq:fractional-periodic-condition-reconstruction},
	$\Delta_{-1}f=\av f$. Since $|k|\ge1$ for $k\in\Zd\setminus\{0\}$,
	Parseval's identity and the definition of $M$ in~\eqref{eq:whole-space-K-M} give
	\begin{equation}\label{eq:periodic-regularized-gap}
		\tfrac1{\sqrt2}\|\Pi_0 f\|_{L^2(\T)}\le\|Mf\|_{L^2(\T)}\le\|\Pi_0 f\|_{L^2(\T)},
		\qquad \|\Pi_0 v\|_{L^2(\T)}\le\|\Lambda^\alpha v\|_{L^2(\T)}.
	\end{equation}
	
	\begin{lemma}[Control of the lowest frequency block on $\T$]\label{lem:zero}
		Let $\rho=R(\sigma)$ with $\av\rho=\bar\rho$ and $\av{\rho u}=0$.
		Denote the smallness threshold in~\eqref{eq:sound-equivalence} by $\delta_0$.
		There exists a sufficiently small $\delta\in(0,\delta_0)$, depending only on $s$
		and the fixed parameters, such that whenever
		\begin{subequations}
			\begin{equation}\label{eq:periodic-mean-smallness}
				Y_{s,\T}\le\delta,
			\end{equation}
			we have
			\begin{equation}\label{eq:zero-quadratic}
				|\av\sigma|\le C\|\Pi_0\sigma\|_{L^2(\T)}^2,\qquad
				\bar\rho\av u=-\av{(\rho-\bar\rho)\Pi_0u}.
			\end{equation}
		\end{subequations}
		Consequently,
		\[
		Y_{s,\T}\simeq\|\sigma\|_{B^s(\T)}+\|u\|_{B^s(\T)}
		\simeq\|\Pi_0\sigma\|_{B^s(\T)}+\|\Pi_0u\|_{B^s(\T)}.
		\]
	\end{lemma}
	\begin{proof}
		By~\eqref{eq:energy} and~\eqref{eq:periodic-mean-smallness},
		$\|\rho-\bar\rho\|_{B^s(\T)}\le Y_{s,\T}\le\delta<\delta_0$.
		Thus~\eqref{eq:sound-equivalence} and Lemma~\ref{lem:bernstein} give
		\[
		\|\sigma\|_{L^\infty(\T)}
		\le C\|\sigma\|_{B^s(\T)}
		\le C\|\rho-\bar\rho\|_{B^s(\T)}
		\le C_0\delta.
		\]
		By~\eqref{eq:sound}, $R(0)=\bar\rho$ and $R'(0)=1/\Psi'(\bar\rho)=\bar\rho/\bar c>0$.
		Taylor's formula gives
		\[
		R(\sigma)=\bar\rho+R'(0)\sigma+\sigma^2 B(\sigma),\qquad
		B(z):=\int_0^1(1-\theta)R''(\theta z)\dd\theta.
		\]
		For $\delta$ sufficiently small, $\|B(\sigma)\|_{L^\infty(\T)}\le\tfrac12\sup_{|z|\le C_0\delta}|R''(z)|\le C$.
		Averaging and using $\av\rho=\bar\rho$, $\av{\Pi_0\sigma}=0$, and $|\av\sigma|\le C_0\delta$, we obtain
		\[
		\begin{aligned}
			|\av\sigma|
			&=\frac{|\av{\sigma^2B(\sigma)}|}{R'(0)}
			\le C\av{\sigma^2}
			=C\left(|\av\sigma|^2+(2\pi)^{-d}\|\Pi_0\sigma\|_{L^2(\T)}^2\right)\le C\delta|\av\sigma|+C\|\Pi_0\sigma\|_{L^2(\T)}^2.
		\end{aligned}
		\]
		Choosing $\delta$ in~\eqref{eq:periodic-mean-smallness} so that $C\delta\le\tfrac12$ gives the first estimate in~\eqref{eq:zero-quadratic}.
		The second follows from $0=\av{\rho u}=\bar\rho\av u+\av{(\rho-\bar\rho)\Pi_0u}$.
		By Cauchy--Schwarz, $|\av u|\le C\|\rho-\bar\rho\|_{L^2(\T)}\|\Pi_0u\|_{L^2(\T)}$, so
		\[
		|\av\sigma|+|\av u|\le C Y_{s,\T}\sum_{j\ge0}2^{js}
		\left(\|\Delta_j\sigma\|_{L^2(\T)}+\|\Delta_j u\|_{L^2(\T)}\right).
		\]
		The norm equivalences now follow from~\eqref{eq:fractional-periodic-condition-besov-exact}
		and~\eqref{eq:sound-equivalence}.
	\end{proof}
	
	We now prove exponential decay on $\T$.
	Consider a smooth solution of~\eqref{eq:model} on $[0,T]\times\T$ under the same
	parameter, pressure, and regularity assumptions as in Lemma~\ref{lem:whole-space-high-frequency-energy}.
	Assume~\eqref{eq:mean-constraints}, $\rho(t,x)\in I_0$, and $\sup_{0\le t\le T}Y_{s,\T}(t)\le\varepsilon$
	for sufficiently small $\varepsilon\in(0,\delta]$. Then~\eqref{eq:periodic-mean-smallness} holds
	for every $t\in[0,T]$, and conservation of mass and momentum allows us to apply Lemma~\ref{lem:zero}.
	
	Use the notation of~\eqref{eq:whole-space-high-block-energy} on $\T$ and set
	$\mathfrak D^2_{s,\T}:=\|\nabla\sigma\|_{B^{s-1}(\T)}^2+\mathcal D^2_{s,\T}(u)$.
	Since the lowest block is constant on $\T$, Lemma~\ref{lem:zero} and~\eqref{eq:periodic-regularized-gap}
	give, as in~\eqref{eq:whole-space-high-block-coercivity}--\eqref{eq:whole-space-high-sum-coercivity},
	\begin{equation}\label{eq:periodic-nonzero-comparison}
		Y_{s,\T}\simeq\mathcal Y^h_{s,\T},\qquad
		\mathcal K^h_{s,\T}\ge c\mathcal Y^h_{s,\T},\qquad
		Y_{s,\T}^2+\mathfrak D^2_{s,\T}\le C\mathcal Y^h_{s,\T}\mathcal K^h_{s,\T}.
	\end{equation}
	For $j\ge0$, we subtract the mean of the differentiated factor in~\eqref{eq:transport-s}.
	Using the periodic estimates in Appendices~\ref{app:mixed} and~\ref{app:cross}
	and arguing as in the proof of~\eqref{eq:whole-space-high-frequency-integral}
	in Lemma~\ref{lem:whole-space-high-frequency-energy}, we obtain
	\begin{equation}\label{eq:periodic-high-frequency-integral}
		\mathcal Y^h_{s,\T}(t)+c\int_0^t\mathcal K^h_{s,\T}(\tau)\dd\tau
		\le\mathcal Y^h_{s,\T}(0)
		+C\int_0^t Y_{s,\T}(\tau)\bigl(\mathcal K^h_{s,\T}(\tau)+\mathfrak D_{s,\T}(\tau)\bigr)\dd\tau.
	\end{equation}
	By~\eqref{eq:periodic-nonzero-comparison}, $\mathfrak D_{s,\T}\le C\mathcal K^h_{s,\T}$.
	Since $\sup_{0\le\tau\le T}Y_{s,\T}(\tau)\le\varepsilon$, we have
	\[
	C\int_0^t Y_{s,\T}(\tau)
	\bigl(\mathcal K^h_{s,\T}(\tau)+\mathfrak D_{s,\T}(\tau)\bigr)\dd\tau
	\le C_1\varepsilon\int_0^t\mathcal K^h_{s,\T}(\tau)\dd\tau.
	\]
	For $C_1\varepsilon\le c/2$, we absorb this term into the left-hand side of~\eqref{eq:periodic-high-frequency-integral} to obtain
	\[
	\mathcal Y^h_{s,\T}(t)+\frac c2\int_0^t\mathcal K^h_{s,\T}(\tau)\dd\tau
	\le\mathcal Y^h_{s,\T}(0),\qquad 0\le t\le T.
	\]
	This estimate holds on every subinterval of $[0,T]$. Arguing as in~\eqref{eq:whole-space-high-sum-differential},
	we obtain, almost everywhere,
	\[
	\bigl(\mathcal Y^h_{s,\T}\bigr)'+\frac c2\mathcal K^h_{s,\T}\le0
	\quad\Longrightarrow\quad
	\frac12\frac{\mathrm d}{\mathrm dt}\bigl(\mathcal Y^h_{s,\T}\bigr)^2
	+c_1\bigl(Y_{s,\T}^2+\mathfrak D^2_{s,\T}\bigr)\le0,
	\]
	where we multiplied by $\mathcal Y^h_{s,\T}$ and used~\eqref{eq:periodic-nonzero-comparison}.
	Choose $\eta_{0,\T}>0$ so that $\eta_{0,\T}(\mathcal Y^h_{s,\T})^2\le\tfrac{c_1}2 Y_{s,\T}^2$.
	Multiplying by $e^{2\eta_{0,\T}t}$ and integrating in time yields, with $C$ independent of $T$,
	\begin{equation}\label{eq:periodic-weighted-apriori}
		\sup_{0\le t\le T} e^{\eta_{0,\T}t}Y_{s,\T}(t)+\left(\int_0^T e^{2\eta_{0,\T}t}
		\bigl(Y^2_{s,\T}(t)+\mathfrak D^2_{s,\T}(t)\bigr)\dd t\right)^{1/2}
		\le C Y_{s,\T}(0).
	\end{equation}
	
	We next prove the periodic counterpart of Lemma~\ref{lem:whole-space-local-linear}.
	For the forced linear system, we estimate the spatial means directly, without imposing
	the conservation constraints~\eqref{eq:mean-constraints}.
	
	\begin{lemma}[Linear estimates on $\T$]\label{lem:periodic-local-linear}
		Let $q\in\{s-1,s\}$ and let $(\sigma,u)$ solve~\eqref{eq:whole-space-local-linear-system}
		on $[0,T]\times\T$. Assume the same regularity for the coefficients, the forcing terms,
		and the solution as in Lemma~\ref{lem:whole-space-local-linear}, with $\T$ in place of $\Rd$.
		Use the notation of~\eqref{eq:whole-space-local-block-energy} on $\T$ and set
		\[
		\delta_{s,\T}:=\|v\|_{B^s(\T)}+\|g\|_{B^s(\T)}+\|h\|_{B^s(\T)},\qquad
		H_{q,\T}:=\|F\|_{B^q(\T)}+\|G\|_{B^q(\T)}.
		\]
		Then~\eqref{eq:periodic-local-linear-unabsorbed} holds for every $t\in[0,T]$ with constants $c,C_p,C_s>0$
		independent of $T$. If $C_p\|h(t)\|_{W^{1,\infty}(\T)}\le c/4$ throughout $[0,T]$,
		we have, for every $t\in[0,T]$,
		\begin{equation}\label{eq:periodic-local-linear-total}
			\begin{aligned}
				&\sup_{0\le\tau\le t}\left(\|\sigma(\tau)\|_{B^q(\T)}+\|u(\tau)\|_{B^q(\T)}\right)
				+\|\mathcal D_{q,\T}(u)\|_{L^2(0,t)}\\
				&\quad\le C_s\exp\!\left(C_s\int_0^t
				\bigl(\delta_{s,\T}+\delta_{s,\T}^2\bigr)\dd\tau\right)
				\left(\|\sigma(0)\|_{B^q(\T)}+\|u(0)\|_{B^q(\T)}
				+\int_0^t H_{q,\T}\dd\tau\right).
			\end{aligned}
		\end{equation}
	\end{lemma}
	\begin{proof}
		\step{Step 1. The lowest frequency block ($j=-1$).}
		On $\T$, $\Delta_{-1}f=\av f$ and $d_{\mathrm{lin},-1,\T}=0$.
		Averaging~\eqref{eq:whole-space-local-linear-system} over $\T$ and integrating by parts gives
		\[
		\begin{aligned}
			\partial_t\av{\sigma}&=\av{F+\sigma\diver v+u\cdot\nabla g},\\
			\partial_t\av{u}&=\av{G+u\,\diver v+\sigma\nabla g-h\LL_\alpha u}.
		\end{aligned}
		\]
		Since $q-\alpha>0$, the Cauchy--Schwarz inequality and~\eqref{eq:viscosity-sharp} give
		\[
		|\av{h\LL_\alpha u}|
		\le C\|h\|_{L^2(\T)}\|\LL_\alpha u\|_{L^2(\T)}
		\le C\|h\|_{B^s(\T)}\mathcal D_{q,\T}(u).
		\]
		Estimating the remaining terms by Cauchy--Schwarz, we obtain
		\begin{equation}\label{eq:periodic-local-mean}
			|\partial_t\av{\sigma}|+|\partial_t\av{u}|
			\le C\delta_{s,\T}\bigl(\|\sigma\|_{B^q(\T)}+\|u\|_{B^q(\T)}+\mathcal D_{q,\T}(u)\bigr)+CH_{q,\T}.
		\end{equation}
		This mean estimate also holds for $q=S>s$ whenever the right-hand side is finite.
		
		\step{Step 2. High frequencies ($j\ge0$).}
		Arguing as in Steps~1--3 of the proof of Lemma~\ref{lem:whole-space-local-linear},
		using Lemmas~\ref{lem:transport}, \ref{lem:fractional-block}, and~\ref{lem:mixed-comm},
		we obtain~\eqref{eq:whole-space-local-block-bound} on $\T$ for $j\ge0$ and
		\eqref{eq:whole-space-local-remainder-sum} with the sum restricted to $j\ge0$.
		
		\step{Step 3. Summation and absorption.}
		For the lowest block, we have $|\partial_t E_{\mathrm{lin},-1,\T}|\le
		(2\pi)^{d/2}(|\partial_t\av{\sigma}|+|\partial_t\av{u}|)$ almost everywhere.
		Summing the high-frequency estimates as in the whole-space case and combining
		the result with~\eqref{eq:periodic-local-mean}, we obtain
		\begin{equation}\label{eq:periodic-local-linear-unabsorbed}
			\begin{aligned}
				\mathcal Y_{\mathrm{lin},q,\T}(t)
				+c\int_0^t\mathcal K_{\mathrm{lin},q,\T}\dd\tau
				&\le \mathcal Y_{\mathrm{lin},q,\T}(0)
				+C_p\int_0^t\|h\|_{W^{1,\infty}(\T)}\mathcal K_{\mathrm{lin},q,\T}\dd\tau\\
				&\quad+C_s\int_0^t\bigl[
				\delta_{s,\T}\bigl(\mathcal Y_{\mathrm{lin},q,\T}+\mathcal D_{q,\T}(u)\bigr)
				+H_{q,\T}\bigr]\dd\tau.
			\end{aligned}
		\end{equation}
		By Young's inequality, the periodic form of~\eqref{eq:whole-space-local-dissipation-algebra},
		and the smallness of $h$, \eqref{eq:periodic-local-linear-unabsorbed} implies
		\begin{equation}\label{eq:periodic-local-linear-absorbed}
			\begin{aligned}
				&\mathcal Y_{\mathrm{lin},q,\T}(t)+\frac c2\int_0^t\mathcal K_{\mathrm{lin},q,\T}\dd\tau\\
				&\quad\le\mathcal Y_{\mathrm{lin},q,\T}(0)+C_s\int_0^t
				\bigl[(\delta_{s,\T}+\delta_{s,\T}^2)\mathcal Y_{\mathrm{lin},q,\T}+H_{q,\T}\bigr]\dd\tau.
			\end{aligned}
		\end{equation}
		Gronwall's inequality and $\mathcal D^2_{q,\T}(u)\le
		C\mathcal Y_{\mathrm{lin},q,\T}\mathcal K_{\mathrm{lin},q,\T}$
		now give~\eqref{eq:periodic-local-linear-total}.
	\end{proof}
	
	\section{Global existence and uniqueness of strong solutions}\label{sec:global-existence}
	
	In this section, we prove Theorem~\ref{thm:wellposedness} on both $\Rd$ and $\T$.
	Following Step~3 in Subsection~\ref{rem:outline}, we first smooth the initial data on $\Rd$
	in Subsection~\ref{subsec:whole-space-data-smoothing} and then construct the corresponding
	global smooth solutions in Subsection~\ref{subsec:whole-space-smooth-local-existence}.
	In Subsection~\ref{subsec:whole-space-data-and-limit}, we pass to the limit to obtain
	a global strong solution of the original system~\eqref{eq:model}.
	In the same subsection, Lemma~\ref{lem:whole-space-continuity} establishes continuous
	dependence on the initial data and persistence of higher regularity.
	Subsection~\ref{sec:smooth} adapts the smoothing procedure to $\T$
	while preserving mass and zero total momentum.

	\subsection{Whole-space smoothing of the initial data and error estimates in \texorpdfstring{\(B^s\) and \(B^{s-1}\)}{Bˢ and Bˢ⁻¹}}
	\label{subsec:whole-space-data-smoothing}

	In this subsection, we smooth the initial density and velocity on $\Rd$ by applying the Fourier cutoff $J_N$.
	%	Lemma~\ref{lem:whole-space-data-approximation} bounds the approximation error in $B^s$ by the high-frequency tail of the initial data. In $B^{s-1}$, the error gains an additional factor of $2^{-N}$.
	%	
	
	Let $(\rho_0-\bar\rho,u_0)\in B^s(\Rd)\times(B^s(\Rd))^d$.
	For each integer $N\ge0$, take $J_N$ from Lemma~\ref{lem:cutoff}. By~\eqref{eq:low-frequency-cutoff}, $J_N=S_{N+1}$. Define the smoothed data by
	\begin{equation}
		\rho_{0,N}
		:=\bar\rho+J_N(\rho_0-\bar\rho),
		\qquad
		u_{0,N}:=J_Nu_0.
		\label{eq:whole-space-data-regularization}
	\end{equation}
	Whenever $\rho_0$ and $\rho_{0,N}$ take values in $I_0$, write
	\[
	\sigma_0=\Psi(\rho_0),\qquad
	\sigma_{0,N}=\Psi(\rho_{0,N}),\qquad
	U_0=(\sigma_0,u_0),\qquad
	U_{0,N}=(\sigma_{0,N},u_{0,N}).
	\]
	Fix an integer $C_\chi\ge1$ depending only on the frequency decomposition, and denote the high-frequency tail of the initial data by
	\begin{equation}
		\tau_{N,\mathbb R^d}
		:=
		\sum_{j\ge\max\{0,N-C_\chi\}}2^{js}
		\left(
		\|\Delta_j(\rho_0-\bar\rho)\|_{L^2(\Rd)}
		+\|\Delta_ju_0\|_{L^2(\Rd)}
		\right).
		\label{eq:whole-space-initial-tail}
	\end{equation}
	
	\begin{lemma}[smoothing of the initial data]
		\label{lem:whole-space-data-approximation}
		There exists $\varepsilon_{\mathrm{app}}>0$, independent of $N$, such that if
		\begin{align}\label{Thusday-5}
			Y_{s,\Rd}(0)\le\varepsilon_{\mathrm{app}},
		\end{align} then $\rho_0$ and all $\rho_{0,N}$ take values in a common compact subinterval of $I_0$.
		Under this smallness condition, the following estimate holds uniformly in $N$:
		\begin{equation}
			\|\rho_{0,N}-\bar\rho\|_{B^s(\Rd)}
			+\|u_{0,N}\|_{B^s(\Rd)}
			+\|U_{0,N}\|_{B^s(\Rd)}
			\le C_{\mathrm{app}}Y_{s,\Rd}(0).
			\label{eq:whole-space-approximation-smallness}
		\end{equation}
		
		Moreover, $\tau_{N,\mathbb R^d}\to0$ as $N\to\infty$, and
		\begin{equation}
			{
				\|U_{0,N}-U_0\|_{B^s(\Rd)}
				+2^N\|U_{0,N}-U_0\|_{B^{s-1}(\Rd)}
				\le C\tau_{N,\mathbb R^d}.
			}
			\label{eq:whole-space-approximation-rates}
		\end{equation}
		Moreover, for every $M\ge N$,
		\begin{equation}
			\|U_{0,M}-U_{0,N}\|_{B^s(\Rd)}
			+2^N\|U_{0,M}-U_{0,N}\|_{B^{s-1}(\Rd)}
			\le C\tau_{N,\mathbb R^d}.
			\label{eq:whole-space-approximation-pairwise}
		\end{equation}
		
		For every real $\theta\ge0$,
		\begin{equation}
			\|\rho_{0,N}-\bar\rho\|_{B^{s+\theta}(\Rd)}
			+\|U_{0,N}\|_{B^{s+\theta}(\Rd)}
			\le C_\theta 2^{N\theta}Y_{s,\Rd}(0).
			\label{eq:whole-space-approximation-high}
		\end{equation}
		In particular, $U_{0,N}$ belongs to the indicated Besov spaces of every finite order. Both $C$ and
		$C_\theta$ are independent of $M,N$, while $C_\theta$ may also depend on $\theta$ and on the composition
		constants at the corresponding regularity.
		%		特别地，对任意有限阶数，$U_{0,N}$ 都属于相应的 Besov 空间。
		%		常数 $C$ 和 $C_\theta$ 均与 $M$ 和 $N$ 无关。
		%		此外，$C_\theta$ 还可以依赖于 $\theta$ 以及相应阶数下复合函数估计中的常数。
	\end{lemma}
	
	\begin{proof}
		We divide the proof into four steps.
		\step{Step 1. 
			Density range and smallness of the smoothed initial data in $B^s(\Rd)$
		}
		
		By Lemma~\ref{lem:cutoff}, $J_N$ is uniformly bounded on $B^s(\Rd)$. Together with $B^s(\Rd)\hookrightarrow L^\infty(\Rd)$, this yields
		\[
		\|\rho_0-\bar\rho\|_{L^\infty(\Rd)}
		+\sup_{N\ge0}\|\rho_{0,N}-\bar\rho\|_{L^\infty(\Rd)}
		\le CY_{s,\Rd}(0).
		\]
		Since $\bar\rho\in\operatorname{int}I_0$, we can decrease $\varepsilon_{\mathrm{app}}$ so that all these
		densities take values in a common fixed compact subinterval of $I_0$.
		%		 We may now use $\Psi$ to define
		%		$\sigma_0$ and $\sigma_{0,N}$.
		
		Under the smallness condition~\eqref{Thusday-5}, the uniform $B^s(\Rd)$ bound for $J_N$
		allows us to apply~\eqref{eq:sound-equivalence} to $\rho_{0,N}$. We obtain
		\[
		\|\sigma_{0,N}\|_{B^s(\Rd)}
		\le C\|\rho_{0,N}-\bar\rho\|_{B^s(\Rd)}
		\le C\|\rho_0-\bar\rho\|_{B^s(\Rd)}.
		\]
		This proves \eqref{eq:whole-space-approximation-smallness}. 
		%	The argument uses only the boundedness of
		%		the cutoff and applies regardless of the sign of its convolution kernel.这一论证只用到截断算子的有界性，对其卷积核的符号没有要求。
		
		\step{Step 2. Whole-space cutoff errors and two-scale estimates}
		
		By Step~1, $\rho_0$ and all $\rho_{0,N}$ take values in a fixed compact interval.
		Moreover, $\|\rho_{0,N}-\bar\rho\|_{B^s(\Rd)}$ is uniformly bounded in $N$.
		Since $s-1>d/2$, we can apply \eqref{eq:composition-diff} for both $q=s$ and $q=s-1$
		to obtain
		\begin{align}\label{sunday}
			\|\sigma_{0,N}-\sigma_0\|_{B^q(\Rd)}
			\le C\|\rho_{0,N}-\rho_0\|_{B^q(\Rd)},
		\end{align}
		where $C$ is independent of $N$.
		
		Further using \eqref{eq:tail-s}  and  \eqref{eq:tail-r} in Lemma~\ref{lem:cutoff}, we obtain estimates:
		\begin{align}\label{sunday-1}
			&\|\rho_{0,N}-\rho_0\|_{B^s(\Rd)}
			+\|u_{0,N}-u_0\|_{B^s(\Rd)}
			\le C\tau_{N,\mathbb R^d}\notag,\\
			&\|\rho_{0,N}-\rho_0\|_{B^{s-1}(\Rd)}
			+\|u_{0,N}-u_0\|_{B^{s-1}(\Rd)}
			\le C2^{-N}\tau_{N,\mathbb R^d}.
		\end{align}
		%		Since $s-1>d/2$, the estimate \eqref{eq:composition-diff} applies at both indices $q=s,s-1$. The common
		%		range and the \Lambda^{2\alpha}v norm bound from Step~1 make the composition constants independent of $N$. Thus
		%		\[
		%		\|\sigma_{0,N}-\sigma_0\|_{B^q(\Rd)}
		%		\le C\|\rho_{0,N}-\rho_0\|_{B^q(\Rd)}.
		%		\]
		
		Combining \eqref{sunday} with \eqref{sunday-1}, we obtain \eqref{eq:whole-space-approximation-rates}. By \eqref{eq:whole-space-initial-tail}, $\tau_{N,\mathbb R^d}$ is the tail of a convergent series and therefore tends to zero as $N\to\infty$.
		
		\step{Step 3. High-order estimates by composition and frequency truncation}
		
		For every $\theta\ge0$, we apply the smoothing estimate~\eqref{eq:smoothing} in
		Lemma~\ref{lem:cutoff} to $\rho_0-\bar\rho$ and $u_0$. By~\eqref{eq:whole-space-data-regularization},
		\[
		\|\rho_{0,N}-\bar\rho\|_{B^{s+\theta}(\Rd)}
		+\|u_{0,N}\|_{B^{s+\theta}(\Rd)}
		\le C_\theta 2^{N\theta}Y_{s,\Rd}(0).
		\]
		Since $\Psi(\bar\rho)=0$, the composition estimate~\eqref{eq:composition} in
		Lemma~\ref{lem:product} with $F(z)=\Psi(\bar\rho+z)$ and $q=s+\theta$ gives
		\[
		\|\sigma_{0,N}\|_{B^{s+\theta}(\Rd)}
		\le C_\theta\|\rho_{0,N}-\bar\rho\|_{B^{s+\theta}(\Rd)}.
		\]
		Combining these two estimates yields~\eqref{eq:whole-space-approximation-high}.
		
		%		In general, $\sigma_{0,N}=\Psi(\rho_{0,N})$ no longer has bounded frequency support, so its frequency
		%		sum cannot be truncated directly at $j\le N+C$. The estimate above first uses composition and then
		%		exploits the cutoff on the original variables.```latex
		%		一般而言，经过复合映射 $\Psi$ 后，$\sigma_{0,N}=\Psi(\rho_{0,N})$ 的频谱支撑未必有界，
		%		因此不能直接将其频率块求和截断到 $j\le N+C$。
		%		上述估计先利用复合函数估计，将问题转化为对 $\rho_{0,N}$ 的估计，
		%		再利用原始变量上的频率截断。
		%		```
		
		\step{Step 4. Comparison of two sets of smoothed initial data}
		
		For $M\ge N$ we have $\tau_{M,\mathbb R^d}\le\tau_{N,\mathbb R^d}$. Applying
		\eqref{eq:whole-space-approximation-rates} at the two scales $M,N$ and using the triangle inequality and
		$2^{-M}\le2^{-N}$ gives \eqref{eq:whole-space-approximation-pairwise}.
	\end{proof}
	
	\subsection{Construction of global approximate solutions on the whole space}\label{subsec:whole-space-smooth-local-existence}
	
	In this subsection, we use Fourier truncation to construct a local smooth solution $U_N$
	of the symmetrized system~\eqref{eq:symmetric} on $\Rd$ with smoothed initial data $U_{0,N}$.
	We then use the a priori estimate~\eqref{eq:whole-space-total-apriori-bound} to extend $U_N$ globally.
	%	Lemma~\ref{lem:whole-space-smooth-local-existence} gives a common existence interval $[0,T_0]$ for smooth initial data that are small in $B^s(\Rd)$. The time $T_0$ is independent of their $B^S(\Rd)$ norms for $S>s$.
	%	Lemma~\ref{lem:whole-space-smoothed-global} extends each approximate solution $U_N$ to all positive times with a $B^s$ bound uniform in $N$.
	
	\begin{lemma}[A uniform lifespan for smooth solutions]
		\label{lem:whole-space-smooth-local-existence}
		There exists $\varepsilon_{\mathrm{loc}}>0$ with the following property.
		If the initial data
		\[
		U_0\in
		\bigcap_{S\ge s}
		\left(B^S(\mathbb R^d)\times(B^S(\mathbb R^d))^d\right)
		\]
		satisfy
		\begin{align}\label{Thusday-1}
			Y_{s,\mathbb R^d}(0)\le\varepsilon_{\mathrm{loc}},
		\end{align}
		then there exists $T_0>0$ such that the symmetrized system~\eqref{eq:symmetric}
		with initial data $U_0$ has a unique smooth solution on $[0,T_0]\times\mathbb R^d$.
		This solution satisfies
		\begin{equation}\label{eq:whole-space-smooth-local-total}
			{
				\sup_{0\le t\le T_0}Y_{s,\mathbb R^d}(t)
				+\norm{\mathcal D_{s,\mathbb R^d}(u)}{L^2(0,T_0)}
				\le C Y_{s,\mathbb R^d}(0),
				\qquad R(\sigma(t,x))\in I_0.
			}
		\end{equation}
		Moreover, for every $S>s$,
		\begin{equation}\label{eq:whole-space-smooth-local-high-bound}
			\sup_{0\le t\le T_0}Y_{S,\mathbb R^d}(t)
			+\norm{\mathcal D_{S,\mathbb R^d}(u)}{L^2(0,T_0)}
			\le C_{T_0,S}Y_{S,\mathbb R^d}(0).
		\end{equation}
		
		The local existence time $T_0$ and the smallness threshold $\varepsilon_{\mathrm{loc}}$
		depend only on an upper bound for
		$\|\rho_0-\bar\rho\|_{B^s(\Rd)}+\|u_0\|_{B^s(\Rd)}$,
		the fixed parameters, and the admissible density interval.
		They are independent of the $B^S(\Rd)$ norms of the initial perturbation for every $S>s$.
		
		%		The time $T_0$ and the smallness threshold at the base regularity depend only on the base norm bound,
		%		the fixed parameters, and the admissible density interval. In particular, they are independent of
		%		higher-order norms of the initial data.
	\end{lemma}
	
	\begin{proof}
		We divide the proof into six steps.
		\step{Step 1. Orthogonal frequency truncation and the local ordinary differential equation}
		
		%		First extend the coefficients $g,h$ smoothly outside their admissible range, retaining their values near
		%		equilibrium. The uniform smallness estimate below ensures that the approximate solutions and their limit
		%		stay in the region where the coefficients have their original values.
		
		Using the Fourier projection~\eqref{eq:whole-space-orthogonal-projection}, we approximate
		the symmetrized system~\eqref{eq:symmetric} by
		\begin{equation}\label{eq:whole-space-projected-construction}
			\left\{
			\begin{aligned}
				&\partial_t U_m+P_{m,\mathbb R^d}\mathscr N(U_m)=0,\\[2pt]
				&U_m(0)=P_{m,\mathbb R^d}U_0.
			\end{aligned}
			\right.
		\end{equation}
		Here $U_m=(\sigma_m,u_m)$ and
		\[
		\mathscr N(U_m)=
		\begin{pmatrix}
			u_m\cdot\nabla\sigma_m+(\bar c+g(\sigma_m))\diver u_m\\[3pt]
			u_m\cdot\nabla u_m+(\bar c+g(\sigma_m))\nabla\sigma_m
			+(\bar a+h(\sigma_m))\LL_\alpha u_m
		\end{pmatrix}.
		\]
		We solve this system on the closed subspace
		\[
		X_{m,\Rd}:=
		\left\{
		U\in L^2(\mathbb R^d)\times(L^2(\mathbb R^d))^d:
		P_{m,\mathbb R^d}U=U
		\right\}.
		\]
		For fixed $m$, Bernstein's inequalities show that $P_{m,\mathbb R^d}\mathscr N$ is locally Lipschitz on
		$X_{m,\Rd}$. By the theory of ordinary differential equations in Banach spaces,
		there exists $T_m>0$ such that the projected system~\eqref{eq:whole-space-projected-construction}
		has a solution $U_m$ on $[0,T_m]\times\Rd$.
		
		\step{Step 2. $B^s(\Rd)$ estimates independent of the truncation parameter $m$}
		
		We first choose a sufficiently small $r>0$ and a compact interval $I_1$,
		both independent of $m$, such that
		\[
		\mathcal Y_{\mathrm{lin},s,\Rd}(U_m(t))\le r
		\quad\Longrightarrow\quad
		R(\sigma_m(t,x))\in I_1\Subset\operatorname{int} I_0
		\qquad\forall x\in\Rd.
		\]
		
		Moreover, by the composition estimate~\eqref{eq:composition}
		in Lemma~\ref{lem:product}, the embedding
		$B^s(\Rd)\hookrightarrow W^{1,\infty}(\Rd)$,
		and~\eqref{eq:whole-space-local-energy-comparison}, we have
		\begin{align*}
			C_p\norm{h(\sigma_m)}{W^{1,\infty}(\Rd)}
			\le C\norm{h(\sigma_m)}{B^s(\Rd)}\le C\norm{\sigma_m}{B^s(\Rd)}\le C\mathcal Y_{\mathrm{lin},s,\Rd}(U_m(t))
			\le Cr.
		\end{align*}
		Taking $r>0$ sufficiently small so that $Cr\le c/4$,
		we ensure that the smallness condition
		\eqref{eq:whole-space-local-coefficient-smallness}
		in Lemma~\ref{lem:whole-space-local-linear} holds.
		
		By~\eqref{eq:whole-space-orthogonal-projection}
		and Plancherel's identity, $P_{m,\Rd}$ is an $L^2(\Rd)$
		contraction on each frequency block.
		It follows from~\eqref{eq:sound-equivalence}
		and~\eqref{eq:whole-space-local-energy-comparison} that
		\begin{align*}
			\mathcal Y_{\mathrm{lin},s,\Rd}(U_m(0))
			\le \mathcal Y_{\mathrm{lin},s,\Rd}(U_0)\le C_0Y_{s,\Rd}(0)\le C_0\varepsilon_{\mathrm{loc}}.
		\end{align*}
		We now choose $\varepsilon_{\mathrm{loc}}>0$
		sufficiently small such that
		\[
		C_0\varepsilon_{\mathrm{loc}}\le\frac r4.
		\]
		
		Let $T_m^*$ denote the maximal existence time of $U_m$.
		Since $U_m$ is continuous in time and
		$\mathcal Y_{\mathrm{lin},s,\Rd}(U_m(0))\le r/4$,
		there exists $T_*\in(0,T_m^*)$ such that
		\begin{equation}\label{eq:whole-space-bootstrap-assumption}
			\sup_{0\le t\le T_*}
			\mathcal Y_{\mathrm{lin},s,\Rd}(U_m(t))
			\le r.
		\end{equation}
		
		On any interval $[0,T_*]$ satisfying
		\eqref{eq:whole-space-bootstrap-assumption},
		we apply Lemma~\ref{lem:whole-space-local-linear}
		and Remark~\ref{rem:whole-space-projected-energy}
		to the projected system~\eqref{eq:whole-space-projected-construction}.
		By the composition estimate~\eqref{eq:composition}
		in Lemma~\ref{lem:product},
		\begin{align*}
			\delta_{s,\Rd}
			&=\norm{u_m}{B^s(\Rd)}
			+\norm{g(\sigma_m)}{B^s(\Rd)}
			+\norm{h(\sigma_m)}{B^s(\Rd)}\le C\mathcal Y_{\mathrm{lin},s,\Rd}(U_m).
		\end{align*}
		Consequently, by~\eqref{eq:whole-space-local-linear-absorbed}
		and~\eqref{eq:whole-space-bootstrap-assumption}, we obtain
		\begin{equation}\label{eq:whole-space-projected-energy-integral}
			\begin{aligned}
				&\mathcal Y_{\mathrm{lin},s,\Rd}(U_m(t))
				+\frac c2\int_0^t
				\mathcal K_{\mathrm{lin},s,\Rd}(U_m(\tau))\,\dd\tau\\
				&\quad\le
				\mathcal Y_{\mathrm{lin},s,\Rd}(U_m(0))
				+C_s\int_0^t
				\mathcal Y^2_{\mathrm{lin},s,\Rd}(U_m(\tau))
				\bigl(1+\mathcal Y_{\mathrm{lin},s,\Rd}(U_m(\tau))\bigr)
				\,\dd\tau\\
				&\quad\le
				\mathcal Y_{\mathrm{lin},s,\Rd}(U_m(0))
				+C_s(r+r^2)\int_0^t
				\mathcal Y_{\mathrm{lin},s,\Rd}(U_m(\tau))\,\dd\tau.
			\end{aligned}
		\end{equation}
		
		Gronwall's inequality gives
		\begin{align*}
			\mathcal Y_{\mathrm{lin},s,\Rd}(U_m(t))
			&\le
			\mathcal Y_{\mathrm{lin},s,\Rd}(U_m(0))
			e^{C_s(r+r^2)t}\le C_0Y_{s,\Rd}(0)e^{C_s(r+r^2)t}.
		\end{align*}
		Taking
		\[
		T_0:=\frac{\ln 2}{C_s(r+r^2)},
		\]
		we obtain, for every $0\le t\le\min\{T_*,T_0\}$,
		\[
		\mathcal Y_{\mathrm{lin},s,\Rd}(U_m(t))
		\le 2C_0Y_{s,\Rd}(0)
		\le 2C_0\varepsilon_{\mathrm{loc}}
		\le\frac r2.
		\]
		This improves~\eqref{eq:whole-space-bootstrap-assumption}.
		A continuity argument therefore yields
		\[
		\sup_{0\le t<\min\{T_m^*,T_0\}}
		\mathcal Y_{\mathrm{lin},s,\Rd}(U_m(t))
		\le 2C_0Y_{s,\Rd}(0)
		\le\frac r2.
		\]
		
		Suppose that $T_m^*\le T_0$.
		Since $B^s(\Rd)\hookrightarrow L^2(\Rd)$,
		\begin{align*}
			\sup_{0\le t<T_m^*}\|U_m(t)\|_{X_{m,\Rd}}
			&\le C\sup_{0\le t<T_m^*}
			\mathcal Y_{\mathrm{lin},s,\Rd}(U_m(t))\le CY_{s,\Rd}(0)<\infty.
		\end{align*}
		We can therefore extend $U_m$ beyond $T_m^*$, contradicting the maximality of $T_m^*$.
		Hence $T_m^*\ge T_0$.
		
		Consequently, all approximate solutions exist on the common
		time interval $[0,T_0]$ and satisfy
		\begin{align}\label{Thusday}
			\sup_{0\le t\le T_0}
			\mathcal Y_{\mathrm{lin},s,\Rd}(U_m(t))
			\le 2\mathcal Y_{\mathrm{lin},s,\Rd}(U_0).
		\end{align}
		Returning to the preceding energy inequality, we obtain
		\begin{align*}
			\frac c2\int_0^{T_0}
			\mathcal K_{\mathrm{lin},s,\Rd}(U_m(\tau))\,\dd\tau
			&\le \mathcal Y_{\mathrm{lin},s,\Rd}(U_0)
			+C_s(r+r^2)\int_0^{T_0}
			\mathcal Y_{\mathrm{lin},s,\Rd}(U_m(\tau))\,\dd\tau\\
			&\le \bigl(1+2C_s(r+r^2)T_0\bigr)
			\mathcal Y_{\mathrm{lin},s,\Rd}(U_0)\\
			&\le C\mathcal Y_{\mathrm{lin},s,\Rd}(U_0).
		\end{align*}
		Using~\eqref{eq:whole-space-local-dissipation-algebra},
		we further have
		\begin{align}\label{Thusday-2}
			\norm{\mathcal D_{s,\Rd}(u_m)}{L^2(0,T_0)}^2
			&\le C\int_0^{T_0}
			\mathcal Y_{\mathrm{lin},s,\Rd}(U_m(\tau))
			\mathcal K_{\mathrm{lin},s,\Rd}(U_m(\tau))\,\dd\tau\notag\\
			&\le C\sup_{0\le t\le T_0}
			\mathcal Y_{\mathrm{lin},s,\Rd}(U_m(t))
			\int_0^{T_0}
			\mathcal K_{\mathrm{lin},s,\Rd}(U_m(\tau))\,\dd\tau\notag\\
			&\le C\mathcal Y_{\mathrm{lin},s,\Rd}^2(U_0).
		\end{align}
		Using the norm equivalence in~\eqref{eq:whole-space-local-energy-comparison} with $q=s$,
		we combine~\eqref{Thusday} and~\eqref{Thusday-2} and take the supremum over $m$ to obtain
		\begin{equation}\label{eq:whole-space-projected-basic-bound}
			\sup_m\left(
			\sup_{0\le t\le T_0}
			\norm{U_m(t)}{B^s(\Rd)\times(B^s(\Rd))^d}
			+\norm{\mathcal D_{s,\Rd}(u_m)}{L^2(0,T_0)}
			\right)
			\le C\norm{U_0}{B^s(\Rd)\times(B^s(\Rd))^d}.
		\end{equation}

		\step{Step 3. Uniform higher-order bounds and the truncation residual}
		
		Lemma~\ref{lem:whole-space-local-high} and the blockwise $L^2(\Rd)$ contraction of $P_{m,\mathbb R^d}$ give, for each fixed $S>s$ on the same time interval,
		\begin{align}\label{Thusday-3}
			\sup_m\left(
			\sup_{0\le t\le T_0}\norm{U_m(t)}{B^S(\Rd)\times(B^S(\Rd))^d}
			+\norm{\mathcal D_{S,\mathbb R^d}(u_m)}{L^2(0,T_0)}
			\right)
			\le C_{T_0,S}
			\norm{U_0}{B^S(\Rd)\times(B^S(\Rd))^d}.
		\end{align}
		We rewrite~\eqref{eq:whole-space-projected-construction} as the symmetrized system
		with the truncation residual $\mathscr R_m$ as the forcing term,
		\begin{equation}\label{eq:whole-space-projected-residual-system}
			\left\{
			\begin{aligned}
				&\partial_t U_m+\mathscr N(U_m)=\mathscr R_m,\\[2pt]
				&\mathscr R_m:=(I-P_{m,\mathbb R^d})\mathscr N(U_m).
			\end{aligned}
			\right.
		\end{equation}
		%		The constant-coefficient linear terms commute with $P_{m,\mathbb R^d}$. Since $U_m$ belongs to the range
		%		of the projection, these terms contribute zero residual.
		
		For $m\ge2$ choose an integer $n\ge0$ such that $2^{n+1}\le m<2^{n+2}$. Since $(I-P_{m,\mathbb
			R^d})J_n=0$, the blockwise $L^2(\Rd)$ contraction of $I-P_{m,\mathbb R^d}$ and the tail estimate \eqref{eq:tail-r} for $J_n$ give
		\begin{align}\label{Thusday-4}
			\norm{(I-P_{m,\mathbb R^d})f}{B^{s-1}(\Rd)}
			\le C\norm{(I-J_n)f}{B^{s-1}(\Rd)}
			\le Cm^{-1}\norm f{B^s(\Rd)}.
		\end{align}
		On the other hand, Lemmas~\ref{lem:product} and~\ref{lem:viscosity-lower} give
		\[
		\begin{aligned}
			&\norm{\mathscr N(U_m)}
			{L^1(0,T_0;B^s(\Rd)\times(B^s(\Rd))^d)}\\
			&\quad\le
			C\left(
			1+\norm{U_m}{C([0,T_0];B^s(\Rd)\times(B^s(\Rd))^d)}
			\right)\\
			&\qquad\quad\times
			\left(
			T_0\norm{U_m}{C([0,T_0];B^{s+1}(\Rd)\times(B^{s+1}(\Rd))^d)}
			+\sqrt{T_0}\,
			\norm{\mathcal D_{s+1,\mathbb R^d}(u_m)}{L^2(0,T_0)}
			\right).
		\end{aligned}
		\]
		Taking $S=s+1$ in the higher-order bound~\eqref{Thusday-3} and using~\eqref{Thusday-4}, we obtain
		\begin{equation}\label{eq:whole-space-projected-residual}
			\norm{\mathscr R_m}
			{L^1(0,T_0;B^{s-1}(\Rd)\times(B^{s-1}(\Rd))^d)}
			\le C_{T_0,U_0}m^{-1}\longrightarrow0.
		\end{equation}
		The constant in the residual convergence estimate may depend on the higher-order norms of the fixed
		initial data. The common existence time $T_0$ is independent of these norms.
		
		\step{Step 4. The whole-space Cauchy sequence and the limit solution}
		
		By~\eqref{eq:whole-space-projected-basic-bound} and~\eqref{eq:sound-equivalence}, choosing
		$\varepsilon_{\mathrm{loc}}$ sufficiently small ensures that both $U_m$ and $U_n$ satisfy
		the smallness condition of Lemma~\ref{lem:whole-space-residual-stability}.
		We apply this lemma with
		\[
		\begin{aligned}
			U_{0,1}&=P_{m,\Rd}U_0, & (F_1,G_1)&=\mathscr R_m,\\
			U_{0,2}&=P_{n,\Rd}U_0, & (F_2,G_2)&=\mathscr R_n.
		\end{aligned}
		\]
		By the cutoff tail estimate~\eqref{Thusday-4} and~\eqref{eq:whole-space-projected-residual}, the right-hand side
		of~\eqref{eq:whole-space-residual-stability-total} tends to zero as $m,n\to\infty$.
		Hence $\{U_m\}$ is Cauchy in $C([0,T_0];B^{s-1}(\Rd)\times(B^{s-1}(\Rd))^d)$.
		Interpolating with the uniform $B^{s+1}(\Rd)$ bound obtained by taking $S=s+1$ in~\eqref{Thusday-3} gives
		\[
		\begin{aligned}
			&\norm{U_m-U_n}{C([0,T_0];B^s(\Rd)\times(B^s(\Rd))^d)}\\
			&\quad\le
			C\norm{U_m-U_n}
			{C([0,T_0];B^{s-1}(\Rd)\times(B^{s-1}(\Rd))^d)}^{1/2}
			\norm{U_m-U_n}
			{C([0,T_0];B^{s+1}(\Rd)\times(B^{s+1}(\Rd))^d)}^{1/2}
			\longrightarrow0.
		\end{aligned}
		\]
		For each fixed $S>s$, the same interpolation argument with the uniform $B^{S+1}(\Rd)$
		bound from~\eqref{Thusday-3} gives strong convergence of $U_m$ to $U=(\sigma,u)$ in
		$C([0,T_0];B^S(\Rd)\times(B^S(\Rd))^d)$.
		
		Since $\mathscr R_m\to0$ by~\eqref{eq:whole-space-projected-residual}, we can pass
		to the limit term by term in system \eqref{eq:whole-space-projected-residual-system} to obtain the symmetrized system~\eqref{eq:symmetric}.
		The limit $U$ thus has the smoothness asserted in Lemma~\ref{lem:whole-space-smooth-local-existence}.
		
		%		对任意固定的 $S>s$，利用更高阶范数的一致界作插值，同样可得近似解在
		%		$C([0,T_0];B^S(\Rd))$ 中强收敛。因此，极限解 $U=(\sigma,u)$ 具有所述的光滑性。
		%		在近似方程中逐项取极限，即得对称化方程组~\eqref{eq:symmetric}。

		\step{Step 4-1. Convergence on finitely many frequency blocks}
		
		Take $q=s$ or any fixed $q=S>s$. For an integer $J\ge0$, truncate \eqref{eq:dissipation} using the weights in \eqref{eq:all-output-block-weights}.
		With the componentwise sum defining the vector Besov norm, set
		%		\[
		%		\mathcal D^{(J)}_{q,\mathbb R^d}(v)
		%		=\sum_{j=-1}^{J}\omega_j(q)\sum_{\ell=1}^{d}
		%		\left(\sqrt a\,\|\Lambda^\alpha\Delta_j v^\ell\|_{L^2(\Rd)}
		%		+\sqrt b\,\|\Lambda^\alpha\Delta_j(\mathbb Q v)^\ell\|_{L^2(\Rd)}\right).
		%		\]
		\[
		\mathcal D^{(J)}_{q,\mathbb R^d}(v)
		=\sum_{j=-1}^{J}\omega_j(q)
		\left(
		\sqrt a\,\|\Lambda^\alpha\Delta_j v\|_{L^2(\Rd)}
		+\sqrt b\,\|\Lambda^\alpha\Delta_j\mathbb Q v\|_{L^2(\Rd)}
		\right).
		\]
		%		The lowest block $j=-1$ has weight $1$ and retains the multiplier $\Lambda^\alpha$.
		The strong convergence in $C([0,T_0];B^s(\Rd))$ proved above gives 
		\begin{align}\label{sunday-2}
			\sup_{0\le t\le T_0}\|\Delta_j\bigl(\sigma_m(t)-\sigma(t)\bigr)\|_{L^2(\Rd)}\to0,
			\sup_{0\le t\le T_0}\|\Delta_j\bigl(u_m(t)-u(t)\bigr)\|_{L^2(\Rd)}\to0,
		\end{align} for each fixed $j\ge-1$.
		Using the Fourier transform, it is easy to show that
		\begin{align}\label{sunday-3}
			\|\Lambda^\alpha\Delta_j\bigl(u_m(t)-u(t)\bigr)\|_{L^2(\Rd)}
			+\|\Lambda^\alpha\mathbb Q\Delta_j\bigl(u_m(t)-u(t)\bigr)\|_{L^2(\Rd)}
			\le C_j\|\Delta_j\bigl(u_m(t)-u(t)\bigr)\|_{L^2(\Rd)}.
		\end{align}
		Summing over the finitely many blocks for a fixed $J$ yields
		\begin{align}\label{sunday-4}
			&\sup_{0\le t\le T_0}
			\left|\mathcal D^{(J)}_{q,\Rd}(u_m(t))
			-\mathcal D^{(J)}_{q,\Rd}(u(t))\right|\notag\\
			&=\sup_{0\le t\le T_0}
			\Biggl|\sum_{j=-1}^{J}\omega_j(q)
			\left(
			\sqrt a\,\|\Lambda^\alpha\Delta_j u_m\|_{L^2(\Rd)}
			+\sqrt b\,\|\Lambda^\alpha\Delta_j\mathbb Q u_m\|_{L^2(\Rd)}
			\right)\notag\\
			&\qquad\quad
			-\sum_{j=-1}^{J}\omega_j(q)
			\left(
			\sqrt a\,\|\Lambda^\alpha\Delta_j u\|_{L^2(\Rd)}
			+\sqrt b\,\|\Lambda^\alpha\Delta_j\mathbb Q u\|_{L^2(\Rd)}
			\right)\Biggr|\notag\\
			&\le\sup_{0\le t\le T_0}
			\Biggl|\sum_{j=-1}^{J}\omega_j(q)
			\Bigl[
			\sqrt a\left(
			\|\Lambda^\alpha\Delta_j u_m\|_{L^2(\Rd)}
			-\|\Lambda^\alpha\Delta_j u\|_{L^2(\Rd)}
			\right)\notag\\
			&\qquad\qquad\qquad
			+\sqrt b\left(
			\|\Lambda^\alpha\Delta_j\mathbb Q u_m\|_{L^2(\Rd)}
			-\|\Lambda^\alpha\Delta_j\mathbb Q u\|_{L^2(\Rd)}
			\right)
			\Bigr]\Biggr|\notag\\
			&\le\sup_{0\le t\le T_0}
			\sum_{j=-1}^{J}\omega_j(q)
			\Bigl(
			\sqrt a\,\|\Lambda^\alpha\Delta_j(u_m-u)\|_{L^2(\Rd)}
			+\sqrt b\,\|\Lambda^\alpha\Delta_j\mathbb Q(u_m-u)\|_{L^2(\Rd)}
			\Bigr)\notag\\
			&\le\sup_{0\le t\le T_0}
			\sum_{j=-1}^{J}\omega_j(q)C_j
			\|\Delta_j(u_m(t)-u(t))\|_{L^2(\Rd)}
			\longrightarrow0
			\qquad(m\to\infty),
		\end{align}
		where we have used the triangle inequality, \eqref{sunday-2}, and \eqref{sunday-3}.
		\step{Step 4-2. Fatou's lemma in time and removal of the block cutoff}
		
		%		First sum the spatial block norms, then square the sum and integrate in time. 
		For fixed $J$, using \eqref{sunday-4}, Fatou's lemma and
		$\mathcal D^{(J)}_{q,\mathbb R^d}(u_m)\le\mathcal D_{q,\mathbb R^d}(u_m)$, we have
		\[
		\begin{aligned}
			\int_0^{T_0}\!\bigl[\mathcal D^{(J)}_{q,\mathbb R^d}(u(t))\bigr]^2\dd t
			&\le \liminf_{m\to\infty}\int_0^{T_0}\!
			\bigl[\mathcal D^{(J)}_{q,\mathbb R^d}(u_m(t))\bigr]^2\dd t\le \liminf_{m\to\infty}\int_0^{T_0}\!
			\mathcal D^2_{q,\mathbb R^d}(u_m(t))\dd t .
		\end{aligned}
		\]
		All terms are nonnegative. By \eqref{eq:besov-norm} and \eqref{eq:dissipation},
		$\mathcal D^{(J)}_{q,\mathbb R^d}(u(t))\uparrow\mathcal D_{q,\mathbb R^d}(u(t))$.
		Letting $J\to\infty$ and applying the monotone convergence theorem yields
		\begin{align}\label{sunday-5}
			\|\mathcal D_{q,\mathbb R^d}(u)\|_{L^2(0,T_0)}
			\le \liminf_{m\to\infty}
			\|\mathcal D_{q,\mathbb R^d}(u_m)\|_{L^2(0,T_0)}.
		\end{align}
		
		\step{Step 4-3. Lower semicontinuity of the energy and the $B^s(\Rd)$ estimate}
		
		Define
		\[
		\mathcal Y^{(J)}_{\mathrm{lin},q,\Rd}(U(t))
		:=\sum_{j=-1}^{J}\omega_j(q)
		\left(
		\|\Delta_j\sigma(t)\|_{L^2(\Rd)}^2
		+\|\Delta_j u(t)\|_{L^2(\Rd)}^2
		\right)^{\frac12}.
		\]
		Then, using the reverse triangle inequality
		and \eqref{sunday-2},
		we have
		\begin{align*}
			&\sup_{0\le t\le T_0}
			\left|\mathcal Y^{(J)}_{\mathrm{lin},q,\Rd}(U_m(t))
			-\mathcal Y^{(J)}_{\mathrm{lin},q,\Rd}(U(t))\right|\\
			&=\sup_{0\le t\le T_0}
			\Biggl|\sum_{j=-1}^{J}\omega_j(q)
			\left(
			\|\Delta_j\sigma_m(t)\|_{L^2(\Rd)}^2
			+\|\Delta_j u_m(t)\|_{L^2(\Rd)}^2
			\right)^{\frac12}\\
			&\qquad\quad
			-\sum_{j=-1}^{J}\omega_j(q)
			\left(
			\|\Delta_j\sigma(t)\|_{L^2(\Rd)}^2
			+\|\Delta_j u(t)\|_{L^2(\Rd)}^2
			\right)^{\frac12}\Biggr|\\
			&\le\sup_{0\le t\le T_0}
			\sum_{j=-1}^{J}\omega_j(q)
			\Bigl(
			\|\Delta_j(\sigma_m(t)-\sigma(t))\|_{L^2(\Rd)}^2\\
			&\qquad\qquad\qquad\qquad
			+\|\Delta_j(u_m(t)-u(t))\|_{L^2(\Rd)}^2
			\Bigr)^{\frac12}\\
			&\longrightarrow0
			\qquad(m\to\infty).
		\end{align*}
		Consequently,
		\begin{align*}
			\sup_{0\le t\le T_0}\mathcal Y^{(J)}_{\mathrm{lin},q,\Rd}(U(t))
			&\le\liminf_{m\to\infty}
			\sup_{0\le t\le T_0}\mathcal Y^{(J)}_{\mathrm{lin},q,\Rd}(U_m(t))\le\liminf_{m\to\infty}
			\sup_{0\le t\le T_0}\mathcal Y_{\mathrm{lin},q,\Rd}(U_m(t)).
		\end{align*}
		Letting $J\to\infty$, we obtain
		\begin{align}\label{sunday-6}
			\sup_{0\le t\le T_0}\mathcal Y_{\mathrm{lin},q,\Rd}(U(t))
			\le\liminf_{m\to\infty}
			\sup_{0\le t\le T_0}\mathcal Y_{\mathrm{lin},q,\Rd}(U_m(t)).
		\end{align}
		
		%		For each finite partial sum defining $\mathcal Y_{\mathrm{lin},q,\Rd}$ in \eqref{eq:whole-space-local-block-energy}, the convergence of the blocks of $U_m$ to those of $U$ is uniform in time.
		%		Passing to the limit in $m$ and then increasing the number of blocks gives
		%		\[
		%		\sup_{0\le t\le T_0} \mathcal Y_{\mathrm{lin},q,\Rd}(U(t))
		%		\le \liminf_{m\to\infty}\sup_{0\le t\le T_0}\mathcal Y_{\mathrm{lin},q,\Rd}(U_m(t)).
		%		\]
		
		The embedding $B^s(\Rd)\hookrightarrow L^\infty(\Rd)$ and smoothness of $R$ give uniform convergence $R(\sigma_m)\to R(\sigma)$ on $[0,T_0]\times\mathbb R^d$.
		By Step~2 all $R(\sigma_m)$ take their values in a common compact subinterval of $I_0$, so $R(\sigma(t,x))\in I_0$.
		On this interval, \eqref{eq:whole-space-local-energy-comparison} and \eqref{eq:sound-equivalence} give
		$\mathcal Y_{\mathrm{lin},s,\Rd}(U(t))\simeq Y_{s,\mathbb R^d}(t)$, also at $t=0$. Then, for $q=s$, combine \eqref{sunday-5}, \eqref{sunday-6} with \eqref{eq:whole-space-projected-basic-bound}, we can prove \eqref{eq:whole-space-smooth-local-total}.
		
		\step{Step 5. Higher-order estimates for the limit solution}
		
		For $q=S>s$, we apply~\eqref{sunday-5} and~\eqref{sunday-6} to the uniform
		higher-order bound~\eqref{Thusday-3} obtained from~\eqref{eq:whole-space-local-high-total} in Step~3.
		By \eqref{eq:whole-space-local-energy-comparison} and the higher-order version of~\eqref{eq:sound-equivalence},
		the $B^S(\Rd)$ norms of the limit solution and the initial data are equivalent to $Y_{S,\mathbb R^d}(t)$ and $Y_{S,\mathbb R^d}(0)$, respectively.
		This proves \eqref{eq:whole-space-smooth-local-high-bound}.
		
		\step{Step 6. Uniqueness}
		
		Choose $\varepsilon_{\mathrm{loc}}$ so that~\eqref{eq:whole-space-smooth-local-total}
		gives $\sup_{0\le t\le T_0}Y^{(1)}_{s,\Rd}(t)\le m_1/2$ for the constructed solution $U_1$.
		Let $U_2$ be another smooth solution on $[0,T_0]$ with the same initial data and set
		\[
		t_*:=\sup\left\{t\in[0,T_0]\;\middle|\;
		\sup_{0\le\tau\le t}Y^{(2)}_{s,\Rd}(\tau)\le m_1\right\}.
		\]
		Since $Y^{(2)}_{s,\Rd}(0)=Y^{(1)}_{s,\Rd}(0)\le m_1/2$, continuity gives $t_*>0$
		and ensures that~\eqref{Wednesday-8} holds on $[0,t_*]$.
		Applying~\eqref{eq:whole-space-residual-stability-total} with zero forcing yields
		$U_1=U_2$ on $[0,t_*]$. Hence
		\[
		\sup_{0\le\tau\le t_*}Y^{(2)}_{s,\Rd}(\tau)
		=\sup_{0\le\tau\le t_*}Y^{(1)}_{s,\Rd}(\tau)
		\le \frac{m_1}{2}<m_1.
		\]
		If $t_*<T_0$, continuity would give $Y^{(2)}_{s,\Rd}(t)<m_1$ on $[0,t_*+\delta]$
		for some $\delta\in(0,T_0-t_*]$, contradicting the definition of $t_*$.
		Thus $t_*=T_0$ and $U_1=U_2$ on $[0,T_0]$.
	\end{proof}
	
	\begin{lemma}[Whole-space global continuation for smoothed initial data]
		\label{lem:whole-space-smoothed-global}
		There exists a sufficiently small constant $\varepsilon_*>0$ such that if
		\begin{equation}\label{eq:whole-space-smoothed-global-smallness}
			Y_{s,\Rd}(0)
			\le\varepsilon_*,
		\end{equation}
		then for each set of initial data $U_{0,N}$ constructed in
		Lemma~\ref{lem:whole-space-data-approximation}, the local solution of
		Lemma~\ref{lem:whole-space-smooth-local-existence} extends uniquely to a global smooth solution
		$U_N=(\sigma_N,u_N)$ with $\rho_N=R(\sigma_N)$.
		
		All $\rho_N$ take values in a common fixed compact subinterval of $I_0$, and the following global estimate holds uniformly in $N$:
		\begin{equation}
			\begin{aligned}
				\sup_{N\ge0}\Bigg\{
				&\sup_{t\ge0}
				\left(
				\|\rho_N(t)-\bar\rho\|_{B^s(\Rd)}
				+\|u_N(t)\|_{B^s(\Rd)}
				\right)^2\\
				&+\int_0^\infty
				\left[
				\|\nabla\sigma_N(t)\|_{B^{s-1}(\Rd)}^2
				+\mathcal D^2_{s,\mathbb R^d}(u_N(t))
				\right]\dd t
				\Bigg\}
				\le CY^2_{s,\Rd}(0).
			\end{aligned}
			\label{eq:whole-space-smoothed-global-bound}
		\end{equation}
		Moreover, for every finite $T>0$ and every $\theta\ge0$,
		\begin{equation}
			\|U_N\|_{C([0,T];B^{s+\theta}(\Rd))}
			+\|\mathcal D_{s+\theta,\mathbb R^d}(u_N)\|_{L^2(0,T)}
			\le C_{T,\theta}2^{N\theta}Y_{s,\Rd}(0).
			\label{eq:whole-space-smoothed-high-bound}
		\end{equation}
		where $C_{T,\theta}$ is independent of $N$ and the smallness threshold
		$\varepsilon_*$ for the $B^s(\Rd)$ norm of the initial perturbation
		is independent of $\theta$.
	\end{lemma}
	
	\begin{proof}
		\step{Step 1. Small initial data and local existence}
		Let $C_{\mathrm{ap}}\ge1$ be the constant in~\eqref{eq:whole-space-total-apriori-bound}.
		Choose $0<m_*\le\min\{\varepsilon_{\mathrm{loc}},\varepsilon_1,m_0,m_1\}$
		so small that $Y_{s,\Rd}\le m_*$ ensures~\eqref{eq:sound-equivalence} and, by Lemma~\ref{lem:bernstein},
		$\rho(x)\in I_1$ for all $x\in\Rd$, where $I_1\Subset\operatorname{int}I_0$ is a fixed compact interval.
		Choose $\varepsilon_*>0$ such that
		\[
		\varepsilon_*\le\varepsilon_{\mathrm{app}},
		\qquad
		\sqrt{C_{\mathrm{ap}}}\,C_{\mathrm{app}}\varepsilon_*
		\le\frac{m_*}{4}.
		\]
		Fix $N\ge0$. By~\eqref{eq:whole-space-smoothed-global-smallness} and
		Lemma~\ref{lem:whole-space-data-approximation}, $U_{0,N}$ is smooth and
		\[
		\|\rho_{0,N}-\bar\rho\|_{B^s(\Rd)}+\|u_{0,N}\|_{B^s(\Rd)}
		\le C_{\mathrm{app}}Y_{s,\Rd}(0)
		\le\frac{m_*}{4}<\varepsilon_{\mathrm{loc}}.
		\]
		Lemma~\ref{lem:whole-space-smooth-local-existence} gives a unique local smooth solution
		$U_N=(\sigma_N,u_N)$ of~\eqref{eq:symmetric} with $U_N(0)=U_{0,N}$.
		
		\step{Step 2. Maximal existence time}
		Let $[0,T_N^*)$ be the maximal interval of smooth existence of $U_N$.
		Suppose for contradiction that $T_N^*<\infty$. Set $\rho_N=R(\sigma_N)$ and
		\[
		Y^{(N)}_{s,\Rd}(t):=\|\rho_N(t)-\bar\rho\|_{B^s(\Rd)}
		+\|u_N(t)\|_{B^s(\Rd)}.
		\]
		
		\step{Step 3. Propagation of smallness}
		Since $Y^{(N)}_{s,\Rd}(0)\le m_*/4$, continuity gives
		\[
		t_N:=\sup\left\{t\in[0,T_N^*)\;\middle|\;
		\sup_{0\le\tau\le t}Y^{(N)}_{s,\Rd}(\tau)\le m_*\right\}>0.
		\]
		For every $0<t<t_N$, we have $\rho_N\in I_1$ on $[0,t]\times\Rd$, so
		$(\rho_N,u_N)$ solves~\eqref{eq:model} there. Since $m_*\le\varepsilon_1$,
		\eqref{eq:whole-space-total-apriori-bound} in Lemma~\ref{lem:whole-space-high-frequency-energy}
		and~\eqref{eq:whole-space-approximation-smallness} yield
		\[
		\sup_{0\le\tau\le t}Y^{(N)}_{s,\Rd}(\tau)
		\le\sqrt{C_{\mathrm{ap}}}\,Y^{(N)}_{s,\Rd}(0)
		\le\sqrt{C_{\mathrm{ap}}}\,C_{\mathrm{app}}Y_{s,\Rd}(0)
		\le\frac{m_*}{4}.
		\]
		If $t_N<T_N^*$, continuity would give some $\delta>0$ such that
		\[
		t_N+\delta<T_N^*,\qquad
		\sup_{0\le\tau\le t_N+\delta}Y^{(N)}_{s,\Rd}(\tau)<m_*,
		\]
		contradicting the definition of $t_N$. Hence $t_N=T_N^*$.
		
		\step{Step 4. Global continuation}
		By Step~3,
		\[
		\sup_{0\le t<T_N^*}Y^{(N)}_{s,\Rd}(t)\le\frac{m_*}{4}<\varepsilon_{\mathrm{loc}}.
		\]
		Lemma~\ref{lem:whole-space-smooth-local-existence} gives a uniform lifespan $\tau_0>0$
		for solutions starting from $U_N(t_0)$ at any $t_0\in[0,T_N^*)$, independently
		of the higher-order norms of $U_N(t_0)$. Choose $t_0$ so that
		\[
		0<T_N^*-t_0<\tau_0.
		\]
		By uniqueness, the solution on $[t_0,t_0+\tau_0]$ agrees with $U_N$ on $[t_0,T_N^*)$.
		It thus extends $U_N$ beyond $T_N^*$, contradicting maximality.
		Hence $T_N^*=\infty$ for every $N\ge0$.
		
		The argument in Step~3 applies on every finite interval, uniformly in $N$.
		Letting $T\to\infty$ in~\eqref{eq:whole-space-total-apriori-bound} and using
		\eqref{eq:whole-space-approximation-smallness} and monotone convergence gives
		\eqref{eq:whole-space-smoothed-global-bound}. This also gives
		\eqref{eq:whole-space-smoothed-high-bound} for $\theta=0$ by~\eqref{eq:sound-equivalence}.
		For $\theta>0$, apply~\eqref{eq:whole-space-local-high-total} with $S=s+\theta$.
		By~\eqref{eq:whole-space-smoothed-global-bound}, the exponential factor is bounded
		independently of $N$ on each finite interval. Thus~\eqref{eq:whole-space-approximation-high}
		yields~\eqref{eq:whole-space-smoothed-high-bound}.
	\end{proof}
	
	\begin{remark}
		The a priori estimate \eqref{eq:whole-space-total-apriori-bound} used for continuation is uniform in the length of the time interval, so the constant in \eqref{eq:whole-space-smoothed-global-bound} is independent of time.
		The constants $C_{T,\theta}$ and $C_T$ in the higher-order estimates and subsequent comparisons may depend on the finite time $T$.
		%		```latex
		%		用于延拓解的先验估计 \eqref{eq:whole-space-total-apriori-bound} 中的常数与时间区间的长度无关，
		%		因此 \eqref{eq:whole-space-smoothed-global-bound} 中的常数也与时间无关。
		%		高阶估计及后续比较估计中的常数 $C_{T,\theta}$ 和 $C_T$ 则可以依赖于所取的有限终止时刻 $T$。
		%		```
	\end{remark}
	
	\subsection{Strong convergence on the whole space via a two-scale Bona--Smith estimate}
	\label{subsec:whole-space-data-and-limit}
	
	In this subsection, we prove that the global approximate solutions $U_N$ converge strongly
	in $C([0,T];B^s(\Rd))$ for every $T>0$. Passing to the limit yields a global strong solution
	for the original initial data.
	%	Lemma~\ref{lem:whole-space-BS-estimate} controls differences of solutions in $B^s$ using initial differences in both $B^s$ and $B^{s-1}$. The $2^{-N}$ gain in the $B^{s-1}$ error offsets the factor $2^N$ in this comparison.
	%	Lemma~\ref{lem:whole-space-BS-estimate} then bounds $\|U_M-U_N\|_{C([0,T];B^s(\Rd))}$ by $C_T\tau_{N,\Rd}$ for $M\ge N$. The initial tail $\tau_{N,\Rd}$ tends to zero, giving strong convergence on every finite interval.
	%	Lemma~\ref{lem:whole-space-limit} identifies the limit as the unique global strong solution for the given small data and proves the global bound.
	%	Lemma~\ref{lem:whole-space-continuity} proves continuous dependence in $B^s(\Rd)$ and persistence of higher regularity under the same $B^s(\Rd)$ smallness condition.
	
	\begin{lemma}[Strong convergence of the smooth approximations]
		\label{lem:whole-space-BS-estimate}
		Let $\{U_N\}_{N\ge0}$ be the sequence of global smooth solutions obtained in
		Lemma~\ref{lem:whole-space-smoothed-global}. There exists
		\[
		U=(\sigma,u)\in C\bigl([0,\infty);B^s(\Rd)\times(B^s(\Rd))^d\bigr)
		\]
		such that, for every finite $T>0$,
		\[
		U_N\longrightarrow U\quad\text{in }C\bigl([0,T];B^s(\Rd)\times(B^s(\Rd))^d\bigr),
		\qquad
		\|\mathcal D_{s,\Rd}(u_N-u)\|_{L^2(0,T)}\longrightarrow0.
		\]
	\end{lemma}
	
	\begin{proof}
		\step{Step 1. Bona--Smith comparison}
		Fix $T>0$ and integers $M\ge N\ge0$. By~\eqref{eq:whole-space-smoothed-global-bound},
		\eqref{eq:sound-equivalence}, and the Besov embedding, for sufficiently small $\varepsilon_*$
		the pair $U_M,U_N$ satisfies~\eqref{Wednesday-8} and $h(\sigma_M)$
		satisfies~\eqref{eq:whole-space-local-coefficient-smallness}. We first prove
		\begin{equation}
			\begin{aligned}
				&\|U_M-U_N\|_{C([0,T];B^s(\Rd))}
				+\|\mathcal D_{s,\mathbb R^d}(u_M-u_N)\|_{L^2(0,T)}\\
				&\qquad\le
				C_T\left(
				\|U_{0,M}-U_{0,N}\|_{B^s(\Rd)}
				+2^N\|U_{0,M}-U_{0,N}\|_{B^{s-1}(\Rd)}
				\right),
			\end{aligned}
			\label{eq:whole-space-BS-estimate}
		\end{equation}
		where $C_T$ is independent of $M$ and $N$.
		
		It is easy to find that
		$U_M-U_N$ satisfies~\eqref{eq:whole-space-local-linear-system} with coefficients
		$u_M$, $g(\sigma_M)$, and $h(\sigma_M)$ and forcing terms
		\begin{align*}
			F_{M,N}
			&=-(u_M-u_N)\cdot\nabla\sigma_N
			-\bigl(g(\sigma_M)-g(\sigma_N)\bigr)\,\diver u_N,\\
			G_{M,N}
			&=-(u_M-u_N)\cdot\nabla u_N
			-\bigl(g(\sigma_M)-g(\sigma_N)\bigr)\,\nabla\sigma_N-\bigl(h(\sigma_M)-h(\sigma_N)\bigr)\,\LL_\alpha u_N.
		\end{align*}
		By Lemma~\ref{lem:viscosity-lower} and the Besov embedding,
		\[
		\|\LL_\alpha u_N\|_{B^s(\Rd)}
		\le C\mathcal D_{s+1,\mathbb R^d}(u_N),
		\qquad
		\|\LL_\alpha u_N\|_{L^\infty(\Rd)}
		\le C\mathcal D_{s,\mathbb R^d}(u_N).
		\]
		Thus, the viscous difference term satisfies
		\begin{equation}\label{Saturday}
			\begin{aligned}
				\|\bigl(h(\sigma_M)-h(\sigma_N)\bigr)\,\LL_\alpha u_N\|_{B^s(\Rd)}
				&\le C\mathcal D_{s+1,\Rd}(u_N)\|U_M-U_N\|_{B^{s-1}(\Rd)}\\
				&\quad+C\mathcal D_{s,\Rd}(u_N)\|U_M-U_N\|_{B^s(\Rd)}.
			\end{aligned}
		\end{equation}
		Combining the product and composition estimates in Lemma~\ref{lem:product}
		with~\eqref{Saturday}, we obtain
		\begin{subequations}
			\begin{equation}\label{eq:whole-space-BS-forcing}
				\begin{aligned}
					&H_{s,\Rd}=\|F_{M,N}\|_{B^s(\Rd)}+\|G_{M,N}\|_{B^s(\Rd)}\\
					&\quad\le C\bigl(\|U_N\|_{B^{s+1}(\Rd)}
					+\mathcal D_{s+1,\Rd}(u_N)\bigr)\|U_M-U_N\|_{B^{s-1}(\Rd)}\\
					&\qquad+C\bigl(\|U_N\|_{B^s(\Rd)}
					+\mathcal D_{s,\Rd}(u_N)\bigr)\|U_M-U_N\|_{B^s(\Rd)}.
				\end{aligned}
			\end{equation}
			Only $U_N$ is differentiated in $F_{M,N}$ and $G_{M,N}$.
			By~\eqref{eq:whole-space-smoothed-high-bound} with $\theta=1$ and the
			Cauchy--Schwarz inequality in time,
			\[
			\int_0^T\bigl(\|U_N(t)\|_{B^{s+1}(\Rd)}+\mathcal D_{s+1,\Rd}(u_N(t))\bigr)\dd t
			\le C_T2^NY_{s,\Rd}(0).
			\]
			By~\eqref{eq:whole-space-residual-stability-total} in
			Lemma~\ref{lem:whole-space-residual-stability} with zero external forcing,
			\[
			\sup_{0\le t\le T}\|U_M(t)-U_N(t)\|_{B^{s-1}(\Rd)}
			\le C_T\|U_{0,M}-U_{0,N}\|_{B^{s-1}(\Rd)}.
			\]
			Integrating~\eqref{eq:whole-space-BS-forcing} over $[0,t]$ and using the product
			of these two bounds for the first term, we obtain, for $0\le t\le T$,
			\begin{equation}\label{eq:whole-space-BS-forcing-integral}
				\begin{aligned}
					\int_0^t H_{s,\Rd}(\tau)\,\dd\tau
					&\le C_T2^N\|U_{0,M}-U_{0,N}\|_{B^{s-1}(\Rd)}\\
					&\quad+C\int_0^t\bigl(\|U_N\|_{B^s(\Rd)}+\mathcal D_{s,\Rd}(u_N)\bigr)
					\|U_M-U_N\|_{B^s(\Rd)}\,\dd\tau.
				\end{aligned}
			\end{equation}
			For the coefficients $u_M$, $g(\sigma_M)$, and $h(\sigma_M)$,
			\eqref{eq:sound-equivalence} and~\eqref{eq:whole-space-smoothed-global-bound} give
			$\delta_{s,\Rd}+\delta_{s,\Rd}^2\le C\|U_M\|_{B^s(\Rd)}$.
			Applying~\eqref{eq:whole-space-local-linear-absorbed} in Lemma~\ref{lem:whole-space-local-linear}
			to $U_M-U_N$ with $q=s$ and using~\eqref{eq:whole-space-BS-forcing-integral}
			and~\eqref{eq:whole-space-local-energy-comparison}, we obtain
			\begin{equation}\label{eq:whole-space-BS-gronwall}
				\begin{aligned}
					&\mathcal Y_{\mathrm{lin},s,\Rd}(U_M(t)-U_N(t))
					+\frac c2\int_0^t\mathcal K_{\mathrm{lin},s,\Rd}(U_M-U_N)\,\dd\tau\\
					&\quad\le C_T\bigl(\|U_{0,M}-U_{0,N}\|_{B^s(\Rd)}
					+2^N\|U_{0,M}-U_{0,N}\|_{B^{s-1}(\Rd)}\bigr)\\
					&\qquad+C\int_0^t\bigl(\|U_M\|_{B^s(\Rd)}+\|U_N\|_{B^s(\Rd)}
					+\mathcal D_{s,\Rd}(u_N)\bigr)
					\mathcal Y_{\mathrm{lin},s,\Rd}(U_M-U_N)\,\dd\tau.
				\end{aligned}
			\end{equation}
			By~\eqref{eq:sound-equivalence} and~\eqref{eq:whole-space-smoothed-global-bound},
			\[
			\int_0^T\bigl(\|U_M\|_{B^s(\Rd)}+\|U_N\|_{B^s(\Rd)}
			+\mathcal D_{s,\Rd}(u_N)\bigr)\,\dd\tau
			\le C(T+\sqrt T)Y_{s,\Rd}(0).
			\]
			Dropping the nonnegative dissipation integral in~\eqref{eq:whole-space-BS-gronwall},
			we apply Gronwall's inequality to $\mathcal Y_{\mathrm{lin},s,\Rd}(U_M-U_N)$.
			Substituting the resulting bound back into~\eqref{eq:whole-space-BS-gronwall} gives
			\begin{equation}
				\begin{aligned}
					&\sup_{0\le t\le T}\mathcal Y_{\mathrm{lin},s,\Rd}(U_M(t)-U_N(t))
					+\int_0^T \mathcal K_{\mathrm{lin},s,\Rd}(U_M(t)-U_N(t))\dd t\\
					&\qquad\le
					C_T\bigl(\|U_{0,M}-U_{0,N}\|_{B^s(\Rd)}+2^N\|U_{0,M}-U_{0,N}\|_{B^{s-1}(\Rd)}\bigr).
				\end{aligned}
				\label{eq:whole-space-BS-energy-dissipation}
			\end{equation}
		\end{subequations}
		
		Finally, using the algebraic relation for the energy over all blocks,
		\[
		\mathcal D^2_{s,\mathbb R^d}(u_M-u_N)
		\le
		C \mathcal Y_{\mathrm{lin},s,\Rd}(U_M-U_N)
		\mathcal K_{\mathrm{lin},s,\Rd}(U_M-U_N),
		\]
		we obtain
		\[
		\begin{aligned}
			&\|\mathcal D_{s,\Rd}(u_M-u_N)\|_{L^2(0,T)}^2\\
			&\quad\le C\sup_{0\le t\le T}\mathcal Y_{\mathrm{lin},s,\Rd}(U_M(t)-U_N(t))
			\int_0^T \mathcal K_{\mathrm{lin},s,\Rd}(U_M(t)-U_N(t))\dd t\\
			&\quad\le C_T\bigl(\|U_{0,M}-U_{0,N}\|_{B^s(\Rd)}+2^N\|U_{0,M}-U_{0,N}\|_{B^{s-1}(\Rd)}\bigr)^2.
		\end{aligned}
		\]
		Together with the equivalence of the energy and Besov norms, this proves \eqref{eq:whole-space-BS-estimate}.
		
		\step{Step 2. Strong convergence}
		Combining~\eqref{eq:whole-space-BS-estimate} with the initial data estimate
		\eqref{eq:whole-space-approximation-pairwise}, we obtain
		\begin{equation}
			\begin{aligned}
				&\|U_M-U_N\|_{C([0,T];B^s(\Rd))}
				+\|\mathcal D_{s,\mathbb R^d}(u_M-u_N)\|_{L^2(0,T)}
				\le C_T\tau_{N,\mathbb R^d}.
			\end{aligned}
			\label{eq:whole-space-Cauchy}
		\end{equation}
		Since $\tau_{N,\Rd}\to0$ by Lemma~\ref{lem:whole-space-data-approximation},
		$\{U_N\}$ is Cauchy in $C([0,T];B^s(\Rd)\times(B^s(\Rd))^d)$.
		Completeness gives a strong limit $U=(\sigma,u)$ on $[0,T]$.
		The limits agree on overlapping intervals, so
		$U\in C\bigl([0,\infty);B^s(\Rd)\times(B^s(\Rd))^d\bigr)$.
		Fix $N$ and let $M\to\infty$ in~\eqref{eq:whole-space-Cauchy}.
		Applying the finite-block argument from Step~4 of the proof of
		Lemma~\ref{lem:whole-space-smooth-local-existence} to $u_M-u_N$ gives
		\begin{equation}
			\|U_N-U\|_{C([0,T];B^s(\Rd))}
			+\|\mathcal D_{s,\mathbb R^d}(u_N-u)\|_{L^2(0,T)}
			\le C_T\tau_{N,\mathbb R^d}.
			\label{eq:whole-space-approximation-solution-rate}
		\end{equation}
	\end{proof}
	
	\begin{lemma}[Uniqueness and global bounds for the limit]
		\label{lem:whole-space-limit}
		Let $U=(\sigma,u)$ be the limit in Lemma~\ref{lem:whole-space-BS-estimate}, and set $\rho=R(\sigma)$.
		Then $(\rho,u)$ is a global strong solution of~\eqref{eq:model} with the original initial data, and the
		density remains in a fixed compact subinterval of $I_0$. The solution is unique among strong solutions
		with the same initial data and locally finite dissipation.
		
		For every finite $T>0$,
		\[
		\begin{gathered}
			(\rho-\bar\rho,u)
			\in C\bigl([0,T];B^s(\Rd)\times(B^s(\Rd))^d\bigr),\\
			\partial_t\rho\in C([0,T];B^{s-1}(\Rd)),
			\qquad
			\partial_tu\in L^2(0,T;(B^{s-1}(\Rd))^d).
		\end{gathered}
		\]
		and we have the global estimate
		\begin{equation}
			{
				\sup_{t\ge0}Y^2_{s,\mathbb R^d}(t)
				+\int_0^\infty
				\left[
				\|\nabla\sigma(t)\|_{B^{s-1}(\Rd)}^2
				+\mathcal D^2_{s,\mathbb R^d}(u(t))
				\right]\dd t
				\le CY^2_{s,\Rd}(0).
			}
			\label{eq:whole-space-final-global-bound}
		\end{equation}
		where $C$ is independent of time.
	\end{lemma}
	
	\begin{proof}
		\step{Step 1. Passage to the limit in the symmetrized system}
		Fix $T>0$. Let $U_N=(\sigma_N,u_N)$ be the smooth solution in
		Lemma~\ref{lem:whole-space-smoothed-global} and set $\rho_N=R(\sigma_N)$.
		By~\eqref{eq:coefficients}, $\kappa(\sigma_N)=\bar c+g(\sigma_N)$ and
		$\rho_N^{-1}=\bar a+h(\sigma_N)$. Integrating~\eqref{eq:symmetric} in time gives,
		for $0\le t\le T$,
		\begin{equation}\label{eq:whole-space-approx-symmetric-integral}
			\left\{
			\begin{aligned}
				\sigma_N(t)-\sigma_{0,N}
				&=-\int_0^t\bigl[u_N\cdot\nabla\sigma_N
				+\kappa(\sigma_N)\diver u_N\bigr](\tau)\dd\tau,\\
				u_N(t)-u_{0,N}
				&=-\int_0^t\bigl[u_N\cdot\nabla u_N
				+\kappa(\sigma_N)\nabla\sigma_N
				+\rho_N^{-1}\LL_\alpha u_N\bigr](\tau)\dd\tau.
			\end{aligned}
			\right.
		\end{equation}
		
		Let $J\subset I_0$ be the compact interval containing the ranges of all $\rho_N$
		in Lemma~\ref{lem:whole-space-smoothed-global}.
		By~\eqref{eq:whole-space-approximation-solution-rate} and
		$B^s(\Rd)\hookrightarrow L^\infty(\Rd)$, $\sigma_N\to\sigma$ uniformly on
		$[0,T]\times\Rd$. Hence $\sigma\in\Psi(J)$ and $\rho=R(\sigma)\in J$ pointwise.
		By~\eqref{eq:composition-diff} and~\eqref{eq:whole-space-approximation-solution-rate},
		we have, in $C([0,T];B^s(\Rd))$,
		\begin{subequations}
			\begin{align}
				\rho_N-\bar\rho &\longrightarrow \rho-\bar\rho,
				\label{eq:whole-space-limit-density}\\
				\rho_N^{-1}-\bar a &\longrightarrow \rho^{-1}-\bar a,
				\label{eq:whole-space-limit-inverse-density}\\
				\kappa(\sigma_N)-\bar c &\longrightarrow \kappa(\sigma)-\bar c.
				\label{eq:whole-space-limit-sound-speed}
			\end{align}
		\end{subequations}
		Since $B^{s-1}(\Rd)$ is an algebra,~\eqref{eq:whole-space-approximation-solution-rate}
		and~\eqref{eq:whole-space-limit-sound-speed} yield, in $C([0,T];B^{s-1}(\Rd))$,
		\begin{subequations}
			\begin{align}
				u_N\cdot\nabla\sigma_N+\kappa(\sigma_N)\diver u_N
				&\longrightarrow u\cdot\nabla\sigma+\kappa(\sigma)\diver u,
				\label{eq:whole-space-limit-first-order-sigma}\\
				u_N\cdot\nabla u_N+\kappa(\sigma_N)\nabla\sigma_N
				&\longrightarrow u\cdot\nabla u+\kappa(\sigma)\nabla\sigma.
				\label{eq:whole-space-limit-first-order-u}
			\end{align}
			For the viscous term,~\eqref{eq:viscosity-lower}
			and~\eqref{eq:whole-space-approximation-solution-rate} give
			\begin{equation}\label{eq:whole-space-limit-viscosity}
				\|\LL_\alpha(u_N-u)\|_{L^2(0,T;B^{s-1}(\Rd))}
				\le C\|\mathcal D_{s,\Rd}(u_N-u)\|_{L^2(0,T)}
				\longrightarrow0.
			\end{equation}
			Writing
			\[
			\rho_N^{-1}\LL_\alpha u_N-\rho^{-1}\LL_\alpha u
			=(\rho_N^{-1}-\rho^{-1})\LL_\alpha u_N+\rho^{-1}\LL_\alpha(u_N-u),
			\]
			we deduce from~\eqref{eq:product}, \eqref{eq:viscosity-lower},
			and~\eqref{eq:whole-space-smoothed-global-bound} that
			\begin{equation}\label{eq:whole-space-limit-weighted-viscosity}
				\begin{aligned}
					&\|\rho_N^{-1}\LL_\alpha u_N-\rho^{-1}\LL_\alpha u\|_{L^2(0,T;B^{s-1}(\Rd))}\\
					&\quad\le C\|\rho_N^{-1}-\rho^{-1}\|_{C([0,T];B^s(\Rd))}
					+C\|\LL_\alpha(u_N-u)\|_{L^2(0,T;B^{s-1}(\Rd))}
					\longrightarrow0,
				\end{aligned}
			\end{equation}
			where the convergence follows from~\eqref{eq:whole-space-limit-inverse-density}
			and~\eqref{eq:whole-space-limit-viscosity}.
		\end{subequations}
		
		By~\eqref{eq:whole-space-limit-first-order-sigma} and~\eqref{eq:whole-space-limit-first-order-u},
		we have, uniformly for $0\le t\le T$ in $B^{s-1}(\Rd)$,
		\begin{subequations}
			\begin{align}
				\int_0^t\bigl[u_N\cdot\nabla\sigma_N+\kappa(\sigma_N)\diver u_N\bigr](\tau)\dd\tau
				&\longrightarrow \int_0^t\bigl[u\cdot\nabla\sigma+\kappa(\sigma)\diver u\bigr](\tau)\dd\tau,
				\label{eq:whole-space-limit-integral-sigma}\\
				\int_0^t\bigl[u_N\cdot\nabla u_N+\kappa(\sigma_N)\nabla\sigma_N\bigr](\tau)\dd\tau
				&\longrightarrow \int_0^t\bigl[u\cdot\nabla u+\kappa(\sigma)\nabla\sigma\bigr](\tau)\dd\tau.
				\label{eq:whole-space-limit-integral-u}
			\end{align}
			The Cauchy--Schwarz inequality in time and~\eqref{eq:whole-space-limit-weighted-viscosity} give
			\begin{equation}\label{eq:whole-space-limit-integral-weighted-viscosity}
				\begin{aligned}
					&\sup_{0\le t\le T}
					\left\|\int_0^t\bigl[\rho_N^{-1}\LL_\alpha u_N-\rho^{-1}\LL_\alpha u\bigr](\tau)\dd\tau
					\right\|_{B^{s-1}(\Rd)}\le\sqrt T\,\|\rho_N^{-1}\LL_\alpha u_N-\rho^{-1}\LL_\alpha u\|_{L^2(0,T;B^{s-1}(\Rd))}
					\longrightarrow0.
				\end{aligned}
			\end{equation}
		\end{subequations}
		Using~\eqref{eq:whole-space-approximation-rates}, \eqref{eq:whole-space-approximation-solution-rate},
		and~\eqref{eq:whole-space-limit-integral-sigma}--\eqref{eq:whole-space-limit-integral-weighted-viscosity},
		we let $N\to\infty$ in~\eqref{eq:whole-space-approx-symmetric-integral} to obtain
		\begin{equation}\label{eq:whole-space-limit-symmetric-integral}
			\left\{
			\begin{aligned}
				\sigma(t)-\sigma_0&=-\int_0^t\bigl[u\cdot\nabla\sigma+\kappa(\sigma)\diver u\bigr](\tau)\dd\tau,\\
				u(t)-u_0&=-\int_0^t\bigl[u\cdot\nabla u+\kappa(\sigma)\nabla\sigma
				+\rho^{-1}\LL_\alpha u\bigr](\tau)\dd\tau.
			\end{aligned}
			\right.
		\end{equation}
		
		\step{Step 2. Regularity of the time derivatives}
		By~\eqref{eq:whole-space-limit-first-order-sigma}, \eqref{eq:whole-space-limit-first-order-u},
		and~\eqref{eq:whole-space-limit-weighted-viscosity}, differentiating
		\eqref{eq:whole-space-limit-symmetric-integral} in the sense of distributions gives
		\begin{subequations}\label{eq:whole-space-limit-symmetric-system}
			\begin{align}
				\partial_t\sigma
				&=-u\cdot\nabla\sigma-\kappa(\sigma)\diver u
				\in C([0,T];B^{s-1}(\Rd)),
				\label{eq:whole-space-limit-sigma-time}\\
				\partial_tu
				&=-u\cdot\nabla u-\kappa(\sigma)\nabla\sigma-\rho^{-1}\LL_\alpha u
				\in L^2(0,T;(B^{s-1}(\Rd))^d).
				\label{eq:whole-space-limit-u-time}
			\end{align}
		\end{subequations}
		Set $r=s-1>d/2$. Since $T<\infty$, $L^2(0,T)\hookrightarrow L^1(0,T)$.
		Thus Lemma~\ref{lem:whole-space-BS-estimate}
		and~\eqref{eq:whole-space-limit-symmetric-system} imply, componentwise,
		\[
		\sigma,u\in C([0,T];B^r(\Rd))\cap W^{1,1}(0,T;B^r(\Rd)).
		\]
		
		\step{Step 3. Recovery of the original system}
		By~\eqref{eq:whole-space-approximation-solution-rate}, \eqref{eq:whole-space-limit-density},
		and~\eqref{eq:whole-space-limit-symmetric-integral},
		\[
		(\rho-\bar\rho,u)\in C\bigl([0,T];B^s(\Rd)\times(B^s(\Rd))^d\bigr),
		\qquad (\rho,u)|_{t=0}=(R(\sigma_0),u_0)=(\rho_0,u_0).
		\]
		By~\eqref{eq:sound} and~\eqref{eq:coefficients},
		$R'(\sigma)=\rho/c(\rho)$ and $\kappa(\sigma)=c(\rho)$.
		Since $B^s(\Rd)\hookrightarrow W^{1,\infty}(\Rd)$, the spatial chain rule gives
		$\nabla\rho=R'(\sigma)\nabla\sigma$.
		Applying Lemma~\ref{lem:chain} to $R(\sigma)-\bar\rho$
		and using~\eqref{eq:whole-space-limit-sigma-time}, we obtain
		\begin{subequations}\label{eq:whole-space-limit-model-system}
			\begin{equation}\label{eq:whole-space-limit-continuity}
				\begin{aligned}
					\partial_t\rho
					&=\frac{\rho}{c(\rho)}\,\partial_t\sigma
					=-\frac{\rho}{c(\rho)}\,u\cdot\nabla\sigma-\rho\diver u\\
					&=-u\cdot\nabla\rho-\rho\diver u
					=-\Div(\rho u)\in C([0,T];B^{s-1}(\Rd)).
				\end{aligned}
			\end{equation}
			Since $\rho\,\kappa(\sigma)\nabla\sigma=c(\rho)^2\nabla\rho=\nabla P(\rho)$,
			multiplying~\eqref{eq:whole-space-limit-u-time} by $\rho$ gives
			\begin{equation}\label{eq:whole-space-limit-velocity}
				\rho(\partial_tu+u\cdot\nabla u)+\nabla P(\rho)+\LL_\alpha u=0.
			\end{equation}
			By~\eqref{eq:whole-space-limit-continuity},
			$\rho-\bar\rho\in W^{1,1}(0,T;B^r(\Rd))$.
			Applying the product rule in Lemma~\ref{lem:chain} to $(\rho-\bar\rho)u$
			and using~\eqref{eq:whole-space-limit-continuity} and~\eqref{eq:whole-space-limit-velocity},
			we find
			\begin{equation}\label{eq:whole-space-limit-momentum}
				\begin{aligned}
					\partial_t(\rho u)+\Div(\rho u\otimes u)
					&=\rho(\partial_tu+u\cdot\nabla u)
					+u\bigl(\partial_t\rho+\Div(\rho u)\bigr)=-\nabla P(\rho)-\LL_\alpha u.
				\end{aligned}
			\end{equation}
		\end{subequations}
		Thus~\eqref{eq:whole-space-limit-continuity}, \eqref{eq:whole-space-limit-momentum},
		and~\eqref{eq:viscosity} show that $(\rho,u)$ solves~\eqref{eq:model}.
		
		\step{Step 4. Uniqueness}
		We follow Step~6 of the proof of Lemma~\ref{lem:whole-space-smooth-local-existence}.
		Let $(\rho_1,u_1)=(\rho,u)$ and let $(\rho_2,u_2)$ be another strong solution on
		$[0,T]$ with the same initial data and locally finite dissipation.
		By~\eqref{eq:whole-space-smoothed-global-bound}, \eqref{eq:whole-space-approximation-solution-rate},
		and~\eqref{eq:whole-space-limit-density},
		$\mathcal D_{s,\Rd}(u_1)\in L^2(0,T)$ and, for sufficiently small $\varepsilon_*$,
		\[
		\sup_{0\le t\le T}Y^{(1)}_{s,\Rd}(t)
		=\lim_{N\to\infty}\sup_{0\le t\le T}Y^{(N)}_{s,\Rd}(t)
		\le C Y_{s,\Rd}(0)\le\frac{m_1}{2}.
		\]
		Set
		\[
		t_*:=\sup\left\{t\in[0,T]\;\middle|\;
		\sup_{0\le\tau\le t}Y^{(2)}_{s,\Rd}(\tau)\le m_1\right\}.
		\]
		By continuity, $t_*>0$ and~\eqref{Wednesday-8} holds on $[0,t_*]$.
		By Lemma~\ref{lem:chain}, $U_i=(\Psi(\rho_i),u_i)$ solve~\eqref{eq:symmetric} there.
		With identical initial data and zero forcing,~\eqref{eq:whole-space-residual-stability-total}
		in Lemma~\ref{lem:whole-space-residual-stability} gives $U_1=U_2$ on $[0,t_*]$. Hence
		\[
		\sup_{0\le t\le t_*}Y^{(2)}_{s,\Rd}(t)
		=\sup_{0\le t\le t_*}Y^{(1)}_{s,\Rd}(t)\le\frac{m_1}{2}<m_1.
		\]
		If $t_*<T$, continuity would extend the bound $Y^{(2)}_{s,\Rd}\le m_1$ beyond $t_*$,
		contradicting its definition. Thus $t_*=T$ and the two solutions coincide.
		
		\step{Step 5. Global energy and dissipation estimate}
		By Lemma~\ref{lem:whole-space-BS-estimate},
		\[
		\begin{aligned}
			\|\nabla(\sigma_N-\sigma)\|_{C([0,T];B^{s-1}(\Rd))}
			&\le C\|\sigma_N-\sigma\|_{C([0,T];B^s(\Rd))}\longrightarrow0,\\
			\|\mathcal D_{s,\Rd}(u_N)-\mathcal D_{s,\Rd}(u)\|_{L^2(0,T)}
			&\le\|\mathcal D_{s,\Rd}(u_N-u)\|_{L^2(0,T)}\longrightarrow0.
		\end{aligned}
		\]
		Combining these limits with~\eqref{eq:whole-space-approximation-solution-rate}
		and~\eqref{eq:whole-space-limit-density}, we let $N\to\infty$
		in~\eqref{eq:whole-space-smoothed-global-bound} on $[0,T]$ to obtain
		\[
		\sup_{0\le t\le T}Y^2_{s,\Rd}(t)
		+\int_0^T\left(\|\nabla\sigma(t)\|_{B^{s-1}(\Rd)}^2
		+\mathcal D^2_{s,\Rd}(u(t))\right)\dd t
		\le CY^2_{s,\Rd}(0).
		\]
		Since $C$ is independent of $T$, monotone convergence as $T\to\infty$
		yields~\eqref{eq:whole-space-final-global-bound}.
		Finally, $\rho=R(\sigma)$, $\sigma=\Psi(\rho)$, and Lemma~\ref{lem:product} give
		\[
		\|\nabla\rho\|_{B^{s-1}(\Rd)}\simeq\|\nabla\sigma\|_{B^{s-1}(\Rd)},
		\]
		which proves~\eqref{eq:global-estimate} on $\Rd$.
	\end{proof}
	
	\begin{lemma}[Continuous dependence and persistence of higher regularity]
		\label{lem:whole-space-continuity}\label{lem:whole-space-high-continuity}
		Fix the parameters of the equations, the pressure law, and the equilibrium density.
		Let $(\rho,u)$ be the global solution in Lemma~\ref{lem:whole-space-limit}
		with initial data $(\rho_0,u_0)$ satisfying~\eqref{eq:whole-space-smoothed-global-smallness}.
		For every finite $T>0$, the following assertions hold.
		\begin{enumerate}[label=(\roman*),ref=(\roman*)]
			\item \textbf{Continuous dependence.}
			Let $(\rho_0^{(m)},u_0^{(m)})$ satisfy~\eqref{eq:whole-space-smoothed-global-smallness}
			for every $m$, and suppose that
			\[
			(\rho_0^{(m)}-\rho_0,u_0^{(m)}-u_0)\longrightarrow0
			\quad\text{in }B^s(\Rd)\times(B^s(\Rd))^d.
			\]
			Then the corresponding global solutions satisfy
			\begin{equation}\label{eq:whole-space-continuous-dependence}
				\begin{aligned}
					&\|\rho^{(m)}-\rho\|_{C([0,T];B^s(\Rd))}
					+\|u^{(m)}-u\|_{C([0,T];B^s(\Rd))}\\
					&\qquad+\|\mathcal D_{s,\Rd}(u^{(m)}-u)\|_{L^2(0,T)}
					\longrightarrow0\quad\text{as }m\to\infty.
				\end{aligned}
			\end{equation}
			
			\item \textbf{Persistence of higher regularity.}
			If $(\rho_0-\bar\rho,u_0)\in B^S(\Rd)\times(B^S(\Rd))^d$ for some $S>s$, then
			\[
			(\rho-\bar\rho,u)\in C\bigl([0,T];B^S(\Rd)\times(B^S(\Rd))^d\bigr),
			\qquad \mathcal D_{S,\Rd}(u)\in L^2(0,T),
			\]
			and
			\begin{equation}\label{eq:whole-space-high-regularity-total}
				\sup_{0\le t\le T}Y_{S,\Rd}(t)
				+\|\mathcal D_{S,\Rd}(u)\|_{L^2(0,T)}
				\le C_{T,S}Y_{S,\Rd}(0).
			\end{equation}
			The smallness threshold $\varepsilon_*$ in~\eqref{eq:whole-space-smoothed-global-smallness}
			is independent of $S$.
		\end{enumerate}
	\end{lemma}
	
	\begin{proof}
		\step{Step 1. Continuous dependence in $B^s(\Rd)$}
		Let $U_N^{(m)}$ and $U_N$ be the solutions corresponding to the initial data
		regularized at the same scale $N$ by~\eqref{eq:whole-space-data-regularization}. Write
		\[
		U^{(m)}-U
		=(U^{(m)}-U_N^{(m)})+(U_N^{(m)}-U_N)+(U_N-U).
		\]
		We then estimate the three terms on the right by arguments similar to those used above.
		
		\step{Step 2. Persistence of higher regularity}
		As in Step~5 of the proof of Lemma~\ref{lem:whole-space-smooth-local-existence},
		we obtain~\eqref{eq:whole-space-high-regularity-total} by passing to the limit
		in~\eqref{eq:whole-space-local-high-total} for $U_N$.
		By~\eqref{eq:whole-space-local-block-bound} and the commutator estimates in the proof of
		Lemma~\ref{lem:whole-space-local-high}, the high-frequency tails of $U$ in $B^S(\Rd)$
		vanish uniformly on $[0,T]$, so continuity of each block and~\eqref{eq:composition-diff}
		yield the asserted time continuity.
	\end{proof}
	
	\subsection{Global existence and uniqueness of strong solutions on the periodic domain}\label{sec:smooth}\label{sec:rough}
	In this subsection, we describe how to smooth the initial data for Theorem~\ref{thm:wellposedness}
	on $\T$ while preserving mass and total momentum.
	For the remaining steps, we follow the arguments in
	Subsections~\ref{subsec:whole-space-smooth-local-existence} and~\ref{subsec:whole-space-data-and-limit}
	using the periodic estimates in Subsection~\ref{subsec:periodic-apriori},
	in particular the weighted estimate~\eqref{eq:periodic-weighted-apriori} for exponential decay.
	We omit the proofs of these remaining steps.
	
	\begin{lemma}[Smoothing with fixed mass and momentum]\label{lem:periodic-data-approximation}
		Suppose the initial data satisfy the periodic hypotheses of Theorem~\ref{thm:wellposedness}, with
		\[
		Y_{s,\T}(0)=\|\rho_0-\bar\rho\|_{B^s(\T)}+\|u_0\|_{B^s(\T)}\le\varepsilon_*.
		\]
		Write $U_0=(\Psi(\rho_0),u_0)$ and let $J_N$ be the smooth cutoff of Lemma~\ref{lem:cutoff}. Set
		\begin{equation}\label{eq:periodic-compatible-smoothing}
			\rho_{0,N}=\bar\rho+J_N(\rho_0-\bar{\rho}),\qquad
			c_N=\bar\rho^{-1}\av{\rho_{0,N}J_Nu_0},\qquad
			U_{0,N}=\bigl(\Psi(\rho_{0,N}),J_Nu_0-c_N\bigr).
		\end{equation}
		Write
		\[
		\tau_{N,\T}=\sum_{j\ge\max(0,N-C)}2^{js}
		\bigl(\|\Delta_j(\rho_0-\bar{\rho})\|_{L^2(\T)}+\|\Delta_ju_0\|_{L^2(\T)}\bigr),
		\]
		where $C$ depends only on the block supports. The constants in the estimates below are independent of $N$.
		\begin{enumerate}[label=(\roman*),ref=(\roman*)]
			\item\label{itm:periodic-data-constraints}
			The smoothed data satisfy $\av{\rho_{0,N}}=\bar\rho$ and $\av{\rho_{0,N}(J_Nu_0-c_N)}=0$.
			\item\label{itm:periodic-data-density-range}
			All $\rho_{0,N}$ take values in a common compact subinterval of $I_0$.
			\item\label{itm:periodic-data-rates}
			The tail satisfies $\tau_{N,\T}\to0$, and
			\begin{equation}\label{eq:periodic-smoothing-rates}
				\|U_{0,N}-U_0\|_{B^s(\T)}
				+2^N\|U_{0,N}-U_0\|_{B^{s-1}(\T)}\le C\tau_{N,\T}.
			\end{equation}
			\item\label{itm:periodic-data-high-order}
			For every $\theta\ge0$, $\|U_{0,N}\|_{B^{s+\theta}(\T)}\le C_\theta 2^{N\theta}Y_{s,\T}(0)$.
		\end{enumerate}
	\end{lemma}
	\begin{proof}
		Since $J_N$ preserves means and $c_N$ is chosen by \eqref{eq:periodic-compatible-smoothing}, part~\ref{itm:periodic-data-constraints} follows. To estimate $c_N$, use $\av{\rho_0u_0}=0$ and $\av{J_Nu_0-u_0}=0$ to obtain
		\[
		\begin{aligned}
			|c_N|
			&=\frac{1}{\bar\rho}\Bigl|
			\av{(J_N-I)(\rho_0-\bar\rho)\,J_Nu_0}
			+\av{(\rho_0-\bar\rho)(J_N-I)u_0}\Bigr|\\
			&\le C\Bigl(
			\|(I-J_N)(\rho_0-\bar\rho)\|_{L^2(\T)}\|J_Nu_0\|_{L^2(\T)}
			+\|\rho_0-\bar\rho\|_{L^2(\T)}\|(I-J_N)u_0\|_{L^2(\T)}
			\Bigr)\\
			&\le C Y_{s,\T}(0)\Bigl(
			\|(I-J_N)(\rho_0-\bar\rho)\|_{B^{s-1}(\T)}
			+\|(I-J_N)u_0\|_{B^{s-1}(\T)}
			\Bigr)\\
			&\le C Y_{s,\T}(0)\,2^{-N}\tau_{N,\T},
		\end{aligned}
		\]
		where the first inequality follows from Cauchy--Schwarz and the last
		from the tail estimate~\eqref{eq:tail-r} with $q=s$.
		The density range, cutoff errors, and higher-order smoothing estimates now follow as in Lemma~\ref{lem:whole-space-data-approximation}, using the bound for $c_N$ in the velocity component. This proves parts~\ref{itm:periodic-data-density-range}--\ref{itm:periodic-data-high-order}.
	\end{proof}
	
	\let\subsection\amsartsubsection
	\appendix
	
	\section{Proof of the dyadic commutator estimates for fractional operators}\label{app:fractional}
	This appendix establishes the estimates for the principal fractional viscosity terms on both $\Omega=\mathbb
	T^d$ and $\Omega=\mathbb R^d$. Unless indicated otherwise, all norms are taken over $\Omega$. The periodic
	integral kernel representation is due to Roncal and Stinga~\cite{RoncalStinga2016}*{Theorem~1.5}. We give the
	proof on the torus first and then describe the argument on the whole space, treating the lowest input block
	$j=-1$ separately.
	
	\begin{lemma}[Negative-order dyadic commutator estimates for fractional operators]\label{lem:fractional-block}
		Let $\Omega\in\{\mathbb T^d,\mathbb R^d\}$, $0<\alpha<1$, and $h\in W^{1,\infty}(\Omega)$. For $j\ge0$,
		suppose that the Fourier support of $w_j$ lies in the $j$th annulus of the inhomogeneous decomposition
		introduced above, with frequencies restricted to the integer lattice in the periodic case. Then
		\begin{equation}\label{eq:app-fractional}
			\norm{[\Lambda^\alpha,h]w_j}2
			\le C_{\alpha,d}\norm{\nabla h}{\infty}
			2^{j(\alpha-1)}\norm{w_j}2.
		\end{equation}
		For a vector-valued block $w_j$ and a scalar block $f_j$, respectively, we also have
		\begin{align}
			\norm{[\diver^\alpha,h]w_j}2
			&\le C_{\alpha,d}\norm{\nabla h}{\infty}
			2^{j(\alpha-1)}\norm{w_j}2,
			\label{eq:app-fractional-div}\\
			\norm{[\nabla^\alpha,h]f_j}2
			&\le C_{\alpha,d}\norm{\nabla h}{\infty}
			2^{j(\alpha-1)}\norm{f_j}2.
			\label{eq:app-fractional-grad}
		\end{align}
		These estimates allow arbitrary frequency support for $h$ and do not require the product $hw_j$ to remain in
		the original frequency band.
		
		On the whole space $\Omega=\mathbb R^d$, we must also account for the lowest blocks $w_{-1}:=\Delta_{-1}w$
		and $f_{-1}:=\Delta_{-1}f$. For scalar- or vector-valued $w_{-1}$, we have
		\begin{equation}\label{eq:app-fractional-whole-low}
			\norm{[\Lambda^\alpha,h]w_{-1}}2
			\le C_{\alpha,d}\norm h{W^{1,\infty}}
			\norm{w_{-1}}2.
		\end{equation}
		For vector-valued $w_{-1}$ and scalar-valued $f_{-1}$, respectively, we have
		\begin{align}
			\norm{[\diver^\alpha,h]w_{-1}}2
			&\le C_{\alpha,d}\norm h{W^{1,\infty}}
			\norm{w_{-1}}2,
			\label{eq:app-fractional-div-whole-low}\\
			\norm{[\nabla^\alpha,h]f_{-1}}2
			&\le C_{\alpha,d}\norm h{W^{1,\infty}}
			\norm{f_{-1}}2.
			\label{eq:app-fractional-grad-whole-low}
		\end{align}
		
	\end{lemma}
	\begin{proof}
		We first consider the periodic case. For a smooth periodic function $f$, the periodic kernel representation reads
		\begin{equation}\label{A.2}
			\begin{aligned}
				\Lambda^\alpha f(x)
				&=\operatorname{P.V.}\int_{\T}J_\alpha(y)
				\bigl(f(x)-f(x-y)\bigr)\dd y,\\
				J_\alpha(y)
				&=\frac{2^\alpha\Gamma\bigl((d+\alpha)/2\bigr)}
				{\pi^{d/2}|\Gamma(-\alpha/2)|}
				\sum_{m\in\Z^d}\frac1{|y+2\pi m|^{d+\alpha}}.
			\end{aligned}
		\end{equation}
		
		Near the origin,
		\begin{equation}\label{A.3}
			J_\alpha(y)\le C|y|^{-d-\alpha},\qquad
			|\nabla J_\alpha(y)|\le C|y|^{-d-\alpha-1};
		\end{equation}
		The periodic kernel is smooth and bounded away from the origin. By periodicity, \eqref{A.3} holds throughout a fundamental cell.
		
		It follows from \eqref{A.2} that
		\begin{equation}\label{eq:revision-101}
			\begin{aligned}
				[\Lambda^\alpha,h]w_j(x)
				&=\Lambda^\alpha(hw_j)(x)-h(x)\Lambda^\alpha w_j(x)\\
				&=\lim_{\varepsilon\to0}\int_{\T\setminus B_\varepsilon(0)}
				J_\alpha(y)\bigl[h(x)w_j(x)-h(x-y)w_j(x-y)\\
				&\hspace{41mm}-h(x)w_j(x)+h(x)w_j(x-y)\bigr]\dd y\\
				&=\lim_{\varepsilon\to0}\int_{\T\setminus B_\varepsilon(0)}
				J_\alpha(y)\bigl[h(x)-h(x-y)\bigr]w_j(x-y)\dd y\\
				&=\lim_{\varepsilon\to0}\int_{\T\setminus B_\varepsilon(0)}
				\frac{2^\alpha\Gamma\bigl((d+\alpha)/2\bigr)}
				{\pi^{d/2}|\Gamma(-\alpha/2)|}
				\sum_{m\in\Z^d}\frac{[h(x)-h(x-y)]w_j(x-y)}
				{|y+2\pi m|^{d+\alpha}}\dd y\\&=\int_{\T}J_\alpha(y)[h(x)-h(x-y)]w_j(x-y)\dd y.
			\end{aligned}
		\end{equation}
		The Lipschitz bound on the difference makes the singularity integrable because $\alpha<1$.
		
		We now estimate
		\[
		\norm{[\Lambda^\alpha,h]w_j}{L^2}
		=\norm{\int_{\T}J_\alpha(y)[h(x)-h(x-y)]w_j(x-y)\dd y}{L_x^2}.
		\]
		\step{Step 1}
		Set $R=2^{-j}$. There exists $j_0$ such that $B_{2R}(0)\subset\T$ whenever $j\ge j_0$. Choose a smooth
		cutoff $\theta_R$ satisfying
		\[
		\theta_R(y)=\begin{cases}
			0,&|y|\le R,\\
			\text{smooth transition},&R<|y|<2R,\\
			1,&|y|\ge2R.
		\end{cases}
		\]
		Then
		\begin{align*}
			&\norm{\int_{\T}J_\alpha(y)[h(x)-h(x-y)]w_j(x-y)\dd y}{L_x^2}\\
			&=\Biggl\|\int_{\T}[1-\theta_R(y)]J_\alpha(y)
			[h(x)-h(x-y)]w_j(x-y)\dd y\\
			&\hspace{16mm}+\int_{\T}\theta_R(y)J_\alpha(y)
			[h(x)-h(x-y)]w_j(x-y)\dd y\Biggr\|_{L_x^2}\\
			&\le\norm{\int_{\T}[1-\theta_R(y)]J_\alpha(y)
				[h(x)-h(x-y)]w_j(x-y)\dd y}{L_x^2}\\
			&\quad+\norm{\int_{\T}\theta_R(y)J_\alpha(y)
				[h(x)-h(x-y)]w_j(x-y)\dd y}{L_x^2}
			=I_1+I_2.
		\end{align*}
		\step{\ding{172} Estimate of $I_1$}
		By Minkowski's inequality and the kernel bound near the origin,
		\begin{align*}
			I_1
			&=\norm{\int_{B_{2R}(0)}[1-\theta_R(y)]J_\alpha(y)
				[h(x)-h(x-y)]w_j(x-y)\dd y}{L_x^2}\\
			&\lesssim\norm{\nabla h}{L^\infty}\norm{w_j}{L^2}
			\int_{B_{2R}(0)}|J_\alpha(y)||y|\dd y\\
			&\lesssim\norm{\nabla h}{L^\infty}\norm{w_j}{L^2}
			\int_0^{2R}r^{-\alpha}\dd r\\
			&\lesssim\norm{\nabla h}{L^\infty}\norm{w_j}{L^2}R^{1-\alpha}.
		\end{align*}
		\step{\ding{173} Estimate of $I_2$}
		\[
		I_2=\norm{\int_{\T}\theta_R(y)J_\alpha(y)
			[h(x)-h(x-y)]w_j(x-y)\dd y}{L_x^2}.
		\]
		Write $w_j=\diver W_j$, where $W_j=-\nabla\Lambda^{-2}w_j$. Then $\norm{W_j}{L^2}\lesssim2^{-j}\norm{w_j}{L^2}$, and hence
		\begin{align*}
			I_2
			&=\norm{\int_{\T}\theta_R(y)J_\alpha(y)
				[h(x)-h(x-y)]\diver W_j(x-y)\dd y}{L_x^2}\\
			&=\norm{\int_{\T}
				\nabla_y\!\left\{\theta_R(y)J_\alpha(y)[h(x)-h(x-y)]\right\}
				\cdot W_j(x-y)\dd y}{L_x^2}\\
			&\le\norm{\int_{\T}
				\nabla_y\theta_R(y)J_\alpha(y)[h(x)-h(x-y)]\cdot W_j(x-y)\dd y}{L_x^2}\\
			&\quad+\norm{\int_{\T}
				\theta_R(y)\nabla_yJ_\alpha(y)[h(x)-h(x-y)]\cdot W_j(x-y)\dd y}{L_x^2}\\
			&\quad+\norm{\int_{\T}
				\theta_R(y)J_\alpha(y)\nabla h(x-y)\cdot W_j(x-y)\dd y}{L_x^2}\\
			&=M_1+M_2+M_3.
		\end{align*}
		
		The derivative bound $\norm{\nabla\theta_R}{L^\infty}\le C/R$ gives
		\begin{align*}
			M_1
			&\lesssim\frac{\norm{\nabla h}{L^\infty}}R\norm{W_j}{L^2}
			\int_{B_{2R}(0)\cap B_R^c(0)}|J_\alpha(y)||y|\dd y\\
			&\lesssim\norm{\nabla h}{L^\infty}\norm{W_j}{L^2}
			\frac1R\int_R^{2R}r^{-\alpha}\dd r\\
			&\lesssim\norm{\nabla h}{L^\infty}\norm{W_j}{L^2}R^{-\alpha}.
		\end{align*}
		Furthermore,
		\begin{align*}
			M_2
			&=\norm{\int_{\T}\theta_R(y)\nabla_yJ_\alpha(y)
				[h(x)-h(x-y)]\cdot W_j(x-y)\dd y}{L_x^2}\\
			&\lesssim\norm{\nabla h}{L^\infty}\norm{W_j}{L^2}
			\int_{\T\setminus B_R(0)}|\nabla_yJ_\alpha(y)||y|\dd y\\
			&\lesssim\norm{\nabla h}{L^\infty}\norm{W_j}{L^2}
			\int_R^{C_d}r^{-\alpha-1}\dd r\\
			&\lesssim\norm{\nabla h}{L^\infty}\norm{W_j}{L^2}
			R^{-\alpha}.
		\end{align*}
		Here $C_d$ is the diameter of the fixed fundamental cell. Thus $M_2\lesssim\norm{\nabla h}{L^\infty}\norm{W_j}{L^2}R^{-\alpha}$.
		\begin{align*}
			M_3
			&=\norm{\int_{\T}\theta_R(y)J_\alpha(y)
				\nabla h(x-y)\cdot W_j(x-y)\dd y}{L_x^2}\\
			&\lesssim\norm{\nabla h}{L^\infty}\norm{W_j}{L^2}
			\int_{\T\setminus B_R(0)}|J_\alpha(y)|\dd y\\
			&\lesssim R^{-\alpha}\norm{\nabla h}{L^\infty}\norm{W_j}{L^2}
			\qquad(R^{-\alpha}>1).
		\end{align*}
		We used the smoothness and boundedness of $J_\alpha(y)$ away from the origin. Collecting the estimates gives
		\[
		I_2\lesssim\norm{\nabla h}{L^\infty}\norm{W_j}{L^2}R^{-\alpha}
		\lesssim_\alpha\norm{\nabla h}{L^\infty}\norm{w_j}{L^2}R^{1-\alpha}.
		\]
		Consequently,
		\[
		\norm{[\Lambda^\alpha,h]w_j}{L^2}
		\le C_{\alpha,d}\norm{\nabla h}{L^\infty}
		2^{j(\alpha-1)}\norm{w_j}{L^2}.
		\]
		\step{Step 2. The range $0\le j\le j_0$}
		
		By Minkowski's inequality,
		\begin{align*}
			\norm{[\Lambda^\alpha,h]w_j}{L^2}
			&\le C_{\alpha,d}\norm{\nabla h}{L^\infty}\norm{w_j}{L^2}\\
			&\le 2^{-j_0(\alpha-1)}C_{\alpha,d}\norm{\nabla h}{L^\infty}
			2^{j(\alpha-1)}\norm{w_j}{L^2}\\
			&\le C_{\alpha,d}\norm{\nabla h}{L^\infty}\norm{w_j}{L^2}.
		\end{align*}
		\step{Step 3. Extension from smooth $h$ to $h\in W^{1,\infty}$}
		
		Choose periodic mollifications $h_n$ such that
		\[
		h_n\longrightarrow h\quad\text{uniformly,}\qquad
		\norm{\nabla h_n}{L^\infty}\le\norm{\nabla h}{L^\infty}.
		\]
		
		The preceding argument gives
		\[
		\norm{[\Lambda^\alpha,h_n]w_j}{L^2}
		\le C_{\alpha,d}\norm{\nabla h}{L^\infty}
		2^{j(\alpha-1)}\norm{w_j}{L^2}.
		\]
		Since $h_nw_j\to hw_j$ in $L^2$, we have
		\[
		\Lambda^\alpha(h_nw_j)\longrightarrow\Lambda^\alpha(hw_j)
		\quad\text{in the sense of distributions}.
		\]
		
		Also, $h_n\Lambda^\alpha w_j\to h\Lambda^\alpha w_j$ in $L^2$, since $\Lambda^\alpha w_j\in L^2$. Thus the
		distributional limit of $[\Lambda^\alpha,h_n]w_j$ is $[\Lambda^\alpha,h]w_j$. In particular,
		$[\Lambda^\alpha,h_n]w_j\rightharpoonup[\Lambda^\alpha,h]w_j$ weakly in $L^2$. By weak lower
		semicontinuity,
		\[
		\norm{[\Lambda^\alpha,h]w_j}{L^2}
		\le\liminf_{n\to\infty}\norm{[\Lambda^\alpha,h_n]w_j}{L^2}
		\le C_{\alpha,d}\norm{\nabla h}{L^\infty}
		\norm{w_j}{L^2}2^{j(\alpha-1)}.
		\]
		The periodic kernels of the components of $\diver^\alpha$ and $\nabla^\alpha$, together with their
		gradients, satisfy bounds of the same orders as in \eqref{A.3}. The corresponding commutators also contain
		the difference $h(x)-h(x-y)$. Applying the preceding near-field and far-field estimates and the same
		mollification argument componentwise proves \eqref{eq:app-fractional-div}--\eqref{eq:app-fractional-grad}.
		
		On $\mathbb R^d$, the same argument gives the estimates for inputs supported in an annulus with $j\ge0$.
		Replace the periodic kernel by the Euclidean kernel $J_\alpha(y)=c_{d,\alpha}|y|^{-d-\alpha}$ and use the
		same near-field and far-field decomposition and smooth approximation. The far-field radial integral becomes
		$\int_R^\infty r^{-1-\alpha}\dd r=\alpha^{-1}R^{-\alpha}$, which again gives the required factor
		$2^{j(\alpha-1)}$. The argument for the components of $\nabla^\alpha$ and $\diver^\alpha$ uses the Euclidean
		kernel and gradient estimates of the same orders.
		
		For the lowest whole-space block $j=-1$, we use the coefficient difference estimate
		\[
		|h(x)-h(x-y)|
		\le \min\bigl\{
		\norm{\nabla h}\infty|y|,\,2\norm h\infty
		\bigr\}.
		\]
		Integrating separately over $|y|\le1$ and $|y|>1$ and applying Minkowski's inequality gives
		\begin{align*}
			\norm{[\Lambda^\alpha,h]w_{-1}}2
			&\le C_{d,\alpha}\norm{w_{-1}}2
			\left(
			\norm{\nabla h}\infty\int_0^1r^{-\alpha}\dd r
			+\norm h\infty\int_1^\infty r^{-1-\alpha}\dd r
			\right)\\
			&\le C_{d,\alpha}\norm h{W^{1,\infty}}
			\norm{w_{-1}}2.
		\end{align*}
		Both radial integrals are finite because $0<\alpha<1$. Applying the same argument componentwise to
		$\diver^\alpha$ and $\nabla^\alpha$ yields
		\eqref{eq:app-fractional-div-whole-low}--\eqref{eq:app-fractional-grad-whole-low}. The preceding smooth
		approximation and weak lower semicontinuity again cover general Lipschitz coefficients.
	\end{proof}
	\begin{remark}
		On the torus, a direct application of Minkowski's inequality gives
		\[
		\norm{[\Lambda^\alpha,h]w_j}{L^2}
		\lesssim C_{\alpha,d}\norm{\nabla h}{L^\infty}\norm{w_j}{L^2}.
		\]
		Frequency localization gives the additional decay factor $2^{j(\alpha-1)}$.
	\end{remark}

	\begin{lemma}[Multiplication by a Lipschitz function on $H^\alpha$ in the whole space]
		\label{lem:whole-space-lipschitz-multiplication}
		%			This lemma is used only on $\mathbb R^d$. Let $0<\alpha<1$ and $h\in W^{1,\infty}(\mathbb R^d)$. 
		For every
		scalar- or vector-valued function $f\in H^\alpha(\mathbb R^d)$, we have
		\begin{equation}\label{eq:app-whole-space-Halpha-product}
			\norm{hf}{H^\alpha(\mathbb R^d)}
			\le C_{d,\alpha}\norm h{W^{1,\infty}(\mathbb R^d)}
			\norm f{H^\alpha(\mathbb R^d)}.
		\end{equation}
		In particular, with $K$ and $M$ as in \eqref{eq:whole-space-K-M}, every $z\in L^2(\mathbb R^d)$ satisfies
		\begin{equation}\label{eq:app-whole-space-K-product}
			\norm{\Lambda^\alpha(hK z)}2
			\le C_{d,\alpha}\norm h{W^{1,\infty}}\norm{Mz}2.
		\end{equation}
		The corresponding conclusion holds for the fractional divergence. For any vector field $V\in(H^\alpha(\mathbb R^d))^d$,
		\begin{align}
			\norm{\diver^\alpha(hV)}2
			&\le C_{d,\alpha}\norm h{W^{1,\infty}}\norm V{H^\alpha},
			\label{eq:app-whole-space-div-product}\\
			\norm{\diver^\alpha(hK z)}2
			&\le C_{d,\alpha}\norm h{W^{1,\infty}}\norm{Mz}2.
			\label{eq:app-whole-space-K-div-product}
		\end{align}
	\end{lemma}
	\begin{proof}
		Multiplication by $h$ is bounded on $L^2(\Rd)$ with operator norm at most $\|h\|_\infty$.
		The product rule gives the $H^1(\Rd)$ bound
		$\|hf\|_{H^1}\le C\|h\|_{W^{1,\infty}}\|f\|_{H^1}$.
		Interpolating these two bounds using $[L^2(\Rd),H^1(\Rd)]_\alpha=H^\alpha(\Rd)$ proves
		\eqref{eq:app-whole-space-Halpha-product}, componentwise for vector fields.
		The Fourier symbols give $\|\diver^\alpha V\|_2\le\|\Lambda^\alpha V\|_2\le\|V\|_{H^\alpha}$.
		Applying these bounds to $hV$ gives \eqref{eq:app-whole-space-div-product}.
		Taking $V=Kz$ and using $\|Kz\|_{H^\alpha}\le\|Mz\|_2$ from~\eqref{eq:whole-space-K-Sobolev}
		gives \eqref{eq:app-whole-space-K-product} and \eqref{eq:app-whole-space-K-div-product}.
	\end{proof}
	
	\section{Mixed viscous commutators and their tame estimates}\label{app:mixed}
	Using the paradifferential decomposition from the preliminaries, we prove the bounds needed for the two
	fractional viscosity terms of the same order. For the general frequency decomposition, see~\cites{Bony,BCD}.
	We choose the dissipation exponents and verify the summations below.
	
	\begin{lemma}[Fractional viscosity commutators at the same order and one order lower]
		\label{lem:mixed-comm}
		Let $\Omega=\mathbb R^d$ or $\mathbb T^d$.
		Let $d\ge2$, $0<\alpha<1$, $s>d/2+1$, $q\in\{s-1,s\}$, and $h\in B^s(\Omega)$. For an $L^2$ vector field
		$w$, the following inequalities hold whenever the corresponding right-hand sides are finite:
		\begin{align}
			\sum_{j\ge0}2^{jq}
			\|[\Delta_j,h]\Lambda^{2\alpha}w\|_2
			&\le C_s\|h\|_{B^s(\Omega)}
			\|\Lambda^\alpha w\|_{B^q(\Omega)},
			\label{eq:app-comm-frac}\\
			\sum_{j\ge0}2^{jq}
			\|[\Delta_j,h]\nabla^\alpha\operatorname{div}^\alpha w\|_2
			&\le C_s\|h\|_{B^s(\Omega)}
			\|\Lambda^\alpha\mathbb Qw\|_{B^q(\Omega)}.
			\label{eq:app-comm-bulk}
		\end{align}
		In the periodic case, the two velocity norms on the right are equivalent to
		$\|\Pi_0w\|_{B^{q+\alpha}(\mathbb T^d)}$ and $\|\mathbb Qw\|_{B^{q+\alpha}(\mathbb T^d)}$, respectively. The
		constant $C_s$ depends on $d,s,\alpha$ and the fixed frequency decomposition.
	\end{lemma}
	\begin{proof}
		We divide the proof into four steps.
		\step{Step 1. Reduction to a single commutator estimate}
		
		By the Fourier definitions given above,
		\[
		\nabla^\alpha\operatorname{div}^\alpha w
		=-\Lambda^{2\alpha}\mathbb Qw.
		\]
		It therefore suffices in both cases to estimate $[\Delta_j,h]\Lambda^{2\alpha}v$. On the torus take
		$v=\Pi_0w$ and $v=\mathbb Qw$, respectively. On the whole space take $v=w$ and $v=\mathbb Qw$, respectively.
		
		Both estimates thus reduce to proving
		\begin{equation}\label{eq:revision-102}
			\sum_{j\ge0}2^{jq}\norm{[\Delta_j,h]\Lambda^{2\alpha}v}{L^2}
			\le C_s\bs hs\,\bs {\Lambda^{\alpha}v}{q},\qquad q=s\ \text{or }s-1.
		\end{equation}
		In each case,
		\begin{equation}\label{eq:revision-103}
			2\alpha-1\le\alpha.
		\end{equation}
		Since $s>d/2+1$, we obtain the following strict inequality, which we will use repeatedly:
		\begin{equation}\label{eq:revision-104}
			\frac d2+\alpha-s<0.
		\end{equation}
		We first treat the periodic case. The lowest frequency block on the whole space is treated at the end of the
		proof. We initially take $h,v$ to be smooth and then remove this assumption by approximation.
		
		\step{Step 2. Two preliminary estimates}
		\step{\ding{172}}
		Set $h_\ell=\Delta_\ell h$ and $v_\ell=\Delta_\ell v$. Since $v_\ell$ is localized at frequencies of order
		$2^\ell$ and $\Lambda^{2\alpha}$ is a multiplier of order $2\alpha$, we have
		\begin{equation}\label{B.6}
			\norm{\Lambda^{2\alpha}v_\ell}{L^2}\le C2^{\ell 2\alpha}\norm{v_\ell}{L^2}.
		\end{equation}
		Bernstein's inequality further gives
		\begin{equation}\label{B.7}
			\norm{\Lambda^{2\alpha}v_\ell}{L^\infty}
			\le C2^{\ell(d/2+2\alpha)}\norm{v_\ell}{L^2}.
		\end{equation}
		Moreover, $\norm{\nabla h}{L^\infty}\le C_s\bs hs$ because $s>d/2+1$.
		
		\step{\ding{173}  }
		Let $H_j$ be the periodic convolution kernel of $\Delta_j$. Then
		\[
		\Delta_jb(x)=\int_\T H_j(y)b(x-y)\dd y.
		\]
		Subtracting gives
		\begin{equation}\label{eq:revision-105}
			[\Delta_j,a]b(x)
			=\int_\T H_j(y)[a(x-y)-a(x)]b(x-y)\dd y.
		\end{equation}
		Since $a$ is Lipschitz, $|a(x-y)-a(x)|\le\norm{\nabla a}{L^\infty}|y|$, where $|y|$ denotes the periodic
		distance to the origin. The first moment of the kernel satisfies
		\[
		\int_\T |y|\,|H_j(y)|\dd y\le C2^{-j}.
		\]
		Minkowski's inequality therefore gives
		\begin{equation}\label{B.9}
			\begin{aligned}
				\norm{[\Delta_j,a]b}{L^2}
				&\le\int_\T |H_j(y)|
				\norm{(a(x-y)-a(x))b(x-y)}{L^2}\dd y\\
				&\le\norm{\nabla a}{L^\infty}\norm b{L^2}
				\int_\T |y|\,|H_j(y)|\dd y\\
				&\le C2^{-j}\norm{\nabla a}{L^\infty}\norm b{L^2}.
			\end{aligned}
		\end{equation}
		The gain of one derivative comes from the coefficient difference $a(x-y)-a(x)$.
		
		\step{Step 3. Decomposition of the commutator}
		\step{Step 3-1. Splitting the product into three frequency interactions}
		
		Both $v$ and $\Lambda^{2\alpha}v$ have mean zero, so $\Lambda^{2\alpha}v=\sum_{\ell\ge0}\Lambda^{2\alpha}v_\ell$.
		
		Hence
		\begin{equation}\label{eq:revision-106}
			h\Lambda^{2\alpha}v=T_h(\Lambda^{2\alpha}v)+T_{\Lambda^{2\alpha}v}h+R(h,\Lambda^{2\alpha}v).
		\end{equation}
		where
		\[
		\begin{aligned}
			T_h(\Lambda^{2\alpha}v)&=\sum_{\ell\ge0}S_{\ell-3}h\,\Lambda^{2\alpha}v_\ell,\quad
			T_{\Lambda^{2\alpha}v}h&=\sum_{\ell\ge0}S_{\ell-3}(\Lambda^{2\alpha}v)\,h_\ell,\quad
			R(h,\Lambda^{2\alpha}v)&=\sum_{\substack{\ell,k\ge0\\|\ell-k|\le3}}h_\ell \Lambda^{2\alpha}v_k.
		\end{aligned}
		\]
		
		\[
		S_{\ell-3}h=\av h+\sum_{0\le k<\ell-3}h_k,\qquad
		h=\av h+\sum_{k\ge0}h_k,\qquad \Lambda^{2\alpha}v=\sum_{k\ge0}\Lambda^{2\alpha}v_k.
		\]
		The Fourier support satisfies $\supp\widehat{S_{\ell-3}h}\subset\{\xi:|\xi|\le2^{\ell-3}\}$. There exists an integer $N_0$, depending only on the fixed frequency decomposition, such that
		\begin{equation}\label{eq:revision-107}
			\Delta_j(S_{\ell-3}h\,\Lambda^{2\alpha}v_\ell)=0
			\qquad\text{when }|j-\ell|>N_0.
		\end{equation}
		Likewise, $\Delta_jv_\ell=0$ for $|j-\ell|>N_0$, and $\Delta_j(S_{\ell-3}\Lambda^{2\alpha}v\,h_\ell)=0$ for $|j-\ell|>N_0$.
		
		\step{Step 3-2. Expansion of $\Delta_j(h\Lambda^{2\alpha}v)-h\Lambda^{2\alpha}\Delta_jv$}
		\[
		\begin{aligned}
			\Delta_j(h\Lambda^{2\alpha}v)
			&=\sum_{|j-\ell|\le N_0}\Delta_j(S_{\ell-3}h\,\Lambda^{2\alpha}v_\ell)
			+\Delta_j(T_{\Lambda^{2\alpha}v}h)+\Delta_jR(h,\Lambda^{2\alpha}v)\\
			&=\sum_{|j-\ell|\le N_0}
			\bigl([\Delta_j,S_{\ell-3}h]\Lambda^{2\alpha}v_\ell
			+S_{\ell-3}h\,\Lambda^{2\alpha}\Delta_jv_\ell\bigr)\\
			&\quad+\Delta_j(T_{\Lambda^{2\alpha}v}h)+\Delta_jR(h,\Lambda^{2\alpha}v).
		\end{aligned}
		\]
		On the other hand, since $\Lambda^{2\alpha}$ commutes with $\Delta_j$,
		\[
		h\Lambda^{2\alpha}\Delta_jv=\sum_{|j-\ell|\le N_0}h\Lambda^{2\alpha}\Delta_jv_\ell.
		\]
		it follows that
		\begin{align*}
			\Delta_j(h\Lambda^{2\alpha}v)-h\Lambda^{2\alpha}\Delta_jv
			&=\underbrace{\sum_{|j-\ell|\le N_0}
				[\Delta_j,S_{\ell-3}h]\Lambda^{2\alpha}v_\ell}_{I_j}+\underbrace{\sum_{|j-\ell|\le N_0}
				(S_{\ell-3}h-h)\Lambda^{2\alpha}\Delta_jv_\ell}_{II_j}\\
			&\quad+\underbrace{\Delta_j(T_{\Lambda^{2\alpha}v}h)}_{III_j}
			+\underbrace{\Delta_jR(h,\Lambda^{2\alpha}v)}_{IV_j}.
		\end{align*}
		\step{Step 4. Estimates of $I_j,II_j,III_j,IV_j$}
		\step{Step 4-1. Estimate of $I_j$}
		By \eqref{B.9},
		\[
		\begin{aligned}
			\norm{I_j}{L^2}
			&\le\sum_{|j-\ell|\le N_0}
			\norm{[\Delta_j,S_{\ell-3}h]\Lambda^{2\alpha}v_\ell}{L^2}\le C\sum_{|j-\ell|\le N_0}
			2^{-j}\norm{\nabla S_{\ell-3}h}{L^\infty}\norm{\Lambda^{2\alpha}v_\ell}{L^2}.
		\end{aligned}
		\]
		By Lemma~\ref{lem:cutoff}, the smooth cutoffs are uniformly bounded on $L^\infty$ (the lowest
		periodic block is the averaging operator). Since they commute with differentiation, $\norm{\nabla
			S_{\ell-3}h}{L^\infty}\le C\norm{\nabla h}{L^\infty}$. Applying \eqref{B.6} then gives
		\[
		\norm{I_j}{L^2}
		\le C\norm{\nabla h}{L^\infty}
		\sum_{|j-\ell|\le N_0}2^{-j}2^{\ell \alpha}\norm{\Lambda^{\alpha}v_\ell}{L^2},
		\]
		Thus
		\[
		\sum_{j\ge0}2^{jq}\norm{I_j}{L^2}
		\le C\norm{\nabla h}{L^\infty}
		\sum_{j\ge0}\sum_{|j-\ell|\le N_0}
		2^{j(q-1)}2^{\ell \alpha}\norm{\Lambda^{\alpha}v_\ell}{L^2}.
		\]
		
		Since $|j-\ell|\le N_0$, we have $2^{j(q-1)}\le C_q2^{\ell(q-1)}$, and only finitely many $j$ contribute for each $\ell$. Hence
		\begin{equation}\label{eq:revision-108}
			\sum_j2^{jq}\norm{I_j}{L^2}
			\le C_q\norm{\nabla h}{L^\infty}
			\sum_\ell2^{\ell(q+\alpha-1)}\norm{\Lambda^{\alpha}v_\ell}{L^2}.
		\end{equation}
		Since $2\alpha-1\le\alpha$, we have $q+\alpha-1\le q$. Using $\norm{\nabla h}{L^\infty}\le C_s\bs hs$ yields
		\begin{equation}\label{eq:revision-109}
			\sum_j2^{jq}\norm{I_j}{L^2}\le C_s\bs hs\,\bs {\Lambda^{\alpha}v}{q}.
		\end{equation}
		
		\step{Step 4-2. Estimate of $II_j$}
		\[
		h-S_{\ell-3}h=\sum_{k\ge\max\{0,\ell-3\}}h_k.
		\]
		It follows that
		\[
		\begin{aligned}
			\norm{h-S_{\ell-3}h}{L^\infty}
			&\le\sum_{k\ge\max\{0,\ell-3\}}\norm{h_k}{L^\infty}\le C\sum_{k\ge\max\{0,\ell-3\}}2^{kd/2}\norm{h_k}{L^2}\\
			&=C\sum_{k\ge\max\{0,\ell-3\}}
			2^{-k(s-d/2)}\bigl(2^{ks}\norm{h_k}{L^2}\bigr).
		\end{aligned}
		\]
		Since $s-d/2>0$ and $k\ge\ell-3$, we have $2^{-k(s-d/2)}\le C_s2^{-\ell(s-d/2)}$. Hence
		\begin{equation}\label{eq:revision-110}
			\norm{h-S_{\ell-3}h}{L^\infty}
			\le C_s2^{-\ell(s-d/2)}\bs hs.
		\end{equation}
		\[
		\begin{aligned}
			\norm{II_j}{L^2}
			&\le\sum_{|j-\ell|\le N_0}
			\norm{h-S_{\ell-3}h}{L^\infty}\norm{\Lambda^{2\alpha}\Delta_jv_\ell}{L^2}\le C_s\bs hs\sum_{|j-\ell|\le N_0}
			2^{-\ell(s-d/2)}2^{\ell \alpha}\norm{\Lambda^{\alpha}v_\ell}{L^2}.
		\end{aligned}
		\]
		Thus
		\[
		\sum_{j\ge0}2^{jq}\norm{II_j}{L^2}
		\le C_s\bs hs
		\sum_{j\ge0}\sum_{|j-\ell|\le N_0}
		2^{jq}2^{-\ell(s-d/2)}2^{\ell \alpha}\norm{\Lambda^{\alpha}v_\ell}{L^2}.
		\]
		Since $|j-\ell|\le N_0$, we have $2^{jq}\le C_q2^{\ell q}$, and only finitely many $j$ contribute for each $\ell$. Thus
		\[
		\sum_j2^{jq}\norm{II_j}{L^2}
		\le C_s\bs hs\sum_\ell
		2^{\ell(\alpha-s+d/2)}
		\bigl(2^{\ell q}\norm{\Lambda^{\alpha}v_\ell}{L^2}\bigr).
		\]
		Since $\alpha-s+d/2<0$, the last expression is bounded by $C_s\bs hs\,\bs {\Lambda^{\alpha}v}{q}$.
		
		\step{Step 4-3. Estimate of $III_j$}
		Since $III_j=\Delta_j(\sum_\ell S_{\ell-3}(\Lambda^{2\alpha}v)h_\ell)$, we have
		\[
		\norm{III_j}{L^2}
		\le C\sum_{|j-\ell|\le N_0}
		\norm{S_{\ell-3}(\Lambda^{2\alpha}v)}{L^\infty}\norm{h_\ell}{L^2}.
		\]
		It follows that
		\begin{equation}\label{B.15}
			\sum_{j\ge0}2^{jq}\norm{III_j}{L^2}
			\le C_q\sum_\ell2^{\ell q}\norm{h_\ell}{L^2}
			\norm{S_{\ell-3}(\Lambda^{2\alpha}v)}{L^\infty}.
		\end{equation}
		
		\step{\ding{172} The case $q=s$}
		We can bound the full $L^\infty$ norm of $\Lambda^{2\alpha}v$. By \eqref{B.7},
		\[
		\begin{aligned}
			\norm{\Lambda^{2\alpha}v}{L^\infty}
			&\le C\sum_{k\ge0}2^{k(d/2+\alpha)}\norm{\Lambda^{\alpha}v_k}{L^2}\le C\sum_{k\ge0}2^{k(d/2+\alpha-s)}
			\bigl(2^{ks}\norm{\Lambda^{\alpha}v_k}{L^2}\bigr).
		\end{aligned}
		\]
		Since $d/2+\alpha-s<0$, we have
		\begin{equation}\label{eq:revision-111}
			\norm{\Lambda^{2\alpha}v}{L^\infty}\le C_s\bs {\Lambda^{\alpha}v}{s}.
		\end{equation}
		Hence $\norm{S_{\ell-3}(\Lambda^{2\alpha}v)}{L^\infty}\le C\norm{\Lambda^{2\alpha}v}{L^\infty}\le C_s\bs
		{\Lambda^{\alpha}v}{s}$. Substituting into \eqref{B.15} gives
		\begin{equation}\label{eq:revision-112}
			\begin{aligned}
				\sum_{j\ge0}2^{js}\norm{III_j}{L^2}
				&\le C_s\bs {\Lambda^{\alpha}v}{s}\sum_\ell2^{\ell s}\norm{h_\ell}{L^2}\le C_s\bs hs\,\bs {\Lambda^{\alpha}v}{s}.
			\end{aligned}
		\end{equation}
		
		\step{\ding{173} The case $q=s-1$}
		
		\[
		S_{\ell-3}(\Lambda^{2\alpha}v)=\sum_{0\le k<\ell-3}\Lambda^{2\alpha}v_k.
		\]
		It follows that
		\[
		\begin{aligned}
			\norm{S_{\ell-3}(\Lambda^{2\alpha}v)}{L^\infty}
			&\le C\sum_{0\le k<\ell-3}
			2^{k(d/2+\alpha-q)}
			\bigl(2^{kq}\norm{\Lambda^{\alpha}v_k}{L^2}\bigr)\le C2^{\ell\max\{d/2+\alpha-q,0\}}\bs {\Lambda^{\alpha}v}{q}.
		\end{aligned}
		\]
		Substituting this into \eqref{B.15} gives
		\[
		\begin{aligned}
			\sum_{j\ge0}2^{jq}\norm{III_j}{L^2}
			&\le C_q\bs {\Lambda^{\alpha}v}{q}\sum_\ell
			2^{\ell q}2^{\ell\max\{d/2+\alpha-q,0\}}\norm{h_\ell}{L^2}\\
			&=C_q\bs {\Lambda^{\alpha}v}{q}\sum_\ell
			\bigl(2^{\ell s}\norm{h_\ell}{L^2}\bigr)
			2^{\ell(\max\{d/2+\alpha-q,0\}-1)}.
		\end{aligned}
		\]
		The final exponent here includes a subtraction of $1$. Since $d/2+\alpha-q<1$, we have $\max\{d/2+\alpha-q,0\}-1<0$. Thus the last expression is bounded by $C_q\bs {\Lambda^{\alpha}v}{q}\bs hs$.
		
		\step{Step 4-4. Estimate of $IV_j$}
		\[
		R(h,\Lambda^{2\alpha}v)=\sum_{\ell\ge0}h_\ell \Lambda^{2\alpha}\widetilde v_\ell,\qquad
		\widetilde v_\ell=\sum_{\substack{k\ge0\\|k-\ell|\le3}}v_k.
		\]
		Thus
		\[
		\Delta_jR(h,\Lambda^{2\alpha}v)=\sum_{j\le\ell+N_0}
		\Delta_j(h_\ell \Lambda^{2\alpha}\widetilde v_\ell),
		\]
		and
		\[
		\begin{aligned}
			\norm{\Delta_jR(h,\Lambda^{2\alpha}v)}{L^2}
			&\le\sum_{j\le\ell+N_0}\norm{\Delta_j(h_\ell \Lambda^{2\alpha}\widetilde v_\ell)}{L^2}\le C\sum_{j\le\ell+N_0}\norm{h_\ell}{L^2}
			\norm{\Lambda^{2\alpha}\widetilde v_\ell}{L^\infty}.
		\end{aligned}
		\]
		Since $\widetilde v_\ell$ contains only finitely many frequency blocks, Bernstein's inequality gives
		\[
		\norm{\Lambda^{2\alpha}\widetilde v_\ell}{L^\infty}
		\le C2^{\ell(d/2+\alpha)}\norm{\Lambda^{\alpha}\widetilde v_\ell}{L^2}.
		\]
		Consequently,
		\begin{equation}\label{eq:revision-113}
			\norm{IV_j}{L^2}\le C\sum_{j\le\ell+N_0}
			2^{\ell(d/2+\alpha)}\norm{\Lambda^{\alpha}\widetilde v_\ell}{L^2}\norm{h_\ell}{L^2}.
		\end{equation}
		Hence
		\[
		\sum_{j\ge0}2^{jq}\norm{IV_j}{L^2}
		\le C\sum_{\ell\ge0}2^{\ell(d/2+\alpha)}
		\norm{h_\ell}{L^2}\norm{\Lambda^{\alpha}\widetilde v_\ell}{L^2}
		\sum_{0\le j\le\ell+N_0}2^{jq}.
		\]
		For both $q=s$ and $q=s-1$, we have
		\[
		\sum_{0\le j\le\ell+N_0}2^{jq}\le C_q2^{\ell q}.
		\]
		It follows that
		\begin{equation}\label{eq:revision-114}
			\begin{aligned}
				\sum_{j\ge0}2^{jq}\norm{IV_j}{L^2}
				&\le C_q\sum_\ell2^{\ell(q+d/2+\alpha)}
				\norm{h_\ell}{L^2}\norm{\Lambda^{\alpha}\widetilde v_\ell}{L^2}\\
				&\le C_q\sum_\ell
				\bigl(2^{\ell s}\norm{h_\ell}{L^2}\bigr)
				\bigl(2^{\ell q}\norm{\Lambda^{\alpha}\widetilde v_\ell}{L^2}\bigr)
				2^{\ell(d/2+\alpha-s)}.
			\end{aligned}
		\end{equation}
		Since $d/2+\alpha-s<0$, we have
		\[
		\sum_{j\ge0}2^{jq}\norm{IV_j}{L^2}
		\le C_q
		\left(\sum_\ell2^{\ell s}\norm{h_\ell}{L^2}\right)
		\left(\sum_\ell2^{\ell q}\norm{\Lambda^{\alpha}\widetilde v_\ell}{L^2}\right).
		\]
		
		Thus
		\begin{equation}\label{eq:revision-115}
			\sum_{j\ge0}2^{jq}\norm{IV_j}{L^2}
			\le C_q\bs hs\,\bs {\Lambda^{\alpha}v}{q}.
		\end{equation}
		Combining Steps~4-1 through~4-4 proves the periodic case.
		
		On the whole space, the lowest input block $v_{-1}$ need not be constant, so we must also include
		$[\Delta_j,h]\Lambda^{2\alpha}v_{-1}$. Its fixed low-frequency support and Bernstein's inequality give
		$\bs{\Lambda^{2\alpha}v_{-1}}q+\norm{\Lambda^{2\alpha}v_{-1}}{L^\infty}\le C_s\norm{\Lambda^\alpha
			v_{-1}}{L^2}$. Using the product estimate in Lemma~\ref{lem:product} and the fact that
		$\Delta_j\Lambda^{2\alpha}v_{-1}$ is nonzero for only finitely many $j\ge0$, we obtain
		\[
		\sum_{j\ge0}2^{jq}
		\norm{[\Delta_j,h]\Lambda^{2\alpha}v_{-1}}{L^2}
		\le C_s\bs hs\norm{\Lambda^\alpha v_{-1}}{L^2},
		\qquad q\in\{s-1,s\}.
		\]
		Here all norms are taken over $\mathbb R^d$. The lowest coefficient block is included in the low-frequency
		cutoff, and its $L^\infty$ and Lipschitz bounds are still controlled by $\bs hs$. The remaining
		high-frequency estimates are the same as above, which proves \eqref{eq:revision-102}. Finally, approximation
		by smooth frequency cutoffs and Fatou's lemma remove the smoothness assumption.
	\end{proof}
	
	\begin{lemma}[Tame estimates for higher-order viscous commutators]\label{lem:mixed-tame}
		Let $\Omega=\mathbb R^d$ or $\mathbb T^d$.
		Let $S\ge s>d/2+1$. If $h\in B^S(\Omega)$ and the corresponding right-hand sides are finite, then the
		following tame estimates hold:
		\begin{align}
			\sum_{j\ge0}2^{jS}
			\|[\Delta_j,h]\Lambda^{2\alpha}w\|_2
			&\le C_S\Bigl(
			\|h\|_{B^s}\|\Lambda^\alpha w\|_{B^S}
			+\|h\|_{B^S}\|\Lambda^\alpha w\|_{B^s}
			\Bigr),
			\label{eq:app-comm-frac-tame}\\
			\sum_{j\ge0}2^{jS}
			\|[\Delta_j,h]\nabla^\alpha\operatorname{div}^\alpha w\|_2
			&\le C_S\Bigl(
			\|h\|_{B^s}\|\Lambda^\alpha\mathbb Qw\|_{B^S}
			+\|h\|_{B^S}\|\Lambda^\alpha\mathbb Qw\|_{B^s}
			\Bigr).
			\label{eq:app-tame-bulk}
		\end{align}
		All norms without a domain subscript are taken over $\Omega$. The constant $C_s$ depends on $d,s,\alpha$ and
		the fixed frequency decomposition, and $C_S$ may also depend on $S$.
	\end{lemma}
	\begin{proof}
		The proof follows the argument of Lemma~\ref{lem:mixed-comm}.
	\end{proof}
	
	\begin{lemma}[Whole-space fractional viscosity commutator estimates for all output blocks]
		\label{lem:whole-space-viscosity-all-blocks}
		
		Let $d\ge2$, $0<\alpha<1$, and $s>d/2+1$. All norms without an indicated domain are taken over $\mathbb
		R^d$. Let $\omega_j(q)$ be the weights defined in \eqref{eq:all-output-block-weights}. For $q\in\{s-1,s\}$,
		$h\in B^s$, and an $L^2$ vector field $w$, the following inequalities hold whenever the corresponding
		right-hand sides are finite:
		\begin{align}
			\sum_{j\ge-1}\omega_j(q)
			\norm{[\Delta_j,h]\Lambda^{2\alpha}w}{2}
			&\le C_s\bs hs\bs{\Lambda^\alpha w}q,
			\label{eq:whole-space-viscosity-all-blocks-shear}\\
			\sum_{j\ge-1}\omega_j(q)
			\norm{[\Delta_j,h]\nabla^\alpha\diver^\alpha w}{2}
			&\le C_s\bs hs\bs{\Lambda^\alpha\Q w}q.
			\label{eq:whole-space-viscosity-all-blocks-bulk}
		\end{align}
		For every $S\ge s$, if $h\in B^S$ and the corresponding right-hand sides are finite, the tame estimates read
		\begin{align}
			&\sum_{j\ge-1}\omega_j(S)
			\norm{[\Delta_j,h]\Lambda^{2\alpha}w}{2}
			\le C_S\Bigl(
			\bs hs\bs{\Lambda^\alpha w}S
			+\bs hS\bs{\Lambda^\alpha w}s
			\Bigr),
			\label{eq:whole-space-viscosity-all-blocks-shear-tame}\\
			&\sum_{j\ge-1}\omega_j(S)
			\norm{[\Delta_j,h]\nabla^\alpha\diver^\alpha w}{2}
			\le C_S\Bigl(
			\bs hs\bs{\Lambda^\alpha\Q w}S
			+\bs hS\bs{\Lambda^\alpha\Q w}s
			\Bigr).
			\label{eq:whole-space-viscosity-all-blocks-bulk-tame}
		\end{align}
		The constants depend on $d,s,\alpha$ and the fixed frequency decomposition. The constant $C_S$ may also depend on $S$.
	\end{lemma}
	\begin{proof}
		Lemmas~\ref{lem:mixed-comm} and~\ref{lem:mixed-tame} give the respective estimates for the output blocks
		$j\ge0$. It remains to estimate the lowest output block $j=-1$.
		
		Using
		\[
		\nabla^\alpha\diver^\alpha w
		=-\Lambda^{2\alpha}\Q w,
		\]
		and taking $v=w$ and $v=\Q w$, respectively, we reduce both viscosity terms to estimating
		$[\Delta_{-1},h]\Lambda^{2\alpha}v$. For any $q\ge s-1$, the assumptions $d\ge2$ and $0<\alpha<1$ imply
		$q\ge s-1>d/2\ge1>\alpha$. By Lemma~\ref{lem:bernstein} and the $L^2$ boundedness of the lowest frequency
		multiplier,
		\begin{align*}
			\norm{\Lambda^{2\alpha}v}{2}
			&=\norm{\Lambda^\alpha(\Lambda^\alpha v)}2\le C\left(
			\norm{\Delta_{-1}\Lambda^\alpha v}2
			+\sum_{\ell\ge0}2^{\ell\alpha}
			\norm{\Delta_\ell\Lambda^\alpha v}2
			\right)\le C_q\bs{\Lambda^\alpha v}q.
		\end{align*}
		The lowest input block still carries the weight $\Lambda^\alpha$. The $L^2$ boundedness of $\Delta_{-1}$ and
		the embedding $B^s\hookrightarrow L^\infty$ give
		\begin{align*}
			\norm{[\Delta_{-1},h]\Lambda^{2\alpha}v}2
			&\le\norm{\Delta_{-1}(h\Lambda^{2\alpha}v)}2
			+\norm{h\Delta_{-1}\Lambda^{2\alpha}v}2\le C\norm h\infty\norm{\Lambda^{2\alpha}v}2\le C_q\bs hs\bs{\Lambda^\alpha v}q.
		\end{align*}
		Taking $q=s$ or $q=s-1$ and using $\omega_{-1}(q)=1$ gives the lowest output block bounds for the two basic estimates.
		
		For $S\ge s$, take $q=S$ in the preceding estimate. Its right-hand side is controlled by the first term on
		the right of the corresponding tame estimate. Taking $v=w$ and $v=\Q w$ in turn and adding the estimates for
		$j\ge0$ from Lemmas~\ref{lem:mixed-comm} and~\ref{lem:mixed-tame} proves all the assertions.
	\end{proof}
	
	\section{Coefficient errors in the cross term}\label{app:cross}
	\begin{lemma}[Variable-coefficient errors for the regularized cross-term operator]
		\label{lem:K-errors-whole-space}
		Let $\Omega=\mathbb R^d$ or $\Omega=\mathbb T^d$. The multipliers $K=\nabla(\mathbf{I}-\Delta)^{-1}$ and
		$M=\Lambda(\mathbf{I}+\Lambda^2)^{-1/2}$ are defined by the Fourier transform on $\mathbb R^d$ and by Fourier series on $\T$. Let
		$0<\alpha<1$, $v\in W^{1,\infty}(\Omega;\mathbb R^d)$, and $g,h\in W^{1,\infty}(\Omega)$. For $z\in
		L^2(\Omega)$, we have
		\begin{equation}\label{eq:K-transport-whole-space}
			\norm{[K,v\cdot\nabla]z}2
			\le C_d\norm{\nabla v}\infty\norm z2.
		\end{equation}
		The commutator is initially defined on smooth compactly supported functions in the whole space or on smooth
		periodic functions on the torus, and then extended by continuity to $L^2$. For any $z\in L^2(\Omega)$ and
		$w\in L^2(\Omega;\mathbb R^d)$, write $z_j=\Delta_jz$ and $w_j=\Delta_jw$. For all $j\ge-1$, we also have
		\begin{align}
			\norm{K(g\diver w_j)}2
			&\le C_d\norm g{W^{1,\infty}}\norm{w_j}2,
			\label{eq:K-g-whole-space}\\
			\left|\ip{g\nabla z_j}{K z_j}\right|
			&\le C_d\norm g{W^{1,\infty}}\norm{z_j}2^2.
			\label{eq:K-g-pair-whole-space}
		\end{align}
		The viscosity coefficient term satisfies
		\begin{align}
			&\norm{\Lambda^\alpha(hK z_j)}2
			+\norm{\diver^\alpha(hK z_j)}2
			\le C_{d,\alpha}\norm h{W^{1,\infty}}\norm{Mz_j}2
			\le C_{d,\alpha}\norm h{W^{1,\infty}}\norm{z_j}2.
			\label{eq:K-h-whole-space}
		\end{align}
		All constants are independent of $j$, and the estimates include the lowest block $j=-1$.
	\end{lemma}
	\begin{proof}
		In the whole space, let $H_t(x)=(4\pi
		t)^{-d/2}e^{-|x|^2/(4t)}$. The heat semigroup formula gives the convolution kernel of $K$ as
		$k(x)=\int_0^\infty e^{-t}\nabla H_t(x)\dd t$. Scaling of the Gaussian kernel gives
		\[
		\|\nabla H_t\|_1+\big\||x|\nabla^2H_t\big\|_1\le C_dt^{-1/2},
		\qquad
		\|k\|_1+\big\||x|\nabla k\big\|_1<\infty .
		\]
		On the torus, the kernel of $K$ is the $2\pi$-periodization of $k$, since its Fourier multiplier at $\ell\in\mathbb
		Z^d$ is $i\ell/(1+|\ell|^2)$. Using the distance on the torus in place of $|x|$ and summing over the
		periodic translates on a fundamental cell gives the same two $L^1$ bounds.
		
		We first work with smooth functions. Write the commutator as
		\[
		[K,v\cdot\nabla]z(x)
		=\int_{\Omega}k(y)\big(v(x-y)-v(x)\big)\cdot\nabla z(x-y)\dd y .
		\]
		Integrating by parts in $y$ and applying the Lipschitz bound for the coefficient difference and Young's
		convolution inequality gives
		\[
		\|[K,v\cdot\nabla]z\|_2
		\le \big(\big\||y|\nabla k\big\|_1\|\nabla v\|_\infty
		+\|k\|_1\|\diver v\|_\infty\big)\|z\|_2 .
		\]
		To justify this computation, first restrict the heat kernel integral to $t\ge\varepsilon$ and then use the
		preceding integrable bounds to pass to the limit as $\varepsilon\downarrow0$. This proves
		\eqref{eq:K-transport-whole-space}.
		
		The Fourier symbols show that $K$, $K\diver$, and $\diver K$ are bounded on $L^2$. In the first term use
		$K(g\diver w_j)=K\diver(gw_j)-K(\nabla g\cdot w_j)$. In the second term transfer the gradient from $z_j$ to
		$gK z_j$ to obtain
		\[
		\ip{g\nabla z_j}{K z_j}
		=-\ip{z_j}{\nabla g\cdot K z_j+g\diver K z_j}.
		\]
		This proves \eqref{eq:K-g-whole-space} and \eqref{eq:K-g-pair-whole-space}. Finally, the Plancherel or
		Parseval identity gives $\|K z_j\|_{H^1}=\|Mz_j\|_2$. Since $0<\alpha<1$, the $H^1$ product rule gives
		\[
		\|\Lambda^\alpha(hK z_j)\|_2+\|\diver^\alpha(hK z_j)\|_2
		\le 2\|hK z_j\|_{H^1}
		\le C\|h\|_{W^{1,\infty}}\|Mz_j\|_2 .
		\]
		Both sides of this estimate vanish on the periodic constant block. Smooth approximation and weak lower
		semicontinuity extend these conclusions to the Lipschitz coefficients and $L^2$ data of the lemma.
	\end{proof}
	\noindent{\bf{Acknowledgments:}}
	This research was supported in part by the National Natural Science Foundation of China under grant 12371221 and the National Key R\&D Program of China 2024YFA1013302. It was also supported
	by Shanghai Frontiers Science Center of Modern Analysis and the Fundamental Research Funds for the Central Universities.
	%		The research of Shengguo Zhu was also supported in part by 
	%		the National Natural Science Foundation of China under the Grant  12471212 
	%		and the Royal Society (UK)-Newton International 
	%		Fellowships NF170015.
	%		
	\bigskip 
	
	\noindent{\bf{Disclosure of AI assistance:}}
	The authors began drafting this manuscript in the first half of 2026. By that time, the authors had already established the overall framework of the proof, with only the details remaining to be worked out. After OpenAI announced its blow-up result for the Navier–Stokes equations with a smooth external force, the authors began using AI tools (GPT-6pro) to assist with language polishing, checking the proofs, and completing some straightforward proofs by analogy with existing arguments. The main ideas presented in this manuscript are entirely the authors' own.

\end{document}